\documentclass[11pt,twoside,a4paper]{article}
\usepackage{tikz}
\usepackage{charter}
\usepackage{amsthm}
\usepackage{amsmath,stmaryrd, mathrsfs}
\usepackage{amsfonts}
\usepackage{amssymb}
\usepackage{dsfont}
\usepackage{tikz-cd}
\usepackage{subcaption}
\usepackage{float}
\usepackage{url}
\usepackage{hyperref}
\usepackage{empheq}
\usepackage{booktabs}
\usepackage{import}
\usepackage{enumitem}
\usepackage[normalem]{ulem}
\usepackage{soul}
\usepackage{mhequ}
\makeatletter
\@MHreset
\makeatother
\usetikzlibrary{decorations.pathmorphing,backgrounds}

\usepackage{upgreek}

\usepackage{wrapfig}
\usepackage{pgfplots}

\usepackage{mathabx}

\usepackage[margin=2cm,top=3cm, bottom=2.7cm]{geometry}

\usepackage{fancyhdr}

\newtheorem{theorem}{Theorem}[section]
\newtheorem{lemma}[theorem]{Lemma}
\newtheorem{conjecture}[theorem]{Conjecture}
\newtheorem{proposition}[theorem]{Proposition}
\newtheorem{corollary}[theorem]{Corollary}

\theoremstyle{definition}
\newtheorem{definition}[theorem]{Definition}
\newtheorem{notation}[theorem]{Notation}

\theoremstyle{remark}
\newtheorem{remark}[theorem]{Remark}
\newtheorem{example}[theorem]{Example}

\newcommand{\R}{\BF{R}}

\newcommand{\St}{\mathrm{St}}
\newcommand{\Id}{\mathrm{Id}}
\newcommand{\ext}{\mathrm{ext}}
\newcommand{\inte}{\mathrm{int}}
\newcommand{\for}{\mathrm{for}}
\newcommand{\hc}{\mathrm{hc}}
\newcommand{\hhc}{\mathrm{hhc}}
\newcommand{\ihc}{\mathrm{ihc}}\newcommand{\lhc}{\mathrm{lhc}}

\newcommand{\mcG}{\mathcal{G}}

\newcommand{\Kappa}{\text{{\Large $\kappa$}}}

\usetikzlibrary{calc}

\tikzset{
  plein/.style={line width=0.9pt,line cap=round,line join=round},
  pointille/.style={plein,dash pattern=on 2.6pt off 3pt},
  champ/.style={font=\large,inner sep=1pt},
  insertion/.style={circle,draw=black,fill=white,line width=0.9pt,
                    minimum size=6.5mm,inner sep=0pt,font=\large},
  numero/.style={font=\small,inner sep=0pt}
}
\newcommand{\PointNoir}[1]{\fill (#1) circle[radius=2.6pt];}

\newcommand{\SommetsChaine}{%
  \coordinate (O) at (0,0);
  \coordinate (M) at (0.95,1.45);
  \coordinate (T) at (0.18,3.1);
}
\newcommand{\TroncChaine}{\draw[plein] (O) -- (M) -- (T);}
\newcommand{\DeuxPhiHaut}{%
  \node[champ,anchor=south east] at ($(T)+(-0.10,0.0)$) {$\varphi$};
  \node[champ,anchor=south west] at ($(T)+( 0.10,0.0)$) {$\varphi$};
}
\newcommand{\UnPhiHaut}{\node[champ,anchor=south] at ($(T)+(0,0.08)$) {$\varphi$};}
\newcommand{\UnPhiMilieu}{\node[champ,anchor=west] at ($(M)+(0.12,0)$) {$\varphi$};}
\newcommand{\DeuxPhiMilieu}{%
  \node[champ,anchor=west] at ($(M)+(0.12,0.18)$) {$\varphi$};
  \node[champ,anchor=west] at ($(M)+(0.12,-0.18)$) {$\varphi$};
}
\newcommand{\UnPhiBas}{\node[champ,anchor=north] at ($(O)+(0.0,-0.10)$) {$\varphi$};}

\newcommand{\ArcExterieur}{%
  \draw[pointille] (O) .. controls (-.90,0.90) and (-.90,2.1) .. (T)
    coordinate[pos=.50] (N);
  \PointNoir{N}
}
\newcommand{\ArcBas}{%
  \draw[pointille] (O) .. controls (0.00,0.80) and (0.45,1.28) .. (M)
    coordinate[pos=.5] (P);
  \PointNoir{P}
}
\newcommand{\ArcHaut}{%
  \draw[pointille] (M) .. controls (0.30,1.70) and (0.02,2.38) .. (T)
    coordinate[pos=.52] (P);
  \PointNoir{P}
}

\newcommand{\SommetsV}{%
  \coordinate (O) at (0,0);
  \coordinate (L) at (-1.05,2.05);
  \coordinate (R) at ( 1.05,2.05);
}
\newcommand{\BranchesV}{\draw[plein] (L) -- (O) -- (R);}
\newcommand{\PhiRacineV}{\node[champ,anchor=south] at (0,0.32) {$\varphi$};}
\newcommand{\DeuxPhiGaucheV}{%
  \node[champ,anchor=east] at (-1.23,1.88) {$\varphi$};
  \node[champ,anchor=east] at (-1.12,2.29) {$\varphi$};
}
\newcommand{\ArcheV}{%
  \draw[pointille] (L) .. controls (-0.84,2.62) and (0.84,2.62) .. (R)
    coordinate[pos=.5] (N);
  \PointNoir{N}
}

\newcommand{\PremierSimple}{%
  \coordinate (A) at (0,0);
  \coordinate (B) at (0,3.15);
  \draw[plein] (A)--(B);
  \draw[pointille] (B) .. controls (1.72,2.46) and (1.66,0.74) .. (A)
    coordinate[pos=.50] (P);
  \PointNoir{P}
  \node[champ,anchor=south east] at (-0.10,3.23) {$\varphi$};
  \node[champ,anchor=south west] at ( 0.10,3.23) {$\varphi$};
  \node[champ,anchor=north] at (0,-0.08) {$\varphi$};
}
\newcommand{\PremierVInterieur}{%
  \SommetsV \BranchesV
  \draw[pointille] (L) .. controls (-0.84,2.62) and (0.84,2.62) .. (R)
    coordinate[pos=.5] (N);
  \PointNoir{N}
  \draw[pointille] (O) .. controls (0.00,0.80) and (0.,1.2) .. (L)
    coordinate[pos=.6] (P);
  \PointNoir{P}
  \node[champ,anchor=east] at (-1.1,2.08) {$\varphi$};
  \node[champ,anchor=west] at (1.1,2.3) {$\varphi$};
  \node[champ,anchor=west] at (1.1,1.9) {$\varphi$};
}

\tikzset{
  pics/graphe 1/.style={code={
    \SommetsV
    \node[insertion] (Z) at (R) {$z$};
    \draw[plein] (L) -- (O) -- (Z);
    \draw[pointille]
      (L) .. controls (-0.84,2.62) and (0.66,2.60) .. (Z)
      coordinate[pos=.55] (N);
    \PointNoir{N}
    \DeuxPhiGaucheV \PhiRacineV
  }},
  pics/graphe 2/.style={code={\SommetsChaine \TroncChaine \ArcExterieur \ArcBas \DeuxPhiHaut \UnPhiMilieu}},
  pics/graphe 3/.style={code={\SommetsChaine \TroncChaine \ArcExterieur \ArcHaut \DeuxPhiHaut \UnPhiBas}},
  pics/graphe 4/.style={code={
    \SommetsChaine \TroncChaine 
    \draw[pointille] (O) .. controls (-0.38,0.92) and (-0.38,2.08) .. (T)
      coordinate[pos=.49] (P);
    \draw[pointille] (O) .. controls (-0.98,0.92) and (-0.98,2.08) .. (T)
      coordinate[pos=.49] (Q);
    \PointNoir{P}
        \PointNoir{Q}
    \UnPhiHaut \DeuxPhiMilieu
  }},
  pics/graphe 5/.style={code={
    \SommetsChaine
    \node[insertion] (Z) at (M) {$z$};
    \draw[plein] (O) -- (Z);
    \draw[plein] (Z) -- (T);
    \draw[pointille] (O) .. controls (-1.10,0.90) and (-1.02,2.45) .. (T)
      coordinate[pos=.50] (N);
    \PointNoir{N}
    \DeuxPhiHaut \UnPhiBas
  }},
  pics/graphe 6/.style={code={
    \SommetsV \BranchesV \ArcheV
    \draw[pointille] (L) .. controls (-0.74,1.70) and (0.74,1.70) .. (R)
      coordinate[pos=.50] (P);
    \PointNoir{P}
    \node[champ,anchor=south east] at (-1.18,2.12) {$\varphi$};
    \node[champ,anchor=south west] at ( 1.18,2.12) {$\varphi$};
    \PhiRacineV
  }},
  pics/graphe 7/.style={code={
    \SommetsChaine \TroncChaine
    \draw[pointille] (O) .. controls (-0.10,0.95) and (0.40,1.36) .. (M)
      coordinate[pos=.50] (P);
    \PointNoir{P}
    \draw[pointille] (M) .. controls (0.12,1.82) and (-0.10,2.46) .. (T)
      coordinate[pos=.5] (Q);
    \PointNoir{Q}
    \DeuxPhiHaut \UnPhiMilieu
  }},
  pics/graphe 8/.style={code={
    \SommetsChaine
    \node[insertion] (Z) at (T) {$z$};
    \draw[plein] (O) -- (M) -- (Z);
    \draw[pointille] (O) .. controls (-1.10,0.90) and (-1.02,2.45) .. (Z)
      coordinate[pos=.50] (N);
    \PointNoir{N}
    \DeuxPhiMilieu \UnPhiBas
  }},
  pics/graphe 9/.style={code={
    \SommetsV \BranchesV \ArcheV
    \draw[pointille]
      (R) .. controls (1.,2.5) and (2.,2.8) ..(2,2.5) .. controls (2.,2) and (1.,2.) .. (R)
      coordinate[pos=0] (P);
    \PointNoir{P}
    \DeuxPhiGaucheV \PhiRacineV
  }},
  pics/graphe 10/.style={code={
    \SommetsChaine \TroncChaine \ArcExterieur
    \draw[pointille] (T) .. controls (-0.32,3.6) and (-0.32,4.2) .. (0.18,4.2)
          .. controls (.68,4.2) and (.68,3.6) .. (T)
      coordinate[pos=0] (P);
    \PointNoir{P}
    \DeuxPhiMilieu \UnPhiBas
  }},
  pics/graphe 11/.style={code={
    \SommetsChaine \TroncChaine \ArcExterieur
    \draw[pointille] (M) .. controls (1.45,1.95) and (2.05,1.95) .. (2.05,1.45)
          .. controls (2.05,0.95) and (1.45,0.95) .. (M)
      coordinate[pos=0] (P);
    \PointNoir{P}
    \DeuxPhiHaut \UnPhiBas
  }},
  pics/graphe 12/.style={code={\PremierSimple}},
  pics/graphe 13/.style={code={\PremierVInterieur}},
   pics/graphe 14/.style={code={
    \draw[pointille] (0,0) .. controls (-0.5,.5) and (-.5,.75) .. (0,.75)
          .. controls (.5,.75) and (.5,.5) .. (0,0)
      coordinate[pos=0] (P);
    \PointNoir{P};
    \node[champ] at (0,0.34) {$\varphi$};
  }},
  pics/graphe 15/.style={code={
    \draw[pointille] (0,0) .. controls (-0.5,.5) and (-.5,.75) .. (0,.75)
          .. controls (.5,.75) and (.5,.5) .. (0,0)
      coordinate[pos=0] (P);
    \PointNoir{P}
     \draw[pointille] (0,1.25) .. controls (-0.5,1.75) and (-.5,2) .. (0,2)
          .. controls (.5,2) and (.5,1.75) .. (0,1.25)
      coordinate[pos=0] (Q);
    \PointNoir{Q};
    \draw[plein] (0,0) -- (0,1.25) ;
    \node[champ,anchor=north] at (0,1.74) {$\varphi$};
  }},
  pics/graphe 16/.style={code={
     \coordinate (A) at (0,0);
  \coordinate (B) at (0,1.5);
  \draw[plein] (A)--(B);
  \draw[pointille] (B) .. controls (.6,1.3) and (.6,.2) .. (A)
    coordinate[pos=.50] (P);
  \PointNoir{P}
   \draw[pointille] (B) .. controls (-.6,1.3) and (-.6,.2) .. (A)
    coordinate[pos=.50] (Q);
  \PointNoir{Q}
  \node[champ] at (0.,1.73) {$\varphi$};
  }},
}

\newcommand{\X}{\raisebox{-.4ex}{\includegraphics[scale=1.3]{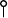}}}
\newcommand{\smallX}{\raisebox{-.4ex}{\includegraphics[scale=.9]{symbol1.pdf}}}
\newcommand{\bigtree}{\raisebox{-.96ex}{\includegraphics[scale=1.15]{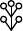}}}
\newcommand{\Xthree}{\raisebox{-.5ex}{\includegraphics[scale=1.3]{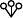}}}

\newcommand{\bdtau}{\boldsymbol{\tau}}
\newcommand{\eps}{\varepsilon}

\newcommand{\RG}{\mathrm{RG}}
\newcommand{\RGS}{\mathrm{RGS}}
\newcommand{\CT}{\mathrm{CT}}
\newcommand{\mfd}{\mathfrak{d}}
\renewcommand{\S}{{\BF S}}
\newcommand{\T}{{\BF T}}
\newcommand{\op}{\mathrm{op}}
\newcommand{\gr}{\mathrm{gr}}

\DeclareMathAlphabet{\BF}{OT1}{ptm}{bx}{n}
\DeclareMathAlphabet{\CB}{U}{BOONDOX-calo}{m}{n}

\newcommand{\mcX}{\mathcal X}

\newcommand{\bfi}{\BF i}

\newcommand{\mcY}{\mathcal Y}
\renewcommand{\P}{\BF P}
\renewcommand{\L}{\BF L}
\newcommand{\I}{\BF I}
\newcommand{\E}{\BF E}
\newcommand{\C}{\BF C}
\newcommand{\N}{\BF N}
\newcommand{\Z}{\BF Z}
\newcommand{\1}{\BF 1}

\newcommand{\mfT}{\mathfrak T}

\newcommand{\eqdef}{\stackrel{\mbox{\tiny\rm def}}{=}}
\newcommand{\eqlaw}{\stackrel{\mbox{\tiny\rm law}}{=}}
\newcommand{\rmd}{\mathrm d}
\newcommand{\supp}{\mathrm{supp}}
\newcommand{\rmh}{\mathrm h}
\newcommand{\rmD}{\mathrm D}
\newcommand{\rmN}{\mathrm N}

\let\emph\relax
\DeclareTextFontCommand{\emph}{\bfseries}

\newcommand{\nnorm}[1]{{\vert\kern-0.25ex\vert\kern-0.25ex\vert #1 
    \vert\kern-0.25ex\vert\kern-0.25ex\vert}}

\makeatletter 
\newcommand*{\bigcdot}{}
\DeclareRobustCommand*{\bigcdot}{%
  \mathbin{\mathpalette\bigcdot@{}}%
}
\newcommand*{\bigcdot@scalefactor}{.5}
\newcommand*{\bigcdot@widthfactor}{1.15}
\newcommand*{\bigcdot@}[2]{%
  \sbox0{$#1\vcenter{}$}
  \sbox2{$#1\cdot\m@th$}%
  \hbox to \bigcdot@widthfactor\wd2{%
    \hfil
    \raise\ht0\hbox{%
      \scalebox{\bigcdot@scalefactor}{%
        \lower\ht0\hbox{$#1\bullet\m@th$}%
      }%
    }%
    \hfil
  }%
}
\makeatother

\definecolor{fixviolet}{rgb}{0.50,0.00,0.78}

\title{Local well-posedness of the multicomponent dynamical $\Phi^4_4$}
\author{L\'eonard Ferdinand\footnote{Email: \href{mailto:leonard.ferdinand@mis.mpg.de}{leonard.ferdinand@mis.mpg.de}, Max Planck Institute for Mathematics in the Sciences, Leipzig, Germany.} 
}
\date{ }

\begin{document}

\pagestyle{fancy}

\maketitle

\vspace{-1cm}

\begin{abstract}
   We use the renormalisation group flow approach to singular PDEs introduced by Kupiainen~\cite{Kupiainen2016} to study the local well-posedness of the $\R^N$-valued dynamical $\Phi^4_4$ equation, for $N$ sufficiently large. We construct some probabilistically strong solutions on $[0,T]\times\T^4$, where $T$ is a random time of existence measurable with respect to the white noise and almost surely non-zero. The dynamical $\Phi^4_4$ model is a critical equation with renormalisation group flow driven by the flow of the coupling constant. The only nontrivial solutions to the flow of the coupling generate a nonlinear term which lacks coercivity, but those solutions vanish logarithmically at short distances, thereby protecting the equation from developing any covariance blow-up. The proof relies on a multiscale Kolmogorov argument, which avoids constructing an infinite enhancement of the noise by instead working with an $n$-dependent but finite number of polynomials in the noise for each scale $n\geqslant|\log T|/(2\log L)$. This step requires yet another small deterministic parameter on top of the random time $T$: our proof relies on the large $N$ expansion of vector models to obtain this smallness. 
\end{abstract}

\vspace{-.1cm}

\noindent\hspace{1cm}{\small\textit{{Keywords.}} Singular SPDEs; Renormalisation Group.}

\noindent\hspace{1cm}{\small\textit{{MSC classification.}} Primary: 60H15, Secondary: 35R60; 81T17.}

\vspace{-.35cm}

\setcounter{tocdepth}{2}
\begingroup
  \hypersetup{hidelinks}
  \tableofcontents
\endgroup

\section{Introduction and main results}

The vector-valued dynamical $\Phi^4_4$ equation is the four dimensional Langevin dynamics with O($N$)$\times\Z_2$-invariant quartic potential. In other words, it is the noisy gradient descent
 \begin{equs}\label{eq:phi44alpha}
    (\partial_{0}-\Delta)u &=
       g |u|^2u+ r u+\sqrt{2}\xi\,,       
  \end{equs}
where $N\geqslant1$ denotes the number of components,
\begin{equs}
    u:[0,T]\times \T^4\ni (x_0,{\tt x})=x\mapsto u(x)=(u_i(x))_{i=1}^N\in \R^N\,,
\end{equs}
$|u|^2\eqdef \sum_{i=1}^N u_i^2$, and $\xi$ is an $\R^N$-valued four dimensional space-time white noise.

The dynamical $\Phi^4_4$ is an instance of a singular equation: the almost sure regularity of space-time white noise on $\R\times\T^4$ being $-3^-$, naive Schauder theory does not allow us to hope for a solution of regularity better than $-1^-$. As a matter of fact, it is even an instance of a critical equation, since it enjoys the following formal scale invariance on $\R\times\R^4$ and at $r=0$: for $\lambda\in(0,1)$, the rescaling $u_\lambda(x)\eqdef \lambda u(\lambda^2x_0,\lambda {\tt x})$ of the solution to \eqref{eq:phi44alpha} solves
 \begin{equs}
    (\partial_{0}-\Delta)u_\lambda &=
       g |u_\lambda|^2u_\lambda+ \lambda^2r u_\lambda+\sqrt{2}\xi_\lambda\,,
  \end{equs}
where ${\xi}_\lambda\eqdef \lambda^3\xi(\lambda^2x_0,\lambda {\tt x})\eqlaw\xi$ is still white.

In the present work, we are concerned with showing that, for $N$ large enough and for a suitable initial condition, the above system has local solutions up to a random time $T^\omega$. As often when studying singular equations, it will turn out that the formal expression \eqref{eq:phi44alpha} is not a good starting point in order to make sense of the solution. In the particular case of the dynamical $\Phi^4_4$ equation, in order to make sense of the nonlinearity, we will have to let both the mass term $r$ and the inverse coupling constant $1/g$ diverge. In this regard, if anything, the starting point should be the heuristic formulation 
\phantomsection
 \begin{equs}\label{eq:phi44version1}\tag{$\Phi^4_4$}
    (\partial_{0}-\Delta)u &=
       (1/\infty) |u|^2u- \infty u+\sqrt{2}\xi\,.      
  \end{equs}

  Some motivation to the above expression of the dynamical $\Phi^4_4$ is given in our main result, Theorem~\ref{thm:1} below. In order to state it, we need to introduce some notation. There and throughout the article, we fix $L>1$ large enough, we denote by $G$ the heat kernel on $\R\times\T^4$, and we are given a scale decomposition $(G_{-n})_{n\geqslant0}$ of the heat kernel, such that $G=\lim_{n\nearrow\infty}G_{-n}$ and $G_{-n}$ is supported after time $L^{-2n}$ for every finite $n$. We refer to Definition~\ref{def:heatkerneldecomposition} for a precise introduction of the scale decomposition of heat kernel.

Then, we introduce the logarithmic H\"older-Besov spaces in which we will prove the convergence of the solution.
\begin{definition}
We fix a smooth partition of unity $(\chi_{i})_{i\geqslant0}$ on $\R_{\geqslant0}$ where $\chi_0$ is supported in a ball of unit radius and $\chi_i$ is supported in an annulus of radius $L^i$ for $i\geqslant 1$, and we set $\CB D\eqdef |-\partial_0^2+(-\Delta)^2|^{1/4}$.

Then, for every $\alpha<0$ and $\beta<0$, we denote by
$\CB C^{\alpha,\beta}(\R\times\T^4)$ the space of those Schwartz distributions with finite norm
\begin{equs}
    \|f\|_{\CB C^{\alpha,\beta}(\R\times\T^4)}
    \eqdef
    \sup_{i\geqslant0}
    L^{\alpha i}(1+i)^\beta
    \|\chi_i(\CB D) f\|_{L^\infty(\R\times\T^4)}
  \,.
\end{equs}
For $T>0$, we also define some logarithmic H\"older-Besov spaces on $[0,T]\times\T^4$, setting
\begin{equs}
    \|f\|_{\CB C^{\alpha,\beta}([0,T]\times\T^4)}
    \eqdef
    \inf_{g\!\upharpoonright_{\!(0,T)\times\T^4}=f}
    \|g\|_{\CB C^{\alpha,\beta}(\R\times\T^4)}\,.
\end{equs}
\end{definition}
  Finally, for every $n_{\max}\geqslant N^6$, we denote by
    \begin{equs}
     \X^{(n_{\max})}\eqdef \sqrt 2 (G_{-n_{\max}}-G_0)\xi
\end{equs}
the smooth solution to the linearised problem and, for every pair $(\Theta,R)\in\R^2$, we denote by $u^{(n_{\max})}\equiv u^{(n_{\max})}(\Theta,R)$ the smooth solution to the fixed point problem 
 \begin{equs}\label{eq:eqforunmax}
    u^{(n_{\max})} = \X^{(n_{\max})} + G_{-n_{\max}}\big( \1_{\geqslant0}(g_{-n_{\max}} |u^{(n_{\max})}|^2u^{(n_{\max})}+ r_{-n_{\max}} u^{(n_{\max})}+\sqrt{2}(\partial_0-\Delta)G_0\xi)\big)\,,
\end{equs}
  where $g_{-n_{\max}}(\Theta,R)>0$ and $r_{-n_{\max}}(\Theta,R)\in\R$ are respectively called the \textit{bare coupling constant} and the \textit{bare mass} $r_{-n_{\max}}$, and are parametrised by the pair $(\Theta,R)\in\R^2$. The bare coupling constant will be expressed in terms of the \textit{$\beta$-function} of the multicomponent $\Phi^4_4$ model, 
  \begin{equs}
    \beta_2\eqdef \frac{1+8/N}{8\pi^2}\,.
  \end{equs}

\begin{theorem}\label{thm:1}
    Fix $\Theta,R\in\R$, $L\geqslant1$ sufficiently large, and $N\geqslant 1$ sufficiently large depending on $L$, $\Theta$ and $R$, alongside a scale $n_{\max}\geqslant N^6$.
    
    The bare coupling constant and the bare mass are uniquely determined by the choice of the pair $(\Theta,R)$ parametrising their renormalised values (see \eqref{eq:firsttimeBCcouplings} for an exact relation), and they satisfy
\begin{equs}
    \begin{aligned}\label{eq:barecouplingsthm}
    g_{-n_{\max}}(\Theta,R)&=\frac{N^{-1}}{\beta_2\log L n_{\max}+f_{-n_{\max}}(\Theta,R)}\quad\text{with}\quad |f_{-n_{\max}}(\Theta,R)|\leqslant N^6 \log n_{\max}\,,\\
   | r_{-n_{\max}}(\Theta,R)|&\leqslant N L^{2n_{\max}}/n_{\max}\,.
    \end{aligned}
\end{equs}
Moreover, there exist a random time $0\leqslant T\equiv T^\omega\leqslant L^{-2N^6}$ and a random constant $C_{\smallX}\equiv C_{\smallX}^\omega(N)>0$ satisfying the moment estimates 
\begin{equs}
    \E[T^{-\sqrt{\log N}/4}]&<\infty \quad\text{and}\quad
      \E[C_{\smallX}^p]^{1/p}\lesssim_L p^{1/2}+N^{1/2}\;\;\;\text{for}\;p\geqslant1 \,,
\end{equs}
and such that the following holds. The sequences of regularised solutions $(u^{(n_{\max})})$ and of regularised linear solutions $(\X^{(n_{\max})})$ converge as $n_{\max}\nearrow\infty$ in probability with respect to the topology of $\CB C^{-1,-5/8}([0,T]
\times \T^4)$ to some limits $u$ and $\X$ satisfying 
    \begin{equs}\label{eq:logHbesovnorm}
  \| u-\X \|_{\CB C^{-1,-1/2}([0,T]\times\T^4,\ell^2_N)}&\leqslant N^{-1/14} \,,
    \\
        \| \X\|_{\CB C^{-1,-1/2}([0,T]\times\T^4,\ell^2_N)}&\leqslant C_{\smallX} \,.       
    \end{equs}
\end{theorem}

Therefore, the random distribution $u$ constructed in the above theorem is the solution to the multicomponent dynamical $\Phi^4_4$ equation \eqref{eq:phi44version1} on $[0,T]\times\T^4$, with initial condition
\begin{equs}
    u(0,{\tt x})=\X(0,{\tt x})= \sqrt{ 2}(G-G_0)\xi (0,{\tt x})\,.
\end{equs}

We formulate below some remarks regarding our main result.

\begin{remark}[Parametrisation of solutions, renormalised coupling, and regularity]
    We construct a two-parameter family of solutions $u(\Theta,R)$. This corresponds to the fact that the $\Phi^4$ equation on the torus has two free parameters: $\Theta$ should be thought of as a finite shift of the inverse coupling $1/g$ and $R$ as a finite shift of the mass $r$. The finite shift of the mass can also be interpreted as the value of the mass at unit distances, or \textit{renormalised mass}. When $\Theta$ is positive, it can be interpreted as the value of the inverse coupling at unit distances; the coupling being positive, this picture does not hold for $\Theta\leqslant0$. In particular, despite the fact that \eqref{eq:phi44version1} has a coupling $1/\infty$ in front of the cubic term, there is absolutely no reason to expect the solution to be Gaussian/the renormalised coupling to be null: the way we wrote \eqref{eq:phi44version1} is only meant to express the fact that (like in the subcritical regime) the short scale behaviour of the solution should match the short scale behaviour of the linear solution. In the renormalisation group language, we say that the solution is a perturbation of the trivial ultraviolet fixed point. We believe the logarithmic H\"older-Besov regularity \eqref{eq:logHbesovnorm} of the solution to be the optimal regularity of both the linear solution and the solution to \eqref{eq:phi44version1}. However, we do not know if the logarithmic regularity of $u-\X$ is optimal.
\end{remark}
\begin{remark}[Role of the large-$N$ assumption]\label{rem:instanton}
    We use $1/N$ as a small perturbative parameter. One may therefore wonder whether the restriction to sufficiently
    large $N$ in our main result is purely technical. Martin Peev has communicated to me the following heuristic argument obtained with the use of AI, and suggesting that the answer might be negative, and that the need for $N$ large enough might have a nonperturbative origin.

    Recall that the asymptotically free trajectory
    \eqref{eq:barecouplingsthm} forces us to consider a positive coupling in front of the cubic nonlinearity. From a large field point of view this can have bad consequences: it could happen that large fluctuations occurring at arbitrarily small scales might prevent the existence of solutions on any positive time interval. To see this, we fix a scale $L^{-n}$ and consider the equation at this scale. Performing
    a parabolic rescaling and multiplying the rescaled
    field by $\sqrt{g_{-n}}$, we end up considering the small noise problem
    \begin{equs}
        (\partial_0-\Delta)v
        =|v|^2v+\sqrt{2g_{-n}}\xi\,.
    \end{equs}
    It is a noisy gradient descent with energy
    \begin{equs}
        E(v)\eqdef\int_{\R^4}
        \Big(\frac12|\nabla v(x)|^2-\frac14|v(x)|^4\Big)
        \rmd x\,.
    \end{equs}
   At null noise, setting $g_{-n}=0$, it admits
    the explicit stationary solution
    \begin{equs}
        v_{\mathrm{inst}}(x)=\Big(\frac{\sqrt 8}{1+|{\tt x}|^2},0,\dots,0\Big)\,,\qquad
        E( v_{\mathrm{inst}})=\frac14\int_{\R^4} |v_{\mathrm{inst}}(x)|^4\rmd x
        =\frac{8\pi^2}{3}\,,
    \end{equs}
    which is called an \textit{instanton}.

    A formal large deviation argument then suggests
    that the cost of reaching this energy barrier
    in a given parabolic box is of exponential order
    \begin{equs}
        \exp\Big(-\frac{8\pi^2}{3g_{-n}}\Big)\,.
    \end{equs}
    On the other hand, for any fixed $t>0$, there
    are of order $tL^{6n}$ parabolic boxes of scale
    $L^{-n}$ in $[0,t]\times\T^4$.
    In view of the asymptotics of $g_{-n}$ given in \eqref{eq:barecouplingsthm}, the balance
    between these two effects is thus given by
    \begin{equs}
        tL^{6n}\exp\Big(-\frac{8\pi^2}{3g_{-n}}\Big)
        =tL^{(6-(N+8)/3+o(1))n}
        =tL^{((10-N)/3+o(1))n}\,.
    \end{equs}
    Interestingly, this expression vanishes
    exponentially fast for $N>10$, while it diverges
    for $N<10$, regardless of how small $t$ is chosen. It suggests that the dynamical $\Phi^4_4$ equation for $N<10$ might well not have any local-in-time solution. Of course, the above argument is entirely
    heuristic, and establishing the occurrence
    of such large fluctuations at the level of the regularised dynamics is a question which we do not address in the present work. Nevertheless, it suggests that the restriction
    to large $N$ might be intrinsic to the problem.
\end{remark}
\begin{remark}[Choice of the initial solution]\label{rem:IC}
    We chose to start at the stationary solution to the linearised problem. In fact, we could start arbitrarily close to equilibrium, adding more and more trees, but the choice of the order of truncation would be quite arbitrary. However, we cannot start \textit{at equilibrium} since we do not even prove that the equilibrium distribution exists and, in fact, due to the positivity of the coupling $g_{-n_{\max}}$ (see the discussion around \eqref{eq:asymptfreedom}) we do not expect the equilibrium distribution to even exist. On the other hand, note that we do not know how to start away from equilibrium without introducing a divergence resulting in an infinite initial condition. Indeed, when solving the equation on $[0,T]\times\T^4$ the mass counterterm possibly depends on time and, after removal of its stationary value, it can still diverge on the null time hyperplane.\footnote{Starting exactly at null initial condition should also eliminate this renormalisation, but we think that starting close to equilibrium is more natural.} Working close to equilibrium allows us to avoid this difficulty (we refer to the discussion around \eqref{eq:flotbintro} for more details).
\end{remark}

\begin{remark}[Construction of maximal solutions]
    We construct a local-in-time solution, and we do not make any claim regarding its maximality. In fact, we are very far from being able to even restart the solution, since we start at the stationary linear value, and the solution is possibly very far from it. Moreover, we are forced to construct an enhancement of the noise which is not stationary in time. In the subcritical regime, it is always possible to avoid doing so, since the non-stationary directions are also irrelevant. In the critical case, they are marginal, and we do not know how to prove that they are not problematic using some pathwise methods and a stationary driver. 
\end{remark}

\hspace{1cm}

\noindent\textbf{Organisation of the article:} The end of the present section is dedicated to some discussion regarding the literature, the proof strategy, and to setting up some notation. Then, the proof is divided into three steps. First, the probabilistic step carried out in Section~\ref{sec:sectiononcumulants}, when we construct some graph amplitudes which control the size of the cumulants of the force coefficients. Then, in Section~\ref{sec:3}, we use these graph amplitudes to control the cumulants of the force coefficients alongside the trajectory of effective coupling. This involves a dynamical system argument performed in Section~\ref{sec:constructioncouplings}, which provides us with an interpretation of renormalisation as the need for a backward flow of the inverse coupling and the mass. The last step is the deterministic construction of the solution achieved in Section~\ref{sec:4}. It relies on a Kolmogorov argument (see Section~\ref{sec:Kolmogorov}), the choice of a good event where to perform the pathwise argument (see Section~\ref{sec:goodeven}), the pathwise construction of the effective force (see Section~\ref{sec:effectiveforce}) and finally the convergence of regularised solutions (see Section~\ref{sec:constructsolution}). Theorem~\ref{thm:1} is proved at the end of Section~\ref{sec:constructsolution}.

\hspace{1cm}

\noindent\textbf{Acknowledgment:} I thank Ajay Chandra, Simon Gabriel and Martin Peev for numerous discussions regarding critical models and equations. I thank Lorenzo Agabiti, Alberto Bonicelli, Viet Dang, Aur\'elien Minguella and Peter Paulovics for giving some feedback regarding the presentation of the material. I thank Martin Peev for communicating to the me to heuristic argument explained in Remark~\ref{rem:instanton}. Finally, I warmly thank Ajay Chandra for finding, with the help of AI agents, a missing term in the flow of the coupling $b_{\bigcdot}$ in an earlier version of the article (see the fourth item of the AI declaration below).

\hspace{1cm}

\noindent\textbf{Use of AI declaration:} The ideas and the proof strategy presented in the present article were developed without the use of AI tools. In the later stages of the redaction of the manuscript, I used ChatGPT to fix some errors in the earlier versions, to improve the presentation, and to fix the typos. I list below some technical points I owe to my use of ChatGPT:
\begin{itemize}
    \item I was not able to find a kernel of order four which was non-anticipative, the kernel introduced in \eqref{eq:Jmu} was suggested to me by ChatGPT.
    
    \item In an earlier version, I was performing the extraction of the counterterms using the heat kernel on $\R\times\R^4$. ChatGPT helped me figure out how to pass to the periodic heat kernel introducing the compactly supported function $\chi$ whose periodisation is equal to one (see Definition~\ref{def:1-19}).
    
    \item ChatGPT pointed out to me that I was using a flow equation for the coupling which was ignoring the boundary effect coming from the fact that the flow is restricted to $\llbracket -n_{\max},-n_{\min}\rrbracket$. In the notation of Lemma~\ref{lem:flowg}, I was using $\beta_2$ instead of $\beta^{(n_{\max})}_{2,-n}$ as a second order term of the flow. I subsequently used ChatGPT to compute the exact expression of $\beta^{(n_{\max})}_{2,-n}$.
    
    \item I was advised by Ajay Chandra, who noticed it with the help of AI agents, that I was missing the contribution of order $b_{-n}g_{-n}$ to the flow of the boundary value mass $b_{\bigcdot}$, treating it as $\CB O(g_{-n}^2)$, which is not quite correct. The effect of this contribution is discussed around \eqref{eq:flotbintro}.

    \item ChatGPT helped figure out how to perform a Kolmogorov estimate in the vector valued case, more precisely how to commute the operator norm as multilinear operator $(\R^N)^m\rightarrow \R^N$ with the probabilistic $L^p_\omega$-norm, see the proof of Lemma~\ref{lem:kolmofornormop}. This is a classical Kolmogorov argument.

    \item I was constructing the effective force without paying attention to the grading of the force. As a result, I was breaking the grading when extracting the expectation of a force coefficient of degree greater than one and placing it inside the flow of some coupling (because the couplings are of degree one). ChatGPT showed to me how to fix this issue introducing the trajectory $(U_{-n})$, see Definition~\ref{def:4-9}. This correction has a mild effect on the flow equation~\eqref{eq:RGflow}, replacing it by \eqref{eq:RGgr}.
    
    \item I asked ChatGPT to help me think about the extension by zero of the solution after the time of existence, in order to be able to control its usual H\"older-Besov norm based on a Littlewood-Paley decomposition (which has an anticipative kernel). I was aware of the fact that Hairer defines modeled distributions with blow-up near the null-time hyperplane, and indeed ChatGPT indicated to me that I should adapt the argument of \cite[Proposition~6.9]{Hairer14} to the non-anticipative regularisation setting (see Lemma~\ref{lem:zero-extension}).
\end{itemize}

\subsection{Literature and related problems}

The proof of Theorem~\ref{thm:1} relies on a pathwise approach called the flow approach, which was introduced by Kupiainen~\cite{Kupiainen2016,KupiainenMarcozzi2017} in order to study local well-posedness of some subcritical singular equations, drawing some inspiration from rigorous renormalisation group techniques~\cite{DIMOCK_2013,BauerschmidtBrydgesSlade2019}. Pathwise approaches to singular PDEs have known an important development since 2014, when they were extended throughout the subcritical regime, using some refined analytic techniques. They mainly fall into three categories:
\begin{itemize}
    \item Regularity structures \cite{Hairer14}, which are based on a local expansion of the solution. In this framework, local well-posedness of a wide class of subcritical parabolic equations was formulated as a quite general black-box theorem~\cite{CH16,BHZ19,BCCH21}.
    \item Fourier decompositions, such as paracontrolled calculus \cite{GIP15,bringmann2022invariantgibbsmeasuresdimensional}, random tensors \cite{Deng2022Random} and random averaging operators \cite{DengNahmodYue2024}. These have proved particularly efficient in order to deal with dispersive equations, where counting estimates on the repartition of the eigenvalues of the Laplacian play a key role.
    
    \item Renormalisation group flow approaches~\cite{Kupiainen2016,Duch21,GR23}, which are based on a scale decomposition of both the solution and the right-hand side of the equation.
\end{itemize}

In the subcritical regime, the results obtained with these approaches are comparable, as well as the difficulties that they present. In particular, both in the context of regularity structures~\cite{LOTT21} and of the flow approach~\cite{Duch21,gKPZFlow}, some inductive constructions of the moments of the polynomials in the noise driving the equation have been developed, allowing for a systematic treatment of some classes of equations.

\subsubsection{Critical equations}

The present article is a tentative to extend some of the results and methods developed in the subcritical case to some critical models. For the present time, the study of critical singular parabolic equations has mostly focused on the following two models:
\begin{enumerate}
    \item The high dimensional stochastic heat flow~\cite{MuellerTribe2004}:
    \begin{equs}\label{eq:hdSHF}\tag{hdSHF}
        (\partial_0-\tfrac{1}{2}\Delta)u=\sqrt\beta u\xi\,,
    \end{equs}
where $u:\R_{\geqslant0}\times\R^d\rightarrow\R$, $d\geqslant3$ and $\xi$ is white in time and of covariance $|\bigcdot|^{-2}$ in space.

    \item The stochastic heat flow~\cite{CaravennaSunZygouras2023,CaravennaSunZygouras2023bis,tsai2024stochasticheatflowmoments,caravenna2026critical2dstochasticheat}:
 \begin{equs}\label{eq:SHF}\tag{2dSHF}
        (\partial_0-\tfrac{1}{2}\Delta)u=(1/\infty) u\xi\,,
    \end{equs}
    where $u:\R_{\geqslant0}\times\R^2\rightarrow\R$ and $\xi$ is a space-time white noise. Recently, the solution theory for the stochastic heat flow was extended so as to be able to consider the logarithm of the solution to \eqref{eq:SHF}~\cite{berger2026critical2dkpzprocess}, which solves the two dimensional KPZ equation:
     \begin{equs}\label{eq:KPZ}\tag{2dKPZ}
        (\partial_0-\tfrac{1}{2}\Delta)u=\tfrac{1}{2}|\nabla u|^2+(1/\infty) \xi\,.
    \end{equs}
    \end{enumerate}

Interestingly, solutions were made sense of for these two models using very different perspectives. For the high dimensional stochastic heat flow~\eqref{eq:hdSHF}, convergence of the solution is directly obtained in $L^2_\omega$ and is thus probabilistically extremely strong. For the two dimensional heat flow~\eqref{eq:SHF} on the other hand (and hence the two dimensional KPZ equation), not only the solution is obtained as a limit in law, but also it was proved that it cannot be measurable with respect to the original Gaussian driver, since it is a black noise~\cite{gu2025stochastic}. \eqref{eq:SHF} now is a very well understood model, the growth of its moments and its intermittency are investigated in \cite{LiuZygouras2026,BergerTurchiZygouras2026}.

In this regard, the result stated in Theorem~\ref{thm:1} for the multicomponent dynamical $\Phi^4_4$ is intermediate: the equation admits some probabilistically strong solutions, which are measurable with respect to the noise, but those solutions only exist up to a random time or, equivalently, on a nice event. We would like to give some motivation for why, in the critical case, certain equations can have such drastically different behaviours.

In the subcritical regime, the behaviour of the different components of the right-hand side of the equation is essentially encompassed by scaling. A signature of critical equations is that they can have one or several marginal couplings, whose evolution is not dictated by scaling, and therefore becomes extremely sensitive to the fine structures of the nonlinearity of the equation. In this regard, while all parabolic subcritical equations are quite similar, one should not expect to find a general argument allowing to control a wide class of critical equations, since the very existence of solutions hugely depends on the equation itself. 

The renormalisation group and its random analogue in the case of singular equations provide us with a set of tools allowing us to formulate some heuristic reasonings regarding the behaviour of critical equations, based on the flow of their marginal parameters.
\begin{enumerate}
    \item In terms of power counting, \eqref{eq:hdSHF} has one marginal coupling, the wave-function $z=(z_0,z_1)$, which is the coupling which one can place in front of the heat operator, adding $-z_0\partial_0 u+z_1\Delta u$ to the right-hand side. Note that for this equation the covariance of the noise $\beta$ is irrelevant, since the noise is of regularity $-2^-$, and the space-time dimension is $2+d\geqslant 5$, so the covariance of the noise is integrable. Moreover, for \eqref{eq:hdSHF}, the wave-function has a trivial flow. This is due to a fine property of the covariances of the Picard iterates of the noise, which comes from the fact that the noise is white in time, so that mass renormalisation boils down to Wick ordering/an It\^o-Stratonovich correction, and wave-function renormalisation is absent. In other words, \eqref{eq:hdSHF} simply does not have any marginal coupling. The triviality of the flow of the couplings also entails that all the trees of different sizes satisfy the same estimates. In fact, the solution to the equation is exactly scale invariant~\cite{kuzgun2024timedependentaveragescriticallongrange}.
    \item \eqref{eq:SHF} has a second marginal coupling on top of the wave-function: the covariance of the noise $\beta$, corresponding to adding $\sqrt\beta u\xi$ to the right-hand side of the equation. While for the same reason as for \eqref{eq:hdSHF} the flow of the wave-function is trivial, this is not the case of the flow of the covariance of the noise. In fact, the flow of the noise can be computed exactly, since the only object contributing is the noise multiplied by the solution to the linear equation, and the flow of the covariance of the noise is given by 
    \begin{equs}\label{eq:flotbeta}
        \beta_{-n+1}=\frac{\beta_{-n}}{1- \tfrac{\log L}{2\pi}\beta_{-n}}\simeq \beta_{-n}+\tfrac{\log L}{2\pi}\beta_{-n}^2+\CB O(\beta_{-n}^3)
        \,.
    \end{equs}
    The flow equation \eqref{eq:flotbeta} cannot be solved forward in $n$. However, it has a family of backward solutions which can be extended up to $\infty$, given by
    \begin{equs}\label{eq:asymptfreedomforbeta}
        \beta_{-n}=\frac{(2\pi/\log L)}{n+\Theta}\,,\quad \Theta\in\R\,,
    \end{equs}
    and which interestingly satisfy $\lim_{n\nearrow\infty}\beta_{-n}=0$. Such a phenomenon is known as \textit{asymptotic freedom}. As a side remark, note that those trajectories are not global, and stop at $n=\lfloor-\Theta\rfloor+1$, and that $\beta_{-n}>0$ regardless of the value of the parameter $\Theta$: this is essential, $\beta_{-n}$ being a covariance term, it had better be positive.

    \item \eqref{eq:phi44version1} in turn has three marginal couplings: the coupling $g|u|^2u$, the aforementioned wave-function and the aforementioned covariance of the noise. This makes it a relatively rich model from a renormalisation group flow perspective. Indeed, whenever the flow involves several couplings, the question becomes to know what is the coupling responsible for the dominant behaviour of the flow. We start by discussing the behaviour of the coupling. The flow of $g_{-n}$ is driven by the second order contribution, so it takes the form 
    \begin{equs}\label{eq:flowgintro}
        g_{-n+1}= g_{-n}+\beta_2 \log L N g_{-n}^2+\big(\beta^2_2 (\log L)^2+\beta_3\log L\big) N^2 g_{-n}^3+\CB O(g_{-n}^4)\,,\quad \beta_2,\beta_3>0\,.
    \end{equs}
    Note that thanks to the fact that $\beta_2>0$, this flow is extremely similar to \eqref{eq:flotbeta}, and in fact its solutions are backward trajectories of the form
    \begin{equs}\label{eq:asymptfreedomforg}
        g_{-n}=\frac{N^{-1}}{\beta_2 \log L n +\beta_3/\beta_2  \log n+\Theta+\CB O(\log n/n)}\,,\quad \Theta\in\R\,.
    \end{equs}
    In particular, right like what happened for $\beta_{-n}$ for \eqref{eq:SHF}\footnote{We apologise for the clash of notation between the $\beta$-functions $\beta_2$ and $\beta_3$ and the effective covariance of the noise $(\beta_{-n})$. Both notations are common, albeit in different communities.}, the backward trajectories can be completed all the way to $\infty$, $g_{-n}$ vanishes like $1/n$ at infinity, we have no guarantee that $g_{-n}$ can be continued up to $-\infty$\footnote{In the present work, this difficulty is handled by the fact that the time of existence is smaller than $L^{-2N^6}$ and $N$ was chosen sufficiently large depending on $\Theta$. Interestingly, finite time blow-up of the nonlinear renormalisation group evolution (known as the Landau pole) seems to constrain us to put a deterministic upper bound on the local time of existence.}, and regardless of the choice of parameter calibrating the trajectory (so regardless of $f_{-n_0}$ for some finite $n_0$) we have 
    \begin{equs}\label{eq:asymptfreedom}
        g_{-n}\underset{n\nearrow\infty}{\mathrel{\scalebox{1.5}{$\sim$}}} \frac{1}{\beta_2 N \log L n}\,.
    \end{equs}
In particular, $g_{-n}$ is asymptotically positive. In other words, \eqref{eq:phi44version1} displays the same asymptotic freedom as \eqref{eq:SHF}, and the rigidity of the sign of the couplings. While the positivity of the covariance of the noise $\beta_{-n}$ appeared as promising, here, from a large field point of view, the positivity of $g_{-n}$ is very discouraging, and implies that the dynamical $\Phi^4_4$ probably should not have global solutions, since the nonlinearity is not coercive. In fact, in the scalar case $N=1$, triviality of the equilibrium distribution is proved~\cite{Aizenman_2021}. On the other hand, from an analytic perspective, the fact that $g_{-n}$ vanishes is extremely promising, since it means that the critical model retains the main characteristic of subcritical equations: the larger the amplitudes, the more convergent (except that now it is the logarithmic power counting which is convergent). Let us now turn to the interplay between the flows of the three marginal couplings. Wave-function is generated by the same counterterms as mass, but the counterterm of size one being local, it does not have any wave-function, so the flow of $z_{-n}$ takes the form
  \begin{equs}
        z_{-n+1}=z_{-n}+\CB O(g_{-n}^2)\,.
    \end{equs}
The flow of the wave-function can be solved forward starting from 0 at infinity, and 
\begin{equs}
    z_{-n}=\CB O(g_{-n})=\CB O(1/n)\,.
\end{equs}
We say that the wave-function is \textit{marginally irrelevant}: right as any irrelevant direction, it vanishes at short distances, but logarithmically so. In particular, it does not require any renormalisation. The key property of the $\Phi^4_4$ dynamics is that this property is shared by the covariance of the noise. Indeed, the first random field contributing to the flow of the covariance of the noise $\beta_{-n}$ is $\Xthree$, which is a tree containing one cubic vertex, so its covariance contains two occurrences of the coupling, and therefore 
\begin{equs}
    \beta_{-n+1}=\beta_{-n}+\CB O(g_{-n}^2)\Rightarrow  \beta_{-n}=\CB O(g_{-n})=\CB O(1/n)\,.
\end{equs}
In other words, the heuristic based on the lowest order contributions to the renormalisation group flow predicts that the covariances of the trees generated by the dynamical $\Phi^4_4$ model are all finite, provided the coupling is correctly renormalised, and therefore follows an asymptotically free trajectory. More details can be found about this observation in Section~\ref{sec:covariancenoise}.
\end{enumerate}

\begin{conjecture}
In view of the above discussion, it seems legitimate to conjecture that the mechanism responsible for the lack of measurability with respect to the noise of \eqref{eq:SHF} is precisely the need to renormalise the covariance of the noise in such a way that it goes to zero in the ultraviolet. We therefore conjecture that critical equations such as \eqref{eq:hdSHF} and \eqref{eq:phi44version1} where only expectations are renormalised while the strength of the noise remains of unit size have probabilistically strong solutions, and that critical equations such as \eqref{eq:SHF} and \eqref{eq:KPZ} where the covariance of the noise is marginal and undergoes a renormalisation sending it to zero at short distances can only be solved in the sense of convergence in law. In the latter case, we also conjecture that the law of the solution is always going to be a black noise.
\end{conjecture}

\begin{remark}[Triviality, asymptotic freedom and subcritical regime]
    We would like to point out another property of the renormalisation group equations \eqref{eq:flotbeta} and \eqref{eq:flowgintro}. Recall that these equations cannot be solved forward in scale and that their multiple possible backward solutions share the rigid structures \eqref{eq:asymptfreedomforbeta} and \eqref{eq:asymptfreedomforg}. In order to understand where this rigidity comes from, it can be tempting to solve  \eqref{eq:flotbeta} and \eqref{eq:flowgintro} forward starting close to $\infty$ and forcing the initial condition to be the one we are interested in. For the effective coupling of the dynamical $\Phi^4_4$ for instance, recall that one would prefer to have a negative coupling. One can therefore try to solve \eqref{eq:flowgintro} starting from $g_{-n_{\max}}<0$. Sadly, the trajectory obtained in this way is trivial: we have, for every fixed $n$
    \begin{equs}
   g_{-n_{\max}}=g<0\Rightarrow  g_{-n}\underset{n_{\max}\nearrow\infty}{\mathrel{\scalebox{1.5}{$\sim$}}}
-\frac{1}{\beta_2 N\log L(n_{\max}-n)}
\underset{n_{\max}\nearrow\infty}{\mathrel{\scalebox{1.5}{$\sim$}}}
-\frac{1}{\beta_2N\log L n_{\max}}\,.
    \end{equs}   
We call this regime the \textit{trivial regime}.

It turns out that the triviality of the flow with $g<0$ slightly pierces through the boundary $g=0$, and survives if $g_{-n}$ is taken positive but not sufficiently large. Indeed, in order to have a nontrivial limit, $g_{-n_{\max}}$ should be chosen to lie exactly on the trajectory \eqref{eq:asymptfreedomforg}:
 \begin{equs}
   g_{-n_{\max}}&=\frac{1}{\beta_2 N \log L n_{\max} +\beta_3/\beta_2 N \log n_{\max}+N\Theta+\CB O(\log n_{\max}/n_{\max})}\\ &\Rightarrow  g_{-n}\underset{n_{\max}\nearrow\infty}{\mathrel{\scalebox{1.5}{$\sim$}}}
 \frac{1}{\beta_2 N \log L n +\beta_3/\beta_2 N \log n+N\Theta+\CB O(\log n/n)}
\,.
    \end{equs} 
If however $g_{-n_{\max}}$ is chosen positive but of even slightly smaller magnitude, then triviality is back. Nonetheless, the following regime has recently gained a lot of attention:
    \begin{equs}
   g_{-n_{\max}}&=\frac{\gamma}{\beta_2N \log L n_{\max}}\,,\; \gamma\in(0,1)\\&\Rightarrow  g_{-n}\underset{n_{\max}\nearrow\infty}{\mathrel{\scalebox{1.5}{$\sim$}}}
 \frac{\gamma}{
        \beta_2N(\log L)
        \big((1-\gamma)n_{\max}+\gamma n\big)}
\underset{n_{\max}\nearrow\infty}{\mathrel{\scalebox{1.5}{$\sim$}}}
 \frac{\gamma}{1-\gamma}
    \frac{1}{\beta_2N(\log L)n_{\max}}\,.
    \end{equs}   
In the literature, it is known as the \textit{subcritical regime}. \eqref{eq:flotbeta} admits the analogous regime, with $\beta_3=0$. The motivation for studying the so called subcritical regime comes from the fact that it somewhat interpolates between the linear case $\gamma=0$ and the nonlinear and nontrivial case $\gamma=1$ being at the same time nonlinear and trivial. This subcritical regime has been investigated for \eqref{eq:SHF}~\cite{CaravennaSunZygouras2017}, \eqref{eq:KPZ}~\cite{CSZ2020KPZ} and, recently, for the four dimensional elliptic Anderson equation \cite{GabRos26,deng2026fourdimensionalandersonmodelcase}, which is a model analogous to the heat flow but where the noise is not white in time, thereby allowing for a factorial number of contractions.\footnote{Recently, some AI-generated results regarding the four dimensional elliptic Anderson equation in the full subcritical regime and in the critical window were annonced [\href{https://github.com/Humanize-Math/Humanize-Anderson}{Humanize Anderson}].} For these equations, it was proved that solutions in the subcritical regime are deterministic and have Gaussian fluctuations. Note that in the subcritical regime, one can even consider some nonlinear modifications of \eqref{eq:SHF}~\cite{DG2022ForwardBackward,DG2023Renormalization}. 
It is an interesting question to ask whether the techniques developed in the present work allow us to prove the triviality of the solution when the value of the bare coupling is fixed either in the trivial regime, or in the subcritical regime (because the bare equation does not have a small parameter in front of the noise, one espects the solution in the subcritical regime to be Gaussian, not deterministic, still with Gaussian fluctuations). Note that the subcritical regime provides one with another small parameter besides $T$ and $1/N$, namely the value of $\gamma$.
\end{remark}

\begin{remark}[Two-loop $\beta$-function]
The two-loop $\beta$-function of the multicomponent $\Phi^4_4$ model is $
\beta_3 =\frac{9+42/N}{64\pi^4N}$ (see~\cite[Eq.~(3.21)]{FeiGiombiKlebanovTarnopolsky2015}). Our asymptotic~\eqref{eq:barecouplingsthm} is slightly less accurate than \eqref{eq:asymptfreedomforg} due to the fact that, in the present work, we do not compute the two-loop $\beta$-function in the dynamical case. However, we are convinced that its value matches the stationary one, and that doing the computation should definitely not present any challenge for LLMs. In fact, we conjecture that the flows of the additional two marginal couplings appearing in the dynamics, namely the time component $z_0$ of the wave-function and the covariance of the noise, should exactly cancel out. This is based on the observation that $e^{-V(x)}\rmd x$ is also invariant under the tweaked Langevin dynamics
\begin{equs}
    (1+z_0)\partial_t X_t= -\nabla V(X_t)+ \sqrt{2(1+z_0)}\xi\,.
\end{equs}
\end{remark}

Besides models with asymptotic freedom and nontrivial solutions, another class of critical singular PDEs which has been studied are the two dimensional anisotropic KPZ equation and Burgers equations. These have Gaussian solutions throughout a subcritical regime parametrised by $\gamma>0$~\cite{CET2023WeakCoupling,CGT2024Burgers} and even outside the subcritical regime~\cite{CET2023Superdiffusivity,CMT2025Burgers}. These studies rely on the existence of an explicit Gaussian invariant measure. Let us also point out that one can consider critical singular initial value problems, such a question has been investigated for the Allen-Cahn equation in a regime analogous to the subcritical regime~\cite{Gabriel2025AllenCahn}.

\subsubsection{Other critical models}

To conclude this review of the literature, we would like to point out that to the best of our knowledge, four nontrivial critical EQFT measures have been studied, besides critical singular SDEs: the four dimensional Yang-Mills measure~\cite{Balaban1987RGI,Balaban1988RGII,Balaban1988Convergent,Balaban1989LargeFieldI,Balaban1989LargeFieldII,Magnen1993YM4}, the two dimensional O($N$) nonlinear $\sigma$-models~\cite{Balaban1980}, the two dimensional Gross-Neveu model~\cite{Disertori:1999hs,Duch:2024gn}, and the $\Phi^4_4$ measure of the Moyal noncommutative space~\cite{Grosse:2014:ConstructionPhi44}. The reason for this relatively low number of studies is that critical models tend to be scarce (think of the absence of any $\Phi^4$ measure in four dimensions). The Gross-Neveu model is a fermionic model, and therefore does not have any large field problem, in the sense that its perturbative series does not have a factorial growth. This property is shared by \eqref{eq:hdSHF} and \eqref{eq:SHF}, which explains why those equations were the first critical PDEs to have been studied. The $\Phi^4_4$ measure on Moyal space enjoys a nice integrability property, and its Schwinger–Dyson equations were solved explicitly. The four dimensional Yang-Mills measure has given rise to a huge body of very technical literature and we would like to point out the fact that, recently, the renormalisation group flow approach of Balaban was used by OpenAI in its tentative to make some progress on the Yang-Mills existence and mass gap millennium problem.\footnote{OpenAI also released a preprint about the O(3) nonlinear $\sigma$-model.} We hope that the present article provides a gentle entry to the use of renormalisation group techniques in the context of critical models.

Besides critical EQFT models, we would like to conclude pointing out two extensions of the problem of the ultraviolet completion of critical theories. First, a hierarchical version of the so-called wrong sign $\Phi^4_4$ was constructed~\cite{GawedzkiKupiainen1985}. It is a complex integral which allows one to bypass triviality working with a negative coupling. Second, EQFTs can exist beyond the critical dimension, in the presence of some nontrivial ultraviolet fixed point. In particular, the construction of the Gross-Neveu model in three dimensions was investigated~\cite{deCalanFariaMagnenSeneor1991}, using the fermionic Wilson-Fisher fixed point as an ultraviolet fixed point.

 \subsection{Strategy of the proof}

 \subsubsection{Renormalisation group flow}
We are interested in solving the initial value problem
 \begin{empheq}[left=\empheqlbrace]{equation}
\label{eq:formalphi4}\tag{Formal $\Phi^4_{4}$}
  \begin{aligned}
    (\partial_{0}-\Delta)u &=
       (1/\infty) |u|^2u-\infty u+\sqrt{2}\xi\quad \text{on }(0,T]\times \T^4\,,\\
       u&=\X\!\!\upharpoonright_{x_0=0}\quad\qquad\qquad\hspace{38pt}\text{on }\quad\{0\}\times\T^4\,.
  \end{aligned}
\end{empheq}
Recast in a mild form formulation, the above system reads
\begin{equs}\label{eq:ICforceS}
    u =G\big( \1_{\geqslant0}S[u]+\delta_0\otimes \X(0,\bigcdot)\big)\,,\quad S[u]\eqdef (1/\infty) |u|^2u-\infty u+\sqrt{2}\xi\,,
\end{equs}
where $G$ denotes the four dimensional heat kernel, $\1_{\geqslant0}(x)$, the indicator function that $x_0$ is nonnegative, and $\delta_0$ the Dirac supported on the null-time hyperplane.

We seek a solution $u$ which is a perturbation of the solution to the stationary linear equation. Letting 
\begin{equs}
v\eqdef u -\X\,,\quad \X\eqdef \sqrt2(G-G_0)\xi\,,
\end{equs}
we have the following fixed point problem for $v$:
\begin{equs}\label{eq:Defv}
    v =G\big( \1_{\geqslant0}(S[\X+v]-\sqrt2\xi+\sqrt2(\partial_0-\Delta)G_0\xi)\big)\,.
\end{equs}
To establish the above, we wrote $\X\eqdef \sqrt2(G-G_0)\xi=\sqrt2G\big(1-(\partial_0-\Delta)G_0\big)\xi$ and used the semigroup property, which implies that 
\begin{equs}
      G\big( \delta_0\otimes \X(0,\bigcdot)\big) = G\big( \1_{\leqslant 0} \big(\sqrt2\xi-\sqrt2(\partial_0-\Delta)G_0\xi\big)\big)\,.
\end{equs}

Note that, in view of \eqref{eq:Defv}, $v(0,\bigcdot)=0$, so $u$ has initial condition $\X(0,\bigcdot)$. For some more comments regarding the choice of initial condition, we refer to Remark~\ref{rem:IC}.

Writing
\begin{equs}
    T[v]\eqdef S[\X+v]-\sqrt2\xi+\sqrt2(\partial_0-\Delta)G_0\xi\
\end{equs}
    and
    \begin{equs}
        \label{eq:number9}
    F[v]\eqdef \1_{\geqslant0}T[v]=\1_{\geqslant0}\big( S[\X+v]-\sqrt2\xi+\sqrt2(\partial_0-\Delta)G_0\xi\big)\,,\qquad
\end{equs}
the fixed point problem for $v$ takes the more amenable form
\begin{equs}
    v=G\big(F[v]\big)\,.
\end{equs}

We now describe the main ingredients of the discrete renormalisation group flow approach. For a gentle introduction to this method, we refer to~\cite{ferdinand2026discretergflowhierarchical}. Let $(G_{-n})_{n\geqslant0}$ denote a scale decomposition of the heat kernel, see Section~\ref{sec:Scale decompositionoftheheatkernel} for the explicit construction. We denote by $v_{-n}$ the \textit{effective solution} defined as
\begin{equs}\label{eq:defeffectivesolution}
    v_{-n}=G_{-n}\big(F[v]\big)\,.
\end{equs}
The aim of the renormalisation group approach is to build up the fixed point problem for the effective solution $v_{-n}$, the so called \textit{effective equation}:
\begin{equs}\label{eq:effectiveequation}
    v_{-n}=G_{-n}\big(F_{-n}[v_{-n}]\big)\,,
\end{equs}
$F_{-n}$ being the \textit{effective force}.

Note that in going from the definition \eqref{eq:defeffectivesolution} of the effective solution to the effective equation \eqref{eq:effectiveequation}, we made the replacement
\begin{equs}\label{eq:Fisconstant}
    F[v]=F_{-n}[v_{-n}]\,.
\end{equs}
Plugging 
\begin{equs}
    v=v_{-n}+v-v_{-n}=v_{-n}+(G-G_{-n})F[v]=v_{-n}+(G-G_{-n})F_{-n}[v_{-n}]
\end{equs}
inside the force $F$ on the right-hand side of \eqref{eq:Fisconstant}, we obtain the relation 
\begin{equs}
F_{-n}[v_{-n}] = F[v_{-n}+(G-G_{-n})F_{-n}[v_{-n}]]\,.
\end{equs}
In fact, setting
\begin{equs}
    \Gamma_{-n+1}\eqdef G_{-n}-G_{-n+1}\,,
\end{equs}
we have the telescoping relation
\begin{equs}
F_{-n+1}[v_{-n+1}] &= F[v_{-n+1}+(G-G_{-n+1})F_{-n+1}[v_{-n+1}]]\\
&=
F[v_{-n+1}+\Gamma_{-n+1}
F_{-n+1}[v_{-n+1}]+
(G-G_{-n})F_{-n}[v_{-n}]]\\
&=
F_{-n}[v_{-n+1}+\Gamma_{-n+1}
F_{-n+1}[v_{-n+1}]]
\,.
\end{equs}
In other words, the right-hand sides $(F_{-n})$ of the effective equations solved by the effective solution form a trajectory of effective forces related by the \textit{renormalisation group flow} equation
\begin{equs}\label{eq:RGflow}
    F_{-n+1} &=F_{-n}[\bigcdot+\Gamma_{-n+1}
F_{-n+1}[\bigcdot]]\,.
\end{equs}

A solution $(F_{-n})$ to \eqref{eq:RGflow} is a trajectory of \textit{random} functionals in the field $v$. In order to construct such a trajectory, the classical approach is to expand the effective force in polynomials in the field and the different couplings. In our vector-valued setting, those polynomials are indexed by trees. We introduce below an index set for the effective force.

\begin{definition}
    We denote by $\mfT$ the set of all open rooted trees $\tau=(V_\tau,E_\tau,r_\tau)$ satisfying the following:
    \begin{enumerate}
        \item The vertex set $V_\tau$ is partitioned as $V_\tau=V_\tau^\inte \sqcup V^\ext_\tau$ into internal and external vertices.
        \item The root $r_\tau\in V^\ext_\tau$ is an external vertex. $E_\tau^\ext$ is the set of those edges which connect an internal vertex to an external vertex, its complement being $E_\tau^\inte$.
        \item The internal vertex set is further partitioned as $V_\tau^\inte=V_\tau^g \sqcup V^{r,z}_\tau \sqcup V_\tau^b \sqcup V_\tau^l$. Vertices in $V_\tau^g$ have three children, vertices in $V_\tau^{r,z}$ and $V_\tau^b$ have one child, and vertices in $V^l_\tau$ have no child (they are the internal leaves). The child of a vertex in $V^b_\tau$ must be a leaf (either internal or external).

         \item The external vertex set is further partitioned as $V_\tau^\ext=V_\tau^f \sqcup \{r_\tau\}$. Vertices in $V_\tau^f$ are the external leaves of $\tau$, we denote by $m_\tau\eqdef |V_\tau^f|$ their number. We must have 
         \begin{equs}\label{eq:upperboundmtau}
            m_\tau\leqslant 2|V^g_\tau|+1\,.
         \end{equs}
        
        \item The internal edge set is partitioned as $E_\tau^\inte= E_\tau^\for\sqcup E_\tau^\hc$, with edges in $E_\tau^\hc$ connecting a vertex in $V_\tau^{g,r,z,b}\eqdef V_\tau^g \sqcup V^{r,z}_\tau \sqcup V_\tau^b $ to a vertex in $V_\tau^l$ and edges in $E_\tau^\for$ connecting two vertices in $V_\tau^{g,r,z,b}$. We denote by $|\tau|\eqdef |V_\tau^{g,r,z,b}|$ the \textit{size} of $\tau$.

    \end{enumerate}
Trees in $\mfT$ are called $\Phi^4$\textit{-trees}. We denote by 
\begin{equs}
    o_\tau\eqdef 3|V^g_\tau|+|V^{r,z}_\tau|+|V^{b}_\tau|-m_\tau
\end{equs}
the \textit{order} of $\tau$, and write $\mfT_{o\geqslant1}$ to denote the set of those $\Phi^4$-trees with positive order. In view of the condition \eqref{eq:upperboundmtau}, $\mfT\setminus\mfT_{o\geqslant1}$ only contains three trees denoted $g$, $m$ and $b$, each having one internal vertex respectively in $V^g_\tau$, $V^{r,z}_\tau$ and in $V^b_\tau$ and no internal edge.
\end{definition}
\begin{example}
    The primary example of tree we will use is 
    \begin{equs}
        \tau=\bigtree\,.
    \end{equs}
    It satisfies $m_\tau=0$, $|\tau|=2$, $|V^g_\tau|=2$ and $|V_\tau^{r,z}|=|V_\tau^b|=0$. Leaves which are noises are pictured as circles.
\end{example}

We assume that the effective force can be expanded over a collection of \textit{effective force coefficients} $(\upzeta_{-n}^\tau)^{\tau\in\mfT}$ as
\begin{equs}
    \begin{aligned}
   \label{eq:ansatzforce}
    F_{-n}[v]&=\1_{\geqslant0}g_{-n}|v|^2 v+\1_{\geqslant0}r_{-n}v+\1_{\geqslant0}z_{-n}\cdot\partial^2 v+\delta_{0}b_{-n} v\\&\quad+\1_{\geqslant0}\sqrt 2(\partial_0-\Delta)G_0\xi+{\sum_{\tau\in\mfT_{o\geqslant1}}}\upzeta_{-n}^{\tau}[v^{\otimes m_\tau}]\,,
    \end{aligned}
\end{equs}
where we view $z_{-n}=(z_{0,-n},z_{1,-n})$ as $\R^2$ valued, and set
\begin{equs}
    z_{-n}\cdot\partial^2 v\eqdef z_{0,-n}(-\partial_0)v+  z_{1,-n}\Delta v\,.
\end{equs}
We call $g_{-n}$ the \textit{effective coupling constant}, $r_{-n}$ the \textit{effective relevant direction} or the \textit{effective mass}, $z_{-n}$ the \textit{effective wave-function} and $b_{-n}$ the \textit{effective boundary value mass}.    

Moreover, we assume that for every $\tau\in\mfT_{o\geqslant1}$, $\upzeta_{-n}^\tau$ is defined to be of homogeneity:
\begin{itemize}
    \item $m_\tau$ under rescaling of the field $v$,
    \item $|V^g_\tau|$ under rescaling of the trajectory of force coefficients $(\upzeta_{-n}^g)$ where $g\in \mfT\setminus \mfT_{o\geqslant1}$ is the tree of null order with $|V^g_g|=1$, 
 \item $|V^{r,z}_\tau|$ under rescaling of the trajectory of force coefficients $(\upzeta_{-n}^m)$ where $m\in \mfT\setminus \mfT_{o\geqslant1}$ is the tree of null order with $|V^{r,z}_m|=1$, \item 
  $|V^{b}_\tau|$ under rescaling of the trajectory of force coefficients $(\upzeta_{-n}^b)$ where $b\in \mfT\setminus \mfT_{o\geqslant1}$ is the tree of null order with $|V^{b}_b|=1$, 
    \item $2|V_\tau^g|+1-m_\tau$ under rescaling of the noise $\xi$. 
\end{itemize} 

Note that $\upzeta^\tau_{-n}$ being $m_\tau$-linear in the field, it is also a multilinear operator $(\R^N)^{m_\tau}\rightarrow \R^N$.

Now that we are equipped with an ansatz \eqref{eq:ansatzforce} and a recursion relation \eqref{eq:RGflow} for the effective force, we would like to start implementing the recursive construction of the effective force. This, however, requires fixing an initial value. In the earlier discussion, we specified the initial value of the effective force in \eqref{eq:ICforceS} and \eqref{eq:number9}: at the formal level, it reads 
\begin{equs}\label{eq:icforcetwotimes}
    F_{-\infty}[v]= \1_{\geqslant0}\big((1/\infty) |\X+v|^2(\X+v)-\infty(\X+v)+\sqrt2(\partial_0-\Delta)G_0\xi\big)\,.
\end{equs}

In other words, the initial value of the force must contain two divergent quantities, the mass and the inverse of the coupling. In order to make the question of the divergent bare force rigorous, we need to introduce an ultraviolet regularisation.

\subsubsection{Ultraviolet regularisation}

The singularity of \eqref{eq:phi44version1} makes it necessary to construct the solution as the limit of a sequence of approximations. We thus introduce a smooth approximation $u^{(n_{\max})}$ to the solution $u$ defined as
\begin{equs}
u^{(n_{\max})}\eqdef  \X^{(n_{\max})}+v^{(n_{\max})}
\end{equs}
where
\begin{equs}
\X^{(n_{\max})}\eqdef\sqrt 2 (G_{-n_{\max}}-G_0)\xi\,,    
\end{equs}
and $v^{(n_{\max})}$ solves the fixed point problem
\begin{equs}\label{eq:Defvnmax}
    v^{(n_{\max})} =G_{-n_{\max}}\big( \1_{\geqslant0}(S_{-n_{\max}}[\X^{(n_{\max})}+v^{(n_{\max})}]-\sqrt 2\xi+\sqrt 2(\partial_0-\Delta)G_0\xi)\big)\,.
\end{equs}
Here, we want $S_{-n_{\max}}$ to be compatible with the heuristic expression given in \eqref{eq:ICforceS}, so we aim to be able to take it of the form
\begin{equs}
    S_{-n_{\max}}[u]=g_{-n_{\max}}|u|^2 u+r_{-n_{\max}}u +\sqrt 2 \xi\,,
\end{equs}
where $1/g_{-n_{\max}}$ and $r_{-n_{\max}}$ are allowed to diverge as $n_{\max}$ is sent to infinity.

Therefore, in view of the relation \eqref{eq:number9} between $S$ and $F$, the initial condition for the force or \textit{bare force} should be
\begin{equs}\label{eq:ansatzforcenmax}
    F_{-n_{\max}}[v]=\1_{\geqslant0} \big(
   S_{{-n_{\max}}}[\sqrt 2(G_{-n_{\max}}-G_0)\xi+v]-\sqrt 2\xi+\sqrt 2(\partial_0-\Delta)G_0\xi
\big)\,.
\end{equs}

The aim of the renormalisation group will be to construct a trajectory of effective solutions
\begin{equs}
    v_{-n}^{(n_{\max})}\eqdef G_{-n}\big(   F_{-n_{\max}}[v^{(n_{\max})}]\big)
\end{equs}
with final condition 
\begin{equs}
    v_{-n_{\min}}=0 \;\text{on}\; [0,L^{-2n_{\min}}]\times \T^4\,,
\end{equs}
alongside a trajectory of effective forces
\begin{equs}
    F^{(n_{\max})}_{-n}
\end{equs}
with initial condition $F^{(n_{\max})}_{-n_{\max}}\equiv F_{-n_{\max}}$ given by \eqref{eq:ansatzforcenmax}.

In fact, the effective force is sufficient to reconstruct the regularised solution $u^{(n_{\max})}$ thanks to the relation 
\begin{equs}
u^{(n_{\max})}\eqdef  \X^{(n_{\max})}+G_{-{n_{\max}}}\big(F^{(n_{\max})}_{-n_{\min}}[v^{(n_{\max})}_{-n_{\min}}]\big)= \X^{(n_{\max})}+G_{-{n_{\max}}}\big(F^{(n_{\max})}_{-n_{\min}}[0]\big)\,,
\end{equs}
and convergence of the approximation $u^{(n_{\max})}$ will then stem from the convergence of the trajectory of effective forces.

\begin{remark}
    We could consider some other ultraviolet regularisations, such as working with a smooth noise obtained by mollification. We chose to adopt the above ultraviolet regularisation since it comes in handy notation-wise. Indeed, in any case, because of the need for a backward flow of the mass and the coupling, we would need to construct truncated trajectories between $n_{\min}$ and $n_{\max}$ and then to prove their convergence. With our choice, we also use $n_{\max}$ as a regularisation scale. Any other ultraviolet regularisation would force us to add yet another scale $n_{\mathrm{reg}}$, and to control stability in both $n_{\max}$ and $n_{\mathrm{reg}}$.
\end{remark}

\subsubsection{The stationary force and the translated force}

In order to fully define the renormalisation group flow transformation relating the effective forces at different scales, we still need to give our choice of effective couplings. In general, we would like the couplings to capture the behaviour of the directions which might be amplified under the linear evolution, and which are therefore harder to control. This is why we need to understand more precisely the linearisation of the renormalisation group flow \eqref{eq:RGflow}. To do so, note that \eqref{eq:RGflow} can be rewritten as
\begin{equs}\label{eq:RGflowlinear}
    F_{-n+1} &=F_{-n}+\int_0^1 \rmD F_{-n}[\bigcdot+\tau\Gamma_{-n+1}
F_{-n+1}[\bigcdot]]\Gamma_{-n+1}
F_{-n+1}[\bigcdot] \rmd\tau\,.
\end{equs}
In other words, the linearisation of the renormalisation group flow equation is the evolution
\begin{equs}
     F_{-n+1} &=F_{-n}\,.
\end{equs}
We seek an effective force which behaves like the noise, that is to say blows up like $L^{3n}$ at short distances. On the other hand, the typical field $v$ at which we expect to evaluate the solution should only blow up like the solution to the linear equation, so like $L^n$. This implies that, under the linear evolution, a certain force coefficient $\upzeta^\tau_{-n}$ is amplified by a factor 
\begin{equs}
    L^{3-m_\tau}\,.
\end{equs}
This means that the directions which are amplified under the flow  correspond to those force coefficients $\upzeta_{-n}^\tau$ with $m_{\tau}\leqslant 3$. In other words, we can expect that 
\begin{equs}
    \upzeta^\tau_{-n} \sim L^{(3-m_\tau)n}\,.
\end{equs}
In fact, we only need to consider the cases $m_\tau=1,3$, since otherwise $\upzeta_{-n}^\tau$ would contain an odd number of occurrences of the noise, and would therefore be automatically centred. Moreover, we only need to consider the local parts of the force coefficients, since they inherit an exponential off-diagonal decay from the heat kernel, which implies that their nonlocal parts are more regular. Finally, because the couplings are deterministic, we are only allowed to extract the expectations of the force coefficients. Here, a small twist in this picture comes from the fact that, due to the indicator function in \eqref{eq:ansatzforcenmax}, the effective force $F$ is not necessarily stationary in distribution in time, and therefore those expectations might depend on time. This is why we will take the couplings $(g_{-n},r_{-n},z_{-n})$ as the local parts of the expectations of some different force coefficients, the stationary force coefficients.

\begin{definition}\label{def:SandT}
    We denote by $S^{(n_{\max})}=(S^{(n_{\max})}_{-n})$ and $T^{(n_{\max})}=(T^{(n_{\max})}_{-n})$ respectively the \textit{stationary effective force} and the \textit{translated effective force}, which are the solutions to the renormalisation group flow \eqref{eq:RGflow} on $\llbracket -n_{\max},-n_{\min}\rrbracket$ with initial conditions respectively given by
\begin{equs}\label{eq:ansatzforceSnmax}
    S_{-n_{\max}}[u]=g_{-n_{\max}}|u|^2 u+r_{-n_{\max}}u +\sqrt 2 \xi
\end{equs}
and
\begin{equs}
    T_{{-n_{\max}}}[u]= S_{{-n_{\max}}}[\sqrt 2(G_{-n_{\max}}-G_0)\xi+u]-\sqrt 2\xi+\sqrt 2(\partial_0-\Delta)G_0\xi\,.
\end{equs}
\end{definition}

As we did for $F^{(n_{\max})}$, we expand the stationary force and the translated force onto some force coefficients called the \textit{stationary force coefficients} and \textit{translated force coefficients}, writing
\begin{equs}\label{eq:ansatzS}
    S^{(n_{\max})}_{-n}[u]&=g_{-n}|u|^2u+r_{-n}u+z_{-n}\cdot\partial^2 u+\sqrt 2 \xi+\sum_{\tau\in\mfT_{o\geqslant1}}\upxi_{-n}^{\tau}[u^{\otimes m_\tau}]\,,\\
     T^{(n_{\max})}_{-n}[u]&=g_{-n}|u|^2u+r_{-n}u+z_{-n}\cdot\partial^2 u+\sqrt 2(\partial_0-\Delta)G_0\xi+\sum_{\tau\in\mfT_{o\geqslant1}}\uplambda_{-n}^{\tau}[u^{\otimes m_\tau}]\,.
\end{equs}
To lighten the notation, we omitted the superscript ${(n_{\max})}$ on all the quantities of the right-hand sides.

The interest of the translated force lies in the fact that it is directly related to the stationary force via the algebraic relation
\begin{equs}\label{eq:fromStoTintro}
    T^{(n_{\max})}_{-n}[u]= S^{(n_{\max})}_{{-n}}[\sqrt 2(G_{-n}-G_0)\xi+\sqrt 2(G_{-n_{\max}}-G_{-n})(\partial_0-\Delta)G_0\xi+u]-\sqrt 2\xi+\sqrt 2(\partial_0-\Delta)G_0\xi\,.\qquad
\qquad\qquad
\end{equs}
The fact that the force $(T^{(n_{\max})}_{-n})$ defined by \eqref{eq:fromStoTintro} solves \eqref{eq:RGflow} is an immediate consequence of the telescoping structure of the renormalisation group flow:
    \begin{equs}
    T^{(n_{\max})}_{-n+1}[u]
    &=S^{(n_{\max})}_{-n+1}\Big[
        u+\sqrt 2(G_{-n+1}-G_0)\xi
        +\sqrt 2(G_{-n_{\max}}-G_{-n+1})(\partial_0-\Delta)G_0\xi
      \Big]
      -\sqrt 2\xi+\sqrt 2(\partial_0-\Delta)G_0\xi
    \\
    &=S^{(n_{\max})}_{-n}\Big[
        u+\sqrt 2(G_{-n+1}-G_0)\xi
        +\sqrt 2(G_{-n_{\max}}-G_{-n+1})(\partial_0-\Delta)G_0\xi
    \\
    &\qquad\qquad
        +(G_{-n}-G_{-n+1})
        \big(T_{-n+1}[u]+\sqrt 2\xi-\sqrt 2(\partial_0-\Delta)G_0\xi\big)
      \Big]
      -\sqrt 2\xi+\sqrt 2(\partial_0-\Delta)G_0\xi
    \\
    &=S^{(n_{\max})}_{-n}\Big[
        u+(G_{-n}-G_{-n+1})T_{-n+1}[u]
        +\sqrt 2(G_{-n}-G_0)\xi
    \\
    &\qquad\qquad
        +\sqrt 2(G_{-n_{\max}}-G_{-n})(\partial_0-\Delta)G_0\xi
      \Big]
      -\sqrt 2\xi+\sqrt 2(\partial_0-\Delta)G_0\xi
    \\
    &=T^{(n_{\max})}_{-n}\Big[
        u+(G_{-n}-G_{-n+1})T_{-n+1}[u]
      \Big]\,.
\end{equs}

 \subsubsection{Extraction and flow of the effective couplings}

As anticipated, the stationary force contains some directions which could undergo some expansion under the action of the linearisation of the renormalisation group. Those are the expectations of the local parts of $\upxi^\tau_{-n}$ with $m_\tau=1$ and 3. Since such a phenomenon would forbid us to control those coefficients, we need to eliminate them. In fact, we use the freedom we have when expanding a functional in polynomials in the field to enforce that these are simply null: we require that, by construction, for every $\tau\in\mfT_{o\geqslant1}$ with $|\tau|\leqslant n$ and $m_\tau=1$, we have that 
\begin{equs}
     \I^0_1\E \upxi_{-n}^{\tau}=\I^2_1\E \upxi_{-n}^{\tau}=0
\end{equs}
and, for every $\tau\in\mfT_{o\geqslant1}$ with $|\tau|\leqslant n$ and $m_\tau=3$, we have that 
\begin{equs}
    \I^0_3\E \upxi_{-n}^{\tau}=0\,.
\end{equs}
Above, $\I_1^0$, $\I_1^2$ and $\I_3^0$ denote the local parts (so the zeroth and second parabolic
moments) of our nonlocal kernels, we refer to Section~\ref{sec:Taylorexpansionsandremainders} for a precise definition.

Unfortunately, even if those terms are null at step $-n$, they can still be generated when going from $S_{-n}$ to $S_{-n+1}$ using \eqref{eq:RGflow}. This issue is solved placing the newly created contributions inside the couplings, which in turn gives us some recursion relations for the flows of the couplings $(g_{-n},r_{-n},z_{-n})$ by \textbf{extraction of the relevant and marginal expectations},
 \begin{equs}
    \label{eq:extractiong}
        g_{-n+1}&=g_{-n}+\sum_{\substack{\tau\in\mfT_{o\geqslant1}\\m_\tau=3\\|\tau|\leqslant n}}\I_3^0\E\widehat\upxi_{-n+1}^{\tau}\,,\\\label{eq:extractionr}
        r_{-n+1}&=r_{-n}+\sum_{\substack{\tau\in\mfT_{o\geqslant1}\\m_\tau=1\\|\tau|\leqslant n}}\I_1^0\E\widehat\upxi_{-n+1}^{\tau}\,,\\
        \label{eq:extractionz}
        z_{-n+1}&=z_{-n}+\sum_{\substack{\tau\in\mfT_{o\geqslant1}\\m_\tau=1\\|\tau|\leqslant n}}\I_1^2\E\widehat\upxi_{-n+1}^{\tau}\,,
    \end{equs}
where $\widehat\upxi_{-n+1}^{\tau}$ is the naive value of the force coefficient obtained by plugging the ansatz \eqref{eq:ansatzS} inside the flow equation relating $S_{-n}$ to $S_{-n+1}$.

With these choices, we obtain the following dynamical system:
 \begin{empheq}[left=\empheqlbrace]{alignat=2}
    \begin{aligned}
        g_{-n+1}&=g_{-n}+\beta_2\log L Ng_{-n}^2+\CB O(g_{-n}^3)\,,\\
  r_{-n+1}&=  r_{-n}+L^{2n}\CB O(g_{-n})\,,\\
  z_{-n+1}&=z_{-n}+\CB O(g_{-n}^2)\,.
     \end{aligned}
    \end{empheq}
The first two equations for the relevant direction and the effective coupling cannot be solved forward in scale. Fortunately, they admit some backward solutions which are parametrised by two choices of real constants $\Theta$ and $R$. Those backward trajectories finish at
\begin{equs}
    g_{-n_{\max}}=\frac{N^{-1}}{\beta_2 \log L n_{\max} +\CB O(\log n_{\max})}\quad\text{and}\quad r_{-n_{\max}} =\CB O(L^{2n_{\max}}/n_{\max})\,,
\end{equs}
thereby justifying the heuristic form \eqref{eq:phi44version1} of the dynamical $\Phi^4_4$. Moreover, as alluded to, the flow of the wave-function can be solved forward starting from zero, which confirms that the wave-function is marginally irrelevant, alongside the absence of need for a wave-function term on the right-hand side of \eqref{eq:phi44version1}.

In order to successfully solve \eqref{eq:phi44version1} on $[0,T]\times\T^4$ with initial condition given by the linear solution, we need to show that the force $F^{(n_{\max})}$ can be built from $S^{(n_{\max})}$ without any additional renormalisation. It turns out that breaking translation invariance improves power counting by two, since the corrections are integrable in time and time has parabolic dimension two. Nevertheless, even with a gain of two degrees of power counting, the force involves a new marginal direction: the restriction to the null time hyperplane of the expectation of newly created mass terms. As we did for the mass, the coupling, and the wave-function, we force these contributions to be zero placing them inside a last coupling, $b_{-n}$, which is obtained through a similar procedure, enforcing at the level of the effective force $F^{(n_{\max})}$ that, for every $\tau\in\mfT_{o\geqslant1}$ with $|\tau|\leqslant n$ and $m_\tau=1$, we have
\begin{equs}
        \I^0_{x_0}\I^0_1\E\big(\upzeta_{-n}^{\tau,\rmh}-\1_{\geqslant0}\upxi_{-n}^{\tau}\big)=0\,,
\end{equs}
where $\upzeta_{-n}^{\tau,\rmh}$ is the \textit{high contribution} to $\upzeta_{-n}^{\tau}$, namely the part of $\upzeta_{-n}^{\tau}$ which does not contain any low propagator $(G_{-n}-G_0)$ or $(\partial_0-\Delta)G_0$.

We use this requirement to obtain the flow of $b_{-n}$ by \textbf{extraction of the marginal expectation},
 \begin{equs}
    \label{eq:extractionb}
        b_{-n+1}&=b_{-n}+\sum_{\substack{\tau\in\mfT_{o\geqslant1}\\m_\tau=1\\|\tau|\leqslant n}}\I^0_{x_0}\I_1^0\E\big(\widehat\upzeta_{-n+1}^{\tau,\rmh}-\1_{\geqslant0}\widehat\upxi_{-n+1}^\tau\big)\,,
 \end{equs}
where, similarly to the above notation $\widehat\upxi^\tau_{-n+1}$, $\widehat\upzeta_{-n+1}^{\tau,\rmh}$ denotes the naive value of the high contribution to the effective force coefficients under one iteration of the renormalisation group flow. Note that $b_{-n}$ is a new marginal direction. Fortunately, thanks to our choice of initial condition, the first order contribution cancels out, and the flow of $b_{-n}$ takes a form which is similar to the flow of the wave-function, namely
\begin{equs}\label{eq:flotbintro}
     b_{-n+1}&=b_{-n}+\tfrac{N+2}{N+8}\beta_2   \log L N g_{-n}b_{-n}+\CB O(g_{-n}^2)\,.
\end{equs}
Despite the similarity of the above equation with the flow of the wave-function, the forward evolution of the above flow is not a contraction, so $b_{-n}$ is not \textit{stricto sensu} marginally irrelevant. However, we will show that it is \textit{de facto} marginally irrelevant, in the sense that despite the lack of contractivity of its flow, it can still be constructed by forward evolution starting from zero, without introducing any additional renormalisation. This justifies going from the stationary force to the effective force.

 The exact definitions of the extraction procedures will be made clearer in Section~\ref{sec:fromgraphtocumul}, using some explicit formulas for the expectations (in fact all the cumulants) of the different force coefficients. We refer to Proposition~\ref{prop:bestrepreesntation} for a more precise formulation.

\subsubsection{Covariance of the noise and marginal power counting}\label{sec:covariancenoise}

Recall that at the beginning of the introduction we claimed that the dynamical $\Phi_4^4$ equation involved three marginal directions: the effective coupling $g_{-n}$, the wave-function $z_{-n}$ and the covariance of the noise\footnote{As a matter of fact, we just discussed the fact that breaking translation invariance adds a fourth marginal direction, the boundary value mass. To develop power counting arguments, we can work in the stationary setting and safely ignore it.}. On the other hand, when discussing the extraction procedure, we did not talk about extracting the covariance of the noise, for a simple reason: it is not extracted, and we let it proliferate. The reason for this is that we do not understand how extracting a covariance would actually be possible. In particular, if $K$ is a smooth positive kernel invariant under reflexions and exchange of coordinates, then 
\begin{equs}
    K(x)-\Big(\int K\Big)\delta(x)
\end{equs} 
is the kernel of a negative operator, so it is definitely not the covariance of a random variable. In other words, we do not have any idea how to move the covariances from larger objects to the noise, in order to gather them as a single scalar quantity. 

However, we said that like the wave-function and the boundary value mass, the covariance of the noise was going to be marginally irrelevant, and therefore it would not be necessary to renormalise it. This is the case, but it has some consequences in terms of logarithmic power counting. We denote by $\Xthree_{-n}\equiv \upxi_{-n}^{\tau}$ where $\tau$ is the tree with $|V^g_\tau| =|\tau|=1$ and $m_\tau=0$. One should think of $\Xthree_{-n}$ as of $g_{-n}$ times the cube of $\sqrt 2(G-G_{-n})\xi$, with a first chaos being tweaked by mass renormalisation (its expression is of course much more complex, and can only be read from a scale-by-scale construction). The covariance of $\Xthree_{-n}-\Xthree_{-n+1}$ is a quantity which looks finite uniformly in the ultraviolet regularisation, and which is of order $1/n^2$, thanks to the presence of two copies of the effective coupling. Therefore, one can sum this contribution and one sees that the covariance of $\Xthree_{-n}$ is finite uniformly in $n_{\max}$ and decays as $1/n$: we have lost one power of $n$ due to the summation. This is the price we pay for not having extracted the covariance of the noise. It means that, when looking at large cumulants and larger force coefficients, we will lose as many powers of $n$ as the number of subamplitudes which contribute to the covariance of the noise: we call those \textit{marginal subamplitudes}. We will thus have to work with a nontrivial logarithmic power counting, and we will have to expect that 
\begin{equs}\label{eq:intuitioncumulant}
  \big \||\upzeta^{\tau}_{-n}|\big\|^p_{L^p_\omega}\sim L^{(3-m_{\tau})np} n^{-p|\tau|+\ell}\,,
\end{equs}
where $\ell$ counts the number of marginal subamplitudes.

Moment estimates allowing us to obtain a rigorous formulation \eqref{eq:intuitioncumulant} are performed through a direct estimation of the cumulants, using multiscale analysis. We refer to \cite{rivasseau1991perturbative} for an introduction to multiscale analysis. Let us point out that, due to the absence of positive renormalisation in the renormalisation group approach, our multiscale estimates end up being a lot simpler than the analysis of~\cite{CH16}. The reader might wonder why we do not rely on an inductive construction in the spirit of \cite{Duch21} using a flow equation for cumulants\footnote{An inductive construction of the model also exists in the context of regularity structures, based on the spectral gap inequality \cite{LOTT21}.}. The reason for avoiding an inductive approach is that we think that the action of the scale derivative creates some factorial which we were not able to compensate, even for a single graph amplitude. Indeed, denoting by $\zeta^d$ a polynomial of degree $\CB O(d)$ in the noise, applying a scale derivative or a Malliavin derivative, which we denote generically by $\partial$, yields using some very naive estimates
\begin{equs}
  \partial  \zeta^d \sim d \zeta^{d-1} \Rightarrow  \partial^d\zeta^d \sim d! \zeta^0\,,
\end{equs} 
so the size of the random polynomial is already factorial even before considering its moments. Such a factorial is absent in a direct estimation.

\subsubsection{Multiscale Kolmogorov argument}

In the subcritical regime, only a finite number of force coefficients have a divergent naive power counting, so defining a good event where to solve the equation is quite simple: it suffices to require that they are all finite. In the critical case, all trees with $m_\tau\leqslant3$ fall into this category. Requiring that they are all finite, on the other hand, is not an option, since we would have to compute the expectation of a supremum over an infinite number of trees, which we would only be able to relate to the sum of the moments of the trees, and this sum would be divergent, due to the factorial growth of the moments\footnote{Recall that $\upzeta^{\tau}_{-n}$ contains $2|V^g_{\tau}|+1-m_\tau$ occurrences of the Gaussian noise.}:
\begin{equs}
 \Big\|   \big\| \sup_\tau |\upzeta_{-n}^\tau| \big\|_{L^p_\omega}\Big\|_{L^\infty_x} \sim \sum_{d} C^{d} \max_{\tau:|\tau|=d}
  \big\|  \|  \upzeta_{-n}^\tau\|_{L^p_\omega}\big\|_{L^\infty_x}\sim \sum_{d} C^{d} (pd)^{d}\,.
\end{equs}

In the present work, we explore a slightly different strategy. Indeed, we actually do not need to assume a priori control on $\upzeta_{-n}^\tau$ at every scale $n$. Indeed, \eqref{eq:intuitioncumulant} suggests that 
\begin{equs}
 \max_{\tau:|\tau|=d} \big\| \|  \upzeta_{-n}^\tau\|_{L^p_\omega}\big\|_{L^\infty_x} \sim (Cpd)^d L^{(3-m_\tau)n} n^{-d+\ell/p}\,.
\end{equs} 
Here, two observations are in order:
\begin{enumerate}
    \item If $d\geqslant n$, then $n^{-d}\leqslant n^{-n} \leqslant L^{-4n} $, so in this regime we no longer have to worry about power counting.
    \item If on the other hand $d\leqslant n$, then there is hope that the factor $n^{-d}$ cancels the factor $d^d$, provided of course the additional factor $n^{\ell/p}$ does not spoil it.
\end{enumerate}

The idea of truncating some series at logarithmic scale is ubiquitous in the study of critical PDEs~\cite{CaravennaSunZygouras2017,CaravennaSunZygouras2023,Gabriel2025AllenCahn,deng2026fourdimensionalandersonmodelcase}, and has proved extremely successful in order to study the critical heat flow \eqref{eq:SHF}. Here, we do not say that we exactly aim to truncate the series at logarithmic scale, but we want to use this scale in order to guide us regarding the need for a Kolmogorov argument: we will only perform a Kolmogorov argument for $(\upzeta_{-n}^\tau)$ provided $d\leqslant n$. In other words, we solve the problem of the infinite number of trees saying that we will construct only finitely many trees, but for an infinite number of scales.

All of this works provided, as anticipated, the factor $n^{\ell/p}$ does not spoil the decay $n^{-d}$ coming from asymptotic freedom. It turns out that this is indeed not the case! We owe this to the fact that the logarithmic losses come from the covariances of the noise, so accumulating logarithmic losses is incompatible with most of the $(pd)^{pd}$ contractions contributing to some amplitude. In fact, the number of contractions with fixed value of $\ell$ is bounded by
\begin{equs}
      C^{pd}p^{p(1-m_\tau)/2} (pd)^{pd-2\ell}\,.
\end{equs}
In other words, the bad combinatorial factor we had to defeat was not $d^d$ but only $d^{d-2\ell/p}$, which can indeed be beaten by $n^{-d+\ell/p}$ for $d\leqslant n$. We refer to Lemma~\ref{lem:numberofgraphswithellgiven} for a rigorous statement. We find some similarity between this observation and \cite[Eq. (1.13)]{deng2026fourdimensionalandersonmodelcase}, but we are not able to conclude if the phenomena identified are actually analogous.

The provisional conclusion is that, for $d\leqslant n$,
\begin{equs}
 \max_{\tau:|\tau|=d} \big\| \|  \upzeta_{-n}^\tau\|_{L^p_\omega}\big\|_{L^\infty_x} \sim (Cpd/n)^d L^{(3-m_\tau)n}\,.
\end{equs} 
A classical Kolmogorov argument thus gives 
\begin{equs}\label{eq:intuitionpathwise0}
 \max_{\tau:|\tau|=d} \big\| \|  \upzeta_{-n}^\tau\|_{L^\infty_x}\big\|_{L^p_\omega} \sim p^{(1-m_\tau)/2}L^{cn/p} (Cpd/n)^d L^{(3-m_\tau)n}\,.
\end{equs} 
Here, we can try to optimise the above bound taking $p$ as large as possible but not too large: $p$ must not spoil the summability, so $p\sim n/d$ is a choice which is satisfactory, since it does not affect the summability, while allowing us to place the contribution $L^{cn/p}$ due to Kolmogorov inside $C^d$. At this stage, we have thus obtained
\begin{equs}\label{eq:intuitionpathwise}
 \max_{\tau:|\tau|=d} \big\| \|  \upzeta_{-n}^\tau\|_{L^\infty_x}\big\|_{L^p_\omega} \sim C^dn^{(1-m_\tau)/2}  L^{(3-m_\tau)n}\,.
\end{equs} 
Such a result is exciting since we entirely got rid of the factorial growth. However, we cannot conclude, since there is no reason why $C$ would be smaller than one, so we cannot sum the contributions. Note that here, having taken $d\leqslant \eps n$ would not have helped since, for $d\geqslant \eps n$, $(C\eps)^d$ is not sufficient to beat the power counting $L^{3n}$ (because $\eps\log \eps^{-1}\rightarrow0$).

\begin{remark}
    Note that the asymptotic freedom, which is present at the level of the law of the force coefficients through the term $n^{-d}$ in \eqref{eq:intuitioncumulant}, is no longer available in the pathwise estimates which can be obtained relying on \eqref{eq:intuitionpathwise}. We do not know how to preserve asymptotic freedom at the pathwise level and, throughout our construction, we will never be able to show that $\Xthree_{\!-n}$ is actually almost surely more regular than a white noise, despite the fact that the covariance of $\Xthree_{\!-n}$ is of size $1/n$. We do not think that this is just an artefact of our strategy, but instead a real feature of asymptotically free critical equations, placing them half-way between what happens for subcritical problems and for strictly critical problems. When expanding the right-hand side of the equation as
    \begin{equs}
        \xi+\Xthree_{\!-n}+\bigtree_{\!-n}+\dots\,,
    \end{equs}
    we have that the trees contain more and more vertices giving good powers of $1/n$, so their moments are smaller and smaller. On the other hand, they contain more and more occurrences of the noise giving bad powers of $\sqrt{n}$ when performing Kolmogorov type arguments. The two effects are exactly balanced, since adding a vertex creates two new occurrences of the noise, so each tree is almost surely of size $\sqrt{n}L^{3n}$, regardless of its number of vertices. This is the reason why, as explained in the next section, because we aim to sum some contributions which are all of the same size, we need to introduce a new small parameter.
\end{remark}

\subsubsection{The large $N$ expansion}
The failure observed above, namely the fact that the contribution of size $d$ grows like $C^d$ with $C>1$ is classical in nonlinear analysis, and simply means that we need to introduce a new small parameter. Indeed, unfortunately, the local time of existence cannot help: it only appears in the analysis through 
\begin{equs}
    g_{-n}\lesssim n^{-1} \lesssim n^{-1+c} n_{\min}^{-c}\,,\quad T=L^{-2n_{\min}}\,,
\end{equs}
so trying to use the smallness of $T$ would cost a power of $n$, which we cannot afford. On the other hand, the equation being critical makes it difficult to introduce by hand some new small parameters, since they can be eliminated by scaling. However, a classical strategy in order to study critical problems such as the three dimensional Wilson fixed point is to work with a multicomponent model, and to use $1/N$ as a new available small parameter~\cite{Gawedzki1983NonGaussian}. This is the path we pursue in the present work. Graph amplitudes come with a scaling in $N$, and more precisely they are proportional to $N^{-k}$ where $k$ is a nonnegative integer which depends on the combinatorics of the graph and is bounded by $d$ the size of the graph. Interestingly, the graphs dominant in the large $N$ limit have a tree like structure, and are thus exponentially bounded in $d$. In fact, things are even more favorable: the number of graphs of size $d$ with decay $N^{-k}$ at large $N$ is bounded by $C^d k!$ (this is not in contradiction with the factorial bound since $\sum_{k\leqslant d}k!\sim d!$). It means that, when using $1/N$ as a small parameter, we can treat the combinatorics bounding the number of contractions as 
\begin{equs}
    \sum_{k\leqslant d}C^d(k/N)^k\lesssim C^d+ (Cd/N)^d\,.
\end{equs}
In other words, using the large $N$ expansion, it is possible to introduce a small constant in \eqref{eq:intuitionpathwise0}, replacing it with
\begin{equs}
 \max_{\tau:|\tau|=d} \big\| \|  \upzeta_{-n}^\tau\|_{L^\infty_x}\big\|_{L^p_\omega} \sim p^{(1-m_\tau)/2}L^{cn/p} (Cpd/Nn)^d L^{(3-m_\tau)n}\Rightarrow \max_{\tau:|\tau|=d} \big\| \|  \upzeta_{-n}^\tau\|_{L^\infty_x}\big\|_{L^p_\omega} \sim (C/N)^dn^{(1-m_\tau)/2}  L^{(3-m_\tau)n}\,.
\end{equs} 
Now, it suffices to take $N\geqslant CL^4$ and we obtain a good prefactor $L^{-4d}$ which, for $d\geqslant n$, decays faster than the blow-up $L^{3n}$ coming from scaling. Some more details on the combinatorics of the large $N$-expansion of vector models can be found in~\cite{Ferdinand:2022yaf}.

 \subsection{Notation and conventions}

Throughout the article, we assume that $L>2$ is fixed and was taken sufficiently large to absorb all combinatorial constants. Then, we assume that $\Theta,R \in\R$ are fixed, and that $N\geqslant N_0(L,|\Theta|,|R|)$ was chosen sufficiently large. We will systematically denote by $C$ some positive constant which may depend on $L$ but is independent from $N$.

 For every $x\in\R\times \T^4$, we write $x=(x_0,\tt x)$ with $\tt x\in\T^4$. We set 
 \begin{equs}
    \1_{\geqslant 0}(x) &\eqdef \1\{x_0\geqslant 0\}\,,\\
\delta_0(x)&\eqdef \delta(x_0)\,.
 \end{equs}

 For any translation and rotation invariant kernel $K$ on $\R\times \T^4$, we denote by $\bar K$ or $K^*$ the adjoint of $K$, namely the operator with kernel 
 \begin{equs}
    \bar K(x) \eqdef K(-x_0,\text{$\tt x$})\,,
 \end{equs}
 and we set 
 \begin{equs}
    |K|^2\eqdef \bar K * K\,.
 \end{equs}

 \subsubsection{Weights}

We will be interested in probing the polynomial decay of some kernels. We thus introduce some weight that allows us to do so, and that has a quartic gap when changing scale (see \eqref{eq:quarticgapforweight}).
\begin{definition}
   For every $n\geqslant0$, we denote by $w_{-n}$ the function on $\R\times \T^4$ defined by 
   \begin{equs}
    w_{-n}(x)\eqdef 1+ L^{20n}|x|^{20}\,,
   \end{equs}
   where 
   \begin{equs}
    |x|\eqdef \sqrt{ |x_0|}+|\tt x|
   \end{equs}
   denotes the parabolic length on $\R\times\T^4$.
\end{definition}

The weight has a quartic gap when changing scale, and can be distributed along convolutions. 
\begin{lemma}
    Uniformly in $i\geqslant e\geqslant 0$ and in $x,y \in \R\times\T^4$ we have
    \begin{equs}\label{eq:quarticgapforweight}
    (1-w_{-e}^{-1})(x)&\leqslant L^{-4(i-e)} w_{-i}(x)w^{-1}_{-e}(x)\,,\\
   w_{-i}(x)&\leqslant C w_{-i}(x-y)w_{-i}(y)\,.
\end{equs}
\end{lemma}

In fact, the gap is of order 20, but we will only use a quartic gap. However, in the Kolmogorov argument, we will need weights of order 18, so we need to verify the polynomial decay of our kernels at order above 18.

 \subsubsection{Regularising kernels}

In this section, we introduce the regularising kernel we will use in order to smoothen the cumulants, the force coefficients, and the solution itself. Because we need to extract not only the mass but also the wave-function renormalisation, we need some kernel which is non-anticipative and has a quartic gap when changing scale, see \eqref{eq:quarticgap}. While in space it suffices to use the bi-Laplacian 
\begin{equs}
    \frac{1}{1+L^{-4n}(-\Delta)^2}\,,
\end{equs}
in time this requires introducing a kernel which has a more complicated expression. Note that for the construction of the solution, we will heavily rely on the fact that our kernels are non-anticipative.

\begin{definition}\label{def:kernelKmu}
For $n\geqslant 0$, define the operator acting on smooth functions on $\R$
\begin{equs}\label{eq:Jmu}
    J_{-n}&\eqdef 3(1+L^{-2n}\partial_t)^{-2}-2(1+L^{-2n}\partial_t)^{-3}
    =(1+3L^{-2n}\partial_t)(1+L^{-2n}\partial_t)^{-3}\,.
\end{equs}
$J_{-n}$ is non-anticipative and has exponential decay. In fact, its kernel is given by 
\begin{equs}
  \1_{\geqslant0}(t)L^{2n}{e^{-L^{2n}t}}
    \big(
        3L^{2n}{t}-L^{4n}{t^2}
    \big)
\end{equs}
and integrates to one.

Finally, we define the operator $K_{-n}$ acting on smooth functions on $\R\times\T^4$ by
\begin{equs}
    K_{-n}\eqdef\Big( J_{-n}\otimes \frac{1}{1+L^{-4n}(-\Delta)^2}\Big)^2\,.
\end{equs}
\end{definition}

Importantly, not only $J_{-n}$ is non-anticipative, but also its inverse 
\begin{equs}
    J_{-n}^{-1}=(1+L^{-2n}\partial_t)^{3}(1+3L^{-2n}\partial_t)^{-1}
\end{equs}
is (since $(1+3 L^{-2n}\partial_t)^{-1}$ is non-anticipative).

\begin{lemma}
We have the identities
\begin{equs}
    J_{-e}(\mathrm{Id}-J_{-i})
    &=
  L^{-4(i-e)}
   \big(\mathrm{Id}-
    (1+L^{-2e}\partial_t)^{-1}
    \big)^2
    \big(3\mathrm{Id}-2(1+L^{-2e}\partial_t)^{-1}\big)
    \Big(
        \frac13\mathrm{Id}+\frac83
        (1+3L^{-2i}\partial_t)^{-1}
    \Big)J_{-i}
    \end{equs}
    and
\begin{equs}
    \frac{1}{1+L^{-4e}(-\Delta)^2} \Big(1- \frac{1}{1+L^{-4i}(-\Delta)^2} \Big)
    &=
  L^{-4(i-e)} \frac{L^{-4e}(-\Delta)^2}{1+L^{-4e}(-\Delta)^2} \times \frac{1}{1+L^{-4i}(-\Delta)^2} \,.
\end{equs}
In particular, using a telescoping argument, for every $0\leqslant e\leqslant i$ and every smooth function $f$ on $\R\times \T^4$, we have
\begin{equs}\label{eq:quarticgap}
    \|K_{-e}(\mathrm{Id}-K_{-i})f\|_{L^\infty}
    \lesssim
     L^{-4(i-e)}   
    \|K_{-i}f\|_{L^\infty}\,.
\end{equs}
\end{lemma}

The kernel $K_{-n}$ we introduced is continuous, its fourth derivatives are still some finite measures, and it has exponential off-diagonal decay. We state these properties as a lemma.
\begin{lemma}
    Uniformly in $n\geqslant 0$, we have
    \begin{equs}
        \label{eq:C4andexpodecay} \| w_{-n}  \partial^{4} K_{-n} \|_{\CB L(L^\infty)}&\lesssim  L^{4n}\,,\\
        \| w_{-n}  K_{-n} \|_{\CB L(L^1, L^\infty)}&\lesssim  L^{6n}\,.
    \end{equs}
\end{lemma}

An important property of our regularising kernels is that, when changing scale, we only pick a combinatorial constant. We bound it by $
\log L$.
\begin{lemma}\label{lem:operatornormquotient}
    For every $n\geqslant p\geqslant0$, we have
\begin{equs}\label{eq:operatornormquotient}
    \|K_{-n}^{-3}K^3_{-n+p} \|_{\CB L(L^\infty)}\leqslant \log L\,.
\end{equs}
    \end{lemma}
\begin{proof}
   We start by focusing on the time kernels. Setting
\begin{equs}
    P_{-j}
    \eqdef (1+L^{-2j}\partial_{x_0})^{-1}\quad\text{and}\quad
    \widetilde P_{-j}
    \eqdef (1+3L^{-2j}\partial_{x_0})^{-1}\,,
\end{equs}
we have the identity 
\begin{equs}
    J_{-n}^{-1}J_{-n+p}
  &=
    \Big(L^{-2p}\mathrm{Id}+(1-L^{-2p})P_{-n+p}\Big)^2
    \Big(\tfrac13\mathrm{Id}+\tfrac23\widetilde P_{-n}\Big)
    \Big(3\mathrm{Id}-2P_{-n+p}\Big)\,,
\end{equs}
The kernels of $P_{-j}$ and $\widetilde{P}_{-j}$ are positive and normalised so
\begin{equs}
    \|P_{-j}\|_{\CB L(L^\infty)}
    =\|\widetilde P_{-j}\|_{\CB L(L^\infty)}
    =1\,,
\end{equs}
whence
\begin{equs}
    \|J_{-n}^{-1}J_{-n+p}\|_{\CB L(L^\infty)}
    &\leqslant5\,.
\end{equs}

  In space, the proof is similar, and uses the identity
  \begin{equs}
\frac{1+{L^{-4n}}(-\Delta)^{2}}{1+{L^{-4(n-p)}}(-\Delta)^{2}}  = L^{-4p}\Id+(1-L^{-4p})\frac{1}{1+{L^{-4(n-p)}}(-\Delta)^{2}} 
 \end{equs}
 and the fact that $(1+{L^{-4(n-p)}}(-\Delta)^{2})^{-1}$ has an $\CB L(L^\infty)$-norm which is bounded uniformly in $L$ (it is the periodisation of the scaling of the Green's function of $1+(-\Delta)^{2}$ on $\R^4$).
\end{proof}

\subsubsection{Taylor expansions and remainders}\label{sec:Taylorexpansionsandremainders}

We introduce some notation for Taylor expansions and Taylor remainders, which is needed in order to perform the extraction procedure allowing us to correctly renormalise the equation. Recall that we work on $\R\times\T^4$. On the other hand, Taylor expansion and Taylor remainders are more easily expressed on $\R^5$. This is why, in the following definition, we explain how to associate to a periodic function $f$ a compactly supported function $\widetilde{f}$ whose periodisation is equal to $f$. In this way, for a given $f$, we will perform the Taylor expansion at the level of $\widetilde{f}$, which is fine since $f$ and $\widetilde{f}$ agree when tested against periodic test functions.

\begin{definition}\label{def:1-19}
    
We fix a nonnegative function $\chi\in C_c^\infty(\R^4)$,
invariant under permutations and reflexions of the coordinates, such that
\begin{equs}
    \supp(\chi)\subset(-3/4,3/4)^4
    \quad\text{and}\quad
    \sum_{k\in\BF Z^4}\chi(h+k)=1\,.
\end{equs}
In particular, $\chi=1$ in a neighbourhood of the origin, and the periodisation of $\chi$ is one.

Then, for any kernel $\upxi^m(x;y_{1:m})$ on $(\R\times \T^4)^{m+1}$, we introduce the compactly supported lift
\begin{equs}
    \widetilde\upxi^m_x(h)
    \eqdef
    \prod_{i=1}^m\chi(\text{$\tt h_i$})\,
    \upxi^m(x;x+h_1,\dots,x+h_m)\,,
\end{equs}
where $h_i=(h_{i,0},{\tt h_i})\in\R^5$.

Then, we define the zeroth moment and the local part:
\begin{equs}
    \I_m^0(\upxi^m)(x)
    &\eqdef \int_{(\R^5)^m}
             \widetilde\upxi^m_x(h)\rmd h\quad\text{and}\quad
    \L_m^0(\upxi^m)(x,y_{1:m})
    \eqdef \I_m^0(\upxi^m)(x)
             \prod_{i=1}^m\delta(y_i-x)\,.
\end{equs}
Here and in the sequel, $\delta(y-x)$ denotes the Dirac distribution on
$\R\times\T^4$, where $\upxi^m$ lives.

Importantly, $\chi$ being a partition of unity, $\I_m^0(\upxi^m)(x)$
is also equal to the integral of $\upxi^m(x;\bigcdot)$ over
$(\R\times\T^4)^m$.

When $m=1$, we additionally define
\begin{equs}
    \I_1^{\partial_0}(\upxi^1)(x)
    &\eqdef
    \int_{\R^5}h_0
        \widetilde\upxi_x^1(h)\rmd h\quad\text{and}\quad  \L_1^{\partial_0}(\upxi^1)(x,y)
    \eqdef
    -\I_1^{\partial_0}(\upxi^1)(x)\,
       \partial_{y_0}\delta(y-x)\,,
        \\
    \I_1^\Delta(\upxi^1)(x)
    &\eqdef
    \int_{\R^5}\frac{|\text{${\tt h}$}|^2}{8}\,
        \widetilde\upxi_x^1(h)\rmd h\quad\text{and}\quad  \L_1^\Delta(\upxi^1)(x,y)
    \eqdef
    \I_1^\Delta(\upxi^1)(x)\,
       \Delta_{{\tt y}}\delta(y-x)
        \,,
\end{equs}
and we set
\begin{equs}
    \L_1^{\leqslant2}
    &\eqdef \L_1^0+\L_1^{\partial_0}+\L_1^\Delta\,,
    \quad
    \R_1\eqdef\Id-\L_1^{\leqslant2}\quad\text{and}\quad\R_3\eqdef\Id-\L_3^0\,.
\end{equs}
We view $\I_1^{\partial_0}$ and $\I_1^\Delta$ as the pair
\begin{equs}
    \I_1^2\eqdef\big(-\I_1^{\partial_0},\I_1^\Delta\big)\,.
\end{equs}

Finally, if $\upxi^{0,0}$ is a kernel on $(\R\times\T^4)^2$ depending on two variables $x_1,x_2$ we define $\L_{0,0}^0$ as we did for $\upxi^1$ using $x_2-x_1$ instead of $y-x$ and we set $\R_{0,0}\eqdef\Id-\L_{0,0}^0$.

Given two scaling parameters $a,b\in[0,1]$, we define the scaling operator
$\CB S_{a,b}^{x,m}$ by:
\begin{equs}
    \big\langle \text{$\CB S$}_{a,b}^{x,m}f,\varphi\big\rangle
    \eqdef
    \int_{(\R^5)^m}
    f(h)\,
    \varphi\bigl(x+(ah_{1,0},b{\tt h_1}),\dots,x+(ah_{m,0},b{\tt h_m})\bigr)
    \rmd  h\,.
\end{equs}
We thus have $\CB S_{1,1}^{x,m}\widetilde\upxi^m_x=\upxi^m(x;\bigcdot)$, and
\begin{equs}
    \|\CB S_{a,b}^{x,m}f\|_{\mathrm{TV}}\leqslant\|f\|_{L^1}\,.
\end{equs}

Then, assuming that $\upxi^1$ is invariant under reflexions and under exchange of coordinates, we have the distributional identities
\begin{equs}
    \begin{aligned}
        \label{eq:Taylorrem1}
    \R_1(\upxi^1)(x,\bigcdot)
    &=
    \partial_{y_0}^2
    \int_0^1(1-\tau)\,
       \CB S_{\tau,0}^{x,1}(h_0^2\widetilde\upxi_x^1)\,\rmd \tau\\
    &\quad-
    \frac12\sum_{j,k=1}^4
    \partial_{y_0}\partial_{y_j}\partial_{y_k}
    \int_0^1
       \CB S_{\tau,0}^{x,1}(h_0 h_jh_k\widetilde\upxi_x^1)\,\rmd \tau\\
    &\quad+
    \frac16\sum_{j,k,\ell,q=1}^4
    \partial_{y_j}\partial_{y_k}\partial_{y_\ell}\partial_{y_q}
    \int_0^1(1-\tau)^3
       \CB S_{1,\tau}^{x,1}
       (h_jh_kh_\ell h_q\widetilde\upxi_x^1)\,\rmd \tau
         \end{aligned}
\end{equs}
and
\begin{equs}\label{eq:Taylorrem3}
  \R_3(\upxi^3)(x;\bigcdot)
    &=
    -\sum_{a=1}^3\partial_{y_{a,0}}
       \int_0^1
       \CB S_{\tau,1}^{x,3}(h_{a,0}\widetilde\upxi^3_x)\,\rmd \tau+
    \sum_{a,b=1}^3\sum_{j,k=1}^{4}
       \partial_{y_{a,j}}\partial_{y_{b,k}}
       \int_0^1(1-\tau)
       \CB S_{0,\tau}^{x,3}
       (h_{a,j} h_{b,k}\widetilde\upxi^3_x)\,\rmd \tau\,.\qquad
\end{equs}

Finally, $\R_{0,0}(\upxi^{0,0})$ also being a Taylor remainder of order 2, its representation is analogous to the above, with one variable $h$ instead of three.
\end{definition}

 \subsubsection{Scale decomposition of the heat kernel}\label{sec:Scale decompositionoftheheatkernel}

 We use a scale decomposition of the heat kernel which allows us to (approximately) kill the integral of each slice of the heat kernel, alongside the second parabolic moments. The idea of using such a decomposition originates in~\cite{FGP27}. 

\begin{definition}\label{def:heatkerneldecomposition}
    
 Recall that we denote by 
 \begin{equs}
    G(x) \equiv e^{x_0\Delta}(\text{$\tt x$})= \1_{\geqslant 0}(x) \sum_{m\in\BF Z^4} \frac{1}{(4\pi x_0)^2} e^{-|\text{\scriptsize{$\tt x$}}+m|^2/(4x_0)}
 \end{equs}
 the heat kernel on $\R\times\T^4$.

Then, we fix a smooth function $\theta: \R\rightarrow \R$ which is equal to one before $x_0=1$ and to zero after $x_0=2$, and whose derivative $\theta'$ has null first and second moments (so $\theta$ oscillates on $[1,2]$):
\begin{equs}\label{eq:scaledecompositionkillsnot1pi}
    \int_{\R} s\theta'(s)\rmd s =\int_{\R} s^2\theta'(s)\rmd s=0\,.
\end{equs}
Then, for $n\geqslant 0$, we introduce a cutoff version of the heat kernel, defined by 
\begin{equs}
    G_{-n}(x)\eqdef (1 -\theta)(L^{2n}x_0)  G(x)
\end{equs}
and we denote by
\begin{equs}
    \Gamma_{-n}\eqdef G_{{-n-1}}-G_{{-n}} 
\end{equs}
a slice of the heat kernel decomposition.
\end{definition}

Slices of the heat kernel decomposition are smooth and have vanishing zeroth and first moments.
\begin{lemma}
    Fix $n\geqslant0$. We have
    \begin{equs}
        \begin{aligned}\label{eq:nicepropertyofscaledecomposition}
  \int_{\R\times \T^4}\Gamma_{-n}(x)\rmd x = \int_{\R\times \T^4} x_0 \Gamma_{-n}(x)\rmd x&=0\,,\\
  \Big|  \int_{\R^5}\chi(\text{$\tt x$})|\text{$\tt x$}|^2\Gamma_{-n}(x)\rmd x\Big|&\lesssim_L e^{-cL^{2n}}
  \end{aligned}
\end{equs}
and, for every $p\in[1,\infty]$,
\begin{equs}
    \| w_{-n} \big((K_{-n}^{-3})^*\big)^{\otimes2}\Gamma_{-n} \|_{\CB (L^p,L^\infty)} \lesssim  L^{(-2+6/p)n}\,.
\end{equs}
\end{lemma}
\begin{proof}
We prove the estimate on the spatial second moment of $\Gamma_{-n}$. We denote by $e^{t\Delta}$ the heat kernel on $\R^4$, by $\CB P$ the spatial periodisation operator, and we set 
\begin{equs}
    \theta_n(t)&\eqdef
       \theta(L^{2n}t)-\theta(L^{2(n+1)}t)\,.
\end{equs}
For $x_0>0$, we thus have $\Gamma_{-n}(x)=\theta_n(x_0)\CB P e^{x_0\Delta}({\tt x})$.

To begin, let us compare the spatial moment of the periodic heat kernel with its
Euclidean counterpart. We set
\begin{equs}
    \I^2_\chi(x_0)&\eqdef
       \int_{\R^4}\chi({\tt x})|{\tt x}|^2\CB Pe^{x_0\Delta}({\tt x})\,\rmd {\tt x}\quad\text{and}\quad
    \psi_\chi({\tt x})\eqdef \CB P(\chi|\bigcdot|^2)\equiv
       \sum_{k\in\Z^4}\chi({\tt x}-k)|{\tt x}-k|^2\,.
\end{equs}
They are related through
\begin{equs}
    \I^2_\chi(x_0)=\int_{\R^4}e^{x_0\Delta}({\tt x})\psi_\chi({\tt x})\,\rmd {\tt x}\,.
\end{equs}
Recall that the partition-of-unity $\chi$ is such that $\psi_\chi$ is bounded and that
$\psi_\chi(z)=|z|^2$ whenever $|z|$ is close to zero.
Therefore,
\begin{equs}
   \big |\psi_\chi( {\tt x})-| {\tt x}|^2\big|
    \leqslant C| {\tt x}|^2\1_{\{| {\tt x}|\geqslant1/4\}}.
\end{equs}
Since $\int_{\R^4}| {\tt x}|^2e^{x_0\Delta}( {\tt x})\,\rmd  {\tt x}=8x_0$, we obtain
\begin{equs}
    |\I^2_\chi(x_0)-8x_0|
    &\lesssim \int_{| {\tt x}|\geqslant1/4}| {\tt x}|^2e^{x_0\Delta}( {\tt x})\,\rmd  {\tt x}\lesssim
       e^{-c_0/x_0}\int_{\R^4}| {\tt x}|^2e^{2x_0\Delta}( {\tt x})\,\rmd  {\tt x}\lesssim x_0 e^{-c/x_0}\,,
\end{equs}
for some $c>0$. In the second inequality, we split the kernel into two equal pieces.

Then, since $\theta'$ has vanishing second moment, we have
\begin{equs}
    \int_\R \theta_n(x_0)\I^2_\chi(x_0)\,\rmd x_0
    =
    \int_\R \theta_n(x_0)\big(\I^2_\chi(x_0)-8x_0\big)\,\rmd x_0
\end{equs}
and, since $\theta_n(x_0)=0$ for $x_0\geqslant2L^{-2n}$,
\begin{equs}
    \left| \int_\R \theta_n(x_0)\I^2_\chi(x_0)\,\rmd x_0\right|
    &\lesssim \int_0^{2L^{-2n}}x_0 e^{-c_0/x_0}\,\rmd x_0
    \lesssim
     e^{-cL^{2n}/2}\,,
\end{equs}
which proves the claim.
\end{proof}

Moreover, they are compatible with the time decomposition.
\begin{lemma}
    Assume that $f:\R\times\T^4\rightarrow\R$ is supported on positive times. Then, $G_{-n}f$ is supported on $[L^{-2n},\infty)\times\T^4$.
\end{lemma}

\section{Multiscale analysis}\label{sec:sectiononcumulants}

In this section, we will prove some estimates on some graphical amplitudes. They will be used in Section~\ref{sec:3} to control the cumulants of the effective force coefficients, and to establish the flow of the effective couplings. Since relying on some recursive techniques makes it hard to keep track of the combinatorics, we will perform some direct estimations of the graphical amplitudes using their explicit expressions, and the tools of multiscale analysis.

Because we want to work with time independent couplings, the force we renormalise is the stationary effective force. This is why we need not only to consider the cumulants of the effective force coefficients, but also the cumulants of the stationary force coefficients and those of the translated force coefficients. Then, stationary cumulants will appear as subamplitudes inside the translated and effective cumulants. In Section~\ref{sec:statiocumul}, we start by constructing the cumulants of the stationary force coefficients, before turning in Section~\ref{sec:transcumul} to those of the translated force coefficients and we finish in Section~\ref{sec:effecticumul} with the analysis of the cumulants of the effective force coefficients.

Note that, in this section, we establish some a priori estimates on the cumulants assuming that the couplings are under control. In turn, using these estimates, we will be able to construct the couplings in Section~\ref{sec:constructioncouplings}.

\subsection{Stationary cumulants}\label{sec:statiocumul}

We are interested in constructing the cumulants of the stationary force coefficients introduced in Definition~\ref{def:SandT}.

\begin{definition}
    We let $\kappa_p(X_1,\dots,X_p)$ denote the cumulant of the family $(X_i)$ and, for every $n\geqslant 0$ and every forest $\bdtau=(\tau_1,\dots,\tau_p)$ of trees $\tau_i\in\mfT_{o\geqslant1}$, we write 
\begin{equs}
    \Kappa_{-n}^{S,\bdtau} \eqdef \kappa_p\big((\upxi_{-n}^{\tau_i})_{i\in [p]}\big)\,.
\end{equs}

Recall that a force coefficient $\upxi^{\tau_i}_{-n}$ depends on one output variable $x_i\in\R\times\T^4$ and $m_{\tau_i}$ input variables $y_{\tau_i}=(y_{\tau_i,j})_{j\in [m_{\tau_i}]}\in (\R\times\T^4)^{m_{\tau_i}}$. Therefore, $\Kappa^{S,\bdtau}_{-n}$ depends on some variables $x_{\bdtau}=(x_{i})_{i\in[p]}\in (\R\times\T^4)^{p_{\bdtau}}$ and $y_{\bdtau}=(y_{\tau_i,j})_{i\in[p],j\in [m_{\tau_i}]}\in(\R\times\T^4)^{m_{\bdtau}}$.

Moreover, since $\upxi_{-n}^{\tau_i}$ is a multilinear operator $(\R^N)^{m_{\tau_i}}\rightarrow \R^N$, $\Kappa^{S,\bdtau}_{-n}$ is a multilinear operator $(\R^N)^{m_{{\bdtau}}}\rightarrow (\R^N)^p$, where $m_{\bdtau}\eqdef\sum_{i=1}^p m_{\tau_i}$.
\end{definition}

Our next task is to find a topology in which to control those cumulants. We can gain some insight using power counting arguments. Indeed, recall that the linear evolution of $\upxi_{-n}^\tau$ is an amplification by $L^{m_\tau-3}$. We can therefore expect that
\begin{equs}
   \| \Kappa_{-n}^{S,\bdtau}\|_{L^\infty_xL^1_y}\sim L^{-(m_{\bdtau}-3p_{\bdtau})n}\,,
\end{equs}
where $p_{\bdtau}$ denotes the number of trees in the forest $\bdtau$.

In fact, this is a reasonable but quite pessimistic prediction. Indeed, while by translation invariance $\Kappa_{-n}^{S,\bdtau}$ only depends on $x_2-x_1,\dots,x_{p_{\bdtau}}-x_1$, we can still put an $L^1$-norm on those variables, and hope to gain a volume factor $L^{-6n}$ for each of them (recall that the parabolic space time dimension is equal to 6). This gives 
\begin{equs}
   \| \Kappa_{-n}^{S,\bdtau}\|_{L^\infty_{x_1}L^1_{x_{\hat 1}}L^1_y}\sim L^{-\omega_{\bdtau}n}\,,
\end{equs}
where
\begin{equs}
    \omega_{\bdtau}\eqdef m_{\bdtau}+3(p_{\bdtau}-2)
\end{equs}
is the \textit{superficial degree of convergence} of $\bdtau$. Note that $\omega_\tau$ is positive unless we look at 
\begin{enumerate}
    \item a relevant expectation: $p_{\bdtau}=1$ and $m_{\bdtau}=1$,
    \item a marginal expectation: $p_{\bdtau}=1$ and $m_{\bdtau}=3$,
    \item a marginal covariance: $p_{\bdtau}=2$ and $m_{\bdtau}=0$.
\end{enumerate}

Note that since in view of \eqref{eq:extractiong}, \eqref{eq:extractionr} and \eqref{eq:extractionz} the relevant and marginal expectations are already handled by renormalisation, the only danger should come from the marginal covariances. On the other hand, because they are marginal, marginal covariances can only alter the logarithmic power counting, that is to say the exponent of $n$ itself which we neglected so far. The reason why we can hope to solve the dynamical $\Phi^4$ equation in dimension four is precisely because this model exhibits asymptotic freedom, which means that the coupling constant is marginally irrelevant. In other words, we can rely on the fact that $g_{-n}$ vanishes like $1/n$ at short distances. In particular, each vertex of the forest $\bdtau$ should yield a good power of $n^{-1}$ which, we hope, can contribute to balance the losses coming from the marginal covariances. However, observing this phenomenon requires working with a finer indexing of the cumulants than simply the forest $\bdtau$: we need to adopt some graphical notations allowing us to track those marginal covariances, and therefore to obtain the correct logarithmic power counting.

We thus replace each cumulant by
\begin{equs}
    \Kappa^{S,\bdtau}_{-n}\Rightarrow \Big(\Kappa^{S,G}_{-n}: G\in\mcG_S(\bdtau)\Big)\,,
\end{equs}
where $\mcG_S(\bdtau)$ is a class of graphs, and $\Kappa^{S,G}_{-n}$ is a scalar valued graph amplitude which is introduced below. As a matter of fact, $\mcG_S(\bdtau)$ is simply present here in order to index all the possible pairings of the noises in $(\upxi_{-n}^{\tau_i})_{i\in [p]}$ contributing to the cumulants (namely those pairings preserving connectivity). In this section, we will thus forget about the fact that cumulants also are multilinear operators $(\R^N)^{m_{{\bdtau}}}\rightarrow (\R^N)^p$, and we will focus on their scalar amplitudes as products of kernels. We will return to the former aspect in Section~\ref{sec:fromgraphtocumul}. In particular, the exact relation between the graph amplitudes and the cumulants of the effective force coefficients is given in Proposition~\ref{prop:bestrepreesntation}, see \eqref{eq:cumultographs}.

\begin{definition}
    A $\Phi^4$\textit{-graph} $G$ is a pair $G=(\bdtau,\Pi)$ made with a forest $\tau=(\tau_1,\dots,\tau_{p_G})$ of $\Phi^4$-trees $\tau_i\in\mfT_{o\geqslant1}$ with $V_{\tau_i}^b=\emptyset$ and a pairing $\Pi$ of the internal leaves of the trees satisfying the following connectivity requirement. We write $p_G\eqdef p_{\bdtau}$ and denote by $G=(E_G,V_G)$ the graph with edge set given by $E_G=E_{\bdtau}\equiv\bigcup_{i=1}^{p_G} E_{\tau_i}$ and vertex set constructed as follows. First, we have $V^\inte_G= V_G^g\sqcup V_G^{r,z} \sqcup V^l_G$ with $V^g_G=V_{\bdtau}^g\equiv\bigcup_{i=1}^{p_G} V_{\tau_i}^g$, $V^{r,z}_G=V_{\bdtau}^{r,z}\equiv\bigcup_{i=1}^{p_G} V_{\tau_i}^{r,z}$, alongside $V^\ext_G=V_{\bdtau}^\ext\equiv\bigcup_{i=1}^{p_G} V_{\tau_i}^\ext$ and, for each pair $(v_{\pi_{i,1}},v_{\pi_{i,2}})\in \Pi\subset (V_{\bdtau}^l)^2$ there is a unique vertex $v_{\pi_i}$ in $V_G^l$, it has coordination number two and it is connected to the unique ancestor of $v_{\pi_{i,1}}$ in $\bdtau$ and to the unique ancestor of $v_{\pi_{i,2}}$ in $\bdtau$. Then, we must have that $G$ is a connected graph.
           
           In other words, $G$ is obtained from the forest $\bdtau$ and the pairing $\Pi$ merging the leaves which are paired and connecting the resulting vertex to their two incoming edges, and $\Pi$ must be such that the graph obtained under this procedure is connected.

    A $\Phi^4$-graph therefore comes with a partition $V_G=V_G^\inte\sqcup V_G^\ext$ of its vertex set into internal and external vertices and a partition $E_G=E_G^\inte\sqcup E_G^\ext$ into internal and external edges, internal edges being attached to two internal vertices and external edges being attached to one internal and one external vertex, and satisfies the following rules:
    \begin{itemize}
        \item  We write $m_G\eqdef \sum_{i=1}^{p_G}m_{\tau_i}= |V_G^f|$ and $|G|\eqdef |V_G^g|+|V_G^{r,z}|$.

        \item We write each edge $e\in E_G$ as $e=(e_-,e_+)$, the edges inherit the orientation coming from the root of the tree $\tau_i$ they belong to.

        \item External vertices have coordination number one, they are either an external field or a root of $\bdtau$, vertices of type $g$ have coordination number four (one ancestor, three descendants), vertices of type $r,z$ have coordination number two (one ancestor, one descendant) and vertices of type $l$ have coordination number two (two ancestors).

    \end{itemize}
We denote by $\mcG_S$ the set of all $\Phi^4$-graphs, and by $\mcG_S(\bdtau)$ the set of all graphs in $\mcG_S$ with prescribed forest $\bdtau$. Given $G\in\mcG_S$, we sometimes write $\bdtau(G)$ when $G\in \mcG_S(\bdtau)$.

\end{definition}

\begin{definition}
    A $\Phi^4$-subgraph is a connected subgraph of a $\Phi^4$-graph $G$. For any $\Phi^4$-subgraph $\gamma \subset G\in\mcG_S(\bdtau)$, we denote by $p_\gamma$ the number of external edges of $\gamma$ connected to some root of the restriction of $\bdtau$ to $\gamma$, by $m_\gamma$ the number of external edges of $\gamma$ connected to some vertex {$v\in V^{g,r,z,b}_\gamma$} but not to the root of the restriction of $\bdtau$ to $\gamma$, and by $h_\gamma$ the number of external edges of $\gamma$ connected to some vertex $v\in V^l_\gamma$. Note that $h_\gamma$ is non zero if there is a vertex $v\in V_G^l$ such that one of its ancestors is in $\gamma$ but the other one is not. Since this can only happen for subgraphs but not for $\Phi^4$-graphs, by convention if $G$ is a $\Phi^4$-graph then we just set $h_G\equiv0$.
\end{definition}



\begin{example}\label{ex:2}
    We give below two different graphs $G_1,G_2\in \mcG_S(\bdtau)$ for $\bdtau=(\tau,\tau)$ and $\tau=\bigtree$. In our graphical representations, the vertices in $V_G^l$ are pictured as black dots, the pairs of half-covariances as dotted lines, while the edges coming from the forest are continuous lines.

     \begin{center}
  \begin{tikzpicture}[very thick,line cap=round,line join=round]
  \definecolor{openline}{HTML}{145985}
  \definecolor{upperline}{HTML}{A2352B}
  \definecolor{lowerline}{HTML}{684A86}

\begin{scope}[shift={(-4.05,0)},black]
    \draw (-1.05,0) -- (-1.05,2.42);
    \draw (1.05,0) -- (1.05,2.42);
    \draw (-1.05,0) -- (-1.45,-.20);
    \draw (1.05,0) -- (1.45,-.20);

\node at(0,-1){$G_1$};

    \draw[dash pattern=on 3.2pt off 2.3pt]
      (-1.05,2.42) .. controls (-.42,3.22) and (.42,3.22) .. (1.05,2.42);
    \fill[black,overlay] (0,3.02) circle (1.8pt);
    \draw[dash pattern=on 3.2pt off 2.3pt]
      (-1.05,2.42) -- (1.05,2.42);
    \fill[black,overlay] (0,2.42) circle (1.8pt);
    \draw[dash pattern=on 3.2pt off 2.3pt]
      (-1.05,2.42) .. controls (-.42,1.62) and (.42,1.62) .. (1.05,2.42);
    \fill[black,overlay] (0,1.82) circle (1.8pt);

    \draw[dash pattern=on 3.2pt off 2.3pt]
      (-1.05,0) .. controls (-.42,.62) and (.42,.62) .. (1.05,0);
    \fill[black,overlay] (0,0.465) circle (1.8pt);
    \draw[dash pattern=on 3.2pt off 2.3pt]
      (-1.05,0) .. controls (-.42,-.62) and (.42,-.62) .. (1.05,0);
    \fill[black,overlay] (0,-0.465) circle (1.8pt);
  \end{scope}

  \begin{scope}[shift={(0,0)},black]
    \draw (-1.05,0) -- (-1.05,2.42);
    \draw (1.05,0) -- (1.05,2.42);
    \draw (-1.05,0) -- (-1.45,-.20);
    \draw (1.05,0) -- (1.45,-.20);

    \node at(0,-1){$G_2$};

    \draw[dash pattern=on 3.2pt off 2.3pt]
      (-1.05,0) .. controls (-1.58,.72) and (-1.58,1.70)
      .. (-1.05,2.42);
    \fill[black,overlay] (-1.4475,1.21) circle (1.8pt);
    \draw[dash pattern=on 3.2pt off 2.3pt]
      (-1.05,0) .. controls (-.52,.72) and (-.52,1.70)
      .. (-1.05,2.42);
    \fill[black,overlay] (-0.6525,1.21) circle (1.8pt);

    \draw[dash pattern=on 3.2pt off 2.3pt]
      (1.05,0) .. controls (.52,.72) and (.52,1.70)
      .. (1.05,2.42);
    \fill[black,overlay] (0.6525,1.21) circle (1.8pt);
    \draw[dash pattern=on 3.2pt off 2.3pt]
      (1.05,0) .. controls (1.58,.72) and (1.58,1.70)
      .. (1.05,2.42);
    \fill[black,overlay] (1.4475,1.21) circle (1.8pt);

    \draw[dash pattern=on 3.2pt off 2.3pt]
      (-1.05,2.42) -- (1.05,2.42);
    \fill[black,overlay] (0,2.42) circle (1.8pt);
\end{scope}
\end{tikzpicture}
\end{center}
\end{example}

As alluded to, our motivation for working with $\Phi^4$-graphs comes from the fact that we want to introduce a graph-dependent logarithmic power counting. Indeed, as anticipated, certain contributions coming from marginal covariances of the form $\kappa_2(\upxi_{-n}^{\tau_1},\upxi_{-n}^{\tau_2})$ with $m_{\tau_1}+m_{\tau_2}=0$ will be responsible for a logarithmic loss, since they have a marginal power counting. More precisely, those contributions are the ones indexed by graphs $G\in\mcG_S$ which are 2-edge connected. We introduce below a characterisation of such contributions, alongside a notion of loss number counting those logarithmic losses.

\begin{definition}
    A $\Phi^4$-graph $G\in\mcG_S$ is said to be \textit{2-edge connected} if it remains connected upon removal of one of its internal edges. A $\Phi^4$-graph $G\in\mcG_S$ which is not \textit{2-edge connected} is a \textit{1-cut graph}, that is to say that it has a \textit{bridge}, namely an edge whose removal breaks the connectivity. 
\end{definition}

In order to introduce our logarithmic power counting, we need a notion of marginal graphs and subgraphs.
\begin{definition}
 For any $\Phi^4$-graph $G\in\mcG_S$ and $\Phi^4$-subgraph $\gamma\subseteq G$, we write
 \begin{equs}
    \omega_\gamma \eqdef m_\gamma +3h_\gamma +3(p_\gamma-2)\,.
 \end{equs}
 Note that if $G\in \mcG_S(\bdtau)$, then $\omega_G=\omega_{\bdtau}$.

 We have that $\omega_\gamma\leqslant0$ if:
 \begin{itemize}
    \item $p_\gamma=1$, $m_\gamma=1$ and $h_\gamma=0$. We say that $\gamma$ is a \textit{relevant expectation}, and $\omega_\gamma=-2$.

     \item $p_\gamma=1$, $m_\gamma=3$ and $h_\gamma=0$. We say that $\gamma$ is a \textit{marginal expectation}, and $\omega_\gamma=0$.
     
      \item $p_\gamma=1$, $m_\gamma=0$ and $h_\gamma=1$. We say that $\gamma$ is a \textit{legged expectation} and $\omega_\gamma=0$.
      
       \item $p_\gamma=2$ and $m_\gamma=h_\gamma=0$. We say that $\gamma$ is a \textit{marginal covariance}, and $\omega_\gamma=0$.
 \end{itemize}

 Furthermore, we say that a $\Phi^4$-subgraph $\gamma\subseteq G$ is \textit{marginal} if $\gamma$ is a marginal covariance which is 2-edge connected. Equivalently, if $\gamma$ satisfies $p_\gamma=2$, $m_\gamma=h_\gamma=0$ and $\gamma$ is 2-edge connected. If $\gamma$ is a marginal covariance which is not 2-edge connected, we say that $\gamma$ is a \textit{marginal covariance with bridge}.

 We denote by $\CB M_G$ the set of all marginal subgraphs of $G$ and introduce $\ell(G)\eqdef |\CB M_G|$ the \textit{loss number of $G$}, namely the number of marginal subgraphs of $G$. When $G$ itself is marginal, we also set $\mathring{\CB M}_G\eqdef {\CB M}_G\setminus G$ and $\mathring\ell(G)\eqdef \ell(G)-1$. If $G$ is not marginal, we assimilate $\mathring{\CB M}_G$ and $ {\CB M}_G\setminus G$ and write $\mathring\ell(G)\equiv \ell(G)$.
\end{definition}

\begin{example}
    The graph $G_1$ for Example~\ref{ex:2} is a marginal graph, and contains one marginal subgraph, made with its two top vertices and the three edges joining them. The graph $G_2$ is a marginal covariance with bridge.
\end{example}

\begin{example}
    We give below some important examples of graphs of nonpositive power counting. Going from left to right, the first one is an instance of relevant expectation (the \textit{sunshine graph}), the second one an instance of marginal expectation (the \textit{bubble graph} driving the flow of the effective coupling), the third one an instance of legged marginal expectation, and the last one an instance of marginal covariance (the \textit{covariance of the triple cherry} \Xthree):

     \begin{center}
  \begin{tikzpicture}[very thick,line cap=round,line join=round]
  \definecolor{openline}{HTML}{145985}
  \definecolor{upperline}{HTML}{A2352B}
  \definecolor{lowerline}{HTML}{684A86}

\begin{scope}[shift={(6,-1.1)},black]

    \draw[dash pattern=on 3.2pt off 2.3pt]
      (-1.05,2.42) .. controls (-.42,3.22) and (.42,3.22) .. (1.05,2.42);
    \fill[black,overlay] (0,3.02) circle (1.8pt);
    \draw[dash pattern=on 3.2pt off 2.3pt]
      (-1.05,2.42) -- (1.05,2.42);
    \fill[black,overlay] (0,2.42) circle (1.8pt);
    \draw[dash pattern=on 3.2pt off 2.3pt]
      (-1.05,2.42) .. controls (-.42,1.62) and (.42,1.62) .. (1.05,2.42);
    \fill[black,overlay] (0,1.82) circle (1.8pt);

  \end{scope}

\begin{scope}[shift={(3,0)},black]
    \draw (-1.05,0) -- (-1.05,2.42);
    \draw[dash pattern=on 3.2pt off 2.3pt]
      (-1.05,0) .. controls (-1.58,.72) and (-1.58,1.70)
      .. (-1.05,2.42);
    \fill[black,overlay] (-1.4475,1.21) circle (1.8pt);
    \draw[dash pattern=on 3.2pt off 2.3pt]
      (-1.05,0) .. controls (-.52,.72) and (-.52,1.70)
      .. (-1.05,2.42);
    \fill[black,overlay] (-0.6525,1.21) circle (1.8pt);

    \draw[dash pattern=on 3.2pt off 2.3pt]
      (-1.05,2.42)
      .. controls (-.735,2.82) and (-.3675,3.02) .. (0,3.02);
    \fill[black,overlay] (0,3.02) circle (1.8pt);
\end{scope}

  \begin{scope}[shift={(0,0)},black]
    \draw (-1.05,0) -- (-1.05,2.42);

    \draw[dash pattern=on 3.2pt off 2.3pt]
      (-1.05,0) .. controls (-.52,.72) and (-.52,1.70)
      .. (-1.05,2.42);
    \fill[black,overlay] (-0.6525,1.21) circle (1.8pt);
\end{scope}

  \begin{scope}[shift={(-3,0)},black]
    \draw (-1.05,0) -- (-1.05,2.42);
 \draw[dash pattern=on 3.2pt off 2.3pt]
      (-1.05,0) .. controls (-1.58,.72) and (-1.58,1.70)
      .. (-1.05,2.42);
    \fill[black,overlay] (-1.4475,1.21) circle (1.8pt);
    \draw[dash pattern=on 3.2pt off 2.3pt]
      (-1.05,0) .. controls (-.52,.72) and (-.52,1.70)
      .. (-1.05,2.42);
    \fill[black,overlay] (-0.6525,1.21) circle (1.8pt);
\end{scope}
\end{tikzpicture}
\end{center}
\end{example}
\begin{lemma}
    Fix a $\Phi^4$-graph $G\in\mcG_S$. The following combinatorial facts hold true:
    \begin{enumerate}
        \item 
    Two marginal subgraphs $\mu_1,\mu_2\in \CB M_G$ are either nested or disjoint. In other words, $\CB M_G$ is a forest of subgraphs.
    \item The two roots of a marginal subgraph $\mu\in \CB M_G$ (that is to say its two internal vertices which are connected to its two external vertices) belong to $V_G^g$. In particular,
   \begin{equs}\label{eq:atleast2vertices}
        |V_\mu^g|\geqslant2\,.
    \end{equs}
    
    \item If $\mu_1,\mu_2\in \CB M_G$ are two marginal subgraphs with $\mu_2\subsetneq\mu_1$, then the two roots of $\mu_2$ are distinct from the two roots of $\mu_1$.
    \end{enumerate}
    \end{lemma}
    \begin{proof}
        Item 2 is straightforward to prove: indeed, any root of type $r,z$ would be connected to $\mu$ by a bridge. 

        We now prove item 1. To do so, we start with a preliminary observation: a subgraph $\mu\in \CB M_G$ is closed under the pairing of the noises and contains all the descendants of its two roots. Therefore, its only two connections to the rest of $G$ are the two ancestors of its two roots. Let us now fix two marginal subgraphs $\mu_1,\mu_2\in \CB M_G$ and assume $\mu_1\cap\mu_2\neq \emptyset$, $\mu_1\nsubseteq \mu_2$. Let us prove that $\mu_2\subsetneq \mu_1$. We divide $V^\inte_{\mu_1}$ into $V^\inte_{\mu_1\cap\mu_2}\sqcup V^\inte_{\mu_1\setminus\mu_2}$. In view of the 2-edge-connectivity hypothesis, $V^\inte_{\mu_1\cap\mu_2}$ and $V^\inte_{\mu_1\setminus\mu_2}$ are connected by at least two edges. But these edges cross the boundary of $\mu_2$ and are therefore exactly the two edges connecting the two roots of $\mu_2$ to their two ancestors, so that indeed $\mu_2\subsetneq \mu_1$.

        Finally, regarding item 3, assume that $\mu_2\subseteq \mu_1$ and that $\mu_1$ and $\mu_2$ have a common root $r$, and denote by $r_1$ and $r_2$ the other root respectively of $\mu_1$ and $\mu_2$. We claim that $r_1=r_2$, and therefore $\mu_1=\mu_2$. Indeed, if $r_2$ were a descendant of $r_1$, because $\mu_2$ is closed under the pairing of the noises and contains all the descendants of its two roots, $r_1$ and $r_2$ would be linked by a sequence of bridges, which is a contradiction.
    \end{proof}
    \begin{corollary}
    For every $\Phi^4$-graph $G\in\mcG_S$, we have 
    \begin{equs}\label{eq:ellleqd/2}
      \ell(G)\leqslant \Big\lfloor \frac{|V_G^g|}{2}\Big\rfloor\,.
    \end{equs}
    \end{corollary}
    \begin{proof}
        Marginal subgraphs have at least two vertices of type $g$ and cannot share any of their two roots. In other words, the configuration maximising $\ell(G)$ is the iterative construction in which one adds a new marginal subgraph each time one adds two new vertices of type $g$. In particular, $\ell(G)\leqslant |V_G^g|/2$. 
    \end{proof}
    \begin{example}
        An example of graph $G$ maximising the loss number: we have $|V_G^g|=8$ and $\ell(G)=4$. The marginal subgraphs of $G$ are $G=\mu_1\supset \mu_2 \supset \mu_3 \supset \mu_4$, and the two roots of $\mu_i$ are denoted $r_{i,1}$ and $r_{i,2}$:
        \begin{center}
  \begin{tikzpicture}
    \draw[very thick] (.7,0) -- (.7,1);
    \draw[very thick] (-.7,0) -- (-.7,1);
    \draw[very thick, dashed] (-.7,1) -- (.7,1);
    \fill[black,overlay] (0,1) circle (1.8pt);

\node at(-1.1,1){$r_{4,1}$};

\node at(1.1,1){$r_{4,2}$};

\node at(-1.1,0){$r_{3,1}$};

\node at(1.1,0){$r_{3,2}$};

\node at(-1.1,-1){$r_{2,1}$};

\node at(1.1,-1){$r_{2,2}$};

\node at(-1.1,-2){$r_{1,1}$};

\node at(1.1,-2){$r_{1,2}$};

    \draw[very thick,dashed]
    (-.7,1) .. controls (-.4,1.5) and (.4,1.5) .. (.7,1);
    \fill[black,overlay] (0,1.375) circle (1.8pt);

    \draw[very thick,dashed]
    (-.7,1) .. controls (-.4,.5) and (.4,.5) .. (.7,1);
    \fill[black,overlay] (0,0.625) circle (1.8pt);
   
    \draw[very thick,dashed]
    (-.7,0) .. controls (-.4,.3) and (.4,.3) .. (.7,0);
    \fill[black,overlay] (0,0.225) circle (1.8pt);
   
    \draw[very thick,dashed]
    (-.7,0) .. controls (-.4,-.3) and (.4,-.3) .. (.7,0);
    \fill[black,overlay] (0,-0.225) circle (1.8pt);
   
 \draw[very thick] (.7,-1) -- (.7,0);
    \draw[very thick] (-.7,-1) -- (-.7,0);
  \draw[very thick,dashed]
    (-.7,-1) .. controls (-.4,-.7) and (.4,-.7) .. (.7,-1);
    \fill[black,overlay] (0,-0.775) circle (1.8pt);
  
    \draw[very thick,dashed]
    (-.7,-1) .. controls (-.4,-1.3) and (.4,-1.3) .. (.7,-1);
    \fill[black,overlay] (0,-1.225) circle (1.8pt);
   
     \draw[very thick] (.7,-2) -- (.7,-1);
    \draw[very thick] (-.7,-2) -- (-.7,-1);
  \draw[very thick,dashed]
    (-.7,-2) .. controls (-.4,-1.7) and (.4,-1.7) .. (.7,-2);
    \fill[black,overlay] (0,-1.775) circle (1.8pt);
   
    \draw[very thick,dashed]
    (-.7,-2) .. controls (-.4,-2.3) and (.4,-2.3) .. (.7,-2);
    \fill[black,overlay] (0,-2.225) circle (1.8pt);
   
    \draw[very thick] (.7,-2) -- (1,-2.4);
    \draw[very thick] (-.7,-2) -- (-1,-2.4);
\end{tikzpicture}
\end{center}
    \end{example}

    We thus expect that each marginal subgraph is going to cost a power of $n$. Knowing that, thanks to asymptotic freedom, we start with one power of $n^{-1}$ for each internal vertex, the estimate on graph amplitudes we can expect thus takes the form
    \begin{equs}
    \| \Kappa_{-n}^{S,G}\|_{L^\infty_{x_1}L^1_{x_{\hat 1}}L^1_y}\sim n^{\ell(G)-|G|} L^{-\omega_{G}n}\,,
\end{equs}
where for $G\in\mcG_S(\bdtau)$ we set $\omega_G\eqdef \omega_{\bdtau}$.

A priori, the growth of the number of graphs is factorial in $|V_G^g|$, since the number of noises is bounded by $2|V_G^g|+p_G$, so that there are at most $(2|V_G^g|+p_G)!!$ choices of pairings. This means that, naively, it looks like a cumulant might satisfy a bound of the form 
  \begin{equs}
    \| \Kappa_{-n}^{S,\bdtau}\|_{L^\infty_{x_1}L^1_{x_{\hat 1}}L^1_y}\sim d^d n^{\ell-d -|V_{\bdtau}^{r,z}|} L^{-\omega_{G}n}\lesssim
    d^d n^{-d/2 -|V_{\bdtau}^{r,z}|} L^{-\omega_{G}n}
    \,,
\end{equs}
where we wrote $d=|V_{\bdtau}^g|$, denote by $\ell$ the worst possible loss number and, in the upper bound we used \eqref{eq:ellleqd/2} to bound $\ell\leqslant d/2$. This naive bound is dramatic, since working with the assumption that $d\leqslant n$, we would still pick a growth in $n$ like $n^{d/2}$ which is absolutely out of control. 

The solution to this difficulty comes from the fact that, fortunately, the number of graphs with high loss number grows much slower, like $(d-2\ell)!$ instead of $d!$. With this observation at hand, $d^d n^{\ell-d}$ is replaced by $d^{d-\ell} n^{\ell-d}\leqslant 1$, which is perfectly under control. This claim is proved in the following lemma.

    \begin{lemma}\label{lem:numberofgraphswithellgiven}
   We have the following estimate on the number of $\Phi^4$-graphs with prescribed degrees and loss number:
   \begin{equs}
       \#\Big\{ G\in \mcG_S :\ell(G)=\ell\Big\} \leqslant C^{|G|}\sqrt{\frac{p_G!}{m_G!}}( |V_G^g|-2\ell)!\,.
   \end{equs}
\end{lemma}
\begin{remark}
    Recall that a $\Phi^4$-graph is a pair made with a forest and a pairing of the $2|V^g_G|+p_G-m_G$ noise-type leaves. The choice of the forest yields a contribution $C^{|G|}$, so the only factorials come from the choice of pairing. The naive upper bound is 
    \begin{equs}
        (2|V^g_G|+p_G-m_G)!!\leqslant C^{|G|}(2|V^g_G|+p_G-m_G)!\,.
    \end{equs}
    The purpose of the proof will be to refine it in order to observe a gain when $\ell$ becomes large.
 \end{remark}
    \begin{proof}
    We start by choosing the $2\ell(G)$ distinct quartic
vertices $v\in V^g_G$ which are the roots of all the marginal subgraphs (this has an exponential cost). Then, for any marginal subgraph $\mu\in\mathring{\CB M}_G$, we write 
    \begin{equs}
         |\delta V_\mu^g|\eqdef  | V_\mu^g|-  | V_{\mathrm{ch}(\mu)}^g|\,,
    \end{equs}
    where $\mathrm{ch}(\mu)$ denotes the (possibly disconnected) graph made with all the children of $\mu$ in $\mathring{\CB M}_G$. Recall that the graphs in $\mathring{\CB M}_G$ are closed under the pairing of the noises. Therefore, for a fixed $\mu\in \mathring{\CB M}_G$, assuming its children are already constructed, the number of remaining possible pairings of the noises is bounded by
    \begin{equs}
        (2|\delta V_\mu^g|+2)!!\leqslant C^{|\mu\setminus \mathrm{ch}(\mu)|}(|\delta V_\mu^g|+1)!\leqslant C^{|\mu\setminus \mathrm{ch}(\mu)|}(|\delta V_\mu^g|-2)!\,.
    \end{equs}
    In the second inequality, we use the fact that $(n+1)!/(n-2)!=(n+1)n(n-1)\leqslant 6^n$ ($n\geqslant2$). Note that for every marginal subgraph $\mu$, the pairings of the noises also
determine which are its children in $\mathring{\CB M}_G$. Indeed, when removing the children that are already constructed, we have replaced their roots by two noises to be paired, so counting the pairings takes this choice into account.

    Let us now denote by $M=(\mu_1,\dots,\mu_q)$ the maximal marginal graphs in $\mathring{\CB M}_G$ (the roots of $\mathring{\CB M}_G$). The number of possible pairings is therefore 
    \begin{equs}
        (2|V^g_{G\setminus M}|+p_G-m_G)!!\prod_{\mu\in\mathring{\CB M}_G} (2|\delta V^g_{ \mu}|+2)!!&\leqslant C^{|G|} \Big(|V^g_{G\setminus M}|+\frac{p_G-m_G}{2}\Big)!\prod_{\mu\in\mathring{\CB M}_G}(|\delta V^g_{ \mu}|-2)!\\
        &\leqslant
         C^{|G|} \Big(|V^g_{G\setminus M}|+\frac{p_G-m_G}{2}+\sum_{\mu\in\mathring{\CB M}_G}(|\delta V^g_{ \mu}|-2)\Big)!\\
         &= 
         C^{|G|} \Big(|V^g_{G}|-2\mathring\ell(G)+\frac{p_G-m_G}{2}\Big)!\\
         &\leqslant
          C^{|G|} \sqrt{\frac{p_G!}{m_G!}}\Big(|V^g_{G}|-2\mathring\ell(G)+2\Big)!
          \\
         &\leqslant
          C^{|G|} \sqrt{\frac{p_G!}{m_G!}}\Big(|V^g_{G}|-2\ell(G)\Big)!
         \,.
    \end{equs}
   In the end again we used $(n+2)!\leqslant 6^n n!$.
\end{proof}

Now that we understand the power counting and the logarithmic power counting, we are ready to start controlling the graph amplitudes. To do so, we need to give their explicit expressions. This will rely on the following series of observations. First, in a case where renormalisation would be absent, and the couplings thus independent from scale, the expression of $\Kappa^{S,G}_{-n}$ would boil down to 
\begin{equs}
    \begin{aligned}
    \label{eq:naivecumul}
    \Kappa^{S,G}_{-n}\big((z_v)_{v\in V^\ext_G}\big)= 3^{-|V_G^g|} 2^{|V_G^g|+(p_G-m_G)/2} \prod_{v\in V_G^\inte}  \int_{\R\times\T^4} A^S_v \,\rmd z_v  &\prod_{e\in E_G^\inte} (G_{-n_{\max}}-G_{-n})(z_e)
    \prod_{e\in E_G^\ext} \delta(z_e)\qquad
    \end{aligned}
\end{equs}
where, here and in the sequel, we set for $e=(e_-,e_+)\in E_G$
\begin{equs}
    z_e\eqdef z_{e_-}-z_{e_+}\,,
\end{equs}
and where the \textit{vertex amplitude} $A^S_v$ is defined by
    \begin{equs}
       A^S_{v}=\begin{cases}
            g\;&\text{for}\;v\in V_G^g\,,\\ r+z\cdot \partial^2\;&\text{for}\;v\in V_G^{r,z}\,,
            \\1\;&\text{for}\;v\in V_G^{l}\,.
        \end{cases}
    \end{equs}

In order to generalise this expression to the case when renormalisation becomes necessary, we introduce some scale decompositions of the different kernels.

  Recall that for $i\geqslant 0$ we write $\Gamma_{-i}= (G_{-i-1}-G_{-i})$. We have the scale decomposition
    \begin{equs}
G_{-n_{\max}}-G_{-n}=\sum_{n\leqslant i\leqslant n_{\max}-1} \Gamma_{-i}\,.
\end{equs}

Importantly, $\Gamma_{-i}$ satisfies some good estimates. 
\begin{lemma}\label{lem:heatkernelestimates}
    Uniform in $ i\geqslant0$, it holds
    \begin{equs}
        \|w_{-i} K^{-1}_{-i}\Gamma_{-i}\|_{\CB L(L^\infty)}&\lesssim L^{-2i}\,,\\
         \|w_{-i} K^{-1}_{-i}\Gamma_{-i}\|_{\CB L(L^1,L^\infty)}&\lesssim L^{4i}\,.
    \end{equs}
\end{lemma}
\begin{proof}
    These are straightforward heat kernel estimates, the cutoff heat kernel $\Gamma_{0}$ being smooth and having exponential decay.  
\end{proof}

Let us introduce the main two ideas of multiscale analysis. In order to obtain some good bounds on some complicated convolutions of kernels, it is interesting to express those amplitudes as sums where each kernel is localised at a certain dyadic scale. Such a choice is called a \textit{Hepp sector}. Then, estimating a Hepp sector relies on making a correct choice of which kernel is to be estimated in $L^1$ and which kernel is to be estimated in $L^\infty$. The correct choice is the choice maximising the scales of those kernels which are estimated in $L^1$. This is known as the algorithm of Kruskal. Finally, the contribution that is obtained will be controlled only provided all the subamplitudes which gather kernels that have high scales with respect to the scales of the kernels surrounding the subamplitude have a strictly positive degree of convergence.

\begin{definition}\label{def:lambdaofe}
    Edges in $E^\inte_G$ and $E^\ext_G$ will always come with some kernels $\Gamma$ or $\delta$ respectively. This is why in the sequel we will always denote by $I$ a scale attribution giving each original propagator a scale $i\in \llbracket n, n_{\max}-1\rrbracket$. 
    
   A scale attribution $I$ is a list $I=(i_e)_{e\in E^\inte_G}$ of indices $i_e\in \llbracket n, n_{\max}-1\rrbracket$ and, for such a list, we define the effective propagators indexed by the list:
    \begin{equs}
        \Lambda_{I,e}^{S}\eqdef \begin{cases}
            \Gamma_{-i_e}\;&\text{for} \;\;\;e\in E^\inte_G\,,
            \\
           \delta \;&\text{for}\;\;\; e\in E^\ext_G\,.
        \end{cases}
    \end{equs} 
\end{definition}

Expanding each effective propagator, \eqref{eq:naivecumul} becomes
\begin{equs}
\begin{aligned}\label{eq:naivecumulhepp}
  {}&\Kappa^{S,G}_{-n}\big((z_v)_{v\in V^\ext_G}\big)=\sum_{I\in \llbracket n, n_{\max}-1\rrbracket^{|E_G^\inte|}}\Kappa^{S,G}_{I}\big((z_v)_{v\in V^\ext_G}\big) \quad \text{where}\quad I=(i_e)_{e\in E_G^\inte}\\ {}&\text{and}\quad\Kappa^{S,G}_{I}\big((z_v)_{v\in V^\ext_G}\big)= 3^{-|V_G^g|}2^{|V_G^g|+(p_G-m_G)/2} \prod_{v\in V_G^\inte}  \int_{\R\times\T^4} A^S_v\, \rmd z_v  \prod_{e\in E_G} \Lambda^S_{I,e}(z_e)\,.
    \end{aligned}
\end{equs}
Here, the factor $3^{-|V_G^g|}$ accounts for the three possible choices of vertices corresponding to the fact that the tensorial writing of $|u|^2u$ is
\begin{equs}
    \frac{1}{3}\big(\delta_{a_0a_1}\delta_{a_2a_3}+\delta_{a_0a_2}\delta_{a_1a_3}+\delta_{a_0a_3}\delta_{a_1a_2}\big)\,,
\end{equs}
and the factor $2^{|V_G^g|+(p_G-m_G)/2}$ counts the number of occurrences of the noise, which is multiplied by $\sqrt{2}$.

The representation \eqref{eq:naivecumulhepp} is the expansion of the graph amplitudes over \textit{Hepp sectors}. The interest of this representation lies in the fact that, when renormalisation is present, it is easier to understand what happens to each Hepp sector. Indeed, each time a subgraph $\gamma\subsetneq G$ corresponding to a relevant or marginal expectation has appeared in the past of the inductive construction over scales, its local part has been extracted. Such a graph $\gamma$ undergoes the extraction at a certain scale $-i$ provided it comes from the past of the induction over scales at this scale. This is the case whenever the minimum $-e$ over the scales of all slice propagators in the subamplitude associated to $\gamma$ is strictly larger than $-i$. This motivates the following definition.

\begin{definition}
    Given a pair $(G,I)$ made with a $\Phi^4$-graph $G$, a scale attribution $I=(i_e)_{e\in E^\inte_G}$ of the internal edges of $G$, an external scale $e_G\leqslant i_G=\min I$ and a $\Phi^4$-subgraph $\gamma\subset G$, we introduce the \textit{internal and external scales of $\gamma$} 
    \begin{equs}
        i_\gamma &\eqdef \min_{e\in E^\inte_\gamma} i_e\,,\\
         e_\gamma &\eqdef \max_{e\in E^\ext_\gamma} i_e\,.
    \end{equs}
   We denote by $I_\gamma$ the restriction of $I$ to $\gamma$. 
   

    We say that a subgraph $\gamma\subseteq G$ is \textit{high} if it satisfies the condition 
    \begin{equs}
        i_\gamma > e_\gamma\,.
    \end{equs}
    Note that high subgraphs are either disjoint or nested and \textbf{cannot overlap}. We thus denote by $\CB H_{G,I}$ the tree of the high subgraphs of $G$ together with $G$ itself (if $e_G<i_G$, $G$ itself is high, but we allow $e_G=i_G$ so $G$ is included in $\CB H_{G,I}$ without necessarily being high). $G$ is the root of $\CB H_{G,I}$. We also denote by $\mathring{\CB H}_{G,I}$ the forest $\CB H_{G,I}\setminus\{G\}$ of the high strict subgraphs.

    Finally, we say that a strict subgraph $\gamma\in \mathring{\CB H}_{G,I}$ is \textit{dangerous} if it is of one of the following types:
    \begin{enumerate}
        \item A relevant expectation ($(p_\gamma,m_\gamma,h_\gamma)=(1,1,0)$).
        
         \item A marginal expectation ($(p_\gamma,m_\gamma,h_\gamma)=(1,3,0)$).
         
          \item A legged expectation ($(p_\gamma,m_\gamma,h_\gamma)=(1,0,1)$).
          
           \item A marginal covariance with bridge ($(p_\gamma,m_\gamma,h_\gamma)=(2,0,0)$ and $\gamma$ is not 2-edge connected).
    \end{enumerate}
    
    Pay attention to the fact that we \textbf{do not list the high marginal subgraphs as dangerous}. In other words, if $\gamma$ is a 2-edge connected high marginal covariance, then it is not dangerous.

    Moreover, we declare that the root $G$ is dangerous whenever it belongs to one of the above classes, including when $e_G=i_G$. This convention makes the extraction at the root systematic.

    Again, dangerous strict subgraphs have a forest structure, and we denote by $\mathring{\CB D}_{G,I}$ the forest of all dangerous strict subgraphs. If $G$ itself is dangerous, we denote by ${\CB D}_{G,I}\eqdef \mathring{\CB D}_{G,I}\sqcup\{G\}$ the tree of all dangerous subgraphs.

    In the sequel, given a pair $(G,I)$, we will always assume that we are given an enumeration $\gamma_1,\gamma_2,\dots$ of the dangerous graphs compatible with the forest structure, in the sense that 
    \begin{equs}
        \gamma_a \subsetneq \gamma_b\Rightarrow  a> b \,.
    \end{equs}
\end{definition}

\begin{definition}
       For every vertex $v\in G$, we define the \textit{internal scale of $v$}
    \begin{equs}
        i_v \eqdef \max_{e\in E_G: e_\pm=v } i_e\,,
    \end{equs}
    and the \textit{external scale of $v$}
     \begin{equs}
        e_v \eqdef \min_{e\in E_G: e_\pm=v } i_e\,.
    \end{equs}
Here, again, when a covariance edge $e\in E^\hc_G$ is attached to $v$, we write $i_e$ to denote the index $i_e^k$ of the half-edge $e_k$ of $e$ that is directly attached to $v$. Here, we use the convention that external edges are at scale $-1$.

    Then, for every internal vertex $v$, we introduce the vertex amplitude defined as the operator $A^S_{I,v}$ given by
    \begin{equs}
       A^S_{I,v}\eqdef \begin{cases}
            g_{-i_v-1}\;&\text{for}\;v\in V_G^g\,,\\ r_{-i_v-1}+z_{-i_v-1}\cdot\partial^2\;&\text{for}\;v\in V_G^{r,z}\,,\\
            1\;&\text{for}\;v\in V_G^l
            \,.
        \end{cases}
    \end{equs}
    In the second case, for the wave-function insertion, $A^S_{I,v}$ acts on the (unique) descendant of $v$, the (unique) edge with $e_-=v$.
\end{definition}

With these definitions at hand, we are close to being ready to express the way renormalisation alters \eqref{eq:naivecumul}. A last piece of notation is given in the following definition.

\begin{definition}
    We denote by
\begin{equs}\label{eq:naivekernel}
  \mathrm{N}^{S,G}_{I}\big((z_v)_{v\in V_G}\big)\eqdef  3^{-|V_G^g|}2^{|V_G^g|+(p_G-m_G)/2} \prod_{v\in V_G^\inte}  A^S_{I,v}  \prod_{e\in E_G} \Lambda^S_{I,e}(z_e) 
\end{equs}
the \textit{naive kernel} of $(G,I)$, and use the same notation for the subgraphs $\gamma\subseteq G$, writing $\rmN^{S,\gamma}_{I_\gamma}$. For any dangerous subgraph $\gamma\in\CB D_{G,I}$, we write $\R^S_\gamma\eqdef \R_1$ if $\gamma$ is a relevant expectation, $\R^S_\gamma\eqdef \R_3$ if $\gamma$ is a marginal expectation and $\R^S_\gamma\eqdef \R_{0,0}$ if $\gamma$ is a legged expectation or a marginal covariance with bridge. Note that $\R^S_\gamma$ is designed to act on a kernel with the same number of variables as $\rmN^{S,\gamma}_{I_\gamma}$. Given the enumeration $\gamma_1,\gamma_2,\dots$ of $\CB D_{G,I}$, we write 
\begin{equs}
    \R^S_{\CB D_{G,I}}(\rmN^{S,G}_I) \eqdef \R^S_{\gamma_1}\circ  \R^S_{\gamma_2} \circ \dots \circ \R^S_{\gamma_{|\CB D_{G,I}|}}(\rmN^{S,G}_I)\,.
\end{equs}
If $G\in\CB D_{G,I}$, then $G=\gamma_1$ and we set
\begin{equs}
    \R^S_{\mathring{\CB D}_{G,I}}(\rmN^{S,G}_I) \eqdef \R^S_{\gamma_2}\circ  \R^S_{\gamma_3} \circ \dots \circ \R^S_{\gamma_{|\CB D_{G,I}|}}(\rmN^{S,G}_I)\,.
\end{equs}
We extend this notation to the case where $G$ is not dangerous, just setting $ \R^S_{\mathring{\CB D}_{G,I}}(\rmN^{S,G}_I) \equiv  \R^S_{{\CB D}_{G,I}}(\rmN^{S,G}_I) $.

Finally, we introduce the \textup{Hepp amplitude} $\Kappa^{S,G}_I$ which is given by 
    \begin{equs}
        \Kappa^{S,G}_{I}\big((z_v)_{v\in V^\ext_G}\big)\eqdef \prod_{v\in V_G^\inte}\int_{\R\times\T^4}\rmd z_v \,\R^S_{\CB D_{G,I}}(\rmN^{S,G}_I) \big((z_v)_{v\in V_G}\big)\,.
    \end{equs}

     In the sequel, when $G$ corresponds to a marginal or relevant expectation, we will also write 
    \begin{equs}
     (\R_G^S)^{-1}  \Kappa^{S,G}_{I}\big((z_v)_{v\in V^\ext_G}\big)\eqdef \prod_{v\in V_G^\inte}\int_{\R\times\T^4}\rmd z_v \,\R^S_{\mathring{\CB D}_{G,I}}(\rmN^{S,G}_I) \big((z_v)_{v\in V_G}\big)\,.
\end{equs}
Note that it satisfies
\begin{equs}
     \Kappa^{S,G}_{I}\big((z_v)_{v\in V^\ext_G}\big)=\R^S_G\big((\R^S_G)^{-1}  \Kappa^{S,G}_{I}\big)\big((z_v)_{v\in V^\ext_G}\big)\,.
\end{equs}
If $G$ is not dangerous, we will use the conventions $\R^S_G=(\R^S_G)^{-1}=\Id$.
\end{definition}

\begin{lemma}
    For each scale $N^6\leqslant n\leqslant n_{\max}$ and $\Phi^4$-graph $G\in\mcG_S$, we have the representation 
    \begin{equs}
         \Kappa^{S,G}_{-n}\big((z_v)_{v\in V^\ext_G}\big)&=\sum_{I\in\llbracket n,n_{\max}-1\rrbracket^{|E_G^\inte|}}\Kappa^{S,G}_{I}\big((z_v)_{v\in V^\ext_G}\big)
    \end{equs}
    of the cumulant $\Kappa^{S,G}_{-n}$.
\end{lemma}
\begin{proof}
    We need to justify three facts:
    \begin{enumerate}
        \item A coupling $g$, $r$ or $z$ appears at the previous scale with respect to the scale of the highest propagator which is attached to it. This is clear from the construction: a vertex $v$ is added to the graph at a certain scale $-i_v-1$ where, because the effective covariance in \eqref{eq:RGflow} is $\Gamma_{-n+1}=\Gamma_{-i_v}$, it is then connected to a propagator at scale $-i_v$, and grafting some more propagators onto this vertex happens later in the flow of the renormalisation group, and thus corresponds to propagators at lower slices. 

        \item Only the high subgraphs undergo the extraction. This stems from the fact that the scales between $i_\gamma$ and $e_\gamma$ are the only scales in the past of the renormalisation group flow where the subgraph was indeed a connected graph corresponding to a relevant or marginal expectation. After $e_\gamma$, the subgraph is included in a larger graph, and must not be extracted. Before $i_\gamma$, it did not exist. Graphs corresponding to relevant or marginal expectations which are not high were never a graph corresponding to a relevant or marginal expectation alone in the past of the flow of the renormalisation group.
       
        \item The fact that dangerous subgraphs appear with a Taylor remainder is clear for the marginal and relevant expectations in view of the choices \eqref{eq:extractiong}, \eqref{eq:extractionr} and \eqref{eq:extractionz}. However, it requires a justification for the graphs corresponding to legged expectations and marginal covariances with bridge. In fact, this stems from the fact that thanks to our choice of scale decomposition, we have (see \eqref{eq:nicepropertyofscaledecomposition})
        \begin{equs}
            \int_{\R\times\T^4}\Gamma_{-i}(z)\rmd z=0\,.
        \end{equs}
        On the other hand, for every $\gamma$ which is a marginal covariance with bridge or a legged expectation, we have that $\I_{0,0}^0(\rmN_{I_\gamma}^{S,\gamma})$ is proportional to at least one space-time integral of a kernel $\Gamma_{-i_e}$ corresponding to the edge $e\in E^\inte_\gamma$ which is a bridge (for legged marginal expectations, we know that the leg is a bridge). Therefore, we directly have that $\I_{0,0}^0(\rmN_{I_\gamma}^{S,\gamma})=0$ and  $\rmN_{I_\gamma}^{S,\gamma}=\R_{0,0}(\rmN_{I_\gamma}^{S,\gamma})$.
    \end{enumerate}
\end{proof}

The question of controlling cumulants was therefore reduced to the question of how to control Hepp amplitudes $\Kappa^{S,G}_I$. The interest of multiscale analysis lies in the fact that, at least when renormalisation is absent, each propagator being localised in a slice, such an estimation is straightforward. We perform it in the following lemma but, before we do so, we introduce a few more notations necessary in order to express the upper bound. 

First, we need the following notation which will enter the upper bound.
\begin{definition}

For any scale $n\geqslant0$ and $v\in V^{g,r,z}_G$, we introduce the short hand notation 
   \begin{equs}
     c^S_{v,-n}\eqdef\begin{cases}
       | g_{-n}| \,,\;&v\in V^g_G\,,\\
       (  L^{-2n}|r_{-n}|)\vee |z_{-n}|\,,\;&v\in V^{r,z}_G\,,
    \end{cases}
    \end{equs}
    to denote the \textit{reduced coupling} of the vertex $v$.
\end{definition}

Then, we finally need to introduce the topology in which we are going to control the cumulants.

\begin{definition}
Recall the definition of the kernel $K_{-n}$, which was introduced in Definition~\ref{def:kernelKmu}.

  For every $\Phi^4$-tree $\tau\in\mfT$ and $n\geqslant0$, we write
\begin{equs}
\widetilde K_{-n}^{\tau}\eqdef\Id\otimes ( K_{-n}^*)^{\otimes m_\tau}\,,\quad K_{-n}^{\tau}\eqdef K_{-n}\otimes ( K_{-n}^*)^{\otimes m_\tau}\,,
\end{equs}
and we extend this notation to forests $\boldsymbol{\tau}=(\tau_1,\dots, \tau_p)$ writing
    \begin{equs}
     \widetilde   K_{-n}^{\boldsymbol{\tau}}\eqdef \widetilde
 K_{-n}^{\tau_1} \otimes \bigotimes_{i=2}^p
 K_{-n}^{\tau_i}\quad\text{and}\quad
 K_{-n}^{\boldsymbol{\tau}}\eqdef\bigotimes_{i=1}^p
 K_{-n}^{\tau_i}\,.
\end{equs}
We also use the notation $\widetilde K^{(m+1)}_{-n}$ and $K^{(m+1)}_{-n}$ which are defined by $\widetilde K^\tau_{-n}$ and $K^\tau_{-n}$ with $\tau$ verifying $m_\tau=m$.

For a $\Phi^4$-tree $\tau\in\mfT$, we denote by $\St(x,y_\tau)$ the Steiner radius of both the output variable $x$ and all the input variables $y_\tau=(y_i)_{i\in [m_\tau]}$ associated to $\tau$. Then for $n\geqslant0$ we set\footnote{The choice of the exponent 20 is such that $(w_{0}^{\bdtau})^{-1}$ is integrable in the input variables $y$ for $m\leqslant3$, which we will use in the Kolmogorov argument.}
\begin{equs}
    w_{-n}^\tau(x,y_\tau)\eqdef 1+L^{20n} \St(x,y_\tau)^{20}\,.
\end{equs}
We extend this notation to forests $\boldsymbol{\tau}=(\tau_1,\dots, \tau_p)$ writing
\begin{equs}
  w^{\boldsymbol{\tau}}_{-n}(x_{\boldsymbol{\tau}},y_{\boldsymbol{\tau}})\eqdef \prod_{i=1}^{p_{\bdtau}} w_{-n}^{{\tau_i}}(x_i,y_{\tau_i})\,.
\end{equs}

Finally, for any function $\Kappa^{\boldsymbol{\tau}}$ of variables $(x_\tau,y_{\tau})\in (\R\times\T^4)^{p_{\bdtau}+m_{\bdtau}}$, we write
\begin{equs}
  \nnorm{\Kappa^{\boldsymbol{\tau}}}_{S,-n}
&\eqdef \max_{z} \|w^{\boldsymbol{\tau}}_{-n}  \widetilde K_{-n}^{\boldsymbol{\tau}} {\Kappa}^{\boldsymbol{\tau}}\|_{L^\infty_{z} L^1_{\hat z}}\,,
\end{equs}
where the maximum over $z$ runs over all possible choices of one variable amongst all the variables in $(x_{\bdtau},y_{\bdtau})$.
\end{definition}

With this notation at hand, we are ready to state our upper bound in the case where the graph does not have any subdivergence.

\begin{lemma}\label{lem:kruskal}
    Fix $N^6\leqslant e_G\leqslant n_{\max}$, a $\Phi^4$-graph $G\in\mcG_S$, and a Hepp sector $I$ with $n_{\max}-1\geqslant i_G=\min I\geqslant e_G$ such that $\mathring{\CB D}_{G,I}=\emptyset$. Then, we have
    \begin{equs}
        \nnorm{(\R^S_G)^{-1}(\Kappa^{S,G}_I)}_{S,-e_G} \leqslant C^{|G|} L^{-\omega_G i_G} \prod_{v\in V_G^{g,r,z}}  c^S_{v,-i_v-1} 
        \prod_{\eta \in \mathring{\CB H}_{G,I}} L^{-\omega_\eta(i_\eta-e_\eta)}\,.
    \end{equs}
\end{lemma}
\begin{example}
    The proof relies on the algorithm of Kruskal, which consists in fixing a rooted spanning tree $T_K$ of $G$ which also spans each $\eta\in \mathring{\CB H}_{G,I}$. We illustrate this idea on the two $\Phi^4$-graphs $G$ that we previously encountered. We fix some Hepp sectors $I,J$. A choice of trees of Kruskal is pictured in red. 
    
    The graph $(G_1,I)$ does not have any dangerous subgraph.

The graph $(G_2,J)$ has two dangerous subgraphs involving
the vertices $a$ and $c$: a relevant expectation high at
scales $9$ and $10$, made with the three edges joining these vertices, and a legged marginal expectation high at scale $8$,
obtained by adding the half-covariance at scale $8$ to
the previous.

\begin{center}
\begin{tikzpicture}[very thick,line cap=round,line join=round]
  \definecolor{kruskalred}{HTML}{A2352B}
  \tikzset{
    hepp/.style={font=\small,text=black,fill=white,inner sep=1pt},
    covariance/.style={dash pattern=on 3.2pt off 2.3pt}
  }

  \begin{scope}[shift={(-2.35,0)}]
    \draw[kruskalred] (-1.05,0) -- (-1.05,2.42)
      node[midway,hepp] {$8$};
    \draw (1.05,0) -- (1.05,2.42)
      node[midway,hepp] {$1$};
    \draw[kruskalred] (-1.05,0) -- (-1.45,-.20);
    \draw[kruskalred] (1.05,0) -- (1.45,-.20);

    \draw[kruskalred,covariance]
      (-1.05,2.42) .. controls (-.735,2.82) and (-.3675,3.02)
      .. (0,3.02) node[midway,hepp] {$11$};
    \draw[kruskalred,covariance]
      (0,3.02) .. controls (.3675,3.02) and (.735,2.82)
      .. (1.05,2.42) node[midway,hepp] {$10$};

    \draw[kruskalred,covariance] (-1.05,2.42) -- (0,2.42)
      node[midway,hepp] {$10$};
    \draw[covariance] (0,2.42) -- (1.05,2.42)
      node[midway,hepp] {$10$};

    \draw[kruskalred,covariance]
      (-1.05,2.42) .. controls (-.735,2.02) and (-.3675,1.82)
      .. (0,1.82) node[midway,hepp] {$10$};
    \draw[covariance]
      (0,1.82) .. controls (.3675,1.82) and (.735,2.02)
      .. (1.05,2.42) node[midway,hepp] {$10$};

    \draw[kruskalred,covariance]
      (-1.05,0) .. controls (-.735,.31) and (-.3675,.465)
      .. (0,.465) node[midway,hepp] {$5$};
    \draw[kruskalred,covariance]
      (0,.465) .. controls (.3675,.465) and (.735,.31)
      .. (1.05,0) node[midway,hepp] {$5$};

    \draw[kruskalred,covariance]
      (-1.05,0) .. controls (-.735,-.31) and (-.3675,-.465)
      .. (0,-.465) node[midway,hepp] {$1$};
    \draw[covariance]
      (0,-.465) .. controls (.3675,-.465) and (.735,-.31)
      .. (1.05,0) node[midway,hepp] {$1$};

    \fill (0,3.02) circle (1.8pt);
    \fill (0,2.42) circle (1.8pt);
    \fill (0,1.82) circle (1.8pt);
    \fill (0,.465) circle (1.8pt);
    \fill (0,-.465) circle (1.8pt);
    \node at (0,-.95) {$(G_1,I)$};
 
       \node at (-1.22,.12) {$a$};
      \node at (1.22,.12) {$b$};
        \node at (-1.09,2.63) {$c$};
        \node at (1.09,2.67) {$d$};

\end{scope}

  \begin{scope}[shift={(2.35,0)}]
    \draw (-1.05,0) -- (-1.05,2.42)
      node[midway,hepp] {$10$};
    \draw (1.05,0) -- (1.05,2.42)
      node[midway,hepp] {$1$};
    \draw[kruskalred] (-1.05,0) -- (-1.45,-.20);
    \draw[kruskalred] (1.05,0) -- (1.45,-.20);

    \draw[kruskalred,covariance]
      (-1.05,0) .. controls (-1.315,.36) and (-1.4475,.785)
      .. (-1.4475,1.21) node[midway,hepp] {$11$};
    \draw[kruskalred,covariance]
      (-1.4475,1.21) .. controls (-1.4475,1.635) and (-1.315,2.06)
      .. (-1.05,2.42) node[midway,hepp] {$10$};

    \draw[kruskalred,covariance]
      (-1.05,0) .. controls (-.785,.36) and (-.6525,.785)
      .. (-.6525,1.21) node[midway,hepp] {$10$};
    \draw[covariance]
      (-.6525,1.21) .. controls (-.6525,1.635) and (-.785,2.06)
      .. (-1.05,2.42) node[midway,hepp] {$10$};

    \draw[kruskalred,covariance]
      (1.05,0) .. controls (1.315,.36) and (1.4475,.785)
      .. (1.4475,1.21) node[midway,hepp] {$5$};
    \draw[kruskalred,covariance]
      (1.4475,1.21) .. controls (1.4475,1.635) and (1.315,2.06)
      .. (1.05,2.42) node[midway,hepp] {$5$};

    \draw[kruskalred,covariance]
      (1.05,0) .. controls (.785,.36) and (.6525,.785)
      .. (.6525,1.21) node[midway,hepp] {$1$};
    \draw[covariance]
      (.6525,1.21) .. controls (.6525,1.635) and (.785,2.06)
      .. (1.05,2.42) node[midway,hepp] {$1$};

    \draw[kruskalred,covariance] (-1.05,2.42) -- (0,2.42)
      node[midway,hepp] {$8$};
    \draw[kruskalred,covariance] (0,2.42) -- (1.05,2.42)
      node[midway,hepp] {$7$};

    \fill (-1.4475,1.21) circle (1.8pt);
    \fill (-.6525,1.21) circle (1.8pt);
    \fill (1.4475,1.21) circle (1.8pt);
    \fill (.6525,1.21) circle (1.8pt);
    \fill (0,2.42) circle (1.8pt);
    \node at (0,-.95) {$(G_2,J)$};

     \node at (-.92,-.07) {$a$};
      \node at (.92,-.07) {$b$};
        \node at (-1.04,2.57) {$c$};
        \node at (1.04,2.61) {$d$};
  \end{scope}
\end{tikzpicture}
\end{center}
\end{example}
\begin{proof}
   As anticipated, we use the algorithm of Kruskal and fix a rooted spanning tree $T_K$ of $G$ which also spans each $\eta\in \mathring{\CB H}_{G,I}$.

We start by distributing the weight $w_{-e_G}^{\bdtau}$ following the tree of Kruskal. These weights will be placed on propagators $\Gamma_{-i_e}$ in slices $i_e\geqslant e_G$, which can thus absorb the growth of $w_{-e_G}$. When distributing the Steiner weights, we use the fact that 
\begin{equs}
\St(x_{\bdtau},y_{\bdtau})\leqslant \sum_{e\in T_K}|z_{e_-}-z_{e_+}|\,,
\end{equs}
which implies that 
\begin{equs}
w_{-e_G}^{\boldsymbol\tau}(x_{\boldsymbol\tau},y_{\boldsymbol\tau})
\leq C^{|G|}
\prod_{e\in E_G^{\mathrm{for}}\cup E_G^{\mathrm{ext}}}
w_{-e_G}(z_{e_-}-z_{e_+})\,.
\end{equs}
To obtain this, we used that $1+(a+b)^{20}\leqslant C (1+a^{20})(1+b^{20})$.

We also bound the operator norms of the kernels $K_{-e_G}$ by a constant, we do not need them.

Now, recall the expression \eqref{eq:naivekernel} of the naive kernel of $(G,I)$. Taking the norm $\nnorm{\bigcdot}_{S,-e_G}$ amounts to taking an $L^1$-norm over all variables but one. These $L^1$-norms are estimated as follows: we use the integrals over all internal variables and the $L^1$ norms over all external variables but one to integrate those $\Gamma_{-i_e}$ for $e\in T_K$. For all the other propagators, we take an $L^\infty$-norm.

All external edges are part of $T_K$ and, except for one, all their kernels $\delta$ have been replaced by $K_{-e_G}$ due to the presence of the norm $\|\bigcdot\|_{S,-e_G}$.

For the vertices of type $r,z$, since we want an upper bound in terms of $L^{-2i_v}r_{-i_v-1}$, the vertex will produce $c^S_{v,-i_v-1}$ times $L^{2(i_v+1)}(1+L^{-2(i_v+1)}\partial^2)$ which we bound by $C_L L^{2i_v}K^{-1}_{-i_v}$. We apply the differential operator $K^{-1}_{-i_v}$ to a kernel attached to $v$ which is therefore localised at a scale $i_e\leqslant i_v$. This kernel can absorb $K_{-i_e}^{-1}$, which is sufficient since for $i_v\geqslant i_e$
\begin{equs}
    \|K_{-i_v}^{-1} K_{-i_e}\|_{\CB L(L^\infty)}\lesssim 1\,.
\end{equs}

We thus obtain
\begin{equs}
\Big\| &w_{-e_G}^{\bdtau}\widetilde K^{\bdtau}_{-e_G} \Big(\prod_{v\in V_G^\inte}A^S_{I,v}
\prod_{e\in E_G} \Lambda^{S}_{I,e}(z_e)\Big)\Big\|_{L^1}
\\&\leqslant  C^{|G|} \prod_{v\in V_G^{g,r,z}}  c^S_{v,-i_v-1} \prod_{v\in V_G^{r,z}} L^{2i_v}
 \prod_{e\in E^\ext_G} \| w_{-e_G} K_{-e_G}   \|_{\CB L(L^\infty)}
  \\&\quad\times  \prod_{e\in E^\inte_G \cap E_{T_K} } \| w_{-e_G} K_{-i_e}^{-1}\Gamma_{-i_e}   \|_{\CB L(L^\infty)}
   \prod_{e\in E^\inte_G \cap E^c_{T_K} } \| w_{-e_G} K_{-i_e}^{-1}\Gamma_{-i_e}   \|_{\CB L(L^1,L^\infty)}   
   \\&\leqslant C^{|G|}  \prod_{v\in V_G^{g,r,z}}  c^S_{v,-i_v-1}\exp_L\Big( 2\sum_{v\in V_G^{r,z}}i_v -2\sum_{e\in E^\inte_G\cap E_{T_K} } i_e+4\sum_{e\in E^\inte_G\cap E^c_{T_K} } i_e 
   \Big)\,.
\end{equs}
Here, we used Lemma~\ref{lem:heatkernelestimates} to estimate all the kernels, and to shorten the notation we set $\exp_L(x)= \exp(x\log L)$.

We need to rework the logarithm of the upper bound. We first express it as
\begin{equs}
    2\sum_{v\in V_G^{r,z}}i_v -6\sum_{e\in  E^\inte_{T_K} } i_e+4\sum_{e\in E^\inte_G } i_e \,.
\end{equs}

For any edge $e\in E^\inte_G$, we denote by $\gamma_e\in{\CB H}_{G,I} $ the smallest graph in ${\CB H}_{G,I}$ which contains $e$. Since otherwise it would not be minimal, it satisfies
\begin{equs}
    i_{\gamma_e}=i_e\,.
\end{equs}
Now, consider the unique path $\gamma_e \subsetneq \gamma_{e,-1}\subsetneq \dots,\subsetneq \gamma_{e,-q}= G$ in ${\CB H}_{G,I}$ between $G$ and $\gamma_e$ with $\gamma_{e,-k}$ in ${\CB H}_{G,I}$ for every $k\leqslant q$. By definition we have $e_{\gamma_e,-i}=i_{\gamma_e,-i-1}$. Therefore, the sum over $i_{\gamma_{e,-i}}-e_{\gamma_{e,-i}}$ is a telescoping sum, so
\begin{equs}\label{eq:i_everyclever}
    i_e =i_G+\sum_{k=0}^{q-1} \big(i_{\gamma_{e,-k}}-e_{\gamma_{e,-k}}\big)=i_G+\sum_{\substack{\gamma\in \mathring{\CB H}_{G,I}\\ e\in E^\inte_\gamma}}(i_\gamma-e_\gamma)\,.
\end{equs}

Furthermore, recall that $\Phi^4$-graphs verify the combinatorial relations
\begin{equs}
    \begin{aligned}
        \label{eq:relationscombinatoricsgrpahs}
    |E_\gamma^\inte|&= 3|V_\gamma^g|+|V^{r,z}_\gamma|-m_\gamma\,,\\
    |V_\gamma^\inte|&= 2|V_\gamma^g|+|V^{r,z}_\gamma|+(p_\gamma+h_\gamma-m_\gamma)/2
  \end{aligned}
\end{equs}
and, since Kruskal's tree also spans every high subgraph
$\gamma\in\CB H_{G,I}$, we have
\begin{equs}
      |E_{T_K}\cap E_\gamma^\inte|
    =|V_\gamma^\inte|-1.
\end{equs}
We thus have
\begin{equs}
     -6\sum_{e\in  E^\inte_{T_K} } &i_e+4\sum_{e\in E^\inte_G } i_e \\&=-i_G\big( 6(2|V_G^g|+|V^{r,z}_G|+(p_G+h_G-m_G)/2-1)-4(3|V_G^g|+|V^{r,z}_G|-m_G)\big)\\
     &\quad-\sum_{\gamma\in \mathring{\CB H}_{G,I}}(i_\gamma-e_\gamma)\big( 6(2|V_\gamma^g|+|V^{r,z}_\gamma|+(p_\gamma+h_\gamma-m_\gamma)/2-1)-4(3|V_\gamma^g|+|V^{r,z}_\gamma|-m_\gamma)\big)\\
     &=-i_G( 2|V^{r,z}_G|+\omega_G)-\sum_{\gamma\in \mathring{\CB H}_{G,I}}(i_\gamma-e_\gamma)(2|V^{r,z}_\gamma|+\omega_\gamma)\,.
\end{equs}

We must also take the contribution $2\sum_{v\in V_G^{r,z}}i_v$ into account. Using the same telescoping argument as for the edge, we see that
\begin{equs}
    i_v
    =i_G+
    \sum_{\substack{
        \gamma\in\mathring{\CB H}_{G,I}\\
        v\in V_\gamma^\inte
    }}
    (i_\gamma-e_\gamma)\Rightarrow  2\sum_{v\in V_G^{r,z}}i_v=i_G(2|V^{r,z}_G|)+
    \sum_{
        \gamma\in\mathring{\CB H}_{G,I}}
    (i_\gamma-e_\gamma)(2|V_\gamma^{r,z}|)\,.
\end{equs}

Putting everything together, we have thus proved that 
\begin{equs}
        \nnorm{(\R^S_G)^{-1}\Kappa^{S,G}_I}_{S,-e_G} &\leqslant C^{|G|} L^{-\omega_Gi_G} \prod_{v\in V_G^{g,r,z}} c^S_{v,-i_v-1} \prod_{\gamma \in \mathring{\CB H}_{G,I}} L^{-\omega_\gamma(i_\gamma-e_\gamma)}
        \,,
    \end{equs}
which is the desired claim.

\end{proof}

\begin{definition}  We introduce a short-hand notation for the weight in Lemma~\ref{lem:kruskal}, writing for any $\Phi^4$-graph or subgraph with Hepp sector $(\gamma,I_{\gamma})$ 
    \begin{equs}  \mathfrak O^\omega_{\gamma,I_{\gamma}}\eqdef  \prod_{\eta \in \mathring{\CB H}_{\gamma,I_{\gamma}}} L^{-\omega_\eta(i_\eta-e_\eta)}\,. \end{equs}
\end{definition}

Now that we know how to control a graph amplitude with no dangerous subamplitude, we turn to estimating those amplitudes that actually have some dangerous subamplitudes. We start by controlling an amplitude in terms of its larger dangerous subamplitudes.

\begin{lemma}\label{lem:gluequotient}
   Fix $N^6\leqslant i_G\leqslant n_{\max}$, a $\Phi^4$-graph $G\in\mcG_S$, and a Hepp sector $I$ over $G$ with $\min I=i_G$. Denote by $D=(\delta_1,\dots,\delta_q)$ the maximal dangerous graphs in $\mathring{\CB D}_{G,I}$ (the roots of the forest $\mathring{\CB D}_{G,I}$ of all dangerous graphs with the exception of $G$ itself). We have the estimate 
   \begin{equs}
       {}& \nnorm{(\R^S_G)^{-1}\Kappa^{S,G}_I}_{S,-i_G} \leqslant C^{|G\setminus D|} L^{-\omega_G i_G} \prod_{v\in V_{G\setminus D}^{g,r,z}}  c^S_{v,-i_v-1}   \mathfrak O^\omega_{G/D,I_{G/D}}  \prod_{i=1}^q \Big(L^{\omega_{\delta_i}e_{\delta_i}}\nnorm{\Kappa^{S,\delta_i}_{I_{\delta_i}}}_{S,-e_{\delta_i}}\Big)\,.
    \end{equs}
\end{lemma}
\begin{proof}
    The proof is similar to that of Lemma~\ref{lem:kruskal}. The idea is to collapse the graphs $\delta_i$ to some effective vertices of the multigraph $G/D$, and to estimate the amplitude of $G/D$ fixing a tree $T^{G/D}_{K}$ following the algorithm of Kruskal. Note that, when collapsing $G$ to $G/D$, the maximal dangerous subgraphs which are relevant expectations become a vertex of type $r,z$, those which are marginal expectations become a vertex of type $g$, those which are marginal covariances with bridge become a vertex of type $l$, and those which are legged marginal expectations become a new type of vertex of coordination number two, connecting two edges in $E^\inte_G$. For this reason, $G/D$ is not exactly a $\Phi^4$-graph, but it has a similar edge set and an internal vertex set $V^\inte_{G/D}=V^{g}_{G/D}\sqcup V^{r,z}_{G/D}\sqcup 
    V^{l}_{G/D}\sqcup
  V_{G/D}^{\mathrm{leg}}$, where $ V_{G/D}^{\mathrm{leg}}$ is the collection of all collapsed legged marginal expectations.

    As in the proof of Lemma~\ref{lem:kruskal}, we distribute the weight $w_{-i_G}^{\bdtau}$. When distributing the Steiner weights, we use the fact that 
\begin{equs}
\St_G(z_G)\leqslant \St_{G/D}(z_{G/D}) +\sum_{i=1}^q \St_{\delta_i}(z_{\delta_i})
\end{equs}
which implies that, losing a factor $C^{|G\setminus D|}$, we can distribute the weight $w_{-i_G}^{\bdtau}$ onto those $e\in T_K$ and also create a weight 
\begin{equs}
    \prod_{i=1}^q w^{\bdtau(\delta_i)}_{-i_G}(z_{\delta_i})\leqslant  \prod_{i=1}^q w^{\bdtau(\delta_i)}_{-e_{\delta_i}}(z_{\delta_i})\,.
\end{equs}

Then, using the relation $\Id= K_{-i_{e}}^{-1} K_{-i_{e}}$ multiple times, for each external edge of each $\delta_k$, we place some kernels $K_{-i_{e}}$ around the subamplitudes $\Kappa^{S,\delta_k}_{I_{\delta_k}}$. Note that because $i_e\leqslant e_{\delta_k}$, the amplitude $\Kappa^{S,\delta_k}_{I_{\delta_k}}$ convolved with these kernels can be controlled by the same amplitude convolved with some kernels $K_{-e_{\delta_k}}$, which combined with the weight $w^{\bdtau(\delta_k)}_{-e_{\delta_k}}$ gives the norm $\nnorm{\Kappa^{S,\delta_k}_{I_{\delta_k}}}_{S,-e_{\delta_k}}$.

Putting everything together, we thus obtain that
 \begin{equs}
        \nnorm{(\R^S_G)^{-1}\Kappa^{S,G}_I}_{S,-i_G} &\leqslant C^{|G\setminus D|}  \prod_{v\in V_{G\setminus D}^{g,r,z}} c^S_{v,-i_v-1}
        \prod_{v\in V_{G\setminus D}^{r,z}} L^{2i_v}
         \prod_{e\in E^\inte_{G/ D} 
\cap E_{T^{G/D}_K}  } \| w_{-i_G} K^{-2}_{-i_e}\Gamma_{-i_e}   \|_{\CB L(L^\infty)}
        \\&\quad\times \prod_{e\in E^\inte_{G/ D}\cap (E_{T^{G/D}_K})^c} \| w_{-i_G} K^{-2}_{-i_e}\Gamma_{-i_e}   \|_{\CB L(L^1,L^\infty)} 
          \prod_{i=1}^q \nnorm{\Kappa^{S,\delta_i}_{I_{\delta_i}}}_{S,-e_{\delta_i}}\,.
    \end{equs}
Here, note that we have 
    \begin{equs}
       \prod_{v\in V_{G\setminus D}^{r,z}} L^{2i_v}= \prod_{v\in V_{G/ D}^{r,z}} L^{2i_v} \prod_{v \in V^{r,z}_{G/D}\setminus V^{r,z}_{G\setminus D}} L^{-2i_v}=\prod_{v\in V_{G/ D}^{r,z}} L^{2i_v}\prod_{i=1}^q L^{\omega_{\delta_i}e_{\delta_i}}\,.
    \end{equs}
    Indeed, the power counting of marginal expectations, legged marginal expectations and marginal covariances with bridge is null and the power counting of relevant expectations is $-2$, and for those vertices in $V^{r,z}_{G/D}$ which are not in $V^{r,z}_{G\setminus D}$, namely the graphs $\delta_k$, we have $i_v=e_{\delta_k}$.

    We have thus proved that 
\begin{equs}
        \nnorm{(\R^S_G)^{-1}\Kappa^{S,G}_I}_{S,-i_G} &\leqslant C^{|G\setminus D|}  \prod_{v\in V_{G\setminus D}^{g,r,z}} c^S_{v,-i_v-1}
        \prod_{v\in V_{G/ D}^{r,z}} L^{2i_v}
         \prod_{e\in E^\inte_{G/ D} 
\cap E_{T^{G/D}_K}  } \| w_{-i_G} K^{-2}_{-i_e}\Gamma_{-i_e}   \|_{\CB L(L^\infty)}
        \\&\quad\times \prod_{e\in E^\inte_{G/ D}\cap (E_{T^{G/D}_K})^c} \| w_{-i_G} K^{-2}_{-i_e}\Gamma_{-i_e}   \|_{\CB L(L^1,L^\infty)}  \prod_{i=1}^q\Big(L^{\omega_{\delta_i}e_{\delta_i}}\nnorm{\Kappa^{S,\delta_i}_{I_{\delta_i}}}_{S,-e_{\delta_i}}\Big)\,.
    \end{equs}
   We can now conclude, repeating the proof of Lemma~\ref{lem:kruskal} for the graph $G/ D$. Indeed, controlling all the propagators and the product over the vertices of $L^{2i_v}$ will give the statement of Lemma~\ref{lem:kruskal} applied to $G/ D$, since $G/ D$ does not have any dangerous subgraph. Finally, note that contracting the dangerous subgraphs
does not affect the power counting. To see this, we focus on the contraction
of one dangerous subgraph $\delta$, and introduce
\begin{equs}
    \varepsilon_\delta
    \eqdef \1\{\delta \text{ is a relevant expectation}\}\,.
\end{equs}
We have
\begin{equs}
    |V_{G/\delta}^\inte|
    &=|V_G^\inte|-|V_\delta^\inte|+1\,,
    \\
    |E_{G/\delta}^\inte|
    &=|E_G^\inte|-|E_\delta^\inte|\,,
    \\
    |V_{G/\delta}^{r,z}|
    &=|V_G^{r,z}|-|V_\delta^{r,z}|+\varepsilon_\delta\,.
\end{equs}
Consequently, using the combinatorial relations
\eqref{eq:relationscombinatoricsgrpahs}, we obtain
\begin{equs}
    {}6(|V_{G/\delta}^\inte|-1)
       &-4|E_{G/\delta}^\inte|
       -2|V_{G/\delta}^{r,z}|
    \\&=
       6(|V_G^\inte|-1)
       -4|E_G^\inte|-2|V_G^{r,z}|
-\big( 6(|V_\delta^\inte|-1)
           -4|E_\delta^\inte|
           -2|V_\delta^{r,z}|
       \big)
       -2\varepsilon_\delta
    \\
    &=\omega_G-\omega_\delta-2\varepsilon_\delta
      =\omega_G\,.
\end{equs}
To obtain the last equality, we relied on the fact that the only dangerous graphs with nontrivial power counting are the relevant expectations, which have power counting $-2$.
\end{proof}

We are now one step closer to giving our main estimate on the contribution $\Kappa^{S,G}_I$ of a Hepp sector. The key ingredient is now to show that, thanks to the regularising effect of the extraction of the Taylor expansion, dangerous subgraphs turn out to have an improved power counting. This notion of improved power counting is given below. 
\begin{definition}
For any $\Phi^4$-graph $G\in\mcG_S$, we define by
\begin{equs}
    \varrho_G\eqdef\begin{cases}
        \omega_G+4=2\,,\; &\text{$G$ is a relevant expectation}\,,\\
         \omega_G+2=2\,,\; &\text{$G$ is a marginal expectation, a legged marginal expectation}\\
         &\text{or a marginal covariance with bridge}\,,\\
        \omega_G&\text{otherwise}\,,
    \end{cases}
    \end{equs}
   the  \textit{renormalised degree of convergence} of $G$.

   We also write
     \begin{equs}  \mathfrak O^\varrho_{\gamma,I_{\gamma}}\eqdef  \prod_{\eta \in \mathring{\CB H}_{\gamma,I_{\gamma}}} L^{-\varrho_\eta(i_\eta-e_\eta)}\,. \end{equs}
\end{definition}

To go from the superficial degree of convergence to the renormalised degree of convergence, we need to evaluate the gain coming from Taylor remainders. This is done in the next lemma.

\begin{lemma}\label{lem:taylorremainder}
Consider some functions $\upxi^1(x,y)$, $\upxi^3(x,y_{1:3})$ and $\upxi^{0,0}(x_1,x_2)$ invariant under reflexions and under exchange of coordinates. Uniform in $0\leqslant e\leqslant i $, we have the estimates
    \begin{equs}\label{eq:locmass}
        \nnorm{\R_1(\upxi^1 )}_{S,-e} &\lesssim L^{-4(i-e)}       \nnorm{\upxi^1}_{S,-i}\,,\\\label{eq:loccoupling}
\nnorm{\R_3(\upxi^3 )}_{S,-e} &\lesssim L^{-2(i-e)}       \nnorm{\upxi^3}_{S,-i}\,,
\\\label{eq:locbridge}
 \|{w_{-e} \widetilde K^2_{-e}\big(\R_{0,0}\upxi^{0,0}\big)}\|_{L^\infty L^1} &\lesssim L^{-2(i-e)}       \|{w_{-i} \widetilde K^2_{-i}\upxi^{0,0}}\|_{L^\infty L^1}\,.
    \end{equs}
\end{lemma}
\begin{proof}

    We only give the proof of \eqref{eq:locmass}, the other two estimates being absolutely similar, and the gain for the first term being more important.

    We organise the Taylor remainder as follows:
    \begin{equs}
        (1-\L_1^{\leqslant2})( \upxi^1)&=-\L_1^{\leqslant2}\big((1-K_{-i} )\upxi^1\big) +(1-K_{-i}) \upxi^1 +\big((1-w_{-e}^{-1})K_{-i} \upxi^1\big)\\&\quad-\L_1^{\leqslant2}\big((1-w_{-e}^{-1})K_{-i} \upxi^1\big) +(1-\L_1^{\leqslant2})\big(w_{-e}^{-1}K_{-i} \upxi^1\big)\,.
    \end{equs}
    We are left with controlling all the five terms.

 The first term is estimated algebraically, and almost cancels, since 
 \begin{equs}
    \Big( 1-\frac{1}{1+L^{-4i}\partial^4}\Big)\upxi^1={L^{-4i}\partial^4}\Big(\frac1{1+L^{-4i}\partial^4}\upxi^1\Big)
 \end{equs}
is a fourth derivative. This implies that the zeroth moment and the first time moment of $(1-K_{-i})\upxi^1$ are exactly equal to zero, and that the second spatial moment is approximately zero. To understand this last fact, set
\begin{equs}
    \Psi_\chi({\tt h})
    \eqdef \frac18\sum_{m\in\Z^4}
       \chi({\tt h}+m){|{\tt h}+m|^2}
\end{equs}
and perform an integration by parts. This gives, for some bounded coefficients $a_k$,
\begin{equs}
    \I_1^\Delta\big((1-K_{-i})\upxi^1\big)
    =\sum_{k=1}^{2} a_k L^{-4ki}
      \int_{\R\times\T^4}
      (K_{-i}\upxi^1)(0,h)
      \Delta^{2k}\Psi_\chi({\tt h})\rmd h\,.
\end{equs}
Therefore, placing the regularising operator $K_{-e}$ on $\partial^2\delta$ and bounding its contribution by $L^{2e}$, we end up with
\begin{equs}
    \nnorm{\L_1^{\leqslant2}
       \big((1-K_{-i})\upxi^1\big)}_{S,-e} &\lesssim L^{-4i+2e}\nnorm{\upxi^1}_{S,-i} \leqslant L^{-4(i-e)}\nnorm{\upxi^1}_{S,-i}\,.
\end{equs}

  For the second term, we directly have
\begin{equs}
    \nnorm{(1-K_{-i})\upxi^1}_{{S,-e}}=\|w_{-e} K_{-e} (K_{-i}^{-1}-1) K_{-i} \upxi^1\|_{L^\infty L^1}\leqslant \| w_{-e} K_{-e} (K_{-i}^{-1}-1) w_{-e}^{-1} \|_{\CB L(L^\infty)} \nnorm{\upxi^1}_{{S,-i}} \,.
\end{equs}
This is the desired estimate since using that   
    \begin{equs}
        \frac{L^{-4i}\partial^4}{1+L^{-4e}\partial^4}= L^{-4(i-e)} \Big(1-\frac{1}{1+L^{-4e}\partial^4}\Big)   
    \end{equs}
    we can conclude that $K_{-e} (K_{-i}^{-1}-1)$ is equal to $L^{-4(i-e)}$ times a kernel of bounded operator norm and of exponential decay at scale $L^{-e}$ (see \eqref{eq:quarticgap} where this property of our regularising kernels is made explicit). 

    For the third term, we use 
    \begin{equs}
    \nnorm{(1-w_{-e}^{-1})K_{-i} \upxi^1}_{{S,-e}}\leqslant \| w_{-e} K_{-e} w_{-e}^{-1}  \|_{\CB L(L^\infty)} \|(w_{-e}{-1})K_{-i} \upxi^1\|_{L^\infty L^1}\lesssim  \|(w_{-e}{-1})w_{-i}^{-1}\|_{L^\infty} \nnorm{\upxi^1}_{S,-i}  \,.
\end{equs}
Again, this is as desired, since 
\begin{equs}
    \frac{w_{-e}-1}{w_{-i}}=\frac{L^{20e}|x|^{20}}{1+L^{20i}|x|^{20}} \leqslant L^{-20(i-e)}\,.
\end{equs}

The fourth term is very similar, since one can simply bound the local part by the operator norm, so 
\begin{equs}
    \nnorm{\L_1^{\leqslant2}\big( (1-w_{-e}^{-1})K_{-i} \upxi^1\big)}_{S,-e}&\lesssim \| (1+L^{2e}|x|^2)(1-w_{-e}^{-1})K_{-i} \upxi^1\|_{L^\infty L^1} \lesssim
     \| (w_{-e}-1)K_{-i} \upxi^1\|_{L^\infty L^1}\,,
\end{equs}
so we can directly conclude as in the previous step, since $w_{-e}\geqslant1$.

To conclude the proof, it remains to handle the properly localised Taylor remainder, using the expressions \eqref{eq:Taylorrem1} and \eqref{eq:Taylorrem3}. We start from 
\begin{equs}
    \nnorm{(1-\L_1^{\leqslant2})\big(w_{-e}^{-1}K_{-i} \upxi^1\big)}_{S,-e}&\lesssim  \sup_{\tau\in[0,1]}  \nnorm{ \partial^{4}\CB S_\tau\big(\BF X^{4} w_{-e}^{-1}K_{-i} \upxi^1\big)}_{S,-e}\\&\leqslant 
    \| w_{-e}  \partial^{4} K_{-e} w_{-e}^{-1}\|_{\CB L(L^\infty)}
    \sup_{\tau\in[0,1]}
 \|w_{-e}\CB S_\tau\big(\BF X^{4} w_{-e}^{-1}K_{-i} \upxi^1\big)\|_{L^\infty L^1}\\
 &\lesssim L^{4e}
    \sup_{\tau\in[0,1]}
 \|\CB S_\tau\big(\BF X^{4} 
 \CB S^{-1}_\tau
 (w_{-e}) 
 w_{-e}^{-1}K_{-i} \upxi^1\big)\|_{L^\infty L^1}\\&\lesssim{L}^{4e}
    \sup_{\tau\in[0,1]}
\|\CB S_\tau\big(\BF X^{4}  K_{-i} \upxi^1\big)\|_{L^\infty L^1}\\
&=L^{4e}\|\BF X^{4}  K_{-i} \upxi^1\|_{L^\infty L^1}\lesssim L^{-4(i-e)}\nnorm{ \upxi^1}_{S,-i}\,.
\end{equs}
Here, we used that the weights being increasing, we have $\CB S_\tau^{-1}(w_{{-e}})\lesssim w_{{-e}}$, which cancels with $w_{-e}^{-1}$. We also used \eqref{eq:C4andexpodecay}.

We controlled all the five terms, so \eqref{eq:locmass} is proved.

\end{proof}

With the estimate on Taylor remainders at hand, we are ready to formulate our main results on the Hepp amplitudes.

\begin{lemma}\label{lem:inductiononhighgraphs}
   Fix $N^6\leqslant e_G\leqslant n_{\max}$, a $\Phi^4$-graph $G\in\mcG_S$, and a Hepp sector $I$ on $G$ with $i_G=\min I\geqslant e_G$. We have the estimates 
   \begin{equs}
   \begin{aligned}
\label{eq:estimateheppsector}\nnorm{\Kappa^{S,G}_I}_{S,-e_G} &\leqslant C^{|G|} L^{-\omega_G e_G} L^{-\varrho_G (i_G-e_G)} \prod_{v\in V_{G}^{g,r,z}}  c^S_{v,-i_v-1} 
   \,\mathfrak O^\varrho_{G,I}
\end{aligned}
    \end{equs}
    and
    \begin{equs}
\label{eq:estimateheppsectorlocal}\nnorm{(\R^S_G)^{-1}\Kappa^{S,G}_I}_{S,-e_G} &\leqslant C^{|G|} L^{-\omega_G i_G} \prod_{v\in V_{G}^{g,r,z}}  c^S_{v,-i_v-1} 
  \,  \mathfrak O^\varrho_{G,I}
\,.
    \end{equs}
\end{lemma}
\begin{proof}
    First, note that if $\CB D_{G,I}=\emptyset$, there is nothing to prove, since this is the statement of Lemma~\ref{lem:kruskal}.

    Otherwise, we will prove the statement by induction over the nodes of the forest $\CB D_{G,I}$.

Let us now turn to the induction step. We thus fix a dangerous graph $\pi\in \CB D_{G,I}$ which is not a leaf, and denote by $(\delta_i)_{i=1}^q$ its dangerous children and by $D=(\delta_1,\dots,\delta_q)$ the collection of all children of $\pi$ in $\CB D_{G,I}$. We will assume that each child verifies 
 \begin{equs}
        \label{eq:inductionhypo}\nnorm{\Kappa^{S,\delta_i}_{I_{\delta_i}}}_{S,-e_{\delta_i}} \leqslant C^{|\delta_i|} L^{-\omega_{\delta_i} e_{\delta_i}} 
        L^{-\varrho_{\delta_i} (i_{\delta_i}-e_{\delta_i})} 
        \prod_{v\in V_{\delta_i}^{g,r,z}}  c^S_{v,-i_v-1} 
         \,  \mathfrak O^\varrho_{\delta_i,I_{\delta_i}}  \,.
    \end{equs}
Moreover, for those children $\delta_i$ which are legged marginal expectations or marginal covariances with bridge, we assume the slightly stronger bound
 \begin{equs}
    \begin{aligned}
        \label{eq:inductionhypoforbridge}\| w_{-e_{\delta_i}}&\widetilde K^{ 2}_{-e_{\delta_i}}
        {\Kappa^{S,\delta_i}_{I_{\delta_i}}}\|_{L^\infty L^1} \leqslant C^{|\delta_i|} L^{-\omega_{\delta_i} e_{\delta_i}} 
        L^{-\varrho_{\delta_i} (i_{\delta_i}-e_{\delta_i})} 
        \prod_{v\in V_{\delta_i}^{g,r,z}}  c^S_{v,-i_v-1}   \,  \mathfrak O^\varrho_{\delta_i,I_{\delta_i}}  \,.
           \end{aligned}
    \end{equs}

In order to use the above induction hypothesis, we must prove it for each leaf $\lambda$ of the forest of all dangerous high graphs. Recall that, for any leaf $\lambda$, by $(\R^S_\lambda)^{-1}\Kappa^{S,\lambda}_{I_{\lambda}}$, we just mean the amplitude obtained by integrating the naive kernel~\eqref{eq:naivekernel} associated to $(\lambda,I_{\lambda})$, without yet applying $\R^S_\lambda$. $\lambda$ being a leaf, it does not have any dangerous high subgraph, so applying Lemma~\ref{lem:kruskal} gives 
    \begin{equs}
        \label{eq:boundhypolemloc}\nnorm{(\R^S_\lambda)^{-1}\Kappa^{S,\lambda}_{I_{\lambda}}}_{S,-i_{\lambda}} \leqslant C^{|\lambda|} L^{-\omega_{\lambda} i_{\lambda}} 
  \prod_{v\in V_{\lambda}^{g,r,z}} c^S_{v,-i_v-1}   \,  \mathfrak O^\varrho_{\lambda,I_{\lambda}}  \,.
    \end{equs}
    Note that, in the above, we took the freedom to replace $\mathfrak{O}^\omega_\lambda$ by $\mathfrak{O}^\varrho_\lambda$ for the high subgraphs of $\lambda$, which is permitted since these high subgraphs are by definition not dangerous, so their renormalised degrees of convergence match the superficial ones. If $\lambda$ is a legged marginal expectation or a marginal covariance with bridge, we need a slightly stronger version of \eqref{eq:boundhypolemloc}, and we claim that 
     \begin{equs}
        \label{eq:boundhypolemloclambdaspecial}\| w_{-i_{\lambda}}\widetilde K^2_{-i_\lambda}\big({(\R^S_\lambda)^{-1}\Kappa^{S,\lambda}_{I_{\lambda}}} \big)\|_{L^\infty L^1} \leqslant C^{|\lambda|} L^{-\omega_{\lambda} i_{\lambda}} 
  \prod_{v\in V_{\lambda}^{g,r,z}} c^S_{v,-i_v-1}
   \,  \mathfrak O^\varrho_{\lambda,I_{\lambda}} \,.\qquad
    \end{equs}
 This can be proved exactly as Lemma~\ref{lem:kruskal}, using the fact that inside the amplitude of $\Kappa^{S,\lambda}_{I_{\lambda}}$ all the kernels have exponential decay at scale $-i_\lambda$, so that they can absorb the additional weight $w_{-i_\lambda}$. If $\lambda$ is dangerous, we then apply Lemma~\ref{lem:taylorremainder}. Using the assumption \eqref{eq:boundhypolemloc} and, if $\lambda$ is a legged marginal expectation or a marginal covariance with bridge, the assumption \eqref{eq:boundhypolemloclambdaspecial}, we obtain 
     \begin{equs}
        \nnorm{\Kappa^{S,\lambda}_{I_{\lambda}}}_{S,-e_{\lambda}} &\leqslant C^{|\lambda|} L^{-(\varrho_\lambda-\omega_\lambda)(i_\lambda-e_\lambda)} L^{-\omega_{\lambda} i_{\lambda}} 
  \prod_{v\in V_{\lambda}^{g,r,z}}  c^S_{v,-i_v-1}
    \,  \mathfrak O^\varrho_{\lambda,I_{\lambda}}\\
  &=C^{|\lambda|} L^{-\omega_{\lambda} e_{\lambda}}L^{-\varrho_\lambda(i_\lambda-e_\lambda)}  
  \prod_{v\in V_{\lambda}^{g,r,z}}  c^S_{v,-i_v-1} 
  \,  \mathfrak O^\varrho_{\lambda,I_{\lambda}}\,,
    \end{equs}
which is \eqref{eq:inductionhypo} and, if $\lambda$ is a legged marginal expectation or a marginal covariance with bridge, 
 \begin{equs}
      \|w_{-e_{\lambda}}\widetilde K^2_{-e_{\lambda}}\Kappa^{S,\lambda}_{I_{\lambda}}
      \|_{L^\infty L^1} &\leqslant   C^{|\lambda|} L^{-\omega_{\lambda} e_{\lambda}}L^{-\varrho_\lambda(i_\lambda-e_\lambda)}  
  \prod_{v\in V_{\lambda}^{g,r,z}}  c^S_{v,-i_v-1}
  \,  \mathfrak O^\varrho_{\lambda,I_{\lambda}}\,,
    \end{equs}
which is \eqref{eq:inductionhypoforbridge}. The induction hypothesis thus holds true for all the leaves of $\CB D_{G,I}$.

    The induction hypothesis \eqref{eq:inductionhypo} being justified, we can turn to estimating $\nnorm{(\R^S_\pi)^{-1}\Kappa^{S,\pi}_{I_{\pi}}}_{S,-i_{\pi}}$, and then $\nnorm{\Kappa^{S,\pi}_{I_{\pi}}}_{S,-e_{\pi}}$. The amplitude $\nnorm{(\R^S_\pi)^{-1}\Kappa^{S,\pi}_{I_{\pi}}}_{S,-i_{\pi}}$ is estimated plugging the induction hypothesis \eqref{eq:inductionhypo} inside the right-hand side of Lemma~\ref{lem:gluequotient}. Doing so, we obtain
    \begin{equs}
        {}&\!\!\!\!\nnorm{(\R^S_\pi)^{-1}\Kappa^{S,\pi}_{I_{\pi}}}_{S,-i_\pi} \\&\leqslant C^{|\pi\setminus D|} L^{-\omega_\pi i_\pi} \prod_{v\in V_{\pi\setminus D}^{g,r,z}}  c^S_{v,-i_v-1} 
       \,  \mathfrak O^\varrho_{\pi/D,I_{\pi/D}}  \prod_{i=1}^q \Big(L^{\omega_{\delta_i}e_{\delta_i}}\nnorm{\Kappa^{S,\delta_i}_{I_{\delta_i}}}_{S,-e_{\delta_i}}\Big)\\
        &\leqslant C^{|\pi|} L^{-\omega_\pi i_\pi} \prod_{v\in V_{\pi}^{g,r,z}} c^S_{v,-i_v-1} 
        \,  \mathfrak O^\varrho_{\pi/D,I_{\pi/D}} \prod_{i=1}^q \Big( L^{-\varrho_{\delta_i}(i_{\delta_i}-e_{\delta_i})}\mathfrak O^\varrho_{\delta_i,I_{\delta_i}}\Big)
        \\
          &\leqslant C^{|\pi|} L^{-\omega_\pi i_\pi} \prod_{v\in V_{\pi}^{g,r,z}}  c^S_{v,-i_v-1} 
         \,  \mathfrak O^\varrho_{\pi,I_{\pi}}   \,,\label{eq:closetoendinductino}
    \end{equs}
where we used that the high subgraphs of $\pi\setminus D$ are not dangerous, so they satisfy $\omega_\eta=\varrho_\eta$, alongside the multiplicativity of the weight $\mathfrak{O}^\varrho_{\gamma,I_\gamma}$.

If $\pi$ is a relevant or marginal expectation, an application of Lemma~\ref{lem:taylorremainder} then gives \eqref{eq:inductionhypo} for $\pi$. If $\pi$ is a legged marginal expectation or a marginal covariance with bridge, again we can redo the proof of Lemma~\ref{lem:gluequotient} adding a weight $w_{-i_\pi}(x-y)$ and obtain \eqref{eq:inductionhypoforbridge}. The claim follows verbatim since, when we distribute the weight along a path connecting the two roots
in the quotient graph, all the kernels of $\Kappa^{S,\pi}_{I_\pi}$ on the path have exponential decay at scale below $-i_\pi$ (including the vertices of $\pi/D$ which are high marginal covariances with bridge in view of \eqref{eq:inductionhypoforbridge}, and also the vertices which are high relevant or marginal expectations thanks to their Steiner weights), so the additional weight can be absorbed. Having put the additional weight $w_{-i_\pi}(x-y)$ then allows us to conclude using Lemma~\ref{lem:taylorremainder}, and again we obtain \eqref{eq:inductionhypo}.

Now that we proved the induction hypothesis and the induction step, we can conclude that \eqref{eq:inductionhypo} holds for all the roots of $\CB D_{G,I}$. If $G$ is the root of $\CB D_{G,I}$, then \eqref{eq:estimateheppsector} is proved. Otherwise, a last application of Lemma~\ref{lem:gluequotient} to $G$ allows us to obtain \eqref{eq:estimateheppsector}, since the amplitudes of the roots of $\mathring {\CB D}_{G,I}$ are now under control. Indeed, in this last case $(\R^S_G)^{-1}\Kappa^{S,G}_I=\Kappa^{S,G}_I$ and we can bound $\nnorm{\Kappa^{S,G}_I}_{S,-e_G}$ by $C^{|G|}\nnorm{\Kappa^{S,G}_I}_{S,-i_G}$ (this comes from the fact that replacing $K_{-e}$ by $K_{-i}$ creates a constant, see \eqref{eq:operatornormquotient}), then apply Lemma~\ref{lem:gluequotient}, and finally use $\omega_G=\varrho_G$. The proof of \eqref{eq:estimateheppsector} is now complete.

Regarding the proof of \eqref{eq:estimateheppsectorlocal}, it follows from the
bound on the amplitude before applying $\R^S_G$, which can be obtained using Lemma~\ref{lem:gluequotient}, together with the fact that one can bound $\nnorm{(\R^S_G)^{-1}\Kappa^{S,G}_I}_{S,-e_G}$ by $C^{|G|}\nnorm{(\R^S_G)^{-1}\Kappa^{S,G}_I}_{S,-i_G}$.
\end{proof}

Now that we are able to estimate each individual Hepp amplitude indexed by any $(G,I)$, we would like to be able to sum the contributions over $I$ in order to get an estimation of the contribution of a graph $G$. Unfortunately, this is not possible without any assumption on the couplings. Indeed, amongst the high subgraphs of $G$, one still finds some marginal contributions under the renormalised power counting $\varrho_G$, namely the subamplitudes indexed by 2-edge-connected marginal covariances. Below, we thus equip the couplings with a topology which will allow us to resum the Hepp sectors.
\begin{definition}\label{def:topologycouplings1}
  Fix a scale $N^6\leqslant n \leqslant n_{\max}$. We denote by 
\begin{equs}
    \bar r_{-n}\eqdef L^{-2n}r_{-n}
\end{equs}
the \textit{reduced mass}.

Then, we set
  \begin{equs}
      \|  (g_{-n},r_{-n},z_{-n}) \|_{-n}  \eqdef \big(Nn|g_{-n}|\big)\vee\big( N^{-1}n|\bar r_{-n}|\big)\vee \big(N^{-1}n|z_{-n}|\big)\,.
  \end{equs}
  We also set 
  \begin{equs}
        \nnorm{  (g_{\bigcdot},r_{\bigcdot},z_{\bigcdot}) } \eqdef \sup_{N^6\leqslant n \leqslant n_{\max}}  \|  (g_{-n},r_{-n},z_{-n}) \|_{-n} \,.
  \end{equs}
\end{definition}

Note that with the above notation, \eqref{eq:estimateheppsector} and \eqref{eq:estimateheppsectorlocal} can be rewritten as
 \begin{equs}
    \begin{aligned}
    \label{eq:estimateheppsector2}
       \nnorm{\Kappa^{S,G}_I}_{S,-e_G}&\leqslant N^{-|V^g_G|+|V^{r,z}_G|} C^{|G|}   \nnorm{  (g_{\bigcdot},r_{\bigcdot},z_{\bigcdot}) }{}^{|G|}L^{-\omega_G e_G} L^{-\varrho_G (i_G-e_G)}\prod_{v\in V_{G}^{g,r,z}} i_v^{-1} 
  \,  \mathfrak O^\varrho_{G,I} 
          \end{aligned}
    \end{equs}
    and
    \begin{equs}
        \begin{aligned}
        \label{eq:estimateheppsectorlocal2}
        \nnorm{(\R^S_G)^{-1}\Kappa^{S,G}_I}_{S,-e_G} &\leqslant  N^{-|V^g_G|+|V^{r,z}_G|} C^{|G|}   \nnorm{  (g_{\bigcdot},r_{\bigcdot},z_{\bigcdot}) }{}^{|G|}L^{-\omega_G i_G}  
        \prod_{v\in V_{G}^{g,r,z}} i_v^{-1}
                   \,  \mathfrak O^\varrho_{G,I}  \,.
         \end{aligned}
    \end{equs}

    Recall that we anticipated that the logarithmic power counting was going to depend on the loss number. Below, we introduce the loss number of a given Hepp sector.
\begin{definition}
 Fix a pair $(G,I)$ made with a $\Phi^4$-graph and a scale attribution of the internal edges of $G$. Recall that we say that a $\Phi^4$ subgraph $\gamma\subset G$ is \textit{marginal} if it is a 2-edge connected marginal covariance. Note that we have the equivalent characterisation $\varrho_\gamma=0$.

 We denote by $\CB M_{G,I}$ the forest of all high marginal subgraphs of $G$ ($\mathring{\CB M}_{G,I}$ if $G$ is excluded), and we denote by $\ell(I)$ the \textit{loss number of the Hepp sector} $I$, which is defined as the number of nodes of the forest $\CB M_{G,I}$. Note that for every Hepp sector $I$
 \begin{equs}
     \ell(I)\leqslant \ell(G)\,.
 \end{equs}
We also denote by $\mathring\ell(I)$ the number of nodes of the forest $\mathring{\CB M}_{G,I}$.
 
When $\eta$ is a high subgraph, we denote by $\ell(I_\eta)$, $\mathring\ell(I_\eta)$ the loss numbers of the Hepp sector $I$ restricted to $\eta$ respectively including or excluding $\eta$ of the count of the marginal descendants. 

We introduce a trimming operation of Hepp sectors defined as follows: we denote by $\mfT(I)$ the new Hepp sector obtained upon reducing $i_\mu-e_\mu$ to one for every $\mu\in \mathring{\CB M}_{G,I}$. In practice, we have $J=\mfT(I)$ if 
\begin{equs}\label{eq:defJ}
    j_e=i_e-\sum_{\substack{\mu\in \mathring{\CB M}_{G,I}\\ e\in E_\mu}}\big(i_\mu(I)-e_\mu(I)-1\big)\,.
\end{equs}

\end{definition}
\begin{lemma}\label{lem:trimmingwhatitdoes}
We have that $J=\mfT(I)$ obtained in the above way shares the same high graphs, the same forest $\mathring{\CB H}_{G,J}$, the same marginal graphs, and loss number as $I$, and satisfies for every high subgraph $\gamma$
\begin{equs}\label{eq:changeiminuse}
    i_\gamma(J)-e_\gamma(J)=\begin{cases}
         i_\gamma(I)-e_\gamma(I)\,,\;\gamma\notin\mathring{\CB M}_{G,I}\,,\\
          1\,,\;\qquad\qquad\quad\gamma\in\mathring{\CB M}_{G,I}\,.
    \end{cases}
\end{equs}
\end{lemma}
\begin{proof}
  Let us establish the expression of $i_\gamma(J)-e_\gamma(J)$. We start with estimating $i_\gamma(J)$. Fix an internal edge $e$ of $\gamma$ with $i_e=i_\gamma(I)$. \eqref{eq:defJ} gives
    \begin{equs}\label{eq:changeofi}
    j_e=i_\gamma(I)-\sum_{\substack{\mu\in \mathring{\CB M}_{G,I}\\ e\in E_\mu}}\big(i_\mu(I)-e_\mu(I)-1\big)=i_\gamma(I)-\sum_{\substack{\mu\in \mathring{\CB M}_{G,I}\\ \gamma\subseteq\mu}}\big(i_\mu(I)-e_\mu(I)-1\big)\,.
\end{equs}
Indeed, $\gamma$ and $\mu$ being high they are either disjoint or nested, and because $e\in E_\mu$, $\mu$ is necessarily an ancestor of $\gamma$ or $\gamma$ itself. Finally, we also have $j_e=i_\gamma(J)$ because going from $I$ to $J$ conserves the hierarchy of the scales inside the high graphs.

Reasoning in the same way for the external scale, we obtain
 \begin{equs}\label{eq:changeofe}
    e_\gamma(J)=e_\gamma(I)-\sum_{\substack{\mu\in\mathring{ \CB M}_{G,I}\\ \gamma\subsetneq\mu}}\big(i_\mu(I)-e_\mu(I)-1\big)\,,
\end{equs}
since now the edge belongs to $\mu$ but not to $\gamma$ (it is an external edge of $\gamma$).

Subtracting \eqref{eq:changeofe} and \eqref{eq:changeofi} gives \eqref{eq:changeiminuse}.

The fact that the high graphs of $I$ are high graphs of $J$ is an immediate consequence of \eqref{eq:changeiminuse}.
\end{proof}

With this notation at hand, we are ready to give our estimate on the sum over the Hepp sectors $I$ with prescribed minimum.

\begin{lemma}\label{lem:sumoverheppwithfixedminimum}
For any $\Phi^4-$graph $G\in\mcG_S$, we have
    \begin{equs}
      \sum_{\substack{I\\
    \min I=i_G}}\prod_{v\in V_{G}^{g,r,z}} i_v^{-1} 
    \prod_{\eta \in \mathring{\CB H}_{G,I}} L^{-\varrho_\eta(i_\eta-e_\eta)}   \leqslant C^{|G|}
    i_G^{-|V_G^{g,r,z}|+\mathring\ell(G)}\,.
    \end{equs}
\end{lemma}
\begin{proof}
We reorganise the sum over the Hepp sectors $I$ as a sum over the Hepp sectors $J$ in the image of $\mfT$ times a sum over those Hepp sectors $I$ such that $\mfT(I)=J$, writing
\begin{equs}
    \begin{aligned}
    \label{eq:sumoverJinsteadofI}
    \sum_{\substack{I\\
    \min I=i_G}}&\prod_{v\in V_{G}^{g,r,z}} i_v^{-1} 
    \prod_{\eta \in \mathring{\CB H}_{G,I}} L^{-\varrho_\eta(i_\eta-e_\eta)}=  \sum_{\substack{J\in\mathrm{Im}(\mfT)\\
    \min J=i_G}} \sum_{\substack{I\\
    \mfT(I)=J}} \prod_{v\in V_{G}^{g,r,z}} i_v(I)^{-1}
    \prod_{\eta \in \mathring{\CB H}_{G,I}} L^{-\varrho_\eta(i_\eta-e_\eta)(I)}\,.\qquad
     \end{aligned}
\end{equs}
Then, observe that 
\begin{equs}\label{eq:rewriteproducteta}
    \prod_{\eta \in \mathring{\CB H}_{G,I}} L^{-\varrho_\eta(i_\eta-e_\eta)(I)}=\prod_{\eta \in \mathring{\CB H}_{G,J}} L^{-\varrho_\eta(i_\eta-e_\eta)(J)}=L^{\mathring\ell(J)}\prod_{\eta \in \mathring{\CB H}_{G,J}} L^{-(\varrho_\eta+\1\{\eta\in\CB M_{G,J}\})(i_\eta-e_\eta)(J)}\,.
\end{equs}
To obtain \eqref{eq:rewriteproducteta}, we used that either $\eta$ is not marginal and $i_\eta(I)-e_\eta(I)=i_\eta(J)-e_\eta(J)$ or it is marginal and $\varrho_\eta=0$ and, for the second equality, recall that for the marginal subgraphs, $i_\eta(J)-e_\eta(J)=1$ (see Lemma~\ref{lem:trimmingwhatitdoes}).

Plugging \eqref{eq:rewriteproducteta} inside \eqref{eq:sumoverJinsteadofI}, we see that we need to estimate
\begin{equs}
     \sum_{\substack{J\in\mathrm{Im}(\mfT)\\
    \min J=i_G}} L^{\mathring\ell(J)}
    \prod_{\eta \in \mathring{\CB H}_{G,J}} L^{-(\varrho_\eta+\1\{\eta\in\CB M_{G,J}\})(i_\eta-e_\eta)(J)} \sum_{\substack{I\\
    \mfT(I)=J}} \prod_{v\in V_{G}^{g,r,z}} i_v(I)^{-1} \,.
\end{equs}
This expression is controlled in the Lemmas~\ref{lem:sumHepp1} and \ref{lem:sumHepp2} below, the former giving a mere geometric growth in the size of the graph and the latter the contribution ${i_G}^{-|V_G^{g,r,z}|+\mathring\ell(G)}$.
\end{proof}

\begin{lemma}\label{lem:sumHepp1}
For any $\Phi^4-$graph $G\in\mcG_S$, we have
    \begin{equs}
    \sum_{\substack{J\in\mathrm{Im}(\mfT)\\
    \min J=i_G}} L^{\mathring\ell(J)}
    \prod_{\eta \in \mathring{\CB H}_{G,J}} L^{-(\varrho_\eta+\1\{\eta\in\CB M_{G,J}\})(i_\eta-e_\eta)(J)} \leqslant C^{|G|}\,.
    \end{equs}
\end{lemma}
\begin{proof}
We start by using~\eqref{eq:ellleqd/2} to estimate 
\begin{equs}
    L^{\mathring\ell(J)}\leqslant C^{|G|}\,.
\end{equs}
We also notice that for every high subgraph we have
\begin{equs}
    \varrho_\gamma+\1\{\gamma\in\CB M_{G,J}\}\geqslant \frac14|V_\gamma^{\ext}|\,.
\end{equs}
Therefore, with these observations at hand, the proof boils down to showing that 
 \begin{equs}
    \sum_{\substack{J\in\mathrm{Im}(\mfT)\\
    \min J=i_G}} 
    \prod_{\eta \in \mathring{\CB H}_{G,J}} L^{-c|V_\eta^\ext|(i_\eta-e_\eta)(J)} \leqslant C^{|G|}\,.
    \end{equs}

We denote by $G_m$ the graph obtained taking $V_{G_m}\eqdef V_G$ and $E_{G_m}\eqdef \{ e\in E^\inte_G:j_e\geqslant m\}$ and by $G_m^k$ its connected components (the graphs $\eta$ that are high at scale $m$). We have
\begin{equs}
    \prod_{\eta\in\mathring{\CB H}_{G,J}}
        L^{-c|V_\eta^\ext|(i_\eta-e_\eta)(J)}
    &=
    \prod_{m>i_G}\prod_k L^{-c|V^\ext_{G_m^k}|}
     \leqslant \prod_{v\in V^\inte_G}  L^{-c(i_v-(e_v\vee i_G))(J)}\,.
\end{equs}
Indeed, a vertex $v$ is an external vertex of exactly one $G_m^k$ for $i_G<m\leqslant i_v$ and an external edge of $G_m^k$ is attached to $v$ provided $e_v< m \leqslant i_v$, and there are $i_v-(e_v\vee i_G)$ such graphs. Moreover, because the number of edges attached to a vertex is bounded by four, the number of pairs of edges attached to a vertex is bounded by six, and therefore, changing $c$ from line to line, we obtain
\begin{equs}
    \begin{aligned}
    \label{eq:decayprodlhooked}
     \prod_{\eta \in \mathring{\CB H}_{G,J}} L^{-c|V_\eta^\ext|(i_\eta-e_\eta)(J)}
   \leqslant   \prod_{v\in V^\inte_G} \prod_{\substack{e,e'\in E^\inte_G\\e_\pm=v,e'_\pm=v}} L^{-c|j_e-j_{e'}|}\,,
    \end{aligned}
\end{equs}
since by definition $|j_e-j_{e'}|\leqslant i_v-(e_v\vee i_G)$.

At this stage, let us introduce the graph $\widehat G$ which is built from $G$ as follows. We take $V_{\widehat G}\eqdef E^{\inte}_G$ and we connect two vertices of $\widehat G$ provided the edges of $G$ they correspond to are distinct and are connected to the same vertex. We fix a rooted spanning tree $T^{\widehat G}$ of $\widehat G$, with root $e_0\in E^\inte_G$ satisfying $j_{e_0}=i_G(J)$. In view of the decay \eqref{eq:decayprodlhooked}, we can obtain 
\begin{equs}
     \prod_{\eta \in \mathring{\CB H}_{G,J}} L^{-c|V_\eta^\ext|(i_\eta-e_\eta)(J)}
\leqslant  \prod_{(e,e')\in E_{T^{\widehat G}}}  L^{-c|j_e-j_{e'}|}\,.
\end{equs}
We are now ready to sum over $j_e\geqslant i_G(J)$ for $e\neq e_0$. We first sum over the leaves of $T^{\widehat G}$ which are involved in a single pair $(e,e')\in E_{\widehat G}$. For a leaf $l$, we use
\begin{equs}
    \sum_{j_l\geqslant i_G}  L^{-c|j_l-j_{e}|}\leqslant C\,.
\end{equs}
Thanks to the tree structure of $T^{\widehat G}$, we can iterate the operation until we reach the root $e_0$, creating a factor $C^{|G|}$. 
\end{proof}

\begin{lemma}\label{lem:sumHepp2}
Fix a $\Phi^4$-graph $G\in\mcG_S$ and a Hepp sector $J\in\mathrm{Im}(\mfT)$ with $\min J=i_G$. We have
    \begin{equs}
        \sum_{\substack{I\\
    \mfT(I)=J}} \prod_{v\in V_{G}^{g,r,z}} i_v(I)^{-1} \leqslant C^{|G|}
   i_G^{-|V_G^{g,r,z}|+\mathring\ell(G)}\,.
    \end{equs}
\end{lemma}
\begin{proof}
 The main observation is that summing over those Hepp sectors $I$ such that $\mfT(I)=J$ is equivalent to summing over the possible values of $$d_\mu\eqdef i_\mu-e_\mu\geqslant1\quad\text{for}\quad\mu\in\mathring{\CB M}_{G,J}\,.$$

The argument is by induction over the nodes of the trees $\CB H_{G,I}$, and the induction hypothesis is that for any node $\eta \in\mathring{\CB H}_{G,I}$,
\begin{equs}\label{eq:induhypoforsumoverI}
    \sum_{\substack{\{d_\mu\geqslant1\}\\\mu\in{\CB M}_{\eta,I_\eta} }} 
    \prod_{v\in V_{\eta}^{g,r,z}} i_v^{-1}\leqslant C^{|\eta|}e_\eta^{-|V^{g,r,z}_\eta|+\ell(I_\eta)}\,.
\end{equs}
Before we turn to the induction step, let us discuss the initialisation step. When the leaf $\lambda\notin\mathring{\CB M}_{G,I}$, the initialisation is trivial since, for a leaf $\lambda$, $\mathring{\CB M}_{\lambda,I_\lambda}$ is empty, so the initialisation boils down to 
\begin{equs}
    \prod_{v\in V_{\lambda}^{g,r,z}} i_v^{-1}\leqslant{e_\lambda}^{-|V^{g,r,z}_\lambda|}\,,
\end{equs}
which holds since $e_\lambda\leqslant i_v$ for all vertices. If on the contrary the leaf $\lambda\in\mathring{\CB M}_{G,I}$ is marginal, we must compute 
\begin{equs}
   C^{|\lambda|} \sum_{d_\lambda\geqslant1} (e_\lambda+d_\lambda)^{-|V^{g,r,z}_\lambda|}\,.
\end{equs}
Using $\sum_{k\geqslant n}1/k^2\lesssim 1/n$ we end up with 
\begin{equs}
   C^{|\lambda|} \sum_{d_\lambda\geqslant1} (e_\lambda+d_\lambda)^{-|V^{g,r,z}_\lambda|}\leqslant  
   C^{|\lambda|}  e_\lambda^{-|V^{g,r,z}_\lambda|+\ell(I_\lambda)}   \,,
\end{equs}
which concludes the proof of the initialisation step. Here, note that we used $\ell(I_\lambda)=1$ and $|V^{g,r,z}_\lambda|\geqslant2$, which is a consequence of~\eqref{eq:atleast2vertices}.

With the induction hypothesis \eqref{eq:induhypoforsumoverI} and the initialisation at hand, let us now turn to the induction step. We thus fix a node $\eta\in\mathring{\CB H}_{G,I}$ and denote by $D=(\delta_1,\dots,\delta_q)$ its direct descendants. Again, we treat differently the cases where $\eta$ is marginal or not since, when $\eta$ is marginal, we must sum over $d_\eta$. This last case being more subtle, we focus on the case where $\eta\in\mathring{\CB M}_{G,I}$, the other case being simpler. We have, applying the induction hypothesis \eqref{eq:induhypoforsumoverI} to each $\delta_k$
\begin{equs}
    \sum_{\substack{\{d_\mu\geqslant1\}\\\mu\in{\CB M}_{\eta,I_\eta} }} 
    \prod_{v\in V_{\eta}^{g,r,z}} i_v^{-1} &= 
    \sum_{{d_\eta\geqslant1}} 
    \prod_{v\in V_{\eta\setminus D}^{g,r,z}} i_v^{-1} \prod_{k=1}^q  \sum_{\substack{\{d_\mu\geqslant1\}\\\mu\in{\CB M}_{\delta_k,I_{\delta_k}} }} 
    \prod_{v\in V_{\delta_k}^{g,r,z}} i_v^{-1}
    \\
    &\leqslant C^{|\eta|}
    \sum_{{d_\eta\geqslant1}} 
    {i_\eta}^{-|V_{\eta\setminus D}^{g,r,z}|}   
     {i_\eta}^{-|V_D^{g,r,z}|+\mathring\ell(I_\eta)}=C^{|\eta|}
    \sum_{{d_\eta\geqslant1}} 
     {i_\eta}^{-|V_\eta^{g,r,z}|+\mathring\ell(I_\eta)}\,,
\end{equs}
where here and in the sequel $\mathring\ell(I_\eta)\eqdef \sum_{k=1}^q \ell(I_{\delta_k})$ denotes the sum over the children of the number of marginal subgraphs.

In going from the first to the second line, we use the monotonicity of the reference trajectory for the coupling, $i_v\geqslant i_\eta$ for the vertices of $\eta\setminus D$ and $e_{\delta_k}\geqslant i_\eta$ for each maximal high subgraph $\delta_k$. Note that in order to bound 
\begin{equs}
  {e_{\delta_k}}^{-|V^{g,r,z}_{\delta_k}|+\ell(I_{\delta_k})}\leqslant {i_\eta}^{-|V^{g,r,z}_{\delta_k}|+\ell(I_{\delta_k})}
\end{equs}
for each $k\in[q]$, we needed ${|V^{g,r,z}_{\delta_k}|-\ell(I_{\delta_k})}\geqslant0$, which in view of \eqref{eq:ellleqd/2} holds. Therefore, using again $\sum_{k\geqslant n}1/k^2\lesssim 1/n$ we end up with 
\begin{equs}
    \sum_{\substack{\{d_\mu\geqslant1\}\\\mu\in{\CB M}_{\eta,I_\eta} }} 
    \prod_{v\in V_{\eta}^{g,r,z}} i_v^{-1} \leqslant C^{|\eta|}
 \sum_{{d_\eta\geqslant1}}
    {i_\eta}^{-|V_\eta^{g,r,z}|+\mathring\ell(I_\eta)}
     \leqslant 
      C^{|\eta|}
 \sum_{{d_\eta\geqslant1}}
    (e_\eta+d_\eta)^{-|V_\eta^{g,r,z}|+\mathring\ell(I_\eta)}
     \leqslant C^{|\eta|}
  {e_\eta}^{-|V_\eta^{g,r,z}|+\ell(I_\eta)}\,.
\end{equs}
Here, we relied on 
\begin{equs}\label{eq:V-mathringellgeq2}
   |V_\eta^{g,r,z}|-\mathring\ell(I_\eta)=|V_\eta^{g,r,z}|-\ell(I_\eta)+1\geqslant|V_\eta^{g,r,z}|/2+1 \geqslant2\,,
\end{equs}
which is a consequence of \eqref{eq:ellleqd/2} and \eqref{eq:atleast2vertices}.

By induction, we have thus established that the induction hypothesis \eqref{eq:induhypoforsumoverI} holds for all the maximal high subgraphs of $G$ (the children of $G$). Calling $H=(\eta_1,\dots,\eta_q)$ the maximal high subgraphs, we can conclude that 
\begin{equs}
    \sum_{\substack{\{d_\mu\geqslant1\}\\\mu\in\mathring{\CB M}_{G,I} }} 
    \prod_{v\in V_{G}^{g,r,z}} i_v^{-1} &= 
    \prod_{v\in V_{G\setminus H}^{g,r,z}} i_v^{-1} \prod_{k=1}^q  \sum_{\substack{\{d_\mu\geqslant1\}\\\mu\in{\CB M}_{\eta_k,I_{\eta_k}} }} 
    \prod_{v\in V_{\eta_k}^{g,r,z}} i_v^{-1}
    \\
    &\leqslant C^{|G|} 
     i_G^{-|V_{G\setminus H}^{g,r,z}|}   
   i_G^{-|V_H^{g,r,z}|+\sum_{k=1}^q\ell(I_{\eta_k})}=C^{|G|}
    i_G^{-|V_G^{g,r,z}|+\mathring\ell(I_G)}\,.
\end{equs}
Finally, observing that $\mathring\ell(I_G)\leqslant \mathring\ell(G)$, we can conclude the proof.
\end{proof}

Now that we have control on the sum over all the Hepp sectors, we are ready to state our final estimate on the cumulants and the counterterms.
\begin{proposition}\label{prop:cumulantsaftersummingheppsectors}
Fix $N^6\leqslant e_G\leqslant n\leqslant n_{\max}$. For every $\Phi^4-$graph $G\in\mcG_S$, it holds
    \begin{equs}\label{eq:finalestimatecumulG}
        \nnorm{\Kappa^{S,G}_{-n}}_{S,-n} &\leqslant N^{-|V_G^{g}|+|V^{r,z}_G|} C^{|G|}\nnorm{  (g_{\bigcdot},r_{\bigcdot},z_{\bigcdot}) }{}^{|G|} L^{-\omega_G n}  n^{-|G|+\ell(G)}  
    \end{equs}
and, for any relevant expectation $G$, we have the improved estimate implying the large $n$ decay of relevant expectations 
\begin{equs}\label{eq:finalestimatecumulrelevant}
     \nnorm{\Kappa^{S,G}_{-n}}_{S,-e_G} &\leqslant N^{-|V_G^{g}|+|V^{r,z}_G|} C^{|G|}\nnorm{  (g_{\bigcdot},r_{\bigcdot},z_{\bigcdot}) }{}^{|G|} L^{-2 n} L^{4e_G} n^{-|G|+\ell(G)}  \,.
\end{equs}

Moreover, for every relevant expectation $G$ and $k\in\{0,2\}$, we have the following estimates on the mass and wave-function counterterms:
    \begin{equs}\label{eq:finalestimaterandzG}
    |  \I_1^k\R_1^{-1}\big(\Kappa^{S,G}_{-n+1}-\Kappa^{S,G}_{-n}\big) |&\leqslant  N^{-|V_G^{g}|+|V^{r,z}_G|} C^{|G|}\nnorm{  (g_{\bigcdot},r_{\bigcdot},z_{\bigcdot}) }{}^{|G|} L^{(2-k) n} n^{-|G|+\ell(G)}  
    \end{equs}
    and, for every marginal expectation $G$, we have the following estimate on the coupling constant counter-terms:
     \begin{equs}\label{eq:finalestimaterG}
    |  \I_3^0\R_3^{-1}\big(\Kappa^{S,G}_{-n+1}-\Kappa^{S,G}_{-n}\big) |&\leqslant N^{-|V_G^{g}|+|V^{r,z}_G|}C^{|G|}\nnorm{  (g_{\bigcdot},r_{\bigcdot},z_{\bigcdot}) }{}^{|G|}  n^{-|G|+\ell(G)}  \,.
    \end{equs}
\end{proposition}
\begin{remark}
    Before we turn to the proof of the proposition, let us point out an extremely important consequence of \eqref{eq:finalestimatecumulG} and \eqref{eq:finalestimatecumulrelevant}. These estimates imply that provided $\nnorm{  (g_{\bigcdot},r_{\bigcdot},z_{\bigcdot}) }$ is controlled, all other cumulants than the covariance of the noise go to zero as $n\nearrow\infty$. Indeed, irrelevant cumulants decay exponentially as $L^{-\omega_Gn}$, marginal cumulants verify $|G|-\ell(G)\geqslant1$ and thus decay at least like $1/n$, and relevant cumulants decay exponentially like $L^{-2n}$ in view of the improved estimate \eqref{eq:finalestimatecumulrelevant}. In other words, provided we manage to control all the couplings, we successfully constructed all the cumulants without any additional renormalisation, with null initial value in the ultraviolet. This confirms that the bare force $S_{-n_{\max}}$ satisfies \eqref{eq:ansatzforceSnmax}. Moreover, if we manage to construct the effective force $(F_{-n})$ without any new renormalisation with respect to the stationary force $(S_{-n})$, then we will have that its bare value satisfies \eqref{eq:ansatzforcenmax}.
\end{remark}
\begin{proof}

    We first prove \eqref{eq:finalestimatecumulG}, starting from \eqref{eq:estimateheppsector2} and 
    \begin{equs}
        \Kappa^{S,G}_{-n}=\sum_{\substack{I\\
        \min I\geqslant n}}\Kappa^{S,G}_I =\sum_{i_G\geqslant n}\sum_{\substack{I\\
        \min I=i_G}}\Kappa^{S,G}_I\,.
    \end{equs}
  Putting everything together, we have
    \begin{equs}
        \nnorm{  \Kappa^{S,G}_{-n}}_{S,-n}&\leqslant N^{-|V_G^{g}|+|V^{r,z}_G|}
        C^{|G|}   \nnorm{  (g_{\bigcdot},r_{\bigcdot},z_{\bigcdot}) }{}^{|G|}L^{-\omega_G n}
        \sum_{i_G\geqslant n} L^{-\varrho_G (i_G-n)}\sum_{\substack{I\\
        \min I=i_G}}   \prod_{v\in V_{G}^{g,r,z}} i_v^{-1} \prod_{\eta \in \mathring{\CB H}_{G,I}} L^{-\varrho_\eta(i_\eta-e_\eta)} \\
        &\leqslant N^{-|V_G^{g}|+|V^{r,z}_G|}
        C^{|G|}   \nnorm{  (g_{\bigcdot},r_{\bigcdot},z_{\bigcdot}) }{}^{|G|}L^{-\omega_G n}
        \sum_{i_G\geqslant n} L^{-\varrho_G (i_G-n)}{i_G}^{-|G|+\mathring\ell(G)}   \,.
    \end{equs}
    Here, we used the fact that the weighted sum over those Hepp sectors $I$ with $\min I=i_G$ is evaluated in Lemma~\ref{lem:sumoverheppwithfixedminimum}. We can now conclude since either $\varrho_G>0$ and 
    \begin{equs}
         \sum_{i_G\geqslant n} L^{-\varrho_G (i_G-n)}{i_G}^{-|G|+\mathring\ell(G)} \leqslant C n^{-|G|+\mathring\ell(G)}= C n^{-|G|+\ell(G)}
    \end{equs}
    or $G$ is a 2-edge connected marginal covariance and  
     \begin{equs}
         \sum_{i_G\geqslant n} L^{-\varrho_G (i_G-n)}i_G^{-|G|+\mathring\ell(G)}=\sum_{i_G\geqslant n} i_G^{-|G|+\mathring\ell(G)} \leqslant  C n^{-|G|+\ell(G)}\,,
    \end{equs}
    where again we used $\sum_{k\geqslant n}1/k^2\simeq 1/n$ and \eqref{eq:V-mathringellgeq2}.

    The proof of \eqref{eq:finalestimatecumulrelevant} is similar, and we end up summing 
 \begin{equs}
       {}& \nnorm{  \Kappa^{S,G}_{-n}}_{S,-e_G}\\&\quad\leqslant N^{-|V_G^{g}|+|V^{r,z}_G|}
        C^{|G|}   \nnorm{  (g_{\bigcdot},r_{\bigcdot},z_{\bigcdot}) }{}^{|G|}L^{-\omega_G e_G}L^{-\varrho_G (n-e_G)}
        \sum_{i_G\geqslant n} L^{-\varrho_G (i_G-n)}\sum_{\substack{I\\
        \min I=i_G}}   \prod_{v\in V_{G}^{g,r,z}} i_v^{-1} \prod_{\eta \in \mathring{\CB H}_{G,I}} L^{-\varrho_\eta(i_\eta-e_\eta)} \\
        &\quad\leqslant N^{-|V_G^{g}|+|V^{r,z}_G|}
        C^{|G|}   \nnorm{  (g_{\bigcdot},r_{\bigcdot},z_{\bigcdot}) }{}^{|G|}L^{-2 n} L^{4e_G}
        \sum_{i_G\geqslant n} L^{-\varrho_G (i_G-n)}i_G^{-|G|+\mathring\ell(G)}   \,.
    \end{equs}

    We are left with proving \eqref{eq:finalestimaterandzG} and \eqref{eq:finalestimaterG} starting from \eqref{eq:estimateheppsectorlocal2}. We first focus on the case $k=0$. To do so, we use the fact that the action of $K^{-1}_{-n}-\Id$ creates at least fourth derivatives which implies that
    \begin{equs}
        \I_m^0(\upxi^m)=\I_m^0( K_{-n}^m\upxi^m)
    \end{equs}
   and thus
    \begin{equs}
        |\I_m^0(\upxi^m)| \leqslant \| \upxi^m \|_{S,-n}\,,
    \end{equs}
    and 
    \begin{equs}
           \Kappa^{S,G}_{-n+1}- \Kappa^{S,G}_{-n}=\sum_{\substack{I\\
        \min I=n-1}}\Kappa^{S,G}_I\,.
    \end{equs}
    Therefore, using again Lemma~\ref{lem:sumoverheppwithfixedminimum} to control the sum over the Hepp sectors, we end up with
    \begin{equs}
         |  \I_m^0\R_m^{-1}\big(\Kappa^{S,G}_{-n+1}-\Kappa^{S,G}_{-n}\big) |&\leqslant  \sum_{\substack{I\\
        \min I= n-1}}\nnorm{ (\R^S_G)^{-1}\Kappa^{S,G}_I}_{S,-n}\\
        &\leqslant N^{-|V_G^{g}|+|V^{r,z}_G|} C^{|G|}   \nnorm{  (g_{\bigcdot},r_{\bigcdot},z_{\bigcdot}) }{}^{|G|}L^{-\omega_G n}  \sum_{\substack{I\\
        \min I= n-1}}\prod_{v\in V_{G}^{g,r,z}} i_v^{-1} \prod_{\eta \in \mathring{\CB H}_{G,I}} L^{-\varrho_\eta(i_\eta-e_\eta)} \\
        &\leqslant N^{-|V_G^{g}|+|V^{r,z}_G|} C^{|G|}\nnorm{  (g_{\bigcdot},r_{\bigcdot},z_{\bigcdot}) }{}^{|G|} L^{-\omega_G n}  n^{-|G|+\ell(G)} \,.
    \end{equs}

    To conclude the proof, we must deal with the case of the wave-function counterterms. This stems from the fact that the norm $\|\upxi^1\|_{S,-n}$ contains the weight $w_{-n}$ so integrating against a polynomial of degree $2$ in $\I_1^2(\upxi^1)$, it is possible to gain a factor $L^{-2n}$ when creating this weight, so that we have 
    \begin{equs}
        |\I_1^2(\upxi^1)| \leqslant L^{-2n}\| \upxi^1 \|_{S,-n}\,,
    \end{equs}
    and the rest of the proof follows as in the case $k=0$.
\end{proof}

\subsection{Translated cumulants}\label{sec:transcumul}

This section is dedicated to the construction of the cumulants of the translated force coefficients introduced in Definition~\ref{def:SandT}. Recall that since we aim to solve the initial value problem with initial condition given by the equilibrium value of the linear equation, we had to introduce another trajectory of effective forces $(T_{-n})$, the \textit{translated effective force}, which was given by 
\begin{equs}\label{eq:fromStoT}
    T_{-n}[\bigcdot]= S_{{-n}}[\sqrt 2(G_{-n}-G_0)\xi+\sqrt{2}(G_{-n_{\max}}-G_{-n})(\partial_0-\Delta)G_0\xi+\bigcdot]-\sqrt 2\xi+\sqrt 2(\partial_0-\Delta)G_0\xi\,.\qquad
\end{equs}
Recall that we showed that the translated force solves the flow equation \eqref{eq:RGflow} with initial condition
\begin{equs}
    T_{{-n_{\max}}}[\bigcdot]= S_{{-n_{\max}}}[\sqrt 2(G_{-n_{\max}}-G_0)\xi+\bigcdot]-\sqrt 2\xi+\sqrt 2(\partial_0-\Delta)G_0\xi\,,
\end{equs}
and that it can be expanded as a sum over some force coefficients $\uplambda^\tau_{-n}$ indexed by trees called \textit{translated force coefficients} as 
\begin{equs}\label{eq:ansatztranslatedforce}
  T_{-n}[u]&=g_{-n}|u|^2u+r_{-n}u+z_{-n}\cdot\partial^2 u+\sqrt 2(\partial_0-\Delta)G_0\xi+\sum_{\tau\in\mfT_{o\geqslant1}}\uplambda_{-n}^{\tau}[u^{\otimes m_\tau}]\,.
\end{equs}
Note the absence of the noise term in \eqref{eq:ansatztranslatedforce} with respect to \eqref{eq:ansatzS}. Here, the couplings $(g_{-n},r_{-n},z_{-n})$ are the same as the ones defined in terms of the stationary force by \eqref{eq:extractiong}, \eqref{eq:extractionr} and \eqref{eq:extractionz}.

In the rest of the section, we carry out stochastic estimates on cumulants of the force coefficients $(\uplambda^\tau_{-n})$. They are defined as follows: for every $n\geqslant 0$ and every forest $\bdtau=(\tau_1,\dots,\tau_p)$ of trees $\tau_i\in\mfT_{o\geqslant1}$, we write 
\begin{equs}
    \Kappa_{-n}^{T,\bdtau} \eqdef \kappa_p\big((\uplambda_{-n}^{\tau_i})_{i\in [p]}\big)\,.
\end{equs}

As we did for the stationary force, rather than thinking of these cumulants as full multilinear operators, we focus on their scalar amplitudes. To do so, we need to derive their expressions. The only effect of the shifts by $(G_{-n}-G_0)\xi$ and $(G_{-n_{\max}}-G_{-n})(\partial_0-\Delta)G_0\xi$ in \eqref{eq:fromStoT} is that, on top of the usual Gaussian drivers $\xi$, we must take into account the previous two new smooth Gaussian drivers $(G_{-n}-G_0)\xi$ and $(\partial_0-\Delta)G_0\xi$. The former is smooth at scale $-n$ and appears directly while the latter is smooth at unit scale and like the rough driver is always preceded by some covariance slice $\Gamma_{-i}$ for $n\leqslant i\leqslant n_{\max}-1$.

This means that, when looking at the contribution of a certain $\Phi^4$-graph $G$ to a cumulant, some occurrences of $\Gamma_{-i}$ corresponding to some edge $e\in E_G^\hc$ (the set of the half-covariances of $G$) ancestor of some vertex $v\in V^l_G$ will be replaced by either $(G_{-n}-G_0)$ or $\Gamma_{-i}(\partial_0-\Delta)G_0$. On the other hand, the contributions of edges in $E_G^\for$ are left unchanged. Note that from a combinatorial point of view, this change is harmless, since the number of choices of a subset of $E_G^\hc$ is bounded by $C^{|G|}$. These adaptations of the definition of the $\Phi^4$-graphs are done in the following.


\begin{definition}
    We denote by $\mcG_T$ the set of all $\Phi^4$-graphs associated to cumulants of translated force coefficients. Those graphs are $\Phi^4$-graphs $G$ obtained from a pair $(\bdtau,\Pi)$ where $\bdtau=(\tau_1,\dots,\tau_{p_G})$ is a forest of trees in $\mfT_{o\geqslant1}$ and $\Pi$ is a pairing of the leaves, but come with an additional piece of data. Recall that $G$ inherits from $\bdtau$ the partition $E_G^\inte= E_G^\for\sqcup E_G^\hc$ where the edges in $E_G^\hc$ are the \textit{half-covariances}, those edges whose descendant $e_+\in V_G^l$ used to be an internal leaf of $\bdtau$, and the other edges are called \textit{forest edges}. Then, $E_G^\hc$ is further subdivided into the \textit{high half-covariances}, the \textit{intermediate half-covariances} and the \textit{low half-covariances}: $E_G^{\hc}= E_G^{\hhc}\sqcup E_G^{\ihc} \sqcup E_G^{\lhc}$. Moreover, edges in $E_G^{\ihc}$ are in fact made of a pair $e=(e_\Gamma,e_S)$ of two consecutive edges, $e_\Gamma$ being the ancestor of $e_S$.  
    
    We write ${G\in\mcG_T(\bdtau)}$ for the set of those graphs built from a given forest $\bdtau$.
    
    Then, we extend the notation from Definition~\ref{def:lambdaofe} to graphs in $\mcG_T$. We denote by $$I\in\llbracket n,n_{\max}-1\rrbracket^{|E_G^\for|+| E_G^{\hhc}|+| E_G^{\ihc}|}$$ a Hepp sector over $G$. Then, for a pair $(G,I)$ contributing to a given amplitude $\Kappa^{T,G}_{-n}$ with $N^6\leqslant n\leqslant n_{\max}$, we define the edge assignation 
        \begin{equs}
        \Lambda_{I,e}^{T}\eqdef \begin{cases}
            \Gamma_{-i_e}\;&\text{for} \;\;\;e\in E^\for_G\sqcup  E_G^\hhc\,,\\
           \Gamma_{-i_e}\;&\text{for} \;\;\; e_\Gamma\in e\in E^{\ihc}_G\,,\\(\partial_0-\Delta)G_0   \;&\text{for} \;\;\; e_S\in e\in E^{\ihc}_G\,,\\
         G_{-n}-G_0 \;&\text{for} \;\;\; e\in E^{\lhc}_G\,,\\
            \delta \;&\text{for}\;\;\; e\in E^\ext_G\,.
        \end{cases}
    \end{equs}

When defining the high subgraphs, we need that all the propagators in $G$ have a scale assignation. For the edges $e=(e_\Gamma,e_S)\in E_G^\ihc$, we only assign the scale $i_e$ to $e_\Gamma$, and we assign to $e_S$ the scale $0$ (so graphs containing $(\partial_0-\Delta)G_0$ are always low). For the edges $e\in E_G^\lhc$, we assign the scale $n-1$.

    Then, the amplitude $\Kappa^{T,G}_{-n}$ of a $\Phi^4$-graph is given as a sum over Hepp sectors 
     \begin{equs}
         \Kappa^{T,G}_{-n}\big((z_v)_{v\in V^\ext_G}\big)&=\sum_{I\in\llbracket n,n_{\max}-1\rrbracket^{|E_G^\for|+| E_G^{\hhc}|+| E_G^{\ihc}|}}\Kappa^{T,G}_{I}\big((z_v)_{v\in V^\ext_G}\big)\,,
    \end{equs}
    where the Hepp sector amplitude $\Kappa^{T,G}_I$ is given by 
    \begin{equs}
        \Kappa^{T,G}_{I}\big((z_v)_{v\in V^\ext_G}\big)\eqdef \prod_{v\in V_G^\inte}\int_{\R\times\T^4}\rmd z_v \,\R^S_{\CB D_{G,I}}(\rmN^{T,G}_I) \big((z_v)_{v\in V_G}\big)\,,
    \end{equs}
    the naive amplitude being:
    \begin{equs}
  \mathrm{N}^{T,G}_{I}\big((z_v)_{v\in V_G}\big)\eqdef   3^{-|V_G^g|}2^{|V_G^g|+(p_G-m_G)/2} \prod_{v\in V_G^\inte}  A^S_{I,v}  \prod_{e\in E_G} \Lambda^{T}_{I,e}(z_e) \,.
\end{equs}

Above, the forest $\CB D_{G,I}$ remains the forest of those graphs which are high at scale at least $-n$.

\end{definition}

Cumulants of the translated force coefficients can be constructed in the same way we dealt with cumulants of the stationary force coefficients, using Hepp sectors and a Kruskal algorithm. The only difference comes from the fact that these cumulants involve the new low covariances. The operator norms of the new possible half-covariances are estimated in the following lemma.
\begin{lemma}\label{lem:heatkernelestimatesnewkernels}
    Uniformly in $i\geqslant n\geqslant 0$, it holds
    \begin{equs}
        \| K^{-1}_{-i}\Gamma_{-i}(\partial_0-\Delta)G_0\|_{\CB L(L^\infty)}&\lesssim L^{-2i}\,,\\
         \|K^{-1}_{-i}\Gamma_{-i}(\partial_0-\Delta)G_0\|_{\CB L(L^1,L^\infty)}&\lesssim L^{4i}\,,\\
          \| K^{-1}_{-n}(G_{-n}-G_0)\|_{\CB L(L^\infty)}&\lesssim 1\,,\\
             \| K^{-1}_{-n}(G_{-n}-G_0)\|_{\CB L(L^1,L^\infty)}&\lesssim L^{4n}\,,\\
             \|K^{-2}_{-n}|G_{-n}-G_0|^2\|_{\CB L(L^\infty)}&\lesssim 1\,,\\
         \|K^{-2}_{-n}|G_{-n}-G_0|^2\|_{\CB L(L^1,L^\infty)}&\lesssim L^{2n}\,.
    \end{equs}
\end{lemma}
\begin{proof}
    The first four estimates are straightforward heat kernel estimates, so we only prove the bound on the $L^\infty$-norm of $K_{-n}^{-2}|G_{-n}-G_0|^2$, since it requires a finer cancellation (observe that a naive estimate would give $L^{4n}$).

    As usual, following the guiding principle of multiscale analysis, when applying Young's inequality, we put the $L^\infty$-norm on the kernel of lowest scale and the $L^1$-norm on the kernel of highest scale. We have
\begin{equs}
 \|   K_{-n}^{-1}(G_{-n}-G_{0})* K_{-n}^{-1}(\bar G_{-n}-\bar G_{0})\|_{L^\infty}&\lesssim \sum_{k\leqslant\ell\leqslant n} \|   K_{-n}^{-1}\Gamma_{-k}\|_{L^\infty}\|   K_{-n}^{-1}\Gamma_{-\ell}\|_{L^1}
 \lesssim \sum_{k\leqslant\ell\leqslant n}L^{2k} L^{-2(\ell-k)}\\
 &\lesssim \sum_{k\leqslant n}L^{2k}\lesssim  L^{2n}\,.
\end{equs}
\end{proof}

Two remarks are in order regarding the low half covariances $G_{-n}-G_0$. First, they are slightly inconvenient to manipulate since, because they are very convergent in the ultraviolet, their infrared behaviour creates an effective divergence, in the sense that their $L^1$-norm is not as good as that of $\Gamma_{-n}$ (in $L^\infty$-norm, on the contrary, $G_{-n}-G_0$ satisfies the same estimate as $\Gamma_{-n}$ and most importantly $|G_{-n}-G_0|^2$ satisfies the same estimate as $|\Gamma_{-n}|^2$). This has two important consequences:
\begin{enumerate}
    \item First, they will never be part of a high subgraph, or contribute to any ultraviolet divergence. We should always think of these kernels as localised below scale $-n$, which is why we attribute to them the scale $-n+1$ (so they are not even high at scale $-n$).
    \item Second, they must always be evaluated in $L^\infty$-norm, since otherwise one would undergo a loss of power counting. Therefore, they must never be part of the tree of Kruskal.
\end{enumerate}

The second point forces us to slightly modify the proof in order to accommodate the presence of these new kernels, working with some $L^\infty$-norm in $x$. We detail in the proof below the modification we need to bring with respect to Section~\ref{sec:statiocumul} in order to accommodate the presence of those kernels. To do so, a last piece of notation is necessary.

\begin{definition}
    Fix a $\Phi^4$-graph $G\in\mcG_T$. We denote by $c_G$
        the \textit{connection number} of $G$ which is defined as follows. We denote by $G^{\rmh}$ the graph with the same vertex set as $G$ and with edge set $E_{G^{\mathrm h}}\eqdef E_G\setminus E_G^{\lhc}$. Then, $c_G$ is defined as the number of (nontrivial\footnote{Strictly speaking, in the definition of $G^\rmh$, if we need to erase two consecutive low half-covariances, then the vertex joining them becomes a trivial connected component.}) connected components of $G^{\mathrm{h}}$ minus one:
        \begin{equs}
            c_G\eqdef c(G^\rmh)-1\,.
        \end{equs}
       
        Note that the (nontrivial) connected components of $G^\rmh$ are connected by either $(G_{-n}-G_0)$ or $|G_{-n}-G_0|^2$. We denote by $ E_G^{\lhc,\mathrm{sim}}$ the set of all simple low half-covariances, and by $E_G^{\lhc,\mathrm{dou}}$ the set of all pairs of consecutive low half-covariances.


      Since we do not want to evaluate the $L^1$-norm of the low covariances, we also introduce a new norm for cumulants, the $L^\infty$-norm
\begin{equs}\label{eq:deffnorminfty}
            \nnorm{\Kappa^{T,G}_I}_{\infty,-n} \eqdef  \|   w^{\bdtau}_{-n} ( K_{-n}^{\bdtau})^2\Kappa^{T,G}_I\|_{L^\infty_{x} L^1_{y} }\,,
        \end{equs}
        where the $L^\infty_x$-norm is taken over all the output variables $x_i$ and the $L^1_y$-norm is taken over all the input variables $y_{ij}$.
  \end{definition}

\begin{proposition}\label{prop:cumulT}
   Fix a scale $N^6\leqslant n \leqslant n_{\max}$ and a $\Phi^4$-graph $G\in\mcG_T$. The following estimate holds true:
    \begin{equs}
         \nnorm{\Kappa^{T,G}_{-n}}_{\infty,-n} &\leqslant
         N^{-|V_G^{g}|+|V^{r,z}_G|} C^{|G|}\nnorm{  (g_{\bigcdot},r_{\bigcdot},z_{\bigcdot}) }{}^{|G|} L^{(3p_G-m_G) n}  n^{-|G|+\ell(G)} \,.
    \end{equs}
\end{proposition}  
\begin{proof}
    The proof follows the same five steps as the construction of Section~\ref{sec:statiocumul} we did in order to estimate the cumulants of the stationary force:
    \begin{enumerate}
        \item The naive estimate for those graphs without dangerous subgraphs using the algorithm of Kruskal, see Lemma~\ref{lem:kruskal};
        \item A lemma allowing us to glue the maximal dangerous subamplitudes to the rest of the amplitude, see Lemma~\ref{lem:gluequotient};
        \item The gain coming from Taylor remainder, see Lemma~\ref{lem:taylorremainder};
        \item The induction on the nodes of the forest of all dangerous subgraphs, see Lemma~\ref{lem:inductiononhighgraphs};
        \item The sum over the Hepp sectors, see Lemma~\ref{lem:sumoverheppwithfixedminimum}.
    \end{enumerate}

For the translated force, the gluing, the Taylor remainders, the induction and the sum over the Hepp sectors work in the same way as in the previous section (in particular, the induction uses the norm $\nnorm{\bigcdot}_{S,-n}$, and the induction hypotheses are \eqref{eq:inductionhypo} and \eqref{eq:inductionhypoforbridge}). Indeed, the high graphs are the same for the translated and stationary forces, since the new kernels $G_{-n}-G_0$ and $(\partial_0-\Delta)G_0$ are respectively at scale $n-1$ and $0$, so below the internal scale of $G$. We are thus left with explaining the necessary modifications in order to adapt the Kruskal argument.

Therefore, the only thing we need to explain is how to control the norm $\nnorm{\bigcdot}_{\infty,-n}$. The proof is similar to the stationary case since, again, we select some edges using the algorithm of Kruskal. However, in applying the algorithm of Kruskal, we enforce that all the kernels $K_{-n}$ attached to the external vertices $x_i$ are at scale $-n$, while we recall that we gave to the low half-covariances $(G_{-n}-G_0)$ the lower scale $-n+1$. The algorithm of Kruskal will therefore go through $c_G$ of these kernels $K_{-n}$ in order to avoid the $c_G$ low covariances which connect the components of $G^{\mathrm h}$ (the high graph obtained upon removal of the low half covariances), so that, in practice, the tree of Kruskal is replaced by a forest $F_K$ with $c_G+1$ connected components (recall that when working with $L^1$-norms in $x_i$ the algorithm of Kruskal necessarily visits the external $K_{-n}$'s but, with our $L^\infty$-norms, this is not necessarily the case any more). The outcome of this procedure is that, with respect to the usual power counting, we will pick $p_G-1-c_G$ volume factors $L^{6n}$ coming from the $L^\infty$-norms of the kernels $K_{-n}$ which are not integrated. Note that this is the reason why, in the definition of $\nnorm{\bigcdot}_{\infty,-n}$ (see \eqref{eq:deffnorminfty}), we added a new layer of smoothing, so that we still have some kernels $K_{-n}$ available in order to take the $L^\infty$-norm (the first layer of smoothing can be used in order to regularise some dangerous subgraph). Moreover, we must add to this power counting the $c_G$ volume factors $L^{6n}$ coming from the $L^\infty$-norms of the $c_G$ kernels $G_{-n}-G_0$ which connect the components of the graph $G^{\mathrm h}$ but which are avoided by the forest of Kruskal $F_K$. Indeed, in view of Lemma~\ref{lem:heatkernelestimatesnewkernels}, the low covariances in $L^\infty$-norm contribute like
\begin{equs}
    L^{2n}=L^{6n}\times L^{-4n}
\end{equs}
and, $L^{-4n}$ being their expected contribution to the power counting, they give an additional volume factor. Overall, we thus have a loss of 
    \begin{equs}
        L^{6(p_G-1)n}=  L^{(3p_G-m_G+\omega_G)n}\,,
    \end{equs}
    so the usual power counting was indeed replaced by $3p_G-m_G$.

We make this discussion precise, expliciting the effect of the algorithm of Kruskal. We decompose the tree $T_K$ as $T_K=F_\Gamma\sqcup F_S\sqcup F_\ext$ where $F_S$ covers the edges of type $e_S\in e\in E_G^\ihc$ and $F_\Gamma$ covers the edges of type $\Gamma_{-i}$. Recall that the forest $F_K$ avoids the kernels $G_{-n}-G_0$ and instead selects some external kernels $K_{-n}$ in $F_\ext$. We denote by $S_K\eqdef |E_{F_S}|$, and we write $E^\Gamma_G$ for the set of all the edges that have a propagator $\Gamma_{-i_e}$ (the edges in $E^\for_G$, in $E^\hhc_G$ and the edges $e_\Gamma\in e\in E^\ihc_G$). We further denote by $E_G^S$ the set of those $e_S\in e\in E_G^\ihc$. Finally, we write $F_K\eqdef F_\Gamma\sqcup F_S$ and we complete it to a tree $\widehat T_K$ using some edges in $E_G^\lhc$. We consider an amplitude without dangerous subgraph and estimate it as
\begin{equs}
\Big\| &w_{-n}^{\bdtau}\widetilde K^{\bdtau}_{-n} \Big(\prod_{v\in V_G^\inte}A^S_{I,v}
\prod_{e\in E_G} \Lambda^{T}_{I,e}(z_e)\Big)\Big\|_{L^\infty_x L^1_y L^1_{z^\inte}}
\\&\leqslant  C^{|G|} \prod_{v\in V_G^{g,r,z}}  c^S_{v,-i_v-1} \prod_{v\in V_G^{r,z}} L^{2i_v}
 \prod_{e\in E^\ext_G\cap E_{F_\ext}} \| w_{-n} K_{-n}   \|_{\CB L(L^\infty)}
 \prod_{e\in E^\ext_G\cap E^c_{F_\ext}} \| w_{-n} K_{-n}   \|_{\CB L(L^1,L^\infty)}
  \\&\quad\times  \prod_{e\in E^\Gamma_G \cap E_{F_\Gamma} } \| w_{-n} K_{-i_e}^{-1}\Gamma_{-i_e}   \|_{\CB L(L^\infty)}
   \prod_{e\in E^\Gamma_G \cap E^c_{F_\Gamma} } \| w_{-n} K_{-i_e}^{-1}\Gamma_{-i_e}   \|_{\CB L(L^1,L^\infty)}   \\&\quad\times  \prod_{e\in E_G^S\cap  E_{F_S} } \|  K_{-n}^{-1}(\partial_0-\Delta)G_0  \|_{\CB L(L^\infty)}
   \prod_{e\in  E_G^S\cap E^c_{F_S} } \|  K_{-n}^{-1} (\partial_0-\Delta)G_0   \|_{\CB L(L^1,L^\infty)}   
    \\&\quad\times  \prod_{e\in E^{\lhc,\mathrm{sim}}_G} \|  K_{-n}^{-1}(G_{-n}-G_0 ) \|_{\CB L(L^1,L^\infty)}
     \prod_{e\in E^{\lhc,\mathrm{dou}}_G} \|  K_{-n}^{-2}|G_{-n}-G_0 |^2 \|_{\CB L(L^1,L^\infty)}
   \\&\leqslant C^{|G|}  \prod_{v\in V_G^{g,r,z}}  c^S_{v,-i_v-1}\exp_L\Big( 2\sum_{v\in V_G^{r,z}}i_v +6 
   \sum_{e\in E^\ext_G\cap E^c_{F_
   \ext}} n
   -2\sum_{e\in E^\Gamma_G\cap E_{F_\Gamma}} i_e+4\sum_{e\in E^\Gamma_G\cap E^c_{F_\Gamma} } i_e +
   \\&\qquad\qquad\qquad\qquad\qquad\qquad\quad
 +4\sum_{e\in E_G^{\lhc,\mathrm{sim}}} n+2\sum_{e\in E_G^{\lhc,\mathrm{dou}} } n
   \Big)\,.
\end{equs}
Here, we used Lemmas~\ref{lem:heatkernelestimates} and \ref{lem:heatkernelestimatesnewkernels} to estimate all the kernels, and to shorten the notation we set $\exp_L(x)= \exp(x\log L)$.

We rewrite the argument of the exponential as
\begin{equs}
    2\sum_{v\in V_G^{r,z}}i_v\vee n -6\sum_{e\in  E_{\widehat T_K} } i_e \vee n+4\sum_{e\in E^\Gamma_G} i_e 
 +
 6\big(p_G-1+|E_G^{\lhc,\mathrm{dou}}|\big)n+
 \big(6S_K+4| E_G^{\lhc,\mathrm{sim}}| +2| E_G^{\lhc,\mathrm{dou}} | \big)n \,,
\end{equs}
where the factor $6(p_G-1+|E_G^{\lhc,\mathrm{dou}}|)n$ comes from $|E^\ext_G\cap E^c_{F_\ext}|=(p_G-c_G-1)$ (there are in total $p_G-1$ true variables $x$, the last one being redundant by translation invariance) and the fact that in going from $T_K$ to $
\widehat T_K$ we needed to add $c_G+|E_G^{\lhc,\mathrm{dou}}|$ low half-covariance edges (the $c_G$ which are avoided by the tree of Kruskal plus one for each pair of two consecutive half-covariances). 

Using
\begin{equs}
    4| E_G^{\lhc,\mathrm{sim}}| +8| E_G^{\lhc,\mathrm{dou}} |&= 4|E_G^\lhc|\,,
\end{equs}
the above simplifies to
\begin{equs}
    2\sum_{v\in V_G^{r,z}}i_v\vee n -6\sum_{e\in  E_{\widehat T_K} } i_e \vee n+4\sum_{e\in E^\inte_G\setminus E^S_G} i_e \vee n
 +
 6\Big(p_G-1+S_K\Big)n
  \,.
\end{equs}

At scale $n$, the sums over the vertices, the edges of $\widehat{T}_K$ and the internal edges which are not in $E^S_G$ give
\begin{equs}
\big(2|V_G^{r,z}|-6(|V_G^\inte|+|E_G^S|-1)+4|E_G^\inte\setminus E_G^S|\big)n= -(\omega_G+6|E_G^S|)n\,.
\end{equs}
Indeed, those elements of $E^S_G$ exactly add one vertex to the tree $\widehat{T}_K$ with respect to the number of vertices of a tree spanning the graph.

At higher scales, the telescoping argument of the proof of Lemma~\ref{lem:kruskal} remains valid, so
\begin{equs}
2\sum_{v\in V_G^{r,z}}i_v \vee n
-6\sum_{e\in E_{\widehat T_K}}i_e \vee n
+4\sum_{e\in E_G^\inte\setminus E_G^S}i_e \vee n=
-(\omega_G+6|E_G^S|)n
-\sum_{\eta\in\mathring{\CB H}_{G,I}}\omega_\eta \big(i_\eta-(e_\eta\vee n)\big)\,.
\end{equs}

We have thus shown that
\begin{equs}
\Big\| &w_{-n}^{\bdtau}\widetilde K^{\bdtau}_{-n} \Big(\prod_{v\in V_G^\inte}A^S_{I,v}
\prod_{e\in E_G} \Lambda^{T}_{I,e}(z_e)\Big)\Big\|_{L^\infty_x L^1_y L^1_{z^\inte}} 
   \\&\leqslant C^{|G|}  \prod_{v\in V_G^{g,r,z}}  c^S_{v,-i_v-1}\exp_L\Big(  (6p_G-6-\omega_G-6|E_G^S|+6S_K)n
-\sum_{\eta\in\mathring{\CB H}_{G,I}}\omega_\eta \big(i_\eta-(e_\eta\vee n)\big) \Big)\,,
\end{equs}
We can now conclude, since $S_K=|E_{F_S}|\leqslant |E^S_G|$ and $6p_G-6-\omega_G=3p_G-m_G$.

Aside from this modification, the induction over the dangerous subgraphs follows as in the stationary case.

\end{proof}

\subsection{Effective cumulants}\label{sec:effecticumul}

The translated force $(T_{-n})$ was an intermediate step in going from the stationary force to the effective force we are interested in. Indeed, despite taking into account the fact that we aim to solve the equation with initial value given by the stationary solution to the linear problem, the translated force is still stationary in time, and thus does not fully capture the initial value problem.

Therefore, we finally introduce the effective force $(F_{-n})$, which is the solution to the flow equation \eqref{eq:RGflow} with initial condition given by
\begin{equs}
    F_{-n_{\max}}[\bigcdot](x)=\1_{\geqslant0} T_{-n_{\max}}[\bigcdot](x)=\1_{\geqslant0}(x)\Big(S_{{-n_{\max}}}[\sqrt 2(G_{-n_{\max}}-G_0)\xi+\bigcdot]-\sqrt2\xi+\sqrt2(\partial_0-\Delta)G_0\xi\Big)(x)\,.
\end{equs}

As a matter of fact, since the heat kernel is non-anticipative, $(F_{-n})$ solves the flow equation
\begin{equs}
  F_{-n+1}[u]=    F_{-n}[(G^{+}_{-n}-G^{+}_{-n+1})F_{-n+1}[u]+u]
\end{equs}
where, for any non-anticipative translation-invariant kernel $K$ we introduced the notation
\begin{equs}
    K^+(x,y)\eqdef K(x-y)\1_{\geqslant0}(y)\quad\text{and}\quad  K^{+-}(x,y)\eqdef \1_{\geqslant0}(x) K(x-y)\1_{\leqslant0}(y)\,.
\end{equs}

Recall that we assume that the effective force can be expanded as a sum over some effective force coefficients $(\upzeta^\tau_{-n})$ indexed by trees as
\begin{equs}
    \begin{aligned}
    \label{eq:ansatzeffectiveforceinsec2:3}
    F_{-n}[v]&=\1_{\geqslant0}g_{-n}|v|^2 v+\1_{\geqslant0}r_{-n}v+\1_{\geqslant0}z_{-n}\cdot\partial^2 v+\delta_{0}b_{-n} v\\&\quad+\1_{\geqslant0}\sqrt2(\partial_0-\Delta)G_0\xi+{\sum_{\tau\in\mfT_{o\geqslant1}}}\upzeta_{-n}^{\tau}[v^{\otimes m_\tau}]\,,
    \end{aligned}
\end{equs}
where now $x$ is restricted to nonnegative times, the couplings $(g_{-n},r_{-n},z_{-n})$ are the ones defined in terms of the stationary force through the extraction procedures \eqref{eq:extractiong}, \eqref{eq:extractionr} and \eqref{eq:extractionz}, the coupling $b_{-n}$ is a new marginally irrelevant coupling called the boundary value mass, and whenever $|\tau|=1$, $V^b_\tau=\emptyset$ and $x_0\geqslant0$, $\upzeta^\tau_{-n}\simeq\uplambda^\tau_{-n}$, in the sense that the difference between the two only contains the smooth propagator $(\partial_0-\Delta)G_0$. In other words, neglecting the smooth noise $(\partial_0-\Delta)G_0\xi$, like $(T_{-n})$ the effective force $(F_{-n})$ has no null degree component, and its degree one components with no vertex of type $b$ agree with those of $(T_{-n})$.

Again, we aim to carry out stochastic estimates on cumulants of the force coefficients $(\upzeta^\tau_{-n})$. Thus, for every $n\geqslant 0$ and every forest $\bdtau=(\tau_1,\dots,\tau_p)$ of trees $\tau_i\in\mfT_{o\geqslant1}$, we write 
\begin{equs}
    \Kappa_{-n}^{F,\bdtau} \eqdef \kappa_p\big((\upzeta_{-n}^{\tau_i})_{i\in [p]}\big)\,.
\end{equs}

Again, we substitute to the cumulants some scalar amplitudes indexed by graphs, whose expression we need to derive. It turns out that the only differences in going from the translated force to the effective force are the presence of vertices of type $b$ and the fact that all the propagators $\Gamma_{-i}$ corresponding to edges in $E^\for_G$ and $E^\ihc_G$ are replaced by $\Gamma_{-i}^+$ (since the smooth driving noise $\sqrt2(\partial_0-\Delta)G_0\xi$ was replaced with $\1_{\geqslant0}\sqrt2(\partial_0-\Delta)G_0\xi$). Importantly, the propagators in $E_G^\hhc$ and $E_G^\lhc$ \textbf{are not modified}, since thanks to our translation of the noise the covariance of the noise is insensitive to the addition of the indicator of positive times, which only applies to the coupling and mass vertices. It is precisely this mechanism which will allow us to construct the effective force without any new renormalisation. Indeed, in terms of power counting, the difference between the mass terms of the effective force and the translated force is marginal. Fortunately, because the mass term of size one (the tadpole) is still stationary, the flow of this difference is of order $g_{-n}/n$, and we will thus be able to show that like the wave-function (and the covariance of the noise) this new marginal direction can be constructed forward in scale and decays like $1/n$.

We implement the necessary modifications in the following definition.

\begin{definition}
    We denote by $\mcG_F$ the set of all $\Phi^4$-graphs associated to cumulants of effective force coefficients, so $\mcG_F$ is defined like $\mcG_T$, including edges in $E_G^\hc$, but also vertices in $V^b_G$ (that is to say that we no longer enforce that the forest $\bdtau$ $G$ is built from satisfies $V^b_{\bdtau}=\emptyset$). Moreover, vertices $v\in V^b_G$ must satisfy that their unique descendant $v'$ is either an external field vertex $v'\in V^f_G$ or a vertex $v'\in V^l_G$.\footnote{This is because the propagator for the effective force is $\Gamma^+_{-i}$ and $\delta_0\Gamma^+_{-i}f=0$ since the heat kernel is non-anticipative. On the other hand, thanks to the translation, the lollipops remain stationary, so the descendant of the vertex $v\in V^b_G$ can be a half-covariance.}

    As usual, we denote by $I\in \llbracket n,n_{\max}-1\rrbracket^{|E_G^\for|+| E_G^{\hhc}|+|E_G^{\ihc}|}$ a Hepp sector over $G$ and by convention we complete $I$ to $E_G$ setting $i_e=n$ for the external edges and $i_e=n-1$ for the edges in $E_G^{\lhc}$, and $i_e=0$ for the edges $e_S\in e\in E_G^\ihc$. However, for graphs $G\in\mcG_F$, we use a different extension of the notation from Definition~\ref{def:lambdaofe}. First, for the definition of the vertex amplitudes, we redefine
\begin{equs}
    i_v\eqdef
    (n-1)\vee\max_{e\in E_G^\inte :e_\pm=v}i_e \,,
\end{equs}
so as to avoid that the scales of the low covariances interfere with the choices of scales of the couplings.

Then, for every pair $(G,I)$ contributing to a given amplitude $\Kappa^{F,G}_{-n}$ with $N^6\leqslant n\leqslant n_{\max}$ we introduce the new edge amplitude
    \begin{equs}
        \Lambda_{I,e}^{F}\eqdef \begin{cases}
            \Gamma^+_{-i_e}\;&\text{for} \;\;\;e\in E^\for_G\,,\\
             \Gamma_{-i_e}\;&\text{for} \;\;\;e\in E_G^\hhc\,,\\
           \Gamma^+_{-i_e}\;&\text{for} \;\;\; e_\Gamma\in e\in E^{\ihc}_G\,,\\(\partial_0-\Delta)G_0   \;&\text{for} \;\;\; e_S\in e\in E^{\ihc}_G\,,\\
         G_{-n}-G_0 \;&\text{for} \;\;\; e\in E^{\lhc}_G\,,\\
            \delta \;&\text{for}\;\;\; e\in E^\ext_G\,.
        \end{cases}
    \end{equs} 
    and the new vertex amplitude 
       \begin{equs}
       A^F_{I,v}\eqdef \begin{cases}
            g_{-i_v-1}\;&\text{for}\;v\in V_G^g\,,\\ r_{-i_v-1}+z_{-i_v-1}\cdot\partial^2\;&\text{for}\;v\in V_G^{r,z}\,,\\
         \delta_0b_{-i_v-1}\;&\text{for}\;v\in V_G^b\,,
         \\
            1\;&\text{for}\;v\in V_G^l
                  \,.
        \end{cases}
    \end{equs}
For the boundary value mass vertex, the Dirac operator $\delta_0$ acts on the unique descendant of $v\in V_G^b$.

    With this notation at hand, as in the previous cases, we introduce a naive amplitude:
    \begin{equs}\label{eq:naiveamplitudeF}
  \mathrm{N}^{F,G}_{I}\big((z_v)_{v\in V_G}\big)\eqdef  3^{-|V_G^g|}2^{|V_G^g|+(p_G-m_G)/2} \prod_{i=1}^{p_G} 
  \1_{\geqslant0}(x_i)
  \prod_{v\in V_G^\inte}  A^F_{I,v}  \prod_{e\in E_G} \Lambda^{F}_{I,e}(z_e) \,.
\end{equs}
Observe that the naive amplitude $\mathrm{N}^{F,G}_{I}$ is similar to its translation invariant counterpart $\mathrm{N}^{T,G}_{I}$, except for the fact that the forest kernels are now localised after the null time hyperplane. This is why, in the sequel, we will think of $\mathrm{N}^{F,G}_{I}$ as being close to 
\begin{equs}
    \rmN^{T,+,G}_{I}\big((z_v)_{v\in V_G}\big)&\eqdef \1_{\geqslant0}(x_1)\rmN^{T,G}_{I}\big((z_v)_{v\in V_G}\big)\,.
\end{equs}
Indeed, whenever $G$ satisfies $V_G^b=\emptyset$, by a telescoping argument, the remainder term 
    \begin{equs}
          \rmN^{R,G}_{I}\big((z_v)_{v\in V_G}\big)&\eqdef
          \rmN^{F,G}_{I}\big((z_v)_{v\in V_G}\big)- \rmN^{T,+,G}_{I}\big((z_v)_{v\in V_G}\big)
    \end{equs}
    now contains at least one occurrence of $\Gamma_{-i}^{+-}$, and thus has good decay properties away from the null time hyperplane. If $V_G^b$ is nonempty, we assimilate $\rmN^{R,G}_{I}$ and $\rmN^{F,G}_{I}$.

    This will motivate the new topology from Definition~\ref{def:normF}.
\end{definition}

Before we turn to the renormalisation of the effective force, let us point out a nice property of the amplitude $ \rmN^{R,G}_{I}$, and more precisely of the kernels $\Gamma_{-n}^{+-}$.
\begin{lemma}
  For $n\geqslant0$, set
    \begin{equs}
      w_{t,-n}(x)\eqdef  (1+L^{6n}|x_0|^3)\,.
    \end{equs}
    Then, we have 
    \begin{equs}\label{eq:estimateheatplusminus}
        \|w_{t,-n}w_{-n} \Gamma^{+-}_{-n} \|_{L^\infty_yL^p_x} \vee \|w_{t,-n}w_{-n} \Gamma^{+-}_{-n} \|_{L^\infty_xL^p_y}\lesssim L^{n(4-6/p)}\,.
    \end{equs}
\end{lemma}
\begin{proof}
    This stems from the exponential decay of $\Gamma^{+-}_{-n}$ away from the null time hyperplane. Indeed, since $x_0\geqslant0$ and $y_0\leqslant0$, $|x_0|\leqslant |x_0-y_0|$ so $w_{t,-n}(x)\lesssim w_{-n}(x,y)$, which can now be controlled since $\Gamma_{-n}$ has exponential decay at scale $L^{-n}$.
\end{proof}

\begin{definition}
 We turn to defining a localisation procedure for functions depending on time only. For any function $\upxi(t)$ of one time variable $t$, we define 
    \begin{equs}
  \L_{x_0}^0(\upxi)(t)
  \eqdef{}&\I_{x_0}^0(\upxi)
  \delta(t) \, ,\quad   \I_{x_0}^0(\upxi)\eqdef \int_{\R}
    \upxi(z)\rmd z  \,,
\end{equs}
and we set $\R_{x_0}\eqdef 1- \L^0_{x_0}$. We have the representation
\begin{equs}\label{eq:Taylorremx_0}
    \R_{x_0}(\upxi)(t)=-2\int^{1}_0 \tau \partial_{t} \CB S_{x_0,\tau}\big(\BF T\upxi\big)(t)\rmd \tau
\end{equs}
where $\BF T(t)=t$ and $\CB S_{x_0,\tau}\upxi(t)\eqdef \tau^{-2}\upxi(\tau^{-2}t)$.

For functions $\upxi^1$ of $(x,y)\in(\R\times\T^4)^2$, we also write 
\begin{equs} \R_{x_0,1}\upxi^1(x,y)\eqdef (1-\L_{x_0}^0\L_{1}^{0})\upxi^1\end{equs}
to denote the Taylor remainder in both $y-x$ and $x_0$.

 Next, we introduce a new extraction procedure $\R^F_G$ for $G\in \mcG_F$ defined as follows:
\begin{enumerate}
    \item If $G$ corresponds to a relevant expectation ($p_G=m_G=1$), set
    \begin{equs}
        \R^F_G(\rmN^{F,G}_{I})(x,y)&\eqdef  \rmN^{F,G}_{I} (x,y)-\L^{\leqslant2}_1(\rmN^{T,+,G}_{I})(x,y)- \L_{x_0}^0\L_1^0(\rmN^{R,G}_{I})(x,y)\\
        &=
        \R_1(\rmN^{T,+,G}_{I}) (x,y)+
        \R_{x_0,1}(\rmN^{R,G}_{I})(x,y)\,.
    \end{equs}
  
      \item If $G$ corresponds to a marginal expectation ($p_G=1$ and $m_G=3$), set
    \begin{equs}
        \R^F_G(\rmN^{F,G}_{I})(x,y_{1:3})&\eqdef  \rmN^{F,G}_{I} (x,y_{1:3})-\L^{0}_3(\rmN^{T,+,G}_{I})(x,y_{1:3})\\
 &= \R_3(\rmN^{T,+,G}_{I}) (x,y_{1:3})+
      \rmN^{R,G}_{I}(x,y_{1:3})
        \,.
    \end{equs}

    \item $\R^F_G=\Id$ otherwise. Note that in this last case, if $G$ corresponds to a marginal covariance ($p_G=2$ and $m_G=0$) with bridge, then
    \begin{equs}
        \R^F_G(\rmN^{F,G}_{I})(x_1,x_2)&=  \rmN^{F,G}_{I}(x_1,x_2)
 = \R_{0,0}(\rmN^{T,+,G}_{I}) (x_1,x_2)+
      \rmN^{R,G}_{I}(x_1,x_2)
        \,.
    \end{equs}
\end{enumerate}

    Then, again, the amplitude $\Kappa^{F,G}_{-n}$ of a $\Phi^4$-graph is given as a sum over Hepp sectors 
     \begin{equs}
         \Kappa^{F,G}_{-n}\big((z_v)_{v\in V^\ext_G}\big)&=\sum_{I\in\llbracket n,n_{\max}-1\rrbracket^{|E_G^\for|+| E_G^{\hhc}|+|E_G^{\ihc}|}}\Kappa^{F,G}_{I}\big((z_v)_{v\in V^\ext_G}\big)\,,
    \end{equs}
    where the Hepp sector amplitude $\Kappa^{F,G}_I$ is given by 
    \begin{equs}
        \Kappa^{F,G}_{I}\big((z_v)_{v\in V^\ext_G}\big)\eqdef \prod_{v\in V_G^\inte}\int_{\R\times\T^4}\rmd z_v \,\R^F_{\CB D_{G,I}}(\rmN^{F,G}_I) \big((z_v)_{v\in V_G}\big)\,,
    \end{equs}
    the naive amplitude $\rmN^{F,G}_I$ being given in \eqref{eq:naiveamplitudeF}.

Above, the forest $\CB D_{G,I}$ remains the forest of those graphs which are high at scale at least $-n$, and $\R^F_{\CB D_{G,I}}$ is a composition of all the $\R^F_{\gamma_i}$ where $\gamma_i$ is an ordered enumeration of $\CB D_{G,I}$. The only different with the stationary case is that, in order to determine $\CB D_{G,I}$ at scale $-n$, we leave the low half-covariances and the smooth edges $e_S$ external. Therefore, we do not perform any extraction when some low half-covariance or some low smooth forcing is inserted.

Finally, as we did for the naive amplitudes, we split $\Kappa^{F,G}_{I}$ into two parts writing
\begin{equs}
      \Kappa^{F,G}_{I}\eqdef   \Kappa^{T,+,G}_{I}+  \Kappa^{R,G}_{I}\,,
\end{equs}
the former being the indicator of positive times multiplied by $\Kappa^{T,G}_{I}$, and the latter being the difference of the two. If $G$ does not have any low or intermediate half-covariance (which is going to be the case of all the high subgraphs) we have $\Kappa^{T,G}_I=\Kappa^{S,G}_I$, so we will split the graph amplitude as
\begin{equs}
      \Kappa^{F,G}_{I}\eqdef   \Kappa^{S,+,G}_{I}+  \Kappa^{R,G}_{I}\,,
\end{equs}
where again $ \Kappa^{S,+,G}_{I}\eqdef \1_{\geqslant0}(x_1) \Kappa^{S,G}_{I}$. Recall that, in the case where $V^b_G\neq\emptyset$, then $\Kappa^{T,G}_I=\Kappa^{T,+,G}_I=\Kappa^{S,+,G}_I=0$, and $\Kappa^{R,G}_I=\Kappa^{F,G}_I$.
  \end{definition}

\begin{definition}\label{def:normF}
    Keeping this idea that $  \Kappa^{R,G}_{I}$ contains at least one kernel with exponential decay away from the null time hyperplane in mind, we introduce a new topology designed to control the integral of the naive amplitude $\rmN^{R,G}_{I}$ for $G\in\mcG_F(\bdtau)$, setting 
    \begin{equs}
        \nnorm{\Kappa^{R,G}_{I}}_{R,-n}\eqdef  \max_{z_v:v\in V_G^\ext } \| w_{t,-n} (x_1) w^{\bdtau}_{-n}  K_{-n}^{\bdtau}\Kappa^{R,G}_I\|_{L^\infty_{z_v} L^1_{\hat z_v}}\,.    \end{equs}
Then, for every amplitude $\Kappa^{F,G}_{I}$ without low propagators of types $G_{-n}-G_0$ or $(\partial_0-\Delta)G_0$ which can be split as 
\begin{equs}
    \Kappa^{F,G}_{I}\big((z_v)_{v\in V^\ext_G}\big)=\Kappa^{S,+,G}_{I}\big((z_v)_{v\in V^\ext_G}\big)+\Kappa^{R,G}_{I}\big((z_v)_{v\in V^\ext_G}\big)\,,\quad \Kappa^{S,+,G}_{I}\big((z_v)_{v\in V^\ext_G}\big)=\1_{\geqslant0}(x_1)\Kappa^{S,G}_{I}\big((z_v)_{v\in V^\ext_G}\big)\,,
\end{equs}
we introduce the topologies
\begin{equs}
     \nnorm{\Kappa^{F,G}_{I}}_{F,-n} \eqdef
       \nnorm{\Kappa^{S,G}_{I}}_{S,-n} +  \nnorm{\Kappa^{R,G}_{I}}_{R,-n} \,.
\end{equs}
and 
  \begin{equs}\label{eq:deffnorm1}
            \nnorm{\Kappa^{F,G}_I}_{1,-n} \eqdef \max_z \|   w^{\bdtau}_{-n}  K_{-n}^{\bdtau}\Kappa^{F,G}_I\|_{L^\infty_{z} L^1_{\hat z} }\,.
        \end{equs}
\end{definition}

The norm $\nnorm{\bigcdot}_{F,-n}$ controls the usual topology $ \nnorm{\bigcdot}_{1,-n}$.
\begin{lemma}
   We have 
\begin{equs}
    \nnorm{\Kappa^{F,G}_{I}}_{1,-n}  \leqslant  C^{|G|}\nnorm{\Kappa^{F,G}_{I}}_{F,-n} \,.
\end{equs}
\end{lemma}
\begin{proof}
    This is a direct consequence of the fact that the weight $w_{t,-n}$ is greater than one, and that the indicator function is smaller than $1$.
\end{proof}
The interest of the new topology lies in the fact that it makes Taylor remainders contracting under the change of scale.
  \begin{lemma}\label{lem:taylorremainderintime}

    In this lemma, all the graphs are free of low propagators of types $G_{-n}-G_0$ or $(\partial_0-\Delta)G_0$. Uniformly in $0\leqslant e\leqslant i $, if $G$ corresponds to a relevant expectation ($p_G=1$ and $m_G=1$), we have
    \begin{equs}\label{eq:locmassintime}
          \nnorm{\R_1(\Kappa^{S,G}_{I})}_{S,-e} +  \nnorm{\R_{x_0,1}(\Kappa^{R,G}_{I})}_{R,-e}  \lesssim L^{-4(i-e)}  \Big(    \nnorm{\Kappa^{S,G}_{I}}_{S,-i} +  \nnorm{\Kappa^{R,G}_{I}}_{R,-i} \Big)\,,\quad
    \end{equs}
     if $G$ corresponds to a marginal expectation ($p_G=1$ and $m_G=3$), we have
  \begin{equs}\label{eq:locmassintimemarginal}
          \nnorm{\R_3(\Kappa^{S,G}_{I})}_{S,-e} +  \nnorm{\Kappa^{R,G}_{I}}_{R,-e}  \lesssim L^{-2(i-e)}  \Big(    \nnorm{\Kappa^{S,G}_{I}}_{S,-i} +  \nnorm{\Kappa^{R,G}_{I}}_{R,-i} \Big)
    \end{equs}
    and, if $G$ corresponds to a marginal covariance with bridge ($p_G=2$ and $m_G=0$), we have
  \begin{equs}\label{eq:locmassintimemarginalcovbridge}
       \|w_{-e}\widetilde K^2_{-e}\big({\R_{0,0}(\Kappa^{S,G}_{I})}\big)\|_{L^\infty L^1} +  \nnorm{\Kappa^{R,G}_{I}}_{R,-e}  \lesssim L^{-2(i-e)}  \Big(      \|w_{-i}\widetilde K_{-i}^{2}\big({\Kappa^{S,G}_{I}}\big)\|_{L^\infty L^1}  +  \nnorm{\Kappa^{R,G}_{I}}_{R,-i} \Big)\,.\qquad
    \end{equs}
\end{lemma}
\begin{proof}
The estimates on the Taylor remainders of $\Kappa_I^{S,G}$ directly stem from Lemma~\ref{lem:taylorremainder}.

We thus focus on the estimates on the remainder part. Before we take into account the gain coming from the Taylor remainder operation, let us already show why we gain $L^{-2(i-e)}$ when going from $\nnorm{\bigcdot}_{R,-i}$ to $\nnorm{\bigcdot}_{R,-e}$. We start from 
\begin{equs}
    K_{-e}^{\otimes (m+1)}\upxi^m = K_{-e}^{\otimes (m+1)}K_{-i}^{\otimes (m+1)}\upxi^m+
     K_{-e}^{\otimes (m+1)}\big((K_{-i}^{-1})^{\otimes (m+1)}-\Id\big)K_{-i}^{\otimes (m+1)}\upxi^m\,.
\end{equs}
As usual, in the second term the kernel $ K_{-e}^{\otimes (m+1)}\big((K_{-i}^{-1})^{\otimes (m+1)}-\Id\big)$ already has operator norm bounded by $L^{-4(i-e)}$, which is sufficient, so we focus on the first contribution. We can add the weights, commute them with $K_{-e}^{\otimes(m+1)}$ and eliminate it, using it to create an ${L^\infty_{\tt x} L^1_{x_0} L^1_y}$-norm, which costs $L^{2e}$. This contribution becomes
\begin{equs}
  w_{t,-e} w_{-e}  K_{-i}^{\otimes (m+1)}\upxi^m = \big(1+L^{-6(i-e)}(w_{t,-i}-1)\big)\big(1+L^{-20(i-e)}(w_{-i}-1)\big)K_{-i}^{\otimes (m+1)}\upxi^m\,.
\end{equs} 
Again, aside from the contribution with one, we directly have a good factor $L^{-4(i-e)}$ so again we focus on the worst contribution $K_{-i}^{\otimes (m+1)}\upxi^m$. We can now bound
\begin{equs}
    L^{2e} \| K^{\otimes (m+1)}_{-i}\upxi^m \|_{L^\infty_{\tt x} L^1_{x_0} L^1_y}&\lesssim L^{2e} \| w_{t,-i}^{-1}\|_{L^1} \| w_{t,-i} w_{-i}K^{\otimes (m+1)}_{-i}\upxi^m \|_{L^\infty_x L^1_y}\\
    &\lesssim L^{-2(i-e)}\| w_{t,-i} w_{-i}K^{\otimes (m+1)}_{-i}\upxi^m \|_{L^\infty_x L^1_y}\,.
\end{equs}
In the last inequality, we used the fact that $(1+|x_0|^3)^{-1}$ is integrable, which implies that  $\| w_{t,-i}^{-1}\|_{L^1}\lesssim L^{-2i}$.

To conclude the proof, we need to show how to gain another power of $L^{-2(i-e)}$ when a Taylor remainder of order two is present. We already know from Lemma~\ref{lem:taylorremainder} how to gain two degrees of power counting from the presence of $\R_{x_0,1}$. As usual, we decompose it as
\begin{equs}
    \R_{x_0,1}(\upxi^1)&=-\L_{x_0}^{0}\L_1^{0}\big((1-K^{{\otimes 2}}_{-i} )\upxi^1\big) +(1-K^{\otimes 2}_{-i}) \upxi^1 +\big((1-(w_{t,-e}w_{-e})^{-1})K_{-i}^{\otimes2} \upxi^1\big)\\&\quad-\L_{x_0}^{0}\L_1^{0}\big((1-(w_{t,-e}w_{-e})^{-1})K^{\otimes 2}_{-i} \upxi^1\big) +\R_{x_0,1}\big((w_{t,-e}w_{-e})^{-1}K^{\otimes2}_{-i} \upxi^1\big)\,.
\end{equs}
As usual, the contributions containing $(1-K_{-i}^{\otimes2})$ or $(1-(w_{t,-e}w_{-e})^{-1})$ directly give a good factor $L^{-4(i-e)}$, so we can focus on the least convergent contribution, which is the last one. Applying the Taylor remainder of order two to the regularising kernel $K_{-e}$ and taking its $L^\infty$-norm in time, we obtain
\begin{equs}
    \|w_{t,-e}w_{-e} K_{-e}^{\otimes 2}\big(\R_{x_0,1}\big((w_{t,-e}w_{-e})^{-1}K^{\otimes2}_{-i} \upxi^1\big)\big) \|_{L^\infty_x L^1_y}
    &\lesssim L^{4e}
     \| (|x_0|+|y-x|^2) K^{\otimes2}_{-i} \upxi^1 \|_{L^\infty_{\tt x} L^1_{x_0}  L^1_y}\\
     &\lesssim L^{4e-2i}
     \| w_{t,-i}^{1/3} w_{-i}K^{\otimes2}_{-i} \upxi^1 \|_{L^\infty_{\tt x} L^1_{x_0}  L^1_y}\\
     &\lesssim L^{4e-2i} \|w_{t,-i}^{-2/3}  \|_{L^1}
     \| w_{t,-i}w_{-i} K^{\otimes2}_{-i} \upxi^1 \|_{L^\infty_x  L^1_y}
\\
     &\lesssim L^{-4(i-e)}\| w_{t,-i}w_{-i} K^{\otimes2}_{-i} \upxi^1 \|_{L^\infty_x  L^1_y}\,,
\end{equs}
where again we used that $(1+|x_0|^2)^{-1}$ is integrable, so that $\| w_{t,-i}^{-2/3}\|_{L^1}\lesssim L^{-2i}$.

This finishes the proof.
\end{proof}

We are now ready to state our upper bounds on the graph amplitudes associated to the cumulants of the effective force coefficients. Since they involve the new coupling $b_{-n}$, we must adapt the notation, introducing a larger norm on the couplings
\begin{definition}\label{def:topologycouplingswithb}
  Fix a scale $N^6\leqslant n \leqslant n_{\max}$. We denote by 
  \begin{equs}
      \|  (g_{-n},r_{-n},z_{-n},b_{-n}) \|_{-n}  \eqdef \big(Nn|g_{-n}|\big)\vee\big( N^{-1}n|\bar r_{-n}|\big)\vee \big(N^{-1}n|z_{-n}|\big)\vee  \big(N^{-3}n|b_{-n}|\big) \,.
  \end{equs}
  We also set 
  \begin{equs}
        \nnorm{  (g_{\bigcdot},r_{\bigcdot},z_{\bigcdot},b_{\bigcdot}) } \eqdef \sup_{N^6\leqslant n \leqslant n_{\max}}  \|  (g_{-n},r_{-n},z_{-n},b_{-n}) \|_{-n} \,.
  \end{equs}
\end{definition}

We are now ready to give our estimates on the graph amplitudes and the counterterms. They are analogous to those given in Proposition~\ref{prop:cumulantsaftersummingheppsectors} in the stationary case.
\begin{proposition}\label{prop:boundcumulF}
   Fix $N^6\leqslant n \leqslant n_{\max}$. For every $\Phi^4$-graph $G\in\mcG_F$, it holds
   \begin{equs}
\label{eq:estimateheppsectorFinfty}
   \nnorm{\Kappa^{F,G}_{-n}}_{\infty,-n} &\leqslant
         N^{-|V_G^{g}|+|V^{r,z}_G|+3|V^{b}_G|} C^{|G|}\nnorm{  (g_{\bigcdot},r_{\bigcdot},z_{\bigcdot},b_{\bigcdot}) }{}^{|G|} L^{(3p_G-m_G) n}  n^{-|G|+\ell(G)} 
         \,.
    \end{equs}

Moreover, for every relevant expectation graph $G$ (so $p_G=m_G=1$) with $E_G^\lhc=E_G^\ihc=\emptyset$ and for $N^6<n\leqslant n_{\max}$, we have the following estimate on the boundary value mass counterterm:
    \begin{equs}\label{eq:finalestimateCtb}
    |  \I_{x_0}^0\I_1^0\R_{x_0,1}^{-1}\big(\Kappa^{R,G}_{-n+1}-\Kappa^{R,G}_{-n}\big) |&\leqslant  N^{-|V_G^{g}|+|V^{r,z}_G|+3|V^{b}_G|} C^{|G|}\nnorm{  (g_{\bigcdot},r_{\bigcdot},z_{\bigcdot},b_{\bigcdot}) }{}^{|G|}  n^{-|G|+\ell(G)}  \,.
    \end{equs}
   
\end{proposition}
\begin{remark}
    The consequence of the above is that, provided the couplings $(r_{\bigcdot},g_{\bigcdot},z_{\bigcdot})$ can be defined with the correct renormalisation and $b_{\bigcdot}$ can be defined \textit{without any additional renormalisation}, we were able to make sense of the force $F$ without any additional renormalisation with respect to the stationary force $S$. In particular, this implies that we do have the desired expression \eqref{eq:ansatzforcenmax} for the bare force.
\end{remark}
\begin{proof}
Again, the proof follows the same five steps as the construction of Section~\ref{sec:statiocumul} we did in order to estimate the cumulants of the stationary force:
    \begin{enumerate}
        \item The naive estimate for those graphs without dangerous subgraphs using the algorithm of Kruskal, see Lemma~\ref{lem:kruskal};
        \item A lemma allowing us to glue the maximal dangerous subamplitudes to the rest of the amplitude, see Lemma~\ref{lem:gluequotient};
        \item The gain coming from Taylor remainder, see Lemma~\ref{lem:taylorremainder};
        \item The induction on the nodes of the forest of all dangerous subgraphs, see Lemma~\ref{lem:inductiononhighgraphs};
        \item The sum over the Hepp sectors, see Lemma~\ref{lem:sumoverheppwithfixedminimum}.
    \end{enumerate}

The gluing follows in the same way. We have already proved Lemma~\ref{lem:taylorremainderintime}, which is a suitable replacement for Lemma~\ref{lem:taylorremainder}, provided we slightly modify the induction hypothesis and assume that for all dangerous high subgraphs, it holds 
\begin{equs}
    \begin{aligned}
        \label{eq:inductionhypoF}\nnorm{\Kappa^{F,\delta}_{I_{\delta}}}_{F,-e_{\delta}} &\leqslant  N^{-|V_\delta^{g}|+|V^{r,z}_\delta|+3|V^{b}_\delta|} C^{|\delta|} L^{-\omega_{\delta} e_{\delta}} 
        L^{-\varrho_{\delta} (i_{\delta}-e_{\delta})} 
        \nnorm{(g_{\bigcdot},r_{\bigcdot},z_{\bigcdot},b_{\bigcdot}) }^{|\delta|}
\\&\quad\times\prod_{v\in V_{\delta}^{g,r,z,b}} i_v^{-1} \prod_{\eta \in \mathring{\CB H}_{\delta,I_{\delta}}} L^{-\varrho_\eta(i_\eta-e_\eta)}  
  \end{aligned}
    \end{equs}
and, for the legged marginal expectations and the marginal covariances with bridges, we have the analogous statement adding to the norm a weight probing the decay between $x_1$ and $x_2$.

Under this hypothesis and thanks to Lemma~\ref{lem:taylorremainderintime}, the induction propagates. Finally, the sum over the Hepp sectors also works as in the stationary case.

 We are thus left with initialising the induction. First, note that with the overall graph itself, we still have to take into account the low covariances. This is done exactly as in Section~\ref{sec:transcumul}. Then, note that $\Kappa^{S,\delta}_{I_{\delta}}$ is already controlled thanks to our construction of the cumulants of the stationary force coefficients, so all we have to do is estimate the amplitude $\Kappa^{R,\delta}_{I_{\delta}}$ in the case where it does not have any dangerous subgraph. The only difference between the topology for the subamplitude $\Kappa^{R,\delta}_{I_{\delta}}$ and the topology in the translation invariant case is the presence of the weight $w_{t,-e_\delta}$. However, we know that $\Kappa^{R,\delta}_{I_{\delta}}$ can absorb this growth. Indeed, either $\Kappa^{R,\delta}_{I_{\delta}}$ contains at least one vertex of type $b$ and can therefore absorb the weight $w_{t,-e_\delta}$ (after pushing it up to this vertex using a telescoping argument, and the general exponential decay of the other kernels) or, by a telescoping argument, $\Kappa^{R,\delta}_{I_{\delta}}$ contains at least one occurrence of $\Gamma_{-i}^{+-}$ for $i\geqslant e_\delta$ which, in view of \eqref{eq:estimateheatplusminus}, can absorb the weight $w_{t,-e_\delta}$ (after pushing it up to this kernel using a telescoping argument, and the general exponential decay of the other kernels). Pay attention to the fact that here we really need to use $\Gamma_{-i}^{+-}$ and we could not place the indicator functions on the subamplitudes in order to replace it by $\Gamma_{-i}$. This is fine, since we are dealing with the initialisation of the recursion, so the graph we are interested in is a leaf of the forest of all dangerous graphs, so we do not need its regularising properties, since it does not have any dangerous descendant. 

To conclude the proof, let us briefly discuss the role of the boundary value mass in the Kruskal algorithm. Recall that, for the mass and the wave-function, each mass insertion of the vertex $v\in V_\delta^{r,z}$ costs $L^{2i_v}$. Although $b$ is marginal by assumption, its insertions also cost $L^{2i_v}$. Indeed, the kernel associated to the unique descendant of the vertex must be controlled with an $L^\infty$-norm in time, which is responsible for the additional loss of two degrees of power counting (recall that the scale of this descendant is lower or equal to $i_v$). Therefore, the counterterm $b_{-i_v-1}$ gives the exact same contribution as a mass or wave-function counterterm, which allows us to recover the superficial degree of convergence.

We finish the proof with a comment regarding the smoothness of the kernel $\Gamma_{-i}^+$. Of course, this kernel is always smooth on the right-hand side. Regarding the left-hand side, on the other hand, we always view the indicator function as being part of the amplitude which is the descendant of $\Gamma_{-i}$, so we do not lose its smoothness. In other words, we use
\begin{equs}
    \Gamma_{-i}^+(f)=\Gamma_{-i}(\1_{\geqslant0}f)= K_{-i}^{-1}\Gamma_{-i}\big(K_{-i}(\1_{\geqslant0}f)\big)\,,
\end{equs}
and it is really $\1_{\geqslant0}f$ which is a new kind of amplitude, and $\Gamma_{-i}$ remains the usual kernel smooth at scale $-i$.

Finally the boundary value counterterms are controlled in the same way and, in view of the topology on $\Kappa_I^{R,G}$, we do obtain a gain of $L^{-2n}$ coming from the time integration since $w^{-1}_{t,-n}$ is integrable. Since, in \eqref{eq:finalestimateCtb}, $E_G^\lhc=E_G^\ihc=\emptyset$, the sectors with $\min I\geqslant n$ are the same in both amplitudes and cancel, and we are thus left with $\min I=n-1$.

\end{proof}

\section{Construction of the effective cumulants and couplings}\label{sec:3}

In Section~\ref{sec:sectiononcumulants}, we studied the graph amplitudes $\Kappa_{-n}^{S,G}$ and $\Kappa_{-n}^{F,G}$: Proposition~\ref{prop:cumulantsaftersummingheppsectors} gives the estimates in the stationary case, and the estimates of Proposition~\ref{prop:boundcumulF} in the nonstationary case. However, we have not yet connected those graph amplitudes to the actual cumulants and couplings we are interested in. Doing so is the purpose of the present section, and the precise relation between the graph amplitudes and the cumulants will be given in Proposition~\ref{prop:bestrepreesntation}, which is the main result of the section. It allows us to express the cumulants as sums indexed by decorated graphs. The combinatorics of those decorated graphs is studied in Section~\ref{sec:combinatorics}. We use the representation of the cumulants and our combinatorial estimates to construct the trajectory of effective couplings in Section~\ref{sec:constructioncouplings}.

\subsection{From graph amplitudes to cumulants}\label{sec:fromgraphtocumul}

This section is devoted to establishing the relation between cumulants and graph amplitudes. Recall that, since we are interested in a vector valued equation, the force coefficients $(\upzeta^\tau_{-n})$ are multilinear operators $(\R^N)^{m_\tau}\rightarrow \R^N$. We thus need to introduce a topology controlling them as operators. Interestingly, it turns out that we will be able to use the same topology for their cumulants. 
\begin{definition}
    \label{def:operatornorm}
    We equip the multilinear operators $\upxi^m:(\R^N)^{m}\rightarrow \R^N$ with the operator norm
    \begin{equs}
        |\upxi^m|_\op \eqdef\sup_{\substack{u_0,\dots,u_m\\
        |u_i|_{\ell^2}=1}} |\langle u_0, \upxi^m(u_1,\dots,u_m)\rangle|\,.
    \end{equs}
Keeping in mind the case of cumulants of $(\upzeta^\tau,\dots,\upzeta^\tau)$, we extend this definition to operators $\Kappa^{mp}:(\R^N)^{mp}\rightarrow (\R^N)^p$, taking the supremum over all pairings with all collections of unit vectors $(u^i_{j})^{1\leqslant i\leqslant p}_{0\leqslant j\leqslant m}$.
\end{definition}

On top of finally giving the relation between the cumulants and the graph amplitudes, the aim of the present section is to show that it is possible to bound the following norm of the cumulants 
\begin{equs}
        \Big\| w_{-n}^{{\tau^p}}| (K_{-n}^{{\tau^p}})^2\kappa_p(\upzeta_{-n}^\tau,\dots,\upzeta_{-n}^\tau)\big((z_v)_{v\in V_G^\ext}\big) |_{\op}\Big\|_{L^\infty_x L^1_y}
    \end{equs}
in terms of some graph amplitude. This will be achieved in Corollary~\ref{coro:upperboundcumul}, see \eqref{eq:upperboundcumultographs}.

Before we state the upper bound, we must first focus on establishing the algebraic relationship between cumulants and graph amplitudes. Since the force coefficients are multilinear operators $(\R^N)^{m_\tau}\rightarrow \R^N$, we need to think about the cumulants of a multilinear-operator-valued random field. This imposes us to generalise the graphical representation we developed when pretending that we were in the scalar case and design a graph expansion for $\kappa_p(\upzeta_{-n}^\tau,\dots,\upzeta_{-n}^\tau)$. The differences between the scalar case and the multilinear operator case come from the fact that quartic vertices correspond to the interaction $|u|^2u$, and can thus give rise to three possible patterns of identifications of indices:
\begin{equs}\label{eq:alldeltas}
    \delta_{a_0,a_1}\delta_{a_2,a_3}\,,\quad   \delta_{a_0,a_2}\delta_{a_1,a_3}\quad\text{or}  \quad\delta_{a_0,a_3}\delta_{a_1,a_2}\,.
\quad\end{equs}
When performing a diagrammatic expansion, we must therefore sum over all possible choices (this of course only comes with a mild combinatorial cost $3^{|V^g_G|}$). We introduce below some notation.
\begin{definition}
    We denote by $\mcG_S^\rmd(\bdtau)$ the set of all decorated graphs $G^\mfd=(G,\mfd)$ where $G\in\mcG_S(\bdtau)$ and $\mfd: V_G^g\rightarrow [3]$. We also introduce $\mcG_F^\rmd(\bdtau)$ in an analogous way.

    For any graph $G^\mfd\in\mcG_S^\rmd(\bdtau)$, we define a pattern of contraction of indices alongside the edges of $G$ choosing for every quartic vertex $v$ the first contraction of \eqref{eq:alldeltas} if $\mfd(v)=1$, the second if $\mfd(v)=2$ and the third if it is equal to 3. For this pattern of contraction, we denote by $f({G^\mfd})$ the number of closed lines of identification of indices and by $\Delta_{\partial G^\mfd}$ the tensor connecting two external indices which are identified by the pattern of contractions. $\Delta_{\partial G^\mfd}$ is therefore a product of Kronecker symbols.
\end{definition}

Since all lines of identification of indices running alongside the edges of the graph $G^\mfd$ are either open and connect two external indices or closed and yield a factor $N$, we have finally proved the relation between the graph amplitudes and the actual cumulants. We state this result as a lemma.
\begin{lemma}
    For every $\tau\in\mfT_{o\geqslant1}$, denoting by $\tau^p$ the forest with $p$ copies of $\tau$, we have the expansion
    \begin{equs}
    \kappa_p(\upzeta_{-n}^\tau,\dots,\upzeta_{-n}^\tau)^{i_{1,1},\dots,i_{p,m}}_{i_{1,0},\dots,i_{p,0}} \big((z_v)_{v\in V_G^\ext}\big) = \sum_{G^\mfd\in \mcG^\rmd_F(\tau^p)}\Kappa_{-n}^{F,G}\big((z_v)_{v\in V_G^\ext}\big) N^{f({G^\mfd})}  (\Delta_{\partial G^\mfd})^{i_{1,1},\dots,i_{p,m}}_{i_{1,0},\dots,i_{p,0}}\,.\qquad
\end{equs}
\end{lemma}

While the above representation is interesting, it is not entirely satisfactory, since we do not have a precise combinatorial understanding of what $f({G^\mfd})$ is. The rest of the section is thus dedicated to refining this formula, and more precisely our understanding of $f({G^\mfd})$. In order to reexpress this quantity, we introduce a notion of dual graph of $G^\mfd$. We will express the large-$N$ expansion in terms of the cycle excess of the dual graph.

\begin{definition}
    Fix a decorated $\Phi^4$-graph $G^\mfd$. The value of $\mfd(v)$ allows us to split the vertex $v\in V_G^g$ into two half-vertices connected by a dual edge. Then, the \textit{dual graph} $(G^\mfd)^*$ is the graph with edge set the dual edges connecting the two halves of each quartic vertex and with vertex set the lines (both closed and open) of identifications of indices alongside the edges of $G$.

    In particular, we have 
    \begin{equs}
       |V_{(G^\mfd)^*}| =f({G^\mfd})+(p_G+m_G)/2
    \end{equs}
    and 
     \begin{equs}
       |E_{(G^\mfd)^*}| =|V_G^g|\,.
    \end{equs}
  
    Furthermore, we denote by $k({G^\mfd})\geqslant0$ the \textit{dual cycle rank of} $G^\mfd$, that is to say the cycle rank of the dual graph of $G^\mfd$ (its number of edges minus its number of vertices plus one), we thus have the relation 
    \begin{equs}\label{eq:fromftok}
       f({G^\mfd})=- k({G^\mfd})+|V^g_G|+1-(p_G+m_G)/2\,.
    \end{equs}

    We use the same notation for disconnected graphs with $c$ connected components, and \eqref{eq:fromftok} becomes
    \begin{equs}
       f({G^\mfd})=- k({G^\mfd})+|V^g_G|+c-(p_G+m_G)/2\,.
    \end{equs}
\end{definition}
\begin{lemma}
    For every decorated $\Phi^4$-graph $G^\mfd\in\mcG_F^\rmd$ we have
    \begin{equs}\label{eq:kleqd}
        k(G^\mfd)\leqslant |V_G^g|\,.
    \end{equs}
\end{lemma}
\begin{proof}
    The cycle rank is smaller than the number of edges of the dual graph, which is the number of quartic vertices of the original graph.
\end{proof}
  \begin{example}
        We give below an example of graph $G\in \mcG_F(\tau^2)$ with $\tau$ the tree with $2$ quartic vertices and $m_\tau=0$. Then, we draw two graphs $G^{\mfd_1}$ and $G^{\mfd_2}$ in $\mcG^\mfd_F(\tau^2)$ for two different choices of decorations $\mfd_1$ and $\mfd_2$, alongside their dual graphs. The identifications of indices along the edges of the graph $G$ are pictured in colours, and the half-vertices are pictured with zigzag lines. Observe that it holds $k({G^{\mfd_1}})=2$ and $k({G^{\mfd_2}})=3$. For both graphs, $(\Delta_{\partial G^{\mfd_i}})_{i_{1,0},i_{2,0}}=\delta_{i_{1,0},i_{2,0}}$. The vertex of the dual graph which is an open line of identifications of indices is pictured with a cilium.
     \begin{center}
  \begin{tikzpicture}[very thick,line cap=round,line join=round]
  \definecolor{openline}{HTML}{145985}
  \definecolor{upperline}{HTML}{A2352B}
  \definecolor{lowerline}{HTML}{684A86}

\begin{scope}[shift={(-4.05,0)},black]
    \draw (-1.05,0) -- (-1.05,2.42);
    \draw (1.05,0) -- (1.05,2.42);
    \draw (-1.05,0) -- (-1.45,-.20);
    \draw (1.05,0) -- (1.45,-.20);

\node at(0,-1){$G$};

    \draw[dash pattern=on 3.2pt off 2.3pt]
      (-1.05,2.42) .. controls (-.42,3.22) and (.42,3.22) .. (1.05,2.42);
    \fill[black,overlay] (0,3.02) circle (1.8pt);
    \draw[dash pattern=on 3.2pt off 2.3pt]
      (-1.05,2.42) -- (1.05,2.42);
    \fill[black,overlay] (0,2.42) circle (1.8pt);
    \draw[dash pattern=on 3.2pt off 2.3pt]
      (-1.05,2.42) .. controls (-.42,1.62) and (.42,1.62) .. (1.05,2.42);
    \fill[black,overlay] (0,1.82) circle (1.8pt);

    \draw[dash pattern=on 3.2pt off 2.3pt]
      (-1.05,0) .. controls (-.42,.62) and (.42,.62) .. (1.05,0);
    \fill[black,overlay] (0,0.465) circle (1.8pt);
    \draw[dash pattern=on 3.2pt off 2.3pt]
      (-1.05,0) .. controls (-.42,-.62) and (.42,-.62) .. (1.05,0);
    \fill[black,overlay] (0,-0.465) circle (1.8pt);
  \end{scope}
  
  \begin{scope}
    \coordinate (leftoutput) at (-1.05,.22);
    \coordinate (rightoutput) at (1.05,.22);
    \coordinate (leftlowerpair) at (-.82,-.23);
    \coordinate (rightlowerpair) at (.82,-.23);
    \coordinate (leftresponse) at (-1.05,2.18);
    \coordinate (rightresponse) at (1.05,2.18);
    \coordinate (leftnoisepair) at (-.80,2.66);
    \coordinate (rightnoisepair) at (.80,2.66);

    \draw[openline] (-1.05,.2) -- (leftresponse);
    \draw[openline] (1.05,.2) -- (rightresponse);

    \draw[openline] (-1.05,.2) -- (-1.45,-.2);
    \draw[openline] (1.05,.2) -- (1.45,-.2);

    \draw[upperline,dash pattern=on 3.2pt off 2.3pt]
      (leftnoisepair) .. controls (-.36,3.14) and (.36,3.14) .. (rightnoisepair);
    \fill[black,overlay] (0,3.02) circle (1.8pt);
    \draw[openline,dash pattern=on 3.2pt off 2.3pt]
      (leftresponse) .. controls (-.38,1.75) and (.42,1.75) ..(rightresponse);
    \fill[black,overlay] (0.015,1.8575) circle (1.8pt);
    \draw[upperline,dash pattern=on 3.2pt off 2.3pt]
      (leftnoisepair) .. controls (-.37,2.37) and (.37,2.37) .. (rightnoisepair);
    \fill[black,overlay] (0,2.4425) circle (1.8pt);
    \draw[lowerline,dash pattern=on 3.2pt off 2.3pt]
      (leftlowerpair) .. controls (-.42,.06) and (.42,.06) .. (rightlowerpair);
    \fill[black,overlay] (0,-0.0125) circle (1.8pt);
    \draw[lowerline,dash pattern=on 3.2pt off 2.3pt]
      (leftlowerpair) .. controls (-.42,-.54) and (.42,-.54) .. (rightlowerpair);
    \fill[black,overlay] (0,-0.4625) circle (1.8pt);

    \draw[decorate,decoration={zigzag,segment length=3.3pt,amplitude=1.45pt}]
      (leftresponse) -- (leftnoisepair);
    \draw[decorate,decoration={zigzag,segment length=3.3pt,amplitude=1.45pt}]
      (rightresponse) -- (rightnoisepair);
    \draw[decorate,decoration={zigzag,segment length=3.3pt,amplitude=1.45pt}]
      (leftoutput) -- (leftlowerpair);
    \draw[decorate,decoration={zigzag,segment length=3.3pt,amplitude=1.45pt}]
      (rightoutput) -- (rightlowerpair);


\node at(0,-1){$G^{\mfd_1}$};
  \end{scope}

  \begin{scope}[shift={(2.24,0)}]

\node at(0.1,-1){$(G^{\mfd_1})^*$};
    \node[circle,draw=upperline,fill=upperline!12,line width=.85pt,
          minimum size=4.7mm,inner sep=0pt,outer sep=0pt] (upper) at (0,2.89) {};
    \node[circle,draw=openline,fill=openline!12,line width=.85pt,
          minimum size=4.7mm,inner sep=0pt,outer sep=0pt] (open) at (0,1.32) {};
    \node[circle,draw=lowerline,fill=lowerline!12,line width=.85pt,
          minimum size=4.7mm,inner sep=0pt,outer sep=0pt] (lower) at (0,-.17) {};

    \begin{scope}[on background layer={very thick,line cap=round,line join=round}]
      \draw (upper) to[bend left=34] (open);
      \draw (upper) to[bend right=34] (open);
      \draw (open) to[bend left=34] (lower);
      \draw (open) to[bend right=34] (lower);

      \draw[openline,line width=.85pt] (0,1.07) -- (0,.82);
    \end{scope}
  \end{scope}

  \begin{scope}[shift={(5.40,0)}]
    \coordinate (leftoutput) at (-1.05,.22);
    \coordinate (rightoutput) at (1.05,.22);
    \coordinate (leftlowerpair) at (-.82,-.23);
    \coordinate (rightlowerpair) at (.82,-.23);
    \coordinate (leftresponse) at (-1.05,2.18);
    \coordinate (rightresponse) at (1.05,2.66);
    \coordinate (leftnoisepair) at (-.80,2.66);
    \coordinate (rightnoisepair) at (.80,2.18);

    \draw[openline] (-1.05,.2) -- (leftresponse);
    \draw[openline] (1.05,.2) -- (rightresponse);

    \draw[openline] (-1.05,.2) -- (-1.45,-.2);
    \draw[openline] (1.05,.2) -- (1.45,-.2);

    \draw[openline,dash pattern=on 3.2pt off 2.3pt]
      (leftnoisepair) .. controls (-.36,3.14) and (.36,3.14) .. (rightresponse);
    \fill[black,overlay] (0.03125,3.02) circle (1.8pt);
    \draw[openline,dash pattern=on 3.2pt off 2.3pt]
      (leftresponse) .. controls (-.38,1.85) and (.42,1.75) .. (rightnoisepair);
    \fill[black,overlay] (-0.01625,1.895) circle (1.8pt);
    \draw[openline,dash pattern=on 3.2pt off 2.3pt]
      (leftnoisepair) .. controls (-.38,2.45) and (.42,2.55) .. (rightnoisepair);
    \fill[black,overlay] (0.015,2.48) circle (1.8pt);
    \draw[lowerline,dash pattern=on 3.2pt off 2.3pt]
      (leftlowerpair) .. controls (-.42,.06) and (.42,.06) .. (rightlowerpair);
    \fill[black,overlay] (0,-0.0125) circle (1.8pt);
    \draw[lowerline,dash pattern=on 3.2pt off 2.3pt]
      (leftlowerpair) .. controls (-.42,-.54) and (.42,-.54) .. (rightlowerpair);
    \fill[black,overlay] (0,-0.4625) circle (1.8pt);

    \draw[decorate,decoration={zigzag,segment length=3.3pt,amplitude=1.45pt}]
      (leftresponse) -- (leftnoisepair);
    \draw[decorate,decoration={zigzag,segment length=3.3pt,amplitude=1.45pt}]
      (rightresponse) -- (rightnoisepair);
    \draw[decorate,decoration={zigzag,segment length=3.3pt,amplitude=1.45pt}]
      (leftoutput) -- (leftlowerpair);
    \draw[decorate,decoration={zigzag,segment length=3.3pt,amplitude=1.45pt}]
      (rightoutput) -- (rightlowerpair);


\node at(0,-1){$G^{\mfd_2}$};

  \end{scope}

  \begin{scope}[shift={(8.02,0)}]

\node at(0.1,-1){$(G^{\mfd_2})^*$};
    \node[circle,draw=openline,fill=openline!12,line width=.85pt,
          minimum size=4.7mm,inner sep=0pt,outer sep=0pt] (open) at (0,1.32) {};
    \node[circle,draw=lowerline,fill=lowerline!12,line width=.85pt,
          minimum size=4.7mm,inner sep=0pt,outer sep=0pt] (lower) at (0,-.17) {};

    \begin{scope}[on background layer={very thick,line cap=round,line join=round}]

      \draw (open.165) .. controls (-.8,1.7) and (-.2,2.3) .. (open.105);
      \draw (open.75) .. controls (.2,2.3) and (.8,1.7) .. (open.15);

      \draw (open) to[bend left=34] (lower);
      \draw (open) to[bend right=34] (lower);

      \draw[openline,line width=.85pt] (0,1.07) -- (0,.82);
    \end{scope}
  \end{scope}
\end{tikzpicture}
\end{center}
    \end{example}

We were thus able to express the graphical expansion of cumulants in terms of a well-understood combinatorial quantity. We summarise this result in the following proposition. 
\begin{proposition}\label{prop:bestrepreesntation}
    For every $\tau\in\mfT_{o\geqslant1}$, we have the expansion
    \begin{equs}
        \begin{aligned}
        \label{eq:cumultographs}
    \kappa_p(\upzeta_{-n}^\tau,&\dots,\upzeta_{-n}^\tau)^{i_{1,1},\dots,i_{p,m}}_{i_{1,0},\dots,i_{p,0}} \big((z_v)_{v\in V_G^\ext}\big) \\&= \sum_{G^\mfd\in \mcG^\rmd_F(\tau^p)}
     N^{-k({G^\mfd})+|V_G^g|+1-p(1+m_\tau)/2} 
    \Kappa_{-n}^{F,G}\big((z_v)_{v\in V_G^\ext}\big) (\Delta_{\partial G^\mfd})^{i_{1,1},\dots,i_{p,m}}_{i_{1,0},\dots,i_{p,0}}\,.
     \end{aligned}
\end{equs}
Moreover, in view of the extraction procedures \eqref{eq:extractiong}, \eqref{eq:extractionr}, \eqref{eq:extractionz} and \eqref{eq:extractionb}, we have the following representations of the counterterms:
  \begin{subequations}\label{eq:flowcouplings} 
\begin{empheq}[left=\empheqlbrace]{alignat=2}
        g_{-n+1}&=g_{-n}+\sum_{\substack{\tau\in\mfT_{o\geqslant1}\\m_\tau=3\\|\tau|\leqslant n}} \sum_{G^\mfd\in\mcG^\rmd_S(\tau)}N^{-1-k({G^\mfd})+|V_G^g|}\I_3^0\R_3^{-1}\big(\Kappa_{-n+1}^{S,G}-\Kappa_{-n}^{S,G}\big)\,,\\
       \bar r_{-n+1}&=L^2 \bar r_{-n}+L^{-2(n-1)}\sum_{\substack{\tau\in\mfT_{o\geqslant1}\\m_\tau=1\\|\tau|\leqslant n}} \sum_{G^\mfd\in\mcG^\rmd_S(\tau)}N^{-k({G^\mfd})+|V_G^g|}\I_1^0\R_1^{-1}\big(\Kappa_{-n+1}^{S,G}-\Kappa_{-n}^{S,G}\big)\,,\\
 z_{-n+1}&=z_{-n}+
        \sum_{\substack{\tau\in\mfT_{o\geqslant1}\\m_\tau=1\\|\tau|\leqslant n}} \sum_{G^\mfd\in\mcG^\rmd_S(\tau)}N^{-k({G^\mfd})+|V_G^g|}\I_1^2\R_1^{-1}\big(\Kappa_{-n+1}^{S,G}-\Kappa_{-n}^{S,G}\big)
        \,,
        \\
        b_{-n+1}&=b_{-n}+
        \sum_{\substack{\tau\in\mfT_{o\geqslant1}\\m_\tau=1\\1\leqslant|\tau|\leqslant n}} \sum_{\substack{G^\mfd\in\mcG^\rmd_F(\tau)\\E_G^\lhc=E_G^\ihc=\emptyset}}N^{-k({G^\mfd})+|V_G^g|}\I^0_{x_0}\I_1^0\R_{x_0,1}^{-1}\big(\Kappa_{-n+1}^{R,G}-\Kappa_{-n}^{R,G}\big)
        \,.
        \end{empheq}
   \end{subequations}
     Above, recall that $\bar r_{-n}=L^{-2n}r_{-n}$ is the reduced mass. Pay attention to the fact that while the flow of $b_{\bigcdot}$ begins with a tree of size $1$, for $|\tau|=1$ with $V^b_\tau=\emptyset$ we have
     \begin{equs}
        \upzeta_{-n}^{\tau}\simeq\1_{\geqslant0} \uplambda_{-n}^\tau\,,
     \end{equs}
modulo some smooth contributions containing $(\partial_0-\Delta)G_0$, so the force coefficients of size one will not produce any contribution to the flow of $b_{\bigcdot}$.

\end{proposition}
\begin{proof}
    For the mass, the wave-function and the boundary value mass, the only tensor is $ (\Delta_{\partial G^\mfd})^{i_0}_{i_1}=\delta_{i_0,i_1}$. For the coupling, by $O(N)$-invariance, one recovers the only $O(N)$-invariant cubic term, namely $|u|^2u$. One can therefore project from a sum over decorated graphs to a sum over graphs. 
\end{proof}

With the graph expansion of the cumulants at hand, we are ready to give an upper bound on the desired norm of cumulants involving the norm $\nnorm{\bigcdot}_{\infty,-n}$ of the graph amplitudes.
\begin{corollary}\label{coro:upperboundcumul}
     For every $p\geqslant1$, $\tau\in\mfT_{o\geqslant1}$ and $ N^6\leqslant n\leqslant n_{\max}$, we have the upper bound
    \begin{equs}
        \begin{aligned}
        \label{eq:upperboundcumultographs}
      \Big\| w_{-n}^{{\tau^p}}| (K_{-n}^{{\tau^p}})^2\kappa_p(\upzeta_{-n}^\tau,\dots,\upzeta_{-n}^\tau)&\big((z_v)_{v\in V_G^\ext}\big) |_{\op}\Big\|_{L^\infty_x L^1_y} 
      \\&\leqslant  \sum_{G^\mfd\in \mcG^\rmd_F(\tau^p)}
     N^{-k({G^\mfd})+|V_G^g|+1-p(1+m_\tau)/2} 
    \nnorm{\Kappa_{-n}^{F,G}}_{\infty,-n} 
    \\
    &\leqslant
     C^{p|\tau|}\nnorm{  (g_{\bigcdot},r_{\bigcdot},z_{\bigcdot},b_{\bigcdot}) }{}^{p|\tau|}L^{p(3-m_\tau)n}\\&\quad\times\sum_{G^\mfd\in \mcG^\rmd_F(\tau^p)}  N^{-k({G^\mfd})+1-p(1+m_\tau)/2+|V_G^{r,z}|+3|V^b_G|} n^{-p|\tau|+\ell(G)}\,.
     \end{aligned}
\end{equs}
\end{corollary}
\begin{proof}
    The claim follows combining \eqref{eq:cumultographs} with the fact that $|\Delta_{\partial G^\mfd} |_{\op}=1$. This is clear since $\Delta_{\partial G^\mfd}$ is a product of Kronecker symbols. In the second inequality, we used \eqref{eq:estimateheppsectorFinfty}.
\end{proof}

\subsection{Combinatorial estimations}\label{sec:combinatorics}

In Proposition~\ref{prop:bestrepreesntation}, we gave a representation of the cumulants of the force coefficients as a sum indexed by decorated graphs. Therefore, in order to pursue our estimations of the cumulants, we need to estimate the number of possibly disconnected $\Phi^4$-graphs with prescribed loss number and dual cycle rank. We start by estimating both separately.
\begin{lemma}\label{lem:twocountings}
    The number of $\Phi^4$-graphs with prescribed loss number is bounded as 
    \begin{equs}\label{eq:countingforfixedell}
         \#\Big\{ G\in \mcG_F(\tau^q):\ell_G=\ell\Big\} \leqslant  C^{q|\tau|} \sqrt{\frac{q!}{(qm_\tau)!}} (q|V_\tau^g|-2\ell)!\,.
    \end{equs}
    Moreover, the number of possibly disconnected decorated $\Phi^4$-graphs built from $\tau^q$ with prescribed dual cycle rank and $c$ connected components is bounded as
    \begin{equs}\label{eq:countingforfixedk}
         \#\Big\{ G^\mfd\in \mcG^\rmd_F(\tau^q,c): k({G^\mfd})=k\Big\}\leqslant C^{q|\tau|}(q-c)! k! \,.
    \end{equs}     
\end{lemma}
\begin{proof}
\eqref{eq:countingforfixedell} is a consequence of Lemma~\ref{lem:numberofgraphswithellgiven}.

    We prove \eqref{eq:countingforfixedk}. We start by fixing a forest over $G^\mfd$. This has an exponential cost in $(q|\tau|)$ once the $q$ copies of the tree $\tau$ are ordered, which costs $q!$. In ordering them, we made an arbitrary choice of order of the connected components, which gives an additional $1/c!$. Finally, with the forest being fixed, we need to pair the noises in order to construct the decorated graph or, equivalently, the dual graph. Since the dual graph only has $k$ cycles, we still have $2k$ half-edges to pair to construct it, which gives an additional $(2k-1)!!$. Finally, we have $q!(2k-1)!!/c!\leqslant C^{q|\tau|}(q-c)!k!$.
\end{proof}

\begin{corollary}\label{coro:endcombinatorics}
    The number of possibly disconnected decorated $\Phi^4$-graphs with prescribed loss number and dual cycle rank is bounded as 
    \begin{equs}\label{eq:combinatoricsofkandell}
    \#\Big\{ G^\mfd\in \overline\mcG^\rmd_F(\tau^q,c):\ell_G=\ell\;\text{and}\; k({G^\mfd})=k\Big\}  \leqslant C^{q|\tau|} q^{q(1-m_\tau)/2}(q|\tau|)^{q|V^g_\tau|+(-c+q(m_\tau+1)/2-q|V_\tau^g|+k)/2-\ell}\,.\qquad\qquad
\end{equs}
Consequently, taking $n\geqslant N^6$, $|\tau|\leqslant n$, $m_\tau\leqslant3$ and $q$ satisfying \begin{equs}
n/C \leqslant q|\tau| \leqslant Cn\,,
\end{equs}
we have
\begin{equs}
    \begin{aligned}\label{eq:combinatorialsum}
   \sum_{k,\ell,c}  N^{c-q(1+m_\tau)/2+q|V_\tau^g|+q|V_\tau^{r,z}|+3q|V^b_\tau|-k} &n^{-q|\tau|+\ell} \; \#\Big\{ G^\mfd\in \overline  \mcG^\rmd_F(\tau^q,c):\ell_G=\ell\;\text{and}\; k({G^\mfd})=k\Big\}\\&\qquad\qquad\leqslant C^{q|\tau|}  N^{-2q|V_\tau^{r,z,b}|} n^{q(1-m_\tau)/2}  \,.
      \end{aligned}
\end{equs}
\end{corollary}
\begin{proof}
 In order to compare the two estimates from Lemma~\ref{lem:twocountings}, we need to rewrite a bit the upper bounds. We start with the second one: 
\begin{equs}
    (q-c)!k! \leqslant (q|\tau|)^{q-c+k} =  (q|\tau|)^{q(1-m_\tau)/2+q(m_\tau+1)/2-c+k}\,.
\end{equs}
This stems from the fact that the dual cycle rank $k$ is bounded by $q|\tau|$, since the number of cycles of the dual graph is bounded by the number of edges of the dual graph which is the number of quartic vertices of the  original graph. 

Thus, bounding $|\tau|^{q(1-m_\tau)}\leqslant C^{q|\tau|}$, we obtain
\begin{equs}
     (q-c)!k! \leqslant C^{q|\tau|} q^{q(1-m_\tau)/2}  (q|\tau|)^{q(m_\tau+1)/2-c+k}\,.
\end{equs}
Considering we also have
\begin{equs}
    \sqrt{\frac{q!}{(qm_\tau)!}} (q|V_\tau^g|-2\ell)! \leqslant q^{q(1-m_\tau)/2} (q|\tau|)^{q|V^g_\tau|-2\ell}\,,
\end{equs}
we can conclude that Lemma~\ref{lem:twocountings} implies that 
\begin{equs}
    \#\Big\{ G^\mfd\in\overline \mcG^\rmd_F(\tau^q,c):\ell_G=\ell\;\text{and}\; k({G^\mfd})=k\Big\}  \leqslant C^{q|\tau|} q^{q(1-m_\tau)/2}\Big((q|\tau|)^{(q|V^g_\tau|-2\ell)}\wedge (q|\tau|)^{ (q(m_\tau+1)/2-c+k)}\Big)\,.
\end{equs}
To conclude, use the naive bound $a\wedge b\leqslant \sqrt{ab}$, which gives
\begin{equs}
    \#\Big\{ G^\mfd\in \overline \mcG^\rmd_F(\tau^q,c):\ell_G=\ell\;\text{and}\; k({G^\mfd})=k\Big\}  \leqslant C^{q|\tau|} q^{q(1-m_\tau)/2}(q|\tau|)^{(q|V^g_\tau|+q(m_\tau+1)/2-c+k)/2-\ell}\,.
\end{equs}
We have thus proved \eqref{eq:combinatoricsofkandell}.

We thus turn to controlling the sum over all loss numbers and dual cycle ranks. Using \eqref{eq:combinatoricsofkandell}, we start from
\begin{equs}
     \sum_{k,\ell,c}  &N^{c-q(1+m_\tau)/2+q|V_\tau^g|+q|V_\tau^{r,z}|+3q|V^b_\tau|-k} n^{-q|\tau|+\ell} \; \#\Big\{ G^\mfd\in \overline \mcG^\rmd_F(\tau^q,c):\ell_G=\ell\;\text{and}\; k({G^\mfd})=k\Big\}
\\&\qquad\leqslant C^{q|\tau|}
q^{q(1-m_\tau)/2} \Big(\frac{N}{n}\Big)^{q|V^{r,z}_\tau|}
\Big(\frac{N^3}{n}\Big)^{q|V^{b}_\tau|}\Big(\frac{q|\tau|}n\Big)^{q|V^g_\tau|}
 \sum_{k,\ell,c} \Big(\frac{q|\tau|}{N^2}\Big)^{
(-c+q(m_\tau+1)/2-q|V_\tau^g|+k)/2}  \Big(\frac{n}{q|\tau|}\Big)^\ell \,.
\end{equs}
To conclude, recall the relation \eqref{eq:fromftok} between the dual cycle rank and the number of lines of identification of indices. The  number of lines of identification of indices being nonnegative, \eqref{eq:fromftok} implies that 
\begin{equs}
   -c+q(m_\tau+1)/2-q|V_\tau^g|+k \leqslant 0 \,.
\end{equs}
Combining this observation with the assumption that
\begin{equs}
n/C \leqslant q|\tau| \leqslant Cn\,,
\end{equs}
the sum simplifies to 
\begin{equs}
     \sum_{k,\ell,c}  N^{c-q(1+m_\tau)/2+q|V_\tau^g|+q|V_\tau^{r,z}|+3q|V^b_\tau|-k} &n^{-q|\tau|+\ell} \; \#\Big\{ G^\mfd\in \overline \mcG^\rmd_F(\tau^q,c):\ell_G=\ell\;\text{and}\; k({G^\mfd})=k\Big\}
\\&\leqslant C^{q|\tau|} q^{q(1-m_\tau)/2} N^{-2q|V_\tau^{r,z,b}|}
 \sum_{k,\ell,c} \Big(\frac{CN^2}{n}\Big)^{
(c-q(m_\tau+1)/2+q|V_\tau^g|-k)/2}  C^\ell \,.
\end{equs}
Finally, by assumption, $n\geqslant N^6$ and, recalling that both $k$ and $\ell$ are bounded by $q|\tau|$, summing over their admissible values gives another contribution of the form $C^{q|\tau|}$. Also the sum over $c$ is bounded by $q\leqslant C^{q|\tau|}$. To finish the proof, we bound $ q^{q(1-m_\tau)/2} \leqslant C^{q|\tau|} n^{q(1-m_\tau)/2}$.
   \end{proof}

\subsection{The trajectory of effective couplings}\label{sec:constructioncouplings}

This section is devoted to the construction of the trajectory of effective couplings $(g_{\bigcdot},r_{\bigcdot},z_{\bigcdot},b_{\bigcdot})$. This will be achieved solving the flow equations \eqref{eq:flowcouplings} for the stationary couplings $g_{\bigcdot}$, $r_{\bigcdot}$ and $z_{\bigcdot}$ via a fixed point argument (see Lemma~\ref{lem:fixedpoint}), and then constructing $b_{\bigcdot}$ solving its recursion relation (see Lemma~\ref{lem:b-downward}). As a matter of fact, because the coupling constant, the wave-function and the boundary value mass are marginal, we cannot directly solve the system \eqref{eq:flowcouplings}, but instead we need to expand their flows to second order, in order to understand their behaviours. Indeed, at this stage, no contraction mechanism is available. On the other hand, for the relevant direction, the backward flow is directly contractive.

We start by estimating the flow of $r_{\bigcdot}$.
\begin{lemma}\label{lem:flowr}
 We have the flow equation
\begin{equs}
    \bar r_{-n+1}&=L^2\bar r_{-n}+ \CB R^r_{-n}(g_{\bigcdot},r_{\bigcdot},z_{\bigcdot})\,,\label{eq:flowr}
\end{equs}
where, assuming that 
\begin{equs}\label{eq:assumponcouplings}
     \nnorm{  (g_{\bigcdot},r_{\bigcdot},z_{\bigcdot}) }\leqslant 1\quad\text{and }\quad \sup_{N^6+1\leqslant n\leqslant n_{\max}} n^2|g_{-n+1}-g_{-n}| &\leqslant  2 LN^{-1}\,,
\end{equs}
the remainder satisfies 
\begin{equs}\label{eq:boundremainderR}
 |     \CB R_{-n}^r(g_{\bigcdot},r_{\bigcdot},z_{\bigcdot}) |\leqslant N^{1/2}n^{-1}\,.
\end{equs}
\end{lemma}
\begin{proof}
Recall that the remainder $\CB R^r_{-n}$ is given in terms of the counterterms by
\begin{equs}
    \CB R^r_{-n}=L^{-2(n-1)}\sum_{\substack{\tau\in\mfT_{o\geqslant1}\\m_\tau=1\\|\tau|\leqslant n}} \sum_{G^\mfd\in\mcG^\rmd_S(\tau)}N^{-k({G^\mfd})+|V_G^g|}\I_1^0\R_1^{-1}\big(\Kappa_{-n+1}^{S,G}-\Kappa_{-n}^{S,G}\big)\,,
\end{equs}
and that the counterterms are estimated in \eqref{eq:finalestimaterandzG}.

At the end of the proof, we are going to control the sum over $4\leqslant |\tau|\leqslant n$ directly. However, we need some refined estimates on the smaller graphs of size smaller or equal to three.

\textbf{Mass counterterms of size one:} The only such contribution comes from the tadpole graph:
\begin{center}
        \begin{tikzpicture}
    \draw[very thick, dashed]
  (0,0)
  .. controls (.5,.5) and (.5,.9) .. (0,1)
  .. controls (-.5,.9) and (-.5,.5) .. (0,0)
  -- cycle;
    \fill[black,overlay] (0,1) circle (1.8pt);
  \node at (0,.27) {$v$};
     \node at (0,-.23) {$g$};
\end{tikzpicture}
    \end{center}
The estimate on the mass counterterm gives for this graph 
\begin{equs}
    L^{-2(n-1)}N^{-k({G^\mfd})+|V_G^g|}|\I_1^0\R_1^{-1}\big(\Kappa_{-n+1}^{S,G}-\Kappa_{-n}^{S,G}\big)|\leqslant C_L N^{|V^{r,z}_G|} n^{-1+\ell(G)}=C_L n^{-1}\,,
\end{equs}
since $|V^{r,z}_G|=0$ and $\ell(G)=0$.

\textbf{Mass counterterms of size two:} There are several contributions of size two to the flow of the mass, but they all satisfy $\ell=0$ since in view of \eqref{eq:atleast2vertices} the only graph of size 2 with $\ell=1$ is the marginal covariance of size 2. Therefore, bounding the contributions of these graphs as above using \eqref{eq:finalestimaterandzG}, we have
\begin{equs}
    L^{-2(n-1)}N^{-k({G^\mfd})+|V_G^g|}|\I_1^0\R_1^{-1}\big(\Kappa_{-n+1}^{S,G}-\Kappa_{-n}^{S,G}\big)|\leqslant C_L N^{|V^{r,z}_G|} n^{-2+\ell(G)}\leqslant C_L N^2n^{-2}\leqslant C_L n^{-1}\,.
\end{equs}

\textbf{Mass counterterms of size three:} Again there are several graph contributions but, in view of \eqref{eq:ellleqd/2}, they all satisfy $\ell\leqslant1$, so 
\begin{equs}
    L^{-2(n-1)}N^{-k({G^\mfd})+|V_G^g|}|&\I_1^0\R_1^{-1}\big(\Kappa_{-n+1}^{S,G}-\Kappa_{-n}^{S,G}\big)|\leqslant C_L N^{|V^{r,z}_G|} n^{-3+\ell(G)}\leqslant C_L N^3n^{-2}\leqslant C_L n^{-1}\,.
\end{equs}

\textbf{Mass counterterms of size at least four:} We are left with focusing on the rest 
\begin{equs}
   \Big|L^{-2(n-1)}\sum_{\substack{\tau\in\mfT_{o\geqslant1}\\m_\tau=1\\4\leqslant |\tau|\leqslant n}} \sum_{G^\mfd\in\mcG^\rmd_S(\tau)}&N^{-k({G^\mfd})+|V_G^g|}\I_1^0\R_1^{-1}\big(\Kappa_{-n+1}^{S,G}-\Kappa_{-n}^{S,G}\big)\Big|
   \\
    &\leqslant 
\sum_{\substack{\tau\in\mfT_{o\geqslant1}\\m_\tau=1\\4\leqslant|\tau|\leqslant n}} C_L^{|\tau|} \nnorm{  (g_{\bigcdot},r_{\bigcdot},z_{\bigcdot}) }{}^{|\tau|}\sum_{G^\mfd\in\mcG^\rmd_S(\tau)}N^{-k({G^\mfd})+|V^{r,z}_G|}
 n^{-|G|+\ell(G)} \,.
\end{equs}
We can estimate the number of graphs $G^\mfd$ using \eqref{eq:combinatoricsofkandell}. This gives that there are at most
 \begin{equs}
|\tau|^{|V^g_\tau|+(-|V_\tau^g|+k)/2-\ell}\leqslant |\tau|^{(|V^g_\tau|+k)/2-\ell} 
\end{equs}
such graphs. Thus, absorbing the size of the couplings inside the constant $C$ and using the fact that the number of trees of degree $d$ is bounded by $C^d$, we end up with 
\begin{equs}
   \Big|L^{-2(n-1)}\sum_{\substack{\tau\in\mfT_{o\geqslant1}\\m_\tau=1\\4\leqslant |\tau|\leqslant n}} \sum_{G^\mfd\in\mcG^\rmd_S(\tau)}&N^{-k({G^\mfd})+|V_G^g|}\I_1^0\R_1^{-1}\big(\Kappa_{-n+1}^{S,G}-\Kappa_{-n}^{S,G}\big)\Big|
   \\
    &\leqslant 
\sum_{d=4}^n C_L^{d}\sum_{\substack{\ell\leqslant |V^g_{\tau}|/2\\k\leqslant |V^g_{\tau}|}} N^{-k+|V_\tau^{r,z}|}
 n^{-|V^g_\tau|-|V^{r,z}_\tau|+\ell} d^{(|V^g_\tau|+k)/2-\ell}\\
 &=
 \sum_{d=4}^n C_L^{d}\sum_{\substack{\ell\leqslant |V^g_{\tau}|/2\\k\leqslant |V^g_{\tau}|}} (d/N^2)^{k/2} (N/n)^{|V_\tau^{r,z}|} n^{-|V^g_\tau|/2}
(d/n)^{|V^g_\tau|/2-\ell}
\\
&\leqslant 
\sum_{d=4}^n C_L^{d}\sum_{\substack{\ell\leqslant |V^g_{\tau}|/2\\k\leqslant |V^g_{\tau}|}} (d/N^2)^{k/2} N^{-|V^{r,z}_\tau|} n^{-d/2}
(d/n)^{|V^g_\tau|/2-\ell}
\,. \quad\label{eq:lastineqremainderr}
\end{equs}
To obtain the last inequality, we used $n\geqslant N^6$ to write
\begin{equs}
    (N/n)^{|V_\tau^{r,z}|}=  (N/n)^{3|V_\tau^{r,z}|/4}(N/n)^{|V_\tau^{r,z}|/4}\leqslant  (1/n^{2/3})^{3|V_\tau^{r,z}|/4}(1/N^{4})^{|V_\tau^{r,z}|/4}=n^{-|V_\tau^{r,z}|/2}N^{-|V_\tau^{r,z}|}\,.
\end{equs}
Then, we claim that, for $n\geqslant N^6\vee d$, it holds
\begin{equs}\label{eq:gettingridofkandell}
 (d/N^2)^{k/2} N^{-|V^{r,z}_\tau|} n^{-d/2}(d/n)^{|V^g_\tau|/2-\ell} \leqslant n^{-d/2}+ N^{-d}(d/n)^{d/2}\,.
\end{equs}
To see that, observe that for $d\leqslant N^2$, $(d/N^2)^{k/2} N^{-|V^{r,z}_\tau|} n^{-d/2}(d/n)^{|V^g_\tau|/2-\ell} \leqslant n^{-d/2}$ and otherwise using $k\leqslant |V^g_\tau|$ and then $\ell\leqslant |V^g_\tau|/2$ (see \eqref{eq:kleqd} and \eqref{eq:ellleqd/2}) we have
\begin{equs}
    (d/N^2)^{k/2} N^{-|V^{r,z}_\tau|} n^{-d/2}(d/n)^{|V^g_\tau|/2-\ell} &\leqslant  (d/N^2)^{|V^g_\tau|/2} N^{-|V^{r,z}_\tau|} n^{-d/2}(d/n)^{|V^g_\tau|/2-\ell} \\
    &=N^{-d} n^{-|V^{r,z}_\tau|/2} (d/n)^{|V^g_\tau|-\ell}\\
    &\leqslant N^{-d} n^{-|V^{r,z}_\tau|/2} (d/n)^{|V^g_\tau|/2}\\
    &\leqslant N^{-d}(d/n)^{d/2}\,.
\end{equs}

Plugging \eqref{eq:gettingridofkandell} inside \eqref{eq:lastineqremainderr} yields
\begin{equs}
   \Big|L^{-2(n-1)}\sum_{\substack{\tau\in\mfT_{o\geqslant1}\\m_\tau=1\\4\leqslant |\tau|\leqslant n}} \sum_{G^\mfd\in\mcG^\rmd_S(\tau)}&N^{-k({G^\mfd})+|V_G^g|}\I_1^0\R_1^{-1}\big(\Kappa_{-n+1}^{S,G}-\Kappa_{-n}^{S,G}\big)\Big|
   \\
&\leqslant 
\sum_{d=4}^n C_L^{d} \big(n^{-d/2}+N^{-d}(d/n)^2\big)
\leqslant C_Ln^{-2}\,.
\end{equs}
\end{proof}

We pursue with the flow of $g_{\bigcdot}$.
\begin{lemma}\label{lem:flowg}
We introduce for $x\geqslant1$ the integral
\begin{equs}
    J_\theta(x)\eqdef
    \int_{[0,\infty)^2}
    \frac{\big(\theta(t)-\theta(xt)\big)
          \big(\theta(r)-\theta(xr)\big)
          \big(\theta(t+r)-\theta(x(t+r))\big)}{(t+r)^2}
    \rmd t\rmd r\,.
\end{equs}
Note that $J_\theta(1)=0$ and that $J_\theta$ diverges logarithmically at infinity. Next, we define the \textnormal{effective $\beta$-function}
\begin{equs}\label{eq:bubblefiniteUVcoefficient}
    \beta^{(n_{\max})}_{2,-n}\eqdef\frac{1+8/N}{16\pi^2\log L}
    \big(J_\theta(L^{2(n_{\max}-n+1)})-J_\theta(L^{2(n_{\max}-n)})\big)\,.
\end{equs}
It verifies 
\begin{equs}
   \lim_{n_{\max}\nearrow \infty}  \beta^{(n_{\max})}_{2,-n}=\beta_2=\frac{1+8/N}{8\pi^2}\,,
\end{equs}
and
\begin{equs}\label{eq:betanminusbeta}
    |\beta^{(n_{\max})}_{2,-n}-\beta_2|
    \lesssim_L L^{-2(n_{\max}-n)}\,.
\end{equs}

Then, we have the flow equation
\begin{equs}
g_{-n+1}&=g_{-n}+\beta^{(n_{\max})}_{2,-n}\log L N g^2_{-n} + \CB R^g_{-n}(g_{\bigcdot},r_{\bigcdot},z_{\bigcdot})\,,\label{eq:flowg}
\end{equs}
where, under the assumption \eqref{eq:assumponcouplings} on the size of the couplings, the remainder satisfies 
\begin{equs}\label{eq:boundremainderG}
 |     \CB R_{-n}^g(g_{\bigcdot},r_{\bigcdot},z_{\bigcdot}) |\leqslant N^{7/2}n^{-3}\,.
\end{equs}

\end{lemma}

\begin{proof}
    
We start by proving the flow equation~\eqref{eq:flowg}.

\textbf{Effective coupling counterterms of size two:}
The dominant order of the flow of the coupling constant comes from the bubble graph 
\begin{center}
    \begin{tikzpicture}
    \draw[very thick] (0,0) -- (0,1);
    \draw[very thick,dashed]
    (0,0) .. controls (.4,.3) and (.4,.7) .. (0,1);
    \fill[black,overlay] (0.3,0.5) circle (1.8pt);
    \node at (-.13,1.23) {$v$};
     \node at (.13,1.23) {$v$};
        \node at (-.2,.03) {$v$};
             \node at (0,-.185) {$g$};
             \node at (-0.13,.93) {$g$};
\end{tikzpicture}
\end{center}

We write $ L_{-n}\eqdef G_{-n_{\max}}-G_{-n}$ and $C_{-n}\eqdef |L_{-n}|^2$. Recall that the kernel of $L_{-n}$ is
\begin{equs}
    L_{-n}(x_0,\text{$\tt x$})
    =\bigl(\theta(L^{2n}x_0)-\theta(L^{2n_{\max}}x_0)\bigr)e^{x_0\Delta}(\text{$\tt x$})\,.
\end{equs}

Denoting by $e^{t\Delta}$ the heat kernel on $\R^4$ and using
\begin{equs}
  e^{t\Delta}*e^{r\Delta}*e^{(t+r)\Delta}(0)
    =\frac{1}{64\pi^2(t+r)^2}
\end{equs}
and rescaling $t$ and $r$ by $L^{-2n}$, we have
\begin{equs}
  C_{-n}*\bar L_{-n}(0)
    =\frac{J_\theta(L^{2(n_{\max}-n)})}{64\pi^2}\,.
\end{equs}
Therefore, the amplitude of the bubble graph on the full space is
\begin{equs}
     C_{-n+1}*\bar L_{-n+1}(0)- C_{-n}*\bar L_{-n}(0)
    =\frac{J_\theta(L^{2(n_{\max}-n+1)})-J_\theta(L^{2(n_{\max}-n)})}{64\pi^2}.
\end{equs}
Moreover, the combinatorial prefactor of the bubble graph is $4(N+8)$ (2 comes from the 2 noises, there are 18 amplitudes, and 2 of them only are dominant in the large $N$ limit). This proves the expression of $\beta_{2,-n}$.

We have thus proved that working with the flat heat kernel and replacing the coupling $g_{-i_v-1}$ by $g_{-n}$, the contribution of the bubble graph to the flow of the coupling is
$N\beta_{2,-n}\log L\,g_{-n}^2$.

We now turn to the proof of \eqref{eq:betanminusbeta}. We now write $x=L^{2(n_{\max}-n)}$ and, for $t,r>0$, we write
$s_1=t$, $s_2=r$, $s_3=t+r$, and further define
\begin{equs}
    D_x(t,r)
    &\eqdef
    \prod_{i=1}^3
       \big(\theta(s_i/L^2)-\theta(xs_i)\big)
    -
    \prod_{i=1}^3
       \big(\theta(s_i)-\theta(xs_i)\big)\,,
\end{equs}
which is such that 
\begin{equs}
  J_\theta(L^{2(n_{\max}-n+1)})-J_\theta(L^{2(n_{\max}-n)})
    =
    \int_{[0,\infty)^2}
       \frac{D_x(t,r)}{(t+r)^2}\rmd t\rmd r\,.
\end{equs}
In the same way, setting 
    \begin{equs}
    D_\infty(t,r)
    &\eqdef
    \prod_{i=1}^3\theta(s_i/L^2)
    -
    \prod_{i=1}^3\theta(s_i)
\end{equs}
and
\begin{equs}
    F_\theta(u)\eqdef
    \theta(u)\int_0^1
       \theta(uv)\theta\bigl(u(1-v)\bigr)\rmd v\,,
\end{equs}
and doing the change of variables $u=t+r$ and $v=t/u$, we obtain the representation
\begin{equs}
   \lim_{n_{\max}\uparrow\infty} \big(J_\theta(L^{2(n_{\max}-n+1)})-J_\theta(L^{2(n_{\max}-n)})\big)= \int_{[0,\infty)^2}
       \frac{D_\infty(t,r)}{(t+r)^2}\rmd t\rmd r
    =
    \int_0^\infty
       \frac{F_\theta(u/L^2)-F_\theta(u)}u\rmd u
    =
    2\log L\,.
\end{equs}

In other words, in order to compare $\beta_2$ and $\beta^{(n_{\max})}_{2,-n}$, we need to compare $D_x$ and $D_\infty$. If $t+r\leqslant1$, then all
the factors $\theta(s_i/L^2)$ and $\theta(s_i)$ are equal to $1$, so
$D_x=D_\infty=0$. The same holds if $t\wedge r>2/x$ since, then, all the factors
$\theta(xs_i)$ vanish, so again $D_x=D_\infty$. Therefore,
\begin{equs}
    |D_x(t,r)-D_\infty(t,r)|
    \leqslant C_\theta
    \1\{t+r\geqslant1\}
    \1\{t\wedge r\leqslant2/x\}\,,
\end{equs}
whence
\begin{equs}
    |J_\theta(L^2x)-J_\theta(x)-2\log L|
    &\leqslant
    C_\theta
    \int_{\substack{t,r>0\\
                    t+r\geqslant1\\
                    t\wedge r\leqslant2/x}}
       \frac{\rmd t\rmd r}{(t+r)^2}
    \\
    &\leqslant
    \frac{4C_\theta}{x}\int_1^\infty\frac{\rmd u}{u^2}
    =
    \frac{4C_\theta}{x}\leqslant C_L L^{-2(n_{\max}-n)} \,.
\end{equs}
Indeed, picking a factor two we can assume that $r\leqslant t$, and then we integrate over $0<r<2/x$.

Here, we neglected two subdominant contributions:
\begin{enumerate}
    \item In the above computation, we replaced the heat kernel of the torus by the flat heat kernel, so we must control the corrections. At a fixed scale $-n$, the difference between the periodic and flat heat kernels is bounded by
$C_Lx_0^{-2}\exp(-c_LL^{2n})$, so the error is much smaller than $n^{-3}$.

    \item The amplitude of the counterterm contains two copies of the coupling $g_{\bigcdot}$ which can be at scales $-k,-\ell$ below $-n$ while, in order to express the flow of the coupling, we pulled out $g_{-n}^2$. We must therefore take into account the correction. Fortunately, \eqref{eq:assumponcouplings} implies that
    \begin{equs}\label{eq:whatweknowofg}
        N|g_{-n}|\leqslant C_L/n\,,\\
        \label{eq:whatwewantfromgprime}
       N |g_{-n+1}-g_{-n}|\leqslant  C_L/n^2\,,
    \end{equs}
    so we have $|g_{-k}g_{-\ell}-g_{-n}^2|\leqslant C_L\big((k-n)+(\ell-n)\big)N^{-2}n^{-3}$. Therefore, when summing over $k,\ell\geqslant n$, we will just see the factors $L^{-2(k-n)}$ and $L^{-2(\ell-n)}$ coming from the $L^1$-norms of $\Gamma_{-k}$ and $\Gamma_{-\ell}$ and, since $(k-n)L^{-2(k-n)}$ is summable for $k\geqslant n$, the corrections coming from the fact that we pulled out $g_{-n}^2$ are indeed of order $C_L n^{-3}$.
\end{enumerate}

To conclude with the graphs of size two, we must also consider those graphs of size two which have a bridge, like for instance
\begin{center}
    \begin{tikzpicture}
    \draw[very thick]
  (0,0)-- (0,1);
  \node at (0,1.285) {$v$};
   \node at (-0.13,-.05) {$v$};
   \node at (-.13,.2) {$v$};
   \node at (0.23,1) {$g$};
      \node at (0.23,0) {$g$};

   \draw[very thick, dashed]
  (0,1)
  .. controls (-.2,1.3) and (-.5,1.3) .. (-.6,1)
  .. controls (-.5,.7) and (-.2,.7) .. (0,1)
  -- cycle;
    \fill[black,overlay] (-0.6,1) circle (1.8pt);
\end{tikzpicture}
\end{center}
and the graph with a mass insertion and a coupling constant insertion. However, because those graphs have a bridge, their local contributions are proportional to 
\begin{equs}
    \int_{\R\times \T^4}\Gamma_{-i}(z)\rmd z=0\,,
\end{equs}
so they cancel thanks to our choice of scale decomposition (see \eqref{eq:nicepropertyofscaledecomposition}).

\textbf{Effective coupling counterterms of size three:} There are several contributions of size three to the flow of the coupling, but they all satisfy $\ell=0$. Indeed, the only marginal graph with less than four vertices has two vertices (see \eqref{eq:atleast2vertices}) and obviously zero external field so the three external fields should be borne by the last vertex, which is a contradiction, since that vertex would then be connected to nothing. Therefore, bounding the contributions of these graphs using \eqref{eq:finalestimaterG}, we obtain
\begin{equs}
   N^{-k({G^\mfd})+|V_G^g|}|\I_3^0\R_3^{-1}\big(\Kappa_{-n+1}^{S,G}-\Kappa_{-n}^{S,G}\big)|\leqslant C_L N^{|V^{r,z}_G|} n^{-3+\ell(G)}\leqslant C_L N^3n^{-3}\,.
\end{equs}

\textbf{Effective coupling counterterms of size four:} Again there are several graph contributions but they all satisfy $\ell\leqslant1$. Indeed, a graph can only have one marginal subgraph since, in view of \eqref{eq:atleast2vertices}, if it had two marginal subgraphs, it would then be a marginal subgraph itself which is a contradiction. We thus obtain
\begin{equs}
   N^{-k({G^\mfd})+|V_G^g|}|\I_3^0\R_3^{-1}\big(\Kappa_{-n+1}^{S,G}-\Kappa_{-n}^{S,G}\big)|\leqslant C_L N^{|V^{r,z}_G|} n^{-4+\ell(G)}\leqslant C_L N^3n^{-3}\,.
\end{equs}

\textbf{Effective coupling counterterms of size five:} Again there are several graph contributions but in view of \eqref{eq:ellleqd/2}, they all satisfy $\ell\leqslant2$, and those with $\ell=2$ have at least two vertices in $V^g_G$. We thus obtain
\begin{equs}
   N^{-k({G^\mfd})+|V_G^g|}|\I_3^0\R_3^{-1}\big(\Kappa_{-n+1}^{S,G}-\Kappa_{-n}^{S,G}\big)|\leqslant C_L N^{|V^{r,z}_G|} n^{-5+\ell(G)}\leqslant C_L (N^3n^{-3}+N^5n^{-4})\,.
\end{equs}

\textbf{Effective coupling counterterms of size at least six:} Proceeding as we did for the rest of degree at least 4 of the mass, we have
\begin{equs}
   \Big|\sum_{\substack{\tau\in\mfT_{o\geqslant1}\\m_\tau=3\\6\leqslant |\tau|\leqslant n}} \sum_{G^\mfd\in\mcG^\rmd_S(\tau)}&N^{-k({G^\mfd})+|V_G^g|}\I_3^0\R_3^{-1}\big(\Kappa_{-n+1}^{S,G}-\Kappa_{-n}^{S,G}\big)\Big|
   \\
    &\leqslant 
\sum_{d=6}^n C_L^{d}\sum_{\substack{\ell\leqslant |V^g_{\tau}|/2\\k\leqslant |V^g_{\tau}|}} N^{-k+|V_\tau^{r,z}|}
 n^{-|V^g_\tau|-|V^{r,z}_\tau|+\ell} d^{(|V^g_\tau|+k)/2-\ell}\\
&\leqslant 
\sum_{d=6}^n C_L^{d} \big(n^{-d/2}+N^{-d}(d/n)^3\big)
\leqslant C_Ln^{-3}\,.
\end{equs}
\end{proof}

Next, we deal with the flow of $z_{\bigcdot}$.
\begin{lemma}\label{lem:flowz}
We have the flow equation
\begin{equs}
   z_{-n+1}&=z_{-n} +\CB R^{z}_{-n}(g_{\bigcdot},r_{\bigcdot},z_{\bigcdot})\,,\label{eq:flowz0}
\end{equs}
where, under the assumption \eqref{eq:assumponcouplings} on the size of the couplings, the remainder satisfies 
\begin{equs}\label{eq:boundremainderZ}
 |     \CB R_{-n}^z(g_{\bigcdot},r_{\bigcdot},z_{\bigcdot}) |\leqslant N^{1/2}  n^{-2}\,.
\end{equs}
\end{lemma}

\begin{proof}
We control the counterterms order by order up to order five, before we use crude bounds to estimate the rest of order at least six.

\textbf{Wave function counterterms of size one:} The first observation is that the tadpole graph
      \begin{center}
        \begin{tikzpicture}
    \draw[very thick, dashed]
  (0,0)
  .. controls (.5,.5) and (.5,.9) .. (0,1)
  .. controls (-.5,.9) and (-.5,.5) .. (0,0)
  -- cycle;
    \fill[black,overlay] (0,1) circle (1.8pt);
  \node at (0,.27) {$v$};
  \node at (0,-.23) {$g$};
\end{tikzpicture}
    \end{center}
is local (that is to say that its amplitude is proportional to $\delta(y-x)$), so it does not contribute to the flow of the wave-function.

\textbf{Wave function counterterms of size two:}
The unique wave-function counterterm of size two comes from the non-local part of the sunshine graph 
\begin{center}
    \begin{tikzpicture}
    \draw[very thick] (0,0) -- (0,1);
    \draw[very thick,dashed]
    (0,0) .. controls (.4,.3) and (.4,.7) .. (0,1);
    \fill[black,overlay] (0.3,0.5) circle (1.8pt);
      \draw[very thick,dashed]
    (0,0) .. controls (-.4,.3) and (-.4,.7) .. (0,1);
    \fill[black,overlay] (-0.3,0.5) circle (1.8pt);
    \node at (0,1.23) {$v$};
     \node at (0.23,1) {$g$};
      \node at (0.23,0) {$g$};
\end{tikzpicture}
\end{center}
It satisfies
\begin{equs}
   N^{-k({G^\mfd})+|V_G^g|}|\I_1^2\R_1^{-1}\big(\Kappa_{-n+1}^{S,G}-\Kappa_{-n}^{S,G}\big)|\leqslant C_L N^{|V^{r,z}_G|} n^{-2+\ell(G)}\leqslant C_L n^{-2}\,.
\end{equs}

Note that all the graphs of size two that have a bridge, like for instance,
\begin{center}
    \begin{tikzpicture}
    \draw[very thick]
  (0,0)-- (0,1);
  \node at (0,1.285) {$v$};
   \node at (0.23,1) {$g$};
      \node at (0.23,0) {$g$};
  \draw[very thick, dashed]
  (0,0)
  .. controls (-.2,.3) and (-.5,.3) .. (-.6,0)
  .. controls (-.5,-.3) and (-.2,-.3) .. (0,0)
  -- cycle;
    \fill[black,overlay] (-0.6,0) circle (1.8pt);
   \draw[very thick, dashed]
  (0,1)
  .. controls (-.2,1.3) and (-.5,1.3) .. (-.6,1)
  .. controls (-.5,.7) and (-.2,.7) .. (0,1)
  -- cycle;
    \fill[black,overlay] (-0.6,1) circle (1.8pt);
\end{tikzpicture}
\end{center}
or the graph with two mass insertions do not contribute. Indeed, because those graphs have a bridge, their amplitudes for the $\partial_0$ components are proportional to the second moment of the bump function $\theta'$:
\begin{equs}
    \int_0^\infty s^2\theta'(s)\rmd s=0\,,
\end{equs}
so that the contribution of these graphs to the flow of the wave-function is null. This is because a propagator in a slice is proportional to $\theta$, and probing the non-local part of order two thus induces a multiplication by $s$. Note that this cancellation is precisely due to our choice \eqref{eq:nicepropertyofscaledecomposition} of scale decomposition of the heat kernel. For the $\Delta$ component, in view of \eqref{eq:nicepropertyofscaledecomposition}, we do not have an exact cancellation, but we have a contribution of size $e^{-cL^{2n}}$, which easily fits inside the remainder.

 There is a last graph of size two with $|V_G^{r,z}|=1$ and which does not have a bridge, namely
\begin{center}
    \begin{tikzpicture}
    \draw[very thick] (0,0) -- (0,1);
      \draw[very thick,dashed]
    (0,0) .. controls (-.4,.3) and (-.4,.7) .. (0,1);
    \fill[black,overlay] (-0.3,0.5) circle (1.8pt);
    \node at (0.2,.13) {$v$};
     \node at (0,1.2) {$r,z$};
      \node at (0,-.2) {$g$};
\end{tikzpicture}
\end{center}
but the external field $v$ is at the bottom vertex so again this graph is local and does not contribute to the flow of the wave-function.

\textbf{Wave-function counterterms of size three:}
All graphs of size 3 satisfy $\ell(G)=0$, except for
\begin{center}
  \begin{tikzpicture}
    \draw[very thick] (0,0) -- (.7,1);
    \draw[very thick] (0,0) -- (-.7,1);
    \draw[very thick, dashed,red] (-.7,1) -- (.7,1);
    \fill[black,overlay] (0,1) circle (1.8pt);
    \draw[very thick,dashed,red]
    (-.7,1) .. controls (-.4,1.5) and (.4,1.5) .. (.7,1);
    \fill[black,overlay] (0,1.375) circle (1.8pt);
    \draw[very thick,dashed,red]
    (-.7,1) .. controls (-.4,.5) and (.4,.5) .. (.7,1);
    \fill[black,overlay] (0,0.625) circle (1.8pt);
    \node at (0,.27) {$v$};
      \node at (0,-.27) {$g$};
        \node at (.95,1) {$g$};
          \node at (-.95,1) {$g$};
\end{tikzpicture}
\end{center}
where the marginal subgraph is pictured in red. Fortunately, this graph is purely local (note that again the external field $v$ lies on the bottommost vertex) so its amplitude is proportional to $\delta(x-y)$, and it therefore does not contribute to the flow of the wave-function.

All the other terms are bounded like 
\begin{equs}
    C_L N^3 n^{-3}\leqslant C_L n^{-2}\,.
\end{equs}

\textbf{Wave-function counterterms of size four:} 
Exactly as for the effective coupling, for $|G|=4$ we have $\ell\leqslant1$. Indeed, otherwise if $\ell$ were equal to two, the graph itself would be marginal, which is a contradiction, so all the corresponding amplitudes are bounded like
\begin{equs}
    C_L N^4 n^{-3}\leqslant C_L n^{-2}\,.
\end{equs}

\textbf{Wave function counterterms of size five:} In view of \eqref{eq:ellleqd/2}, they satisfy $\ell\leqslant2$, 
so their amplitudes are bounded like
\begin{equs}
    C_L N^5 n^{-3}\leqslant C_L n^{-2}\,.
\end{equs}

\textbf{Wave function counterterms of size at least six:} Proceeding as we did for the rest of degree at least 4 of the mass, we have
\begin{equs}
   \Big|\sum_{\substack{\tau\in\mfT_{o\geqslant1}\\m_\tau=1\\6\leqslant |\tau|\leqslant n}} \sum_{G^\mfd\in\mcG^\rmd_S(\tau)}&N^{-k({G^\mfd})+|V_G^g|}\I_1^2\R_1^{-1}\big(\Kappa_{-n+1}^{S,G}-\Kappa_{-n}^{S,G}\big)\Big|
   \\
    &\leqslant 
\sum_{d=6}^n C_L^{d}\sum_{\substack{\ell\leqslant |V^g_{\tau}|/2\\k\leqslant |V^g_{\tau}|}} N^{-k+|V_\tau^{r,z}|}
 n^{-|V^g_\tau|-|V^{r,z}_\tau|+\ell} d^{(|V^g_\tau|+k)/2-\ell}\\
&\leqslant 
\sum_{d=6}^n C_L^{d} \big(n^{-d/2}+N^{-d}(d/n)^3\big)
\leqslant C_Ln^{-3}\,.
\end{equs}
\end{proof}

To conclude, we establish the flow of $b_{\bigcdot}$.
\begin{lemma}\label{lem:flowb}
We introduce
\begin{equs}
        {\gamma^{(n_{\max})}_{-n}\eqdef\frac{N+2}{N+8}\beta^{(n_{\max})}_{2,-n}\,.}
\end{equs}
It verifies
\begin{equs}\label{eq:limgamma}
   \lim_{n_{\max}\nearrow \infty}  \gamma^{(n_{\max})}_{-n}=\gamma\eqdef\frac{1+2/N}{8\pi^2}
\end{equs}
and
\begin{equs}\label{eq:gammanminusgamma}
    |\gamma^{(n_{\max})}_{-n}-\gamma|
    \lesssim_L L^{-2(n_{\max}-n)}\,.
\end{equs}
Then, we have the flow equation
\begin{equs}
b_{-n+1}&=b_{-n}+\gamma^{(n_{\max})}_{-n}\log L N b_{-n}g_{-n} + \CB R^b_{-n}(g_{\bigcdot},r_{\bigcdot},z_{\bigcdot},b_{\bigcdot})\label{eq:flowb}
\end{equs}
where, under the assumption \eqref{eq:assumponcouplings} on the size of the stationary couplings combined with the assumption
\begin{equs}
    \label{eq:assumponcouplingb}
   \sup_{n\leqslant m\leqslant n_{\max}} m|b_{-m}| \leqslant  N^{3}\,,\quad\text{and }\quad \sup_{n+1\leqslant m\leqslant n_{\max}} m^2|b_{-m+1}-b_{-m}| &\leqslant  N^{3}\,,
\end{equs}
on the size of $b_{-m}$ for $m\geqslant n$, the remainder satisfies 
\begin{equs}\label{eq:boundremainderB}
 |     \CB R_{-n}^b(g_{\bigcdot},r_{\bigcdot},z_{\bigcdot},b_{\bigcdot}) |\lesssim_L(Nn^{-2}+N^6n^{-3})\leqslant N^{3/2}n^{-2}\,.
\end{equs}
\end{lemma}

\begin{proof}
We control the counterterms order by order up to order five, before we use crude bounds to estimate the rest of order at least six.

\textbf{Boundary value mass of size one:} Again, the tadpole graph
      \begin{center}
        \begin{tikzpicture}
    \draw[very thick, dashed]
  (0,0)
  .. controls (.5,.5) and (.5,.9) .. (0,1)
  .. controls (-.5,.9) and (-.5,.5) .. (0,0)
  -- cycle;
    \fill[black,overlay] (0,1) circle (1.8pt);
  \node at (0,.27) {$v$};
  \node at (0,-.23) {$g$};
\end{tikzpicture}
    \end{center}
does not give any contribution. Indeed, both half-covariances are high and there is no forest edge, so the amplitude of the tadpole coincides with the restriction of the stationary one to positive times. Therefore $\Kappa_{I}^{R,G}=0$.

\textbf{Boundary-value mass counterterms of size two:}
As for the wave-function, we start with the sunshine graph 
\begin{center}
    \begin{tikzpicture}
    \draw[very thick] (0,0) -- (0,1);
    \draw[very thick,dashed]
    (0,0) .. controls (.4,.3) and (.4,.7) .. (0,1);
    \fill[black,overlay] (0.3,0.5) circle (1.8pt);
      \draw[very thick,dashed]
    (0,0) .. controls (-.4,.3) and (-.4,.7) .. (0,1);
    \fill[black,overlay] (-0.3,0.5) circle (1.8pt);
    \node at (0,1.23) {$v$};
     \node at (0.23,1) {$g$};
      \node at (0.23,0) {$g$};
\end{tikzpicture}
\end{center}
whose amplitude is of size
\begin{equs}
     C_L N^{|V^{r,z}_G|+3|V^{b}_G|} n^{-2+\ell(G)}\leqslant C_L n^{-2}\,.
\end{equs}

Also, as for the wave-function, all the graphs of size two that have a bridge, like for instance,
\begin{center}
    \begin{tikzpicture}
    \draw[very thick]
  (0,0)-- (0,1);
  \node at (0,1.285) {$v$};
   \node at (0.23,1) {$g$};
      \node at (0.23,0) {$g$};
  \draw[very thick, dashed]
  (0,0)
  .. controls (-.2,.3) and (-.5,.3) .. (-.6,0)
  .. controls (-.5,-.3) and (-.2,-.3) .. (0,0)
  -- cycle;
    \fill[black,overlay] (-0.6,0) circle (1.8pt);
   \draw[very thick, dashed]
  (0,1)
  .. controls (-.2,1.3) and (-.5,1.3) .. (-.6,1)
  .. controls (-.5,.7) and (-.2,.7) .. (0,1)
  -- cycle;
    \fill[black,overlay] (-0.6,1) circle (1.8pt);
\end{tikzpicture}
\end{center}
or the graph with two mass insertions do not contribute. This is because a propagator in a slice is proportional to $\theta$, so integrating twice in time gives a contribution proportional to the second moment of $\theta'$ which, in view of our choice \eqref{eq:nicepropertyofscaledecomposition} of scale decomposition of the heat kernel is null.

However, contrary to what happened for the wave-function, the graph
\begin{center}
    \begin{tikzpicture}
    \draw[very thick] (0,0) -- (0,1);
      \draw[very thick,dashed]
    (0,0) .. controls (-.4,.3) and (-.4,.7) .. (0,1);
    \fill[black,overlay] (-0.3,0.5) circle (1.8pt);
    \node at (0.2,.13) {$v$};
     \node at (0,1.2) {$r,z$};
      \node at (0,-.2) {$g$};
\end{tikzpicture}
\end{center}
contributes to the flow of $b$, with an amplitude of size
\begin{equs}
     C_L N^{|V^{r,z}_G|+3|V^{b}_G|} n^{-2+\ell(G)}\leqslant C_L N n^{-2}\,.
\end{equs}

To conclude with the graphs of size two, we need to handle the contribution coming from the graph 
\begin{center}
    \begin{tikzpicture}
    \draw[very thick] (0,0) -- (0,1);
      \draw[very thick,dashed]
    (0,0) .. controls (-.4,.3) and (-.4,.7) .. (0,1);
    \fill[black,overlay] (-0.3,0.5) circle (1.8pt);
    \node at (0.2,.13) {$v$};
     \node at (0,1.2) {$b$};
      \node at (0,-.2) {$g$};
\end{tikzpicture}
\end{center}
 It turns out that the amplitude of the counterterm corresponding to this graph is essentially similar to that of the counterterm coming from the bubble graph driving the flow of $g_{\bigcdot}$. Indeed, while for the bubble we had
    \begin{equs}
     \int_{-\infty}^u  \int_{-\infty}^v &\varphi(u-v,v-w)   e^{(u-v)\Delta}*e^{(u-w)\Delta}*e^{(v-w)\Delta}(0)\rmd w\rmd v\\&=
     \int_{[0,\infty)^2}  \varphi(t,r)   e^{t \Delta}*e^{(t+r)\Delta}*e^{r\Delta}(0)\rmd t\rmd r \,,
    \end{equs}
where $\varphi$ denotes the scale-dependent test function corresponding to the time localisation of the slices of the heat kernel, when the top vertex is in $V^b_G$ instead of $V^g_G$, the Dirac and the additional time integration cancel out and we have
       \begin{equs}
    \int_0^\infty \int_{-\infty}^u  \int_{-\infty}^v &\psi(u-v,v-w)   e^{(u-v)\Delta}*e^{(u-w)\Delta}*e^{(v-w)\Delta}(0)\delta(v)\rmd w\rmd v\rmd u\\
    &= \int_0^\infty \int_{-\infty}^0  \psi(u,-w)   e^{u\Delta}*e^{(u-w)\Delta}*e^{-w\Delta}(0)\rmd w\rmd u
    \\&=
     \int_{[0,\infty)^2}  \psi(t,r)   e^{t \Delta}*e^{(t+r)\Delta}*e^{r\Delta}(0)\rmd t\rmd r \,.
    \end{equs}
Of course, the combinatorial prefactor differs from that of the bubble graph, and reduces to $4(N+2)$ (2 comes from the 2 noises, there are 6 amplitudes, and 2 of them only are dominant in the large $N$ limit). This proves the estimates \eqref{eq:limgamma} and \eqref{eq:gammanminusgamma} on $\gamma_{-n}$. Indeed, thanks to the assumptions \eqref{eq:assumponcouplings} and \eqref{eq:assumponcouplingb}, we can localise the couplings $g_{-m}$ and $b_{-m}$ to the lower scale $-n$  paying the price of some errors that fit inside the remainder. Finally, since, $E_G^\lhc=E_G^\ihc=\emptyset$, in the computations of $\beta_{2,-n}^{(n_{\max})}$ and $\gamma_{-n}^{(n_{\max})}$ we sum over the same triples of slices of minimum index $n-1$, so that, after replacing the couplings by their values at scale $-n$, we have $\psi=\varphi$.


\textbf{Boundary value mass counterterms of size three:}
As for the wave-function, the only graph of size three with $\ell(G)\neq 0$ is
\begin{center}
  \begin{tikzpicture}
    \draw[very thick] (0,0) -- (.7,1);
    \draw[very thick] (0,0) -- (-.7,1);
    \draw[very thick, dashed,red] (-.7,1) -- (.7,1);
    \fill[black,overlay] (0,1) circle (1.8pt);
    \draw[very thick,dashed,red]
    (-.7,1) .. controls (-.4,1.5) and (.4,1.5) .. (.7,1);
    \fill[black,overlay] (0,1.375) circle (1.8pt);
    \draw[very thick,dashed,red]
    (-.7,1) .. controls (-.4,.5) and (.4,.5) .. (.7,1);
    \fill[black,overlay] (0,0.625) circle (1.8pt);
    \node at (0,.27) {$v$};
      \node at (0,-.27) {$g$};
        \node at (.95,1) {$g$};
          \node at (-.95,1) {$g$};
\end{tikzpicture}
\end{center}
which satisfies $|V_G^{r,z}|=|V_G^b|=0$, and thus gives a contribution in
\begin{equs}
     C_L N^{|V^{r,z}_G|+3|V^{b}_G|} n^{-3+\ell(G)}\leqslant C_L n^{-2}\,.
\end{equs}

All the other terms are bounded like 
\begin{equs}
    C_L N^6 n^{-3}\leqslant C_L n^{-2}\,.
\end{equs}

\textbf{Boundary value mass counterterms of size at least four:} 
Exactly as for the wave-function, for $|G|=4$ we have $\ell\leqslant1$, for $|G|=5$ we have $\ell\leqslant2$, and otherwise we can bound the sum over $|G|\geqslant 6$ by $C_Ln^{-3}$, so overall we always get 
\begin{equs}
    C_LN^6 n^{-3}\leqslant C_L n^{-2}\,.
\end{equs}
\end{proof}

The provisional conclusion of Lemmas~\ref{lem:flowr}, \ref{lem:flowg}, \ref{lem:flowz} and \ref{lem:flowb} is that we were able to rewrite \eqref{eq:flowcouplings} under the more amenable form
\begin{empheq}[left=\empheqlbrace]{alignat=2}
    \begin{aligned}\label{eq:systemflowequs}
        g_{-n+1}&=g_{-n}+\beta_{2,-n}\log L Ng_{-n}^2+ \CB R^g_{-n}(g_{\bigcdot},r_{\bigcdot},z_{\bigcdot})\,,\\
   \bar  r_{-n+1}&=L^2 \bar r_{-n}+ \CB R^r_{-n}(g_{\bigcdot},r_{\bigcdot},z_{\bigcdot})\,,\\
  z_{-n+1}&=z_{-n} +\CB R^{z}_{-n}(g_{\bigcdot},r_{\bigcdot},z_{\bigcdot})\,,
  \\
  b_{-n+1}&=b_{-n}+\gamma_{-n}\log L N b_{-n}g_{-n}+\CB R^{b}_{-n}(g_{\bigcdot},r_{\bigcdot},z_{\bigcdot},b_{\bigcdot})\,.
     \end{aligned}
    \end{empheq}
Recall also that we want to start from the bare force \eqref{eq:ansatzforcenmax}, where the relevant direction and the coupling only can take some nontrivial values in the ultraviolet, so we want to solve the above system with boundary conditions 
\begin{empheq}[left=\empheqlbrace]{alignat=2}
    \begin{aligned}\label{eq:firsttimeBCcouplings}
        g_{-N^6}&=\frac{N^{-1}}{\beta_2\log L N^6+\Theta}\,,\;\Theta\in\R\\
   \bar  r_{-N^6}&=R/N^6\,,\;R\in\R\,,\\
  z_{-n_{\max}}&=0\,,
  \\
  b_{-n_{\max}}&=0\,.
     \end{aligned}
    \end{empheq}

 As a matter of fact, while this latter rewriting of the flow has allowed us to exhibit the contraction of the flows of the mass and the wave-function, the contractivities of the flows of the coupling and the boundary value mass are still unclear. We first discuss how to handle the effective coupling. It is easier to see the good properties of its flow when working with $(h_{-n})$ which is related to $(g_{-n})$ by 
\begin{equs}\label{eq:fromhtog}
    g_{-n}= \frac{N^{-1}\lambda_{-n}}{1+\lambda_{-n}h_{-n}}\,,
\end{equs}
where the reference trajectory $(\lambda_{-n})$ is given by 
\begin{equs}
    \lambda_{-n}\eqdef\frac{1}{\beta_2 \log L N^6+\log L\sum_{k=N^6+1}^n\beta_{2,-k}+\Theta}\,.
\end{equs}

The reference trajectory captures the expected behaviour of the effective coupling.
\begin{lemma}
    For every $n_{\max}\geqslant n\geqslant N^6$, it holds 
\begin{equs}\label{eq:boundlambda}
     \frac{1}{2\beta_2 \log L n}\leqslant\lambda_{-n}\leqslant \frac{2}{\beta_2 \log L n}\,.
\end{equs} 
\end{lemma}
\begin{proof}
    We have 
    \begin{equs}
   \lambda_{-n}^{-1}= \beta_2 \log L N^6+\log L\sum_{k=N^6+1}^n\beta_{2,-k}+\Theta= \beta_2 \log L n+
    \log L\sum_{k=N^6+1}^n(\beta_{2,-k}-\beta_2)+\Theta
    \end{equs}
and, in view of \eqref{eq:betanminusbeta}, 
\begin{equs}
    \Big| \sum_{k=N^6+1}^n(\beta_{2,-k}-\beta_2)\Big|\leqslant C_L  \sum_{k=N^6+1}^n L^{-2(n_{\max}-k)} \leqslant C_L 
    \sum^{n_{\max}-N^6-1}_{k=n_{\max}-n} L^{-2k} \leqslant C_L L^{-2(n_{\max}-n)}\,.
\end{equs}
The claim then follows, assuming that $N$ is taken large enough depending on $\Theta$ and $L$.
\end{proof}

Thus, defining 
\begin{equs}
     \CB R^h_{-n}(g_{\bigcdot},r_{\bigcdot},z_{\bigcdot})
    &\eqdef
    \frac{
        (\beta_{2,-n}\log L)^2 Ng_{-n}
        -\big(1-\beta_{2,-n}\log L Ng_{-n}\big)N^{-1}\CB R^g_{-n}(g_{\bigcdot},r_{\bigcdot},z_{\bigcdot})/g_{-n}^2
    }{
        \big(
            1+\beta_{2,-n}\log L Ng_{-n}+\CB R^g_{-n}(g_{\bigcdot},r_{\bigcdot},z_{\bigcdot})/g_{-n}
        \big)
    }
\end{equs}
with $g_{-n}$ being given by \eqref{eq:fromhtog}, we have replaced the system \eqref{eq:systemflowequs} by
\begin{empheq}[left=\empheqlbrace]{alignat=2}
    \begin{aligned}\label{eq:systemwithh}
        h_{-n+1}&=h_{-n}+ \CB R^h_{-n}(g_{\bigcdot},r_{\bigcdot},z_{\bigcdot})\,,\\
   \bar  r_{-n+1}&=L^2 \bar r_{-n}+ \CB R^r_{-n}(g_{\bigcdot},r_{\bigcdot},z_{\bigcdot})\,,\\
  z_{i,-n+1}&=z_{i,-n} +\CB R^{z}_{i,-n}(g_{\bigcdot},r_{\bigcdot},z_{\bigcdot})\,,
  \\
  b_{-n+1}&=b_{-n}+\gamma_{-n}\log L N b_{-n}g_{-n}+\CB R^{b}_{-n}(g_{\bigcdot},r_{\bigcdot},z_{\bigcdot},b_{\bigcdot})\,,
     \end{aligned}
    \end{empheq}
with boundary values
\begin{empheq}[left=\empheqlbrace]{alignat=2}
    \begin{aligned}\label{eq:firsttimeBCcouplingswithh}
        h_{-N^6}&=0\,,\\
   \bar  r_{-N^6}&=R/N^6\,,\\
  z_{-n_{\max}}&=0\,,
  \\
  b_{-n_{\max}}&=0\,.
     \end{aligned}
    \end{empheq}

At this stage, we were able to handle the flow of the effective coupling, since the backward flow of $h_{\bigcdot}$ is contractive. However, for the boundary value mass, things are more delicate, since its flow involves a linear term which at dominant order is given by $(1+\gamma/\beta_2n^{-1})=(1+(1-6/(N+8))n^{-1})$. Therefore, the flow of $\log b_{\bigcdot}$ is given by 
\begin{equs}\label{eq:nocontractionforb}
    \log b_{-n+1}=  \log b_{-n}+\big(1-6/(N+8)\big)n^{-1}+\CB O(n^{-2})\,,
\end{equs}
so the forward flow is not a contraction, and the backward flow (besides forcing us to renormalise the initial condition) would give
\begin{equs}
    b_{-n}\sim n^{-1+6/(N+8)}\gg n^{-1}\,,
\end{equs}
thereby partially destroying asymptotic freedom. In other words, $b_{\bigcdot}$ is not \textit{stricto sensu} a marginally irrelevant coupling. However, there is a way to circumvent this difficulty. In fact, thanks to the triangularity of the system \eqref{eq:systemwithh}, we simply do not need to construct the boundary value mass via a fixed point argument, and can simply make sense of it via a recursive argument, using the fact that we already control the other couplings. Doing so, we will be able to prove that despite its unpleasant flow, its forward solutions starting from 0 in the ultraviolet are of order $n^{-1}$. This is why we will proceed in two steps: first, we will construct $(h_{\bigcdot},r_{\bigcdot},z_{\bigcdot})$ solving a fixed point problem, and then we will iteratively construct $b_{\bigcdot}$.

We start with the former fixed point problem, we will use the following topology.

    \begin{definition}\label{def:topologycouplingswithh}
  Fix a scale $N^6\leqslant n \leqslant n_{\max}$. We denote by 
  \begin{equs}
      \|  (h_{-n},r_{-n},z_{-n}) \|_{-n}  \eqdef \big(N^{-5}(\log n)^{-1}|h_{-n}|\big)\vee\big( N^{-1}n|\bar r_{-n}|\big)\vee \big(N^{-1}n|z_{-n}|\big) \,.
  \end{equs}
  We also set 
  \begin{equs}
        \nnorm{  (h_{\bigcdot},r_{\bigcdot},z_{\bigcdot}) } \eqdef \sup_{n\geqslant N^6}  \|  (h_{-n},r_{-n},z_{-n}) \|_{-n}\vee \sup_{n\geqslant N^6+1} 
        \big(N^{-5}n|h_{-n+1}-h_{-n}|\big)  \,.
  \end{equs}
\end{definition}

Importantly, control on the new sequence $h_{\bigcdot}$ implies control on the original sequence $g_{\bigcdot}$.
\begin{lemma}\label{lem:fromblalhtog}
    Assume that 
 \begin{equs}
     \nnorm{  ( h_{\bigcdot}, r_{\bigcdot}, z_{\bigcdot}) }    \leqslant 1\,.
    \end{equs}
Then, it holds
    \begin{equs}
     \nnorm{  ( g_{\bigcdot}, r_{\bigcdot}, z_{\bigcdot}) }    \leqslant 1\,,
    \end{equs}
    and for $n_{\max}\geqslant n\geqslant N^6$ we have the following bounds on the coupling:   
\begin{equs}\label{eq:boundgnlikelambda}
     \frac{1}{4\beta_2 \log L n}\leqslant Ng_{-n}&\leqslant \frac{4}{\beta_2 \log L n}\,,\\
     |g_{-n}-g_{-n-1}| &\leqslant  2 LN^{-1}(n+1)^{-2}
     \,.
\end{equs} 
\end{lemma}
\begin{proof}
    Suppose that $|h_{-n}|\leqslant N^5  \log n$. Then, \eqref{eq:boundlambda} gives (using that $n\geqslant N^6$)
    \begin{equs}
        \lambda_{-n}|h_{-n}|\leqslant C_L N^5 \log n /n \leqslant C_L  \log n / n^{1/8}
         \leqslant 1/2\,,
    \end{equs}
  thus 
    \begin{equs}
   \frac{1}{2}\leqslant\frac{1}{1+\lambda_{-n}h_{-n}}\leqslant 2\,,
    \end{equs}
    which, combined with \eqref{eq:boundlambda} gives the claimed inequality on $g_{-n}$.

To conclude the proof, let us establish the estimate on the difference $g_{-n+1}-g_{-n}$. We have 
\begin{equs}
    |g_{-n+1}-g_{-n}|=N g_{-n}g_{-n+1}|\beta_{2,-n}\log L+h_{-n}-h_{-n+1}|\leqslant N^{-1}n^{-2}(L+N^5/n)\leqslant 2L N^{-1}n^{-2}\,.
\end{equs}
\end{proof}

With the topology at hand, we are now ready to introduce the fixed point map. This is done in the following definition.

\begin{definition}
    We denote by $\CB B$ the complex Banach space made with those trajectories of stationary couplings $s_{\bigcdot}=( h_{\bigcdot}, r_{\bigcdot}, z_{\bigcdot})$ which are sequences $\{-\infty,\dots,-N^6 \}\rightarrow \C^4$ equipped with the norm $\nnorm{(h_{\bigcdot}, r_{\bigcdot}, z_{\bigcdot})}$, and by $\CB B^\R$ its restriction to the real sequences, which is a closed subspace.

    Then, for any $n_{\max}\geqslant N^6$, we introduce a map $\CB T^
    {(n_{\max})}:\CB  B\rightarrow \CB B$ with components $$(\CB T^{(n_{\max}), h}_{\bigcdot},\CB T^{(n_{\max}), r}_{\bigcdot},\CB T^{(n_{\max}), z}_{\bigcdot})$$ given for $N^6\leqslant n\leqslant n_{\max}$ by 
\begin{empheq}[left=\empheqlbrace]{alignat=2}
    \begin{aligned}\nonumber
    \CB  T^{(n_{\max}),h}_{-n}(s_{\bigcdot})
    &=
    -\sum_{k=N^6+1}^{n}
        \CB R^h_{-k}(s_{\bigcdot})
   \,,\\\nonumber
 \CB  T^{(n_{\max}),\bar r}_{-n}(s_{\bigcdot})
    &=
    { L^{-2(n-N^6)}}
   R/N^6
    -\sum_{k=N^6+1}^{n}
    L^{-2(n-k+1)}
  \CB R^r_{-k}(s_{\bigcdot})
  \,,\\\nonumber
    \CB  T^{(n_{\max}),z}_{-n}(s_{\bigcdot})
    &=
    \sum_{k=n+1}^{n_{\max}}
        \CB R^z_{-k}(s_{\bigcdot})
  \,,
  \end{aligned}
\end{empheq}
   and for $n>n_{\max}$ by
$$(\CB T^{(n_{\max}), h}_{-n},\CB T^{(n_{\max}), r}_{-n},\CB T^{(n_{\max}), z}_{-n}) (s_{\bigcdot})=\big(\CB T^{(n_{\max}), h}_{-n_{\max}} (s_{\bigcdot}),0,0\big)\,.$$

Observe that $\CB T^{(n_{\max})}_{\bigcdot}(s_{\bigcdot})$ does not depend on $s_{-n}$ for $n>n_{\max}$. In fact, we will always consider that its argument satisfies 
\begin{equs}
    n> n_{\max}\Rightarrow s_{-n}= (h_{-n_{\max}},0,0)\,.
\end{equs}

Note also that $\CB T^{(n_{\max})}$ is chosen in such a way that its fixed points are trajectories of stationary couplings satisfying the first three equations of the system \eqref{eq:systemwithh} with boundary conditions following \eqref{eq:firsttimeBCcouplingswithh}.

\end{definition}
\begin{lemma}\label{lem:fixedpoint}
   Uniformly in $n_{\max} \geqslant N^6$, the map $\CB T^{(n_{\max})}:\CB B\rightarrow \CB B$ is Frechet analytic on the centred ball of radius 2, and it is a contraction on the centred ball of radius $1/4$ of $\CB B$. It thus admits a unique fixed point $(h^{(n_{\max}),\star}_{\bigcdot}, r^{(n_{\max}),\star}_{\bigcdot}, z^{(n_{\max}),\star}_{\bigcdot})$ which is the real trajectory solving the flow equations \eqref{eq:systemwithh} with boundary conditions \eqref{eq:firsttimeBCcouplingswithh}. This trajectory satisfies the estimate 
    \begin{equs}\label{eq:couplignsarefinite}
        \nnorm{(h^{(n_{\max}),\star}_{\bigcdot}, r^{(n_{\max}),\star}_{\bigcdot}, z^{(n_{\max}),\star}_{\bigcdot})}\leqslant 1/4\,.
    \end{equs}
\end{lemma}
\begin{proof}
    First, note that in view of their explicit expressions, all the cumulants and therefore all the counterterms are polynomial and thus analytic in the couplings $( g_{\bigcdot}, r_{\bigcdot}, z_{\bigcdot})$. This is because we only extract the counterterms from those graphs which verify $|G|\leqslant n$. Of course, this per se is not uniform in $n_{\max}$. However, for any fixed $n$ and $(h^\star_{\bigcdot}, r^\star_{\bigcdot}, z^\star_{\bigcdot})$ in the unit ball of $\CB B$, the counterterms are polynomials which are uniformly bounded in terms of a convergent geometric series. Therefore, the sequence of the counterterms is bounded uniformly in $n_{\max}$ locally uniformly in $\CB B$. Finally, the local boundedness of $\CB T$ and the holomorphy of each component imply that the map $\CB T$ is Frechet holomorphic in the ball of radius 2.

Using Lemma~\ref{lem:tricksmalerball} below, we thus have that, $\CB T$ being a Frechet holomorphic map, in order to prove the contraction, it is sufficient to show that $\CB T$ sends the centred ball of radius $1$ into the centred ball of radius $1/8$.

    Let us now prove this, assuming that the sequence $s$ satisfies $\nnorm{s_{\bigcdot}}\leqslant 1$. Combining this assumption with Lemma~\ref{lem:fromblalhtog}, we see that the estimates in \eqref{eq:assumponcouplings} hold true, so we can rely on our upper bounds on all the remainder terms.

    We must control $\CB T^h_{-n}(s_{\bigcdot})$, which is the sum of $\CB R^h_{-n}(s_{\bigcdot})$.
  \begin{equs}
   |  \CB R^h_{-n}(s_{\bigcdot})|
    &\leqslant
    \frac{
        (\beta_{2,-n}\log L)^2 Ng_{-n}
        +\big(1+\beta_{2,-n}\log L Ng_{-n}\big)N^{-1}|\CB R^g_{-n}(s_{\bigcdot})|/g_{-n}^2
    }{
        \big|
            1+\beta_{2,-n}\log L Ng_{-n}+\CB R^g_{-n}(g_{\bigcdot},r_{\bigcdot},z_{\bigcdot})/g_{-n}
        \big|
    }
\end{equs}
Therefore, using the estimate \eqref{eq:boundremainderG} on $\CB R^g$ and estimating the coupling using \eqref{eq:boundgnlikelambda}, we have
 \begin{equs}\label{eq:boundremainderH}
   |  \CB R^h_{-n}(s_{\bigcdot})|
    &\leqslant
    \frac{
       N^{9/2} C_L/n
    }{  1-C_L/n
    }\leqslant C_L N^{9/2} n^{-1}\,,
\end{equs}
and thus 
\begin{equs}
   |  \CB T^h_{-n}(s_{\bigcdot})|
    &\leqslant
   C_L N^{9/2}\log n \leqslant N^5 \log n/8\,.
\end{equs}

Then, we deal with $\CB T^{\bar r}_{-n}(s_{\bigcdot})$. We start with the crude upper bound:
\begin{equs}
   | \CB  T^{\bar r}_{-n}(s_{\bigcdot})|
    &\leqslant 
   {|R |N^{-6} L^{-2(n-N^6)}}
     +\sum_{k=N^6+1}^{n}
    L^{-2(n-k+1)}
   |\CB R^r_{-k}(s_{\bigcdot})|\\
        &\leqslant |R|N^{-6}L^{-2(n-N^6)}  +\sqrt{N}\sum_{k=N^6+1}^{n}
    L^{-2(n-k)}  {k}^{-1}
 \,.
\end{equs}
Here, we used \eqref{eq:boundremainderR} to bound the remainder.

Then, since
\begin{equs}
    \sum_{k=1}^n L^{2k}/k \leqslant 2L^{2n}/n\,,
\end{equs}
we end up with 
\begin{equs}
   | \CB  T^{\bar r}_{-n}(s_{\bigcdot})|
   &\leqslant |R| n^{-1}\sup_{k\geqslant N^6}\big( k N^{-6}L^{-2(k-N^6)} \big) + C_L\sqrt{N}   {n}^{-1} \leqslant 
   N n^{-1}/8  \,,
\end{equs}
where we used the fact that $N$ was chosen large enough depending on $R$.

We finish with the wave-function. Using \eqref{eq:boundremainderZ}, we have
\begin{equs}
   |  \CB  T^{z}_{i,-n}(s_{\bigcdot})|
&\leqslant
    \sum_{k=n+1}^{n_{\max}}
   |\CB R^z_{i,-k}(s_{\bigcdot})|
  \leqslant
   N^{1/2} \sum_{k=n+1}^{n_{\max}}
    k^{-2} \leqslant
     C_L  N^{1/2}  n^{-1}\leqslant  Nn^{-1}/8
  \,.
\end{equs}

To conclude, we are left with controlling the increment $\CB T^{h}_{-n+1}(s_{\bigcdot})-\CB T^{h}_{-n}(s_{\bigcdot})$. This is straightforward, since \eqref{eq:boundremainderH} gives
\begin{equs}
    |\CB T^{h}_{-n+1}(s_{\bigcdot})-\CB T^{h}_{-n}(s_{\bigcdot})|=|\CB R^{h}_{-n}(s_{\bigcdot})|\leqslant C_L N^{9/2} n^{-1}\leqslant N^5  n^{-1}/8\,.
\end{equs}

Overall, we have thus shown that, assuming that $
        \nnorm{s_{\bigcdot}}\leqslant 1$,
we have
\begin{equs}
        \nnorm{\CB T(s_{\bigcdot})}\leqslant 1/8\,.
    \end{equs}
    The proof is therefore completed.
\end{proof}

For the reader's convenience, we recall the Cauchy argument leading to the contraction.
\begin{lemma}\label{lem:tricksmalerball}
   Consider an analytic function $f:\mcX\rightarrow\mcY$ where $\mathcal X$, $\mathcal Y$ are (complex) Banach spaces, that maps the unit ball of $\mathcal X$ into the ball of radius $1/8$ of $\mcY$. Then, $f$ is $1/2$-Lipschitz on the ball of radius $1/4$ of $\mcX$. 
\end{lemma}
\begin{proof}
 This is a classical Cauchy argument, relying on the representation
    \begin{equs}
        f(s+\Delta s)-f(s)=\int_0^1\frac{\text{$\rmd$}}{\text{$\rmd$}t} \big[f(s+t\Delta s)\big]\text{$\rmd$}t\,,\quad\text{and}\quad\frac{\text{$\rmd$}}{\text{$\rmd$} t} \big[f(s+t\Delta s)\big]=\frac{1}{2\pi\text{$\bfi$}}\oint_{\mathcal C_t}
\frac{f(s+z\Delta s) }{(z-t)^2}\text{$\rmd$} z\,.
    \end{equs}
Here, $\mathcal C_t$ is the circle centered at $t$ and of radius $(4\|\Delta s\|_\mcX)^{-1}$, this radius is chosen so that $s+z\Delta s$ lies in the unit ball:
\begin{equs}
    \| s+z\Delta s\|_\mcX=\| s+t\Delta s+(z-t)\Delta s\|_\mcX\leqslant \frac{1}{4}+\frac{1}{2}+\frac{1}{4}=1\,.
\end{equs}
Therefore, 
\begin{equs}
\|f(s+\Delta s)-f(s)\|_\mcY\leqslant\sup_{t\in[0,1]}    \Big\| \frac{1}{2\pi}\oint_{\mathcal C_t}
\frac{f(s+z\Delta s) }{(z-t)^2}\rmd z\Big\|_\mcY\leqslant \frac{1}{2}\|\Delta s\|_\mcX \,.
\end{equs}
\end{proof}

With the stationary couplings at hand, we are ready to construct the boundary value mass, solving its recursion relation.

\begin{lemma}\label{lem:b-downward}
Fix the trajectory of stationary couplings
$(g_{\bigcdot}^{(n_{\max})},r_{\bigcdot}^{(n_{\max})},
z_{\bigcdot}^{(n_{\max})})$ constructed above. Then, the flow equation \eqref{eq:flowb} starting from $b_{-n_{\max}}^{(n_{\max})}=0$ determines a unique trajectory
$(b_{-n}^{(n_{\max})})_{N^6\leqslant n\leqslant n_{\max}}$ satisfying the estimate
\begin{equs} 
 \sup_{N^6\leqslant n\leqslant n_{\max}} n|b_{-n}^{(n_{\max})}|
 \ \vee\
 \sup_{N^6+1\leqslant n\leqslant n_{\max}}
 n^2|b_{-n+1}^{(n_{\max})}-b_{-n}^{(n_{\max})}|
 &\leqslant N^3/4\,.
 \label{eq:bisfinite}
\end{equs}
\end{lemma}

\begin{proof}
We construct the trajectory $b_{\bigcdot}$ by induction, starting in the ultraviolet from $b_{-n_{\max}}^{(n_{\max})}=0$. We assume that, for some
$N^6<n\leqslant n_{\max}$, we have constructed the trajectory between $-n_{\max}$ and $-n$, and that we have the estimates
\begin{equs}
 \sup_{n\leqslant j\leqslant n_{\max}} j|b_{-j}|
 \ \vee\
 \sup_{n<j\leqslant n_{\max}}
 j^2|b_{-j+1}-b_{-j}|
 &\leqslant N^3/4\,.
\end{equs}
We will construct $b_{-n+1}$ using the algebraic expression of the sequence $(b_{-n})$:
\begin{equs}\label{eq:expressionofbiterated}
 b_{-n}
 &=\sum_{k=n+1}^{n_{\max}}
 \Big(\prod_{j=n+1}^{k-1}
 \big(1+\gamma_{-j}\log L N g_{-j}\big)\Big)
 \CB R_{-k}^{b}
 (g_{\bigcdot},r_{\bigcdot},z_{\bigcdot},b_{\bigcdot})\,,
\end{equs}
which is obtained iterating \eqref{eq:flowb}.

We start by estimating the effect of the iteration of the linear term. Recall that
\begin{equs}
 \frac{\gamma}{\beta_2}=\frac{N+2}{N+8}\,.
\end{equs}
Using also $|\gamma_{-j}-\gamma|
\lesssim_L L^{-2(n_{\max}-j)}$, $|Ng_{-j}-\lambda_{-j}|
\lesssim_L \frac{N^5\log j}{j^2}$ and $|\lambda_{-j}-1/{(\beta_2\log Lj)}|
\lesssim_L 1/j^2$, we obtain
\begin{equs}
 \Big|\gamma_{-j}\log LN g_{-j}
       -\frac{N+2}{N+8}\frac1j\Big|
 &\lesssim_L \frac{N^5+N^5\log j}{j^2}
       +\frac{L^{-2(n_{\max}-j)}}{j}\,.
 \label{eq:b-linear-error}
\end{equs}
Both upper bounds are summable (for the second one, $\sum_{j=N^6+1}^{n_{\max}}\frac{L^{-2(n_{\max}-j)}}{j}
 \lesssim_L \sum_{j\geqslant0}L^{-2j}$). Therefore, we have for $N^6\leqslant n\leqslant k\leqslant n_{\max}$
\begin{equs}\label{eq:lineartermforflowb}
 \Big|\prod_{j=n+1}^{k-1}
 \big(1+\gamma_{-j}\log LN g_{-j}\big)\Big|
 &\lesssim_L\exp\Big(\frac{N+2}{N+8}   \sum_{j=n+1}^k\frac1j\Big)
 \lesssim_L({k}/{n})^{(N+2)/(N+8)}\,.
\end{equs}
Thus, combining the above with the estimate \eqref{eq:boundremainderB} on the remainder, we end up with 
\begin{equs}
 |b_{-n}|
 &\lesssim_L N^{3/2}\sum_{k=n+1}^{n_{\max}}k^{-2}
 ( k/n)^{(N+2)/(N+8)}
\lesssim_L N^{3/2}n^{-(N+2)/(N+8)}
\sum_{k\geqslant n}k^{-1-6/(N+8)}\\&\lesssim_L N^{5/2}n^{-1}\leqslant N^3/(4n)\,.
\end{equs}
The estimate of the difference is straightforward, and we have
\begin{equs}
 n^2|b_{-n+1}-b_{-n}|
 &\lesssim_L n|b_{-n}|+N^{3/2}\lesssim_L N^{5/2}\leqslant N^{3}/4\,.
\end{equs}
\end{proof}

\subsection{Ultraviolet stability of the couplings and cumulants}
The conclusion of Lemma~\ref{lem:fixedpoint} is that we were able to construct a truncated trajectory of effective couplings running between $n=N^6$ and $n=n_{\max}$. Combining this result with Corollary~\ref{coro:upperboundcumul}, we can now conclude the cumulant analysis. Our final estimate on graph amplitudes associated to the cumulants of the effective force coefficients is stated in the following lemma.
\begin{lemma}\label{lem:upperboundcumul}
     For every $p\geqslant1$, $\tau\in\mfT_{o\geqslant1}$ and $n_{\max}\geqslant n\geqslant N^6$, we have the upper bound
    \begin{equs}
        \begin{aligned}
        \label{eq:finalfinalboundcumul}
      \Big\| w_{-n}^{{\tau^p}} &|(K_{-n}^{{\tau^p}})^2\kappa_p(\upzeta_{-n}^\tau,\dots,\upzeta_{-n}^\tau)\big((z_v)_{v\in V_G^\ext}\big) |_{\op}\Big\|_{L^\infty_x L^1_y} \\
    &\qquad\leqslant
     C^{p|\tau|} L^{p(3-m_\tau)n}\sum_{G^\mfd\in \mcG^\rmd_F(\tau^p)}  N^{-k({G^\mfd})+1-p(1+m_\tau)/2+|V_G^{r,z}|+3|V^b_G|} n^{-p|\tau|+\ell(G)}\,.
     \end{aligned}
\end{equs}
\end{lemma}
\begin{proof}
    This is obtained combining Corollary~\ref{coro:upperboundcumul} with the estimates \eqref{eq:couplignsarefinite} and \eqref{eq:bisfinite} on the couplings.
\end{proof}

With Lemma~\ref{lem:upperboundcumul}, we achieved our main objective of the present section, namely we were able to prove that for every $n\in \llbracket N^6,n_{\max}\rrbracket$, the cumulant $\kappa_p(\upzeta_{-n}^{\tau,(n_{\max})},\dots,\upzeta_{-n}^{\tau,(n_{\max})})$ is bounded uniformly in $n_{\max}$. In fact, since we are also interested in the convergence of the approximate solution $u^{(n_{\max})}$, we need to show that the force coefficients, and therefore their cumulants are convergent as $n_{\max}\nearrow\infty$. The rest of this section is devoted to this analysis.

We consider for $a\geqslant0$ 
\begin{equs}
    \kappa_p\big(\upzeta_{-n}^{\tau,(n_{\max}+a)}-\upzeta_{-n}^{\tau,(n_{\max})},\dots,\upzeta_{-n}^{\tau,(n_{\max}+a)}-\upzeta_{-n}^{\tau,(n_{\max})}\big)\,.
\end{equs}
Right like its counterpart for fixed ultraviolet cutoff $n_{\max}$, it admits a graph expansion 
  \begin{equs}
    \kappa_p\big(\upzeta_{-n}^{\tau,(n_{\max}+a)}-\upzeta_{-n}^{\tau,(n_{\max})},\dots,\upzeta_{-n}^{\tau,(n_{\max}+a)}-\upzeta_{-n}^{\tau,(n_{\max})}\big)
   ^{i_{1,1},\dots,i_{p,m}}_{i_{1,0},\dots,i_{p,0}}  = \sum_{G^\mfd\in \mcG^\rmd_F(\tau^p)}\Kappa_{-n}^{F,G,(n_{\max},a)} N^{f({G^\mfd})}  (\Delta_{\partial G^\mfd})^{i_{1,1},\dots,i_{p,m}}_{i_{1,0},\dots,i_{p,0}}\,,
\end{equs}
and its associated graph amplitudes also admit a Hepp sector expansion. For every cutoff scale $n_{\max}$, we denote by $s_{\bigcdot}^{(n_{\max})}=(h_{\bigcdot}^{(n_{\max})},r_{\bigcdot}^{(n_{\max})},z_{\bigcdot}^{(n_{\max})})$ the trajectory of stationary effective couplings at a certain cutoff constructed in Lemma~\ref{lem:fixedpoint}. Note that it is a trajectory on $\llbracket N^6,n_{\max}\rrbracket$, but we complete it to $n\geqslant N^6$ setting it to $(h_{-n_{\max}}^{(n_{\max})},0,0)$ after $n_{\max}$. We denote the full trajectory of couplings by $t_{\bigcdot}^{(n_{\max})}=(h_{\bigcdot}^{(n_{\max})},r_{\bigcdot}^{(n_{\max})},z_{\bigcdot}^{(n_{\max})},b_{\bigcdot}^{(n_{\max})})$, and again we complete $b_{\bigcdot}$ by 0 after $n_{\max}$. The graph amplitudes have the following Hepp sector expansion:
\begin{equs}
    \Kappa_{-n}^{F,G,(n_{\max},a)}\big(t_{\bigcdot}^{(n_{\max}+a)},t_{\bigcdot}^{(n_{\max})} \big) = \sum_{I}  \Kappa_{I}^{F,G,(n_{\max},a)}\big(t_{\bigcdot}^{(n_{\max}+a)},t_{\bigcdot}^{(n_{\max})} \big)\,,
\end{equs}
where now $I$ and the graph amplitude must satisfy the following restriction: for each of the $p$ copies $\tau_i$ of $\tau$ in $G$, either there is an edge $e\in E^\inte_{\tau_i}$ of scale at least $n_{\max}$ (its propagator is $\Lambda^G_{I,e}=\Gamma^{(+)}_{-i_e}$ for $i_e\geqslant n_{\max}$) or there is a vertex $v\in V^{g,r,z,b}_{\tau_i}$ whose vertex amplitude is the difference of the trajectories of couplings at the two different ultraviolet regularisations: $A^F_{I,v}= c^{(n_{\max}+a)}_{-i_v-1}-c^{(n_{\max})}_{-i_v-1}$ where $c_{-i_v-1}$ denotes either the effective coupling or one of the possible mass terms.

In fact, in the stationary case, with the same notation for stationary cumulants, we have the analogous expansion
\begin{equs}
    \Kappa_{-n}^{S,G,(n_{\max},a)}\big(s_{\bigcdot}^{(n_{\max}+a)},s_{\bigcdot}^{(n_{\max})} \big) = \sum_{I}  \Kappa_{I}^{S,G,(n_{\max},a)}\big(s_{\bigcdot}^{(n_{\max}+a)},s_{\bigcdot}^{(n_{\max})} \big)\,.
\end{equs}
In the above expansion for ultraviolet cutoff differences of the stationary graph amplitudes, if a certain edge is at scale $i_e\geqslant n_{\max}$, we can directly pick a vertex attached to this edge and bound for $c>0$
\begin{equs}
    1\leqslant \big((i_v+1)/ n_{\max}\big)^c\,.
\end{equs}

When we see the difference of two trajectories of couplings, however, we need more information about the couplings. We thus introduce a new topology on sequences of stationary couplings allowing us to probe the ultraviolet convergence.
 \begin{definition}\label{def:topologycouplingswithhUV}
  Fix a scale $N^6\leqslant n \leqslant n_{\max}$, $a\geqslant0$ and $c>0$. We set for $s_{\bigcdot}=(h_{\bigcdot},r_{\bigcdot},z_{\bigcdot})$  
  \begin{equs}
      \|  s^{(n_{\max}+a)}_{-n}- s^{(n_{\max})}_{-n} \|_{-n,c}  \eqdef\; &\big(N^{-5} n^{-c}|h^{(n_{\max}+a)}_{-n}-h^{(n_{\max})}_{-n}|\big)\vee\big( N^{-1}n^{1-c}|\bar r^{(n_{\max}+a)}_{-n}-\bar r^{(n_{\max})}_{-n}|\big)\\&\qquad\vee \big(N^{-1}n^{1-c}|z^{(n_{\max}+a)}_{-n}-z^{(n_{\max})}_{-n}|\big) 
  \end{equs}
and
  \begin{equs}
        \nnorm{  s^{(n_{\max}+a)}_{\bigcdot}-s^{(n_{\max})}_{\bigcdot} }_c \eqdef \;&n_{\max}^{c}\sup_{n_{\max}\geqslant n\geqslant N^6}  \|  s^{(n_{\max}+a)}_{-n}- s^{(n_{\max})}_{-n} \|_{-n,c}\\&\vee n_{\max}^{c} \sup_{n_{\max}\geqslant n\geqslant N^6+1} 
        \big(N^{-5}n^{1-c}|h^{(n_{\max}+a)}_{-n+1}-h^{(n_{\max}+a)}_{-n}-h^{(n_{\max})}_{-n+1}+h^{(n_{\max})}_{-n}|\big)  \,.
  \end{equs}

  We use the analogous notation for trajectories of nonstationary couplings, writing $t_{\bigcdot}=(s_{\bigcdot},b_{\bigcdot})$ and setting  
  \begin{equs}
        \nnorm{  t^{(n_{\max}+a)}_{\bigcdot}-t^{(n_{\max})}_{\bigcdot} }_c \eqdef \;&  \nnorm{  s^{(n_{\max}+a)}_{\bigcdot}-s^{(n_{\max})}_{\bigcdot} }_c\vee n_{\max}^{c} \sup_{n_{\max}\geqslant n\geqslant N^6}  \big(N^{-3}n^{1-c}|b^{(n_{\max}+a)}_{-n}-b^{(n_{\max})}_{-n}|\big) \\&\vee n_{\max}^{c} \sup_{n_{\max}\geqslant n\geqslant N^6+1} 
        \big(N^{-3}n^{2-c}|b^{(n_{\max}+a)}_{-n+1}-b^{(n_{\max}+a)}_{-n}-b^{(n_{\max})}_{-n+1}+b^{(n_{\max})}_{-n}|\big)  \,.
  \end{equs}
\end{definition}
This topology is sufficient to control all the couplings.
\begin{lemma}
  Under the assumption
\begin{equs}
      \nnorm{  s^{(n_{\max}+a)}_{\bigcdot}-s^{(n_{\max})}_{\bigcdot} }_c\leqslant 1\,,
\end{equs}
we have for every $n\leqslant n_{\max}$
\begin{equs}
    |g^{(n_{\max}+a)}_{-n}-g^{(n_{\max})}_{-n} |\leqslant N^{-1}n^{-1+c} n_{\max}^{-c}\,.
\end{equs}
\end{lemma}
\begin{proof}
The proof follows from the fact that we can compare the approximate beta functions: using \eqref{eq:betanminusbeta}, we have for $N^6\leqslant n\leqslant n_{\max}$,
\begin{equs}
    |\beta_{2,-n}^{(n_{\max}+a)}-\beta_{2,-n}^{(n_{\max})}|
    &\leqslant
    |\beta_{2,-n}^{(n_{\max}+a)}-\beta_2|
    +|\beta_{2,-n}^{(n_{\max})}-\beta_2|
    \\
    &\lesssim_L
    L^{-2(n_{\max}+a-n)}+L^{-2(n_{\max}-n)}
    \lesssim_L L^{-2(n_{\max}-n)}\,.
\end{equs}
This entails that we have control on the reference trajectories
\begin{equs}
    \big|
        1/\lambda_{-n}^{(n_{\max}+a)}
        -1/\lambda_{-n}^{(n_{\max})}
    \big|= \log L\big|
       \sum_{k=N^6+1}^{n}
    \big(\beta_{2,-k}^{(n_{\max}+a)}-\beta_{2,-k}^{(n_{\max})}\big)
    \big|
    &\lesssim_L
    \sum_{k=N^6+1}^{n}L^{-2(n_{\max}-k)}
    \lesssim_L L^{-2(n_{\max}-n)}\,.
\end{equs}

Then, observe that we have the algebraic identity
\begin{equs}
    g_{-n}^{(n_{\max}+a)}-g_{-n}^{(n_{\max})}
    ={}&
    -N g_{-n}^{(n_{\max}+a)}g_{-n}^{(n_{\max})}
    \Big(
        1/\lambda_{-n}^{(n_{\max}+a)}
        -1/\lambda_{-n}^{(n_{\max})}
        +h_{-n}^{(n_{\max}+a)}-h_{-n}^{(n_{\max})}
    \Big)\,,
\end{equs}
so combining all the estimates yields
\begin{equs}
    |g_{-n}^{(n_{\max}+a)}-g_{-n}^{(n_{\max})}|
    \lesssim_L
    \frac{1}{Nn^2}
    \Big(
        L^{-2(n_{\max}-n)}+N^5(n/n_{\max})^c
    \Big)
\lesssim_{L,c}
    \frac{1+N^5}{Nn^2}(n/n_{\max})^c\leqslant
      N^{-1}n^{-1+c}n_{\max}^{-c}\,.
\end{equs}
\end{proof}

The provisional conclusion is that, when looking at the cumulants $
    \kappa_p\big(\upxi_{-n}^{\tau,(n_{\max}+a)}-\upxi_{-n}^{\tau,(n_{\max})},\dots,$ $\upxi_{-n}^{\tau,(n_{\max}+a)}-\upxi_{-n}^{\tau,(n_{\max})}\big)$ probing the convergence of the stationary force coefficients, we must consider similar graphical amplitudes, but with an extra factor
    \begin{equs}
        n_{\max}^{-cp}\prod_{i=1}^p\Big(\sum_{v\in V^\inte_{\tau_i}}(i_v+1)^c\Big)\,.
    \end{equs}
We denote by $V_G^{\mathrm{marked}}$ the set of those $p$ internal vertices which are selected. We claim that, when summing over the Hepp sectors, the additional loss at the level of the marked vertices is directly propagated to the overall estimate on the graph amplitude, without creating any new subdivergence. This is proved in the following adaptation of Lemma~\ref{lem:sumHepp2}.
\begin{lemma}\label{lem:sumHepp2bis}
Fix a $\Phi^4$-graph $G\in\mcG_S$, a Hepp sector $J\in\mathrm{Im}(\mfT)$ with $\min J=i_G$, and $0<c<1/4$. We have
    \begin{equs}
        \sum_{\substack{I\\
    \mfT(I)=J}} \prod_{v\in V_{G}^{g,r,z,b}\setminus V_G^{\mathrm{marked}}} i_v(I)^{-1} 
     \prod_{v\in V_G^{\mathrm{marked}}} i_v(I)^{-1+c} 
    \leqslant C^{|G|}
   i_G^{-|V_G^{g,r,z}|+p_Gc+\mathring\ell(G)}\,.
    \end{equs}
\end{lemma}
\begin{proof}

We recall the main ideas of the proof. Summing over the Hepp sectors $I$ with given trimming $\mfT(I)=J$ corresponds to summing over the values of $i_\mu-e_\mu\geqslant1$ for the marginal high graphs $\mu\in\mathring{\CB M}_{G,J}$. The argument was by induction over the high graphs, assuming that for every high graph $\eta$
\begin{equs}
    \sum_{\substack{\{d_\mu\geqslant1\}\\\mu\in{\CB M}_{\eta,I_\eta} }} 
    \prod_{v\in V_{\eta}^{g,r,z,b}} i_v^{-1}\leqslant C^{|\eta|}e_\eta^{-|V^{g,r,z}_\eta|+\ell(I_\eta)}\,.
\end{equs}
In this context, the induction hypothesis becomes 
\begin{equs}
    \sum_{\substack{\{d_\mu\geqslant1\}\\\mu\in{\CB M}_{\eta,I_\eta} }} 
    \prod_{v\in V_{\eta}^{g,r,z}} i_v^{-1}
     \prod_{v\in V_{\eta}^{\mathrm{marked}}} i_v^{c}
    \leqslant C^{|\eta|}e_\eta^{-|V^{g,r,z,b}_\eta|+c|V^{\mathrm{marked}}_\eta|+\ell(I_\eta)}\,.
\end{equs}

To initialise the induction, we used the fact that when $\lambda$ is a marginal leaf, then it has at least two vertices. This is still sufficient here since, for $c<1/4$,
\begin{equs}
   C^{|\lambda|} \sum_{d_\lambda\geqslant1} (e_\lambda+d_\lambda)^{-|V^{g,r,z}_\lambda|+c|V^{\mathrm{marked}}_\lambda|}
   \leqslant  
   C^{|\lambda|}  e_\lambda^{-|V^{g,r,z}_\lambda|+c|V^{\mathrm{marked}}_\lambda|+\ell(I_\lambda)} 
   \,,
\end{equs}
because 
\begin{equs}
    |V^{g,r,z}_\lambda|-c|V^{\mathrm{marked}}_\lambda|\geqslant (1-c)|V^{g,r,z}_\lambda|\geqslant 3|V^{g,r,z}_\lambda|/4>1\,.
\end{equs}

The induction step works in the same way, relying on the following adaptation of \eqref{eq:V-mathringellgeq2}:
\begin{equs}
   |V_\eta^{g,r,z,b}|-c|V^{\mathrm{marked}}_\eta|-\mathring\ell(I_\eta)
   &\geqslant (1-c)|V_\eta^{g,r,z}|-\ell(I_\eta)+1
   \\&\geqslant3|V_\eta^{g,r,z}|/4-\ell(I_\eta)+1\geqslant|V_\eta^{g,r,z}|/4+1 \geqslant3/2\,,
\end{equs}
which is a consequence of \eqref{eq:ellleqd/2} and \eqref{eq:atleast2vertices}, so the proof follows in the same way.
\end{proof}

The consequence of this lemma is that we can construct the stationary counterterms and graph amplitudes obtained when comparing two ultraviolet regularisations in the same way we did for fixed regularisation, expanding the stationary amplitudes over some Hepp sectors and resumming the Hepp sectors. We gather this conclusion in the following proposition.

\begin{proposition}\label{prop:boundcumulFconvergence}
   Fix $n_{\max}\geqslant N^6$, $0<c<1/4$, $a\geqslant0$, and $N^6\leqslant n \leqslant n_{\max}$ ($n\leqslant n_{\max}-1$ for the estimates on the counterterms below). For every $\Phi^4$-graph $G\in\mcG_S$, it holds
   \begin{equs}
\label{eq:estimateheppsectorFinftyconvergence}
   \nnorm{ \Kappa_{-n}^{S,G,(n_{\max},a)}}_{S,-n} &\leqslant n_{\max}^{-cp_G}
         N^{-|V_G^{g}|+|V^{r,z}_G|} C^{|G|}
         L^{-\omega_G n}  n^{-|G|+cp_G+\ell(G)}
         \\&\quad\times  
         \big(1+\nnorm{ s^{(n_{\max})}_{\bigcdot} }+\nnorm{  s^{(n_{\max}+a)}_{\bigcdot} }\big)^{|G|}\big(1+\nnorm{ s^{(n_{\max}+a)}_{\bigcdot}-s^{(n_{\max})}_{\bigcdot} }_c\big)^{p_G}
         \,.
    \end{equs}

Moreover, for every relevant expectation graph (so $p_G=m_G=1$) we have the following estimate on the stability of the mass and wave-function counterterms:
 \begin{equs}
   {}& |  \I_1^k\R_{1}^{-1}\big(\Kappa^{S,G,(n_{\max}+a)}_{-n}-\Kappa^{S,G,(n_{\max}+a)}_{-n-1}\big)- \I_1^k\R_{1}^{-1}\big(\Kappa^{S,G,(n_{\max})}_{-n}-\Kappa^{S,G,(n_{\max})}_{-n-1}\big) | \\
   &\leqslant n_{\max}^{-c}
         N^{-|V_G^{g}|+|V^{r,z}_G|} C^{|G|}L^{(2-k)n}
      n^{-|G|+c+\ell(G)}
         \\&\quad\times  
        \big(1+\nnorm{ s^{(n_{\max})}_{\bigcdot} }+\nnorm{  s^{(n_{\max}+a)}_{\bigcdot} }\big)^{|G|}\big(1+\nnorm{ s^{(n_{\max}+a)}_{\bigcdot}-s^{(n_{\max})}_{\bigcdot} }_c\big)
    \end{equs}
Finally, for every marginal expectation graph (so $p_G=1$ and $m_G=3$) we have the following estimate on the stability of effective coupling counterterms:
 \begin{equs}
   {}& |  \I_3^0\R_{3}^{-1}\big(\Kappa^{S,G,(n_{\max}+a)}_{-n}-\Kappa^{S,G,(n_{\max}+a)}_{-n-1}\big)- \I_3^0\R_{3}^{-1}\big(\Kappa^{S,G,(n_{\max})}_{-n}-\Kappa^{S,G,(n_{\max})}_{-n-1}\big) | \\
   &\leqslant n_{\max}^{-c}
         N^{-|V_G^{g}|+|V^{r,z}_G|} C^{|G|}
      n^{-|G|+c+\ell(G)}
         \\&\quad\times  
         \big(1+\nnorm{ s^{(n_{\max})}_{\bigcdot} }+\nnorm{  s^{(n_{\max}+a)}_{\bigcdot} }\big)^{|G|}\big(1+\nnorm{ s^{(n_{\max}+a)}_{\bigcdot}-s^{(n_{\max})}_{\bigcdot} }_c\big)\,.
    \end{equs}

    On top of the comparison between the cumulants at ultraviolet cutoffs $n_{\max}$ and $n_{\max}+a$, we can also compare the cumulants at fixed cutoff $n_{\max}$ built from two different trajectories of stationary couplings $s_{\bigcdot}$
and $\widetilde s_{\bigcdot}$. In fact, we obtain some similar estimates, but with each occurrence of $\big(1+\nnorm{ s^{(n_{\max})}_{\bigcdot} }+\nnorm{  s^{(n_{\max}+a)}_{\bigcdot} }\big)$ replaced by $\big(1+\nnorm{ s^{(n_{\max})}_{\bigcdot} }+\nnorm{ \tilde s^{(n_{\max})}_{\bigcdot} }\big)$ and each occurrence of $\big(1+\nnorm{ s^{(n_{\max}+a)}_{\bigcdot}-s^{(n_{\max})}_{\bigcdot} }_c\big)$ replaced by $ \nnorm{ s^{(n_{\max})}_{\bigcdot}-\tilde s^{(n_{\max})}_{\bigcdot} }_c$.

Finally, the same statements hold for the non-stationary contributions. In particular we have for every $\Phi^4$-graph $G\in\mcG_F$
   \begin{equs}
\label{eq:estimateheppsectorFinftyconvergencenonstation}
   \nnorm{ \Kappa_{-n}^{F,G,(n_{\max},a)}}_{\infty,-n} &\leqslant n_{\max}^{-cp_G}
         N^{-|V_G^{g}|+|V^{r,z}_G|+3|V^{b}_G|} C^{|G|}
         L^{(3p_G-m_G) n}  n^{-|G|+cp_G+\ell(G)}
         \\&\quad\times  
         \big(1+\nnorm{ t^{(n_{\max})}_{\bigcdot} }+\nnorm{  t^{(n_{\max}+a)}_{\bigcdot} }\big)^{|G|}\big(1+\nnorm{ t^{(n_{\max}+a)}_{\bigcdot}-t^{(n_{\max})}_{\bigcdot} }_c\big)^{p_G}
         \,,
    \end{equs}
and we have the following estimate regarding the stability of the boundary value mass counterterm, for every relevant expectation $G\in\mcG_F$ with $p_G=m_G=1$ and $E_G^\lhc=E_G^\ihc=\emptyset$:
    \begin{equs}
   {}& |  \I_{x_0}^0\I_1^0\R_{x_0,1}^{-1}\big(\Kappa^{R,G,(n_{\max}+a)}_{-n}-\Kappa^{R,G,(n_{\max}+a)}_{-n-1}\big)- \I_{x_0}^0\I_1^0\R_{x_0,1}^{-1}\big(\Kappa^{R,G,(n_{\max})}_{-n}-\Kappa^{R,G,(n_{\max})}_{-n-1}\big) | \\
   &\leqslant n_{\max}^{-c}
         N^{-|V_G^{g}|+|V^{r,z}_G|+3|V^{b}_G|} C^{|G|}
      n^{-|G|+c+\ell(G)}
         \\&\quad\times  
        \big(1+\nnorm{ t^{(n_{\max})}_{\bigcdot} }+\nnorm{  t^{(n_{\max}+a)}_{\bigcdot} }\big)^{|G|}\big(1+\nnorm{ t^{(n_{\max}+a)}_{\bigcdot}-t^{(n_{\max})}_{\bigcdot} }_c\big)
         \,.
    \end{equs}
    Again, we can also compare the cumulants built from different trajectories of couplings $t_{\bigcdot}$, replacing occurrences of $\big(1+\nnorm{ t^{(n_{\max})}_{\bigcdot} }+\nnorm{  t^{(n_{\max}+a)}_{\bigcdot} }\big)$ and $\big(1+\nnorm{ t^{(n_{\max}+a)}_{\bigcdot}-t^{(n_{\max})}_{\bigcdot} }_c\big)$ by $\big(1+\nnorm{ t^{(n_{\max})}_{\bigcdot} }+\nnorm{ \tilde t^{(n_{\max})}_{\bigcdot} }\big)$ and $ \nnorm{ t^{(n_{\max})}_{\bigcdot}-\tilde t^{(n_{\max})}_{\bigcdot} }_c$.
\end{proposition}

A consequence of the estimates on the counterterms is that, following the same steps as in the proof of Lemma~\ref{lem:fixedpoint}, we have for every $0<c<1/4$, $n_{\max}\geqslant N^6$ and every pair of sequences $s_{\bigcdot},\tilde s_{\bigcdot}$ in the centred ball of radius $1/4$ of $\CB B$:
\begin{equs}   
\nnorm{\CB T_{\bigcdot}^
    {(n_{\max})}(s_{\bigcdot})
-\CB T_{\bigcdot}^
    {(n_{\max})}(\tilde s_{\bigcdot})}_c
\leqslant \nnorm{s_{\bigcdot}-\tilde s_{\bigcdot}}_c/2
\end{equs}
and, for every $a\geqslant0$,
\begin{equs}   
\nnorm{\CB T_{\bigcdot}^
    {(n_{\max}+a)}(s_{\bigcdot})
-\CB T_{\bigcdot}^
    {(n_{\max})}( s_{\bigcdot})}_c
\leqslant 2  \,.
\end{equs}
In order to prove the above we rely on the fact that, importantly, for the wave-function, $n^{-2+c}$ is still summable at infinity for $c<1/4$.

These estimates entail that
\begin{equs}
\nnorm{s^{(n_{\max}+a)}_{\bigcdot}-s_{\bigcdot}^{(n_{\max})}}_c
&=
\nnorm{\CB T_{\bigcdot}^
    {(n_{\max}+a)}(s^{(n_{\max}+a)}_{\bigcdot})
-\CB T_{\bigcdot}^
    {(n_{\max})}( s^{(n_{\max})}_{\bigcdot})}_c\\
&\leqslant
\nnorm{s_{\bigcdot}^{(n_{\max}+a)}-s_{\bigcdot}^{(n_{\max})}}_c/2+2\leqslant 4\,.
\end{equs}

We have thus shown that the trajectory of stationary couplings $s_{\bigcdot}^{(n_{\max})}=(h^{(n_{\max})}_{\bigcdot},r^{(n_{\max})}_{\bigcdot},z^{(n_{\max})}_{\bigcdot})$ converges as $n_{\max}$ goes to infinity to a complete trajectory $s_{\bigcdot}=(h_{\bigcdot},r_{\bigcdot},z_{\bigcdot})$ on $\{-\infty,\dots,-N^6\}$. We state this as a lemma.
\begin{lemma}
Fix $0<c<1/4$. The truncated trajectory of stationary couplings $s^{(n_{\max})}_{\bigcdot}$ which was constructed in Lemma~\ref{lem:fixedpoint} converges as $n_{\max}\nearrow\infty$ to a limit $s_{\bigcdot}=(h_{\bigcdot},r_{\bigcdot},z_{\bigcdot})$ at rate given by
\begin{equs}\label{eq:rateconcouplings}
    \nnorm{s^{(n_{\max})}_{\bigcdot}-s_{\bigcdot}}_c\leqslant 4\,,
\end{equs}
and the limiting trajectory satisfies 
\begin{equs}
    \nnorm{s_{\bigcdot}}\leqslant 1/4\,.
\end{equs} 

\end{lemma}

Now that we established the convergence of the stationary couplings, let us investigate the convergence of the trajectory of couplings $b_{\bigcdot}^{(n_{\max})}$. It turns out that, due to the absence of contractivity of the linear evolution of $b_{\bigcdot}$ (see the discussion around \eqref{eq:nocontractionforb}), $b_{\bigcdot}^{(n_{\max})}$ will converge very slowly, at rate prescribed by its linear evolution. This is proved in the following lemma.
\begin{lemma}
For every $0<c\leqslant 6/(N+8)$, $a\geqslant0$ and $N^6\leqslant n\leqslant n_{\max}$,
\begin{equs}
    n^{2}|b^{(n_{\max}+a)}_{-n+1}-b^{(n_{\max}+a)}_{-n}-b^{(n_{\max})}_{-n+1}+b^{(n_{\max})}_{-n}|\vee
 n|b_{-n}^{(n_{\max}+a)}-b_{-n}^{(n_{\max})}|
 &\leqslant N^3
 ({n}/{n_{\max}})^{c}/4\,.
 \label{eq:b-cut-bound}\qquad
\end{equs}
In particular, at every fixed scale $-n$, $b_{-n}^{(n_{\max})}$
converges as $n_{\max}\nearrow\infty$ to a limit $b_{-n}$ and the full trajectory $t_{\bigcdot}=(s_{\bigcdot},b_{\bigcdot})$ satisfies the convergence rate
\begin{equs}
    \nnorm{t^{(n_{\max})}_{\bigcdot}-t_{\bigcdot}}_{c}\leqslant 4
\end{equs}
and the estimate
\begin{equs}
    \nnorm{t_{\bigcdot}}\leqslant 1/4\,.
\end{equs} 
\end{lemma}
\begin{proof}
    As for the construction of the trajectory, the starting point is the identity obtained by iterating the flow equation. Subtracting the expressions of $b_{-n}^{(n_{\max}+a)}$ and $b_{-n}^{(n_{\max})}$ coming from \eqref{eq:expressionofbiterated} and using $b_{-n_{\max}}^{(n_{\max})}=0$, we have the following exact identity
\begin{equs}
 {}b_{-n}^{(n_{\max}+a)}-b_{-n}^{(n_{\max})}
 &=\Big(\prod_{j=n+1}^{n_{\max}}
 \big(1+\gamma_{-j}^{(n_{\max})}\log L N
 g_{-j}^{(n_{\max})}\big)\Big)
 b_{-n_{\max}}^{(n_{\max}+a)}
 \\
 &\quad+\sum_{k=n+1}^{n_{\max}}
 \Big(\prod_{j=n+1}^{k-1}
 \big(1+\gamma_{-j}^{(n_{\max})}\log L N
 g_{-j}^{(n_{\max})}\big)\Big)
 \\
 &\qquad\times\Big(
 N\log L
 \big(
 \gamma_{-k}^{(n_{\max}+a)}g_{-k}^{(n_{\max}+a)}
 -\gamma_{-k}^{(n_{\max})}g_{-k}^{(n_{\max})}
 \big)b_{-k}^{(n_{\max}+a)}
 \\
 &\qquad\qquad+
 \CB R_{-k}^{b,(n_{\max}+a)}
 \big(t_{\bigcdot}^{(n_{\max}+a)}\big)
-
 \CB R_{-k}^{b,(n_{\max})}
 \big(
 t_{\bigcdot}^{(n_{\max})}\big)
 \Big)\,.
\end{equs}
Note that the presence of the first contribution is due to the fact that $b_{-n_{\max}}^{(n_{\max}+a)}$ is not necessarily null. In fact, it is going to be the contribution responsible for the slow convergence rate of $b_{\bigcdot}$.

The last contribution involves the convergence rate of the remainder term for the flow of $b_{\bigcdot}$. We need to be slightly careful with this term. Indeed, with some naive estimates, we only have 
\begin{equs}
    \big|\CB R_{-k}^{b,(n_{\max}+a)}\big(t_{\bigcdot}^{(n_{\max}+a)}\big)-\CB R_{-k}^{b,(n_{\max})}\big(t_{\bigcdot}^{(n_{\max})}\big)\big|\lesssim_L N^{3/2} k^{-2}(k/n_{\max})^{6/(N+8)}\,.
\end{equs}
In fact, we claim that we have the more accurate convergence rate
\begin{equs}
    \begin{aligned}
    \label{eq:betterconvergenceforremainderb}
    \big|\CB R_{-k}^{b,(n_{\max}+a)}\big(t_{\bigcdot}^{(n_{\max}+a)}\big)-&\CB R_{-k}^{b,(n_{\max})}\big(t_{\bigcdot}^{(n_{\max})}\big)\big|\\&\lesssim_L N^{3/2} k^{-2}(k/n_{\max})^{1/8}+N^{6}k^{-3}(k/n_{\max})^{6/(N+8)}\,.
  \end{aligned}
\end{equs}
The above estimate is obtained repeating the proof of Lemma~\ref{lem:flowb}. Indeed, the only counterterms which were in $1/n^2$ and not $1/n^3$ also turn out to be independent from $b_{\bigcdot}$: they only depend on the stationary couplings $s_{\bigcdot}$ and thus enjoy the fast convergence rate of the stationary couplings and counterterms (see \eqref{eq:rateconcouplings}). On the other hand, the counterterms of order $n^{-3}$ depend on $b_{-i}$ for $i\geqslant n+1$ so we can assume that by induction we already control their rate of convergence.

Moreover, using \eqref{eq:gammanminusgamma} and the ultraviolet
stability of the stationary coupling, we have
\begin{equs}
 N\big|
 \gamma_{-k}^{(n_{\max}+a)}g_{-k}^{(n_{\max}+a)}
 -\gamma_{-k}^{(n_{\max})}g_{-k}^{(n_{\max})}
 \big|
 &\lesssim_L k^{-1}\Big(
 L^{-2(n_{\max}-k)}
 +({k}/{n_{\max}})^{1/8}\Big)
 \\
 &\lesssim_L k^{-1}
({k}/{n_{\max}})^{1/8}\,.
\end{equs}
Therefore, using \eqref{eq:lineartermforflowb},
\eqref{eq:betterconvergenceforremainderb} and the fact that
$|b_{-k}^{(n_{\max}+a)}|\lesssim_L N^{5/2}/k$ (we obtained this result as an intermediate step in the proof of Lemma~\ref{lem:b-downward}), we obtain
\begin{equs}
 |b_{-n}^{(n_{\max}+a)}&-b_{-n}^{(n_{\max})}|
 \\
 &\lesssim_L N^{5/2} n_{\max}^{-1}
 ({n_{\max}}/n)^{(N+2)/(N+8)}
 \\
 &\quad+\sum_{k=n+1}^{n_{\max}}
 ( k/n)^{(N+2)/(N+8)}
 \Big({N^{5/2}}k^{-2}
 ( k/{n_{\max}})^{1/8}
 +{N^6}{k^{-3}}
 ( k/{n_{\max}})^{6/(N+8)}\Big)
 \\
 &={N^{5/2}}n^{-1}
 ( n/{n_{\max}})^{6/(N+8)}
 \Big(1+\sum_{k=n+1}^{n_{\max}}
 \big(k^{-1}
 ( k/{n_{\max}})^{1/8-6/(N+8)}
 +{N^{7/2}}k^{-2}\big)\Big)
 \\
 &\lesssim_L
 {N^{5/2}}n^{-1}
 ( n/{n_{\max}})^{6/(N+8)}
 (1+N^{-5/2})
 \\
 &\leqslant
 {N^3}n^{-1}
 ( n/{n_{\max}})^{6/(N+8)}/4\,.
\end{equs}

To conclude, the ultraviolet convergence of $b^{(n_{\max})}_{-n+1}-b^{(n_{\max})}_{-n}$ is proved similarly.
\end{proof}

Now that all the couplings are under control, we can conclude regarding the $L^p_\omega$ convergence of the effective force coefficients. We have the analogous statement to Lemma~\ref{lem:upperboundcumul} regarding convergence.
\begin{lemma}\label{lem:upperboundcumulconvergence}
     For every $p\geqslant1$, $0<c\leqslant 6/(N+8)$, $\tau\in\mfT_{o\geqslant1}$, $a\geqslant0$ and $n_{\max}\geqslant n\geqslant N^6$, we have the upper bound
    \begin{equs}
        \begin{aligned}
        \label{eq:finalfinalboundcumulconveggence}
      \Big\| w_{-n}^{{\tau^p}} &\big|(K_{-n}^{{\tau^p}})^2\kappa_p\big(\upzeta_{-n}^{\tau,(n_{\max}+a)}-\upzeta_{-n}^{\tau,(n_{\max})},\dots,\upzeta_{-n}^{\tau,(n_{\max}+a)}-\upzeta_{-n}^{\tau,(n_{\max})}\big) \big|_{\op}\Big\|_{L^\infty_x L^1_y} \\
    &\qquad\leqslant
   n_{\max}^{-pc}  C^{p|\tau|} L^{p(3-m_\tau)n}\sum_{G^\mfd\in \mcG^\rmd_F(\tau^p)}  N^{-k({G^\mfd})+1-p(1+m_\tau)/2+|V_G^{r,z}|+3|V^b_G|} n^{-p|\tau|+pc+\ell(G)}\,.\qquad
     \end{aligned}
\end{equs}
\end{lemma}

\section{Deterministic analysis}\label{sec:4}

This section is dedicated to the deterministic construction of the solution. We start in Section~\ref{sec:Kolmogorov} with a Kolmogorov argument allowing us to use our bound on graph amplitudes to control the probabilistic $L^q$-norms of the force coefficients $\upzeta^\tau_{-n}$ for $|\tau|\leqslant n$. This is the multiscale Kolmogorov argument. In Section~\ref{sec:goodeven}, we convert this probabilistic control into the choice of a good event where the force coefficients are under control. It is on this event that we will be able to control the effective force in Section~\ref{sec:effectiveforce}, and then in Section~\ref{sec:constructsolution} that we will obtain some upper bound on some logarithmic H\"older-Besov norm of the solution. 

\subsection{Kolmogorov argument}\label{sec:Kolmogorov}

The aim of the present section is to relate the probabilistic $L^q$-norm of some force coefficient $(\upzeta^\tau_{-n})$ to its cumulants equipped with a certain topology.

 We now need to relate the operator norm of its cumulants to the moments of the operator norm of a certain force coefficient. This is achieved through a Kolmogorov-type argument which is carried out in the present section.

For $q\geqslant2$ even, recall the relation between the probabilistic $L^q$-norm and the cumulants:
\begin{equs}
   \|\upxi\|_{L^q_\omega}^q= \E[\upxi^{q}]=\sum_{\pi\in\CB P([q]) } \prod_{i\in [|\pi|]} \kappa_{|\pi_i|}(\upxi,\dots,\upxi)\,,
\end{equs}
where $\pi=(\pi_1,\dots,\pi_{|\pi|})$ runs over all partitions of $[q]$.

When $\upxi^m$ is a random multilinear operator $\upxi^m:(\R^N)^{m}\rightarrow \R^N$, the above relation implies that
\begin{equs}\label{eq:fromsupoutsidetocum}
    \sup_{\substack{u_0,\dots,u_m\\
        |u_i|_{\ell^2}=1}}\| \langle u_0, \upxi^m(u_1,\dots,u_m)\rangle\|_{L^q_\omega} \leqslant \Big(\sum_{\pi\in\CB P([q]) } \prod_{i\in [|\pi|]} |\kappa_{|\pi_i|}(\upxi^m,\dots,\upxi^m)|_{\op}\Big)^{1/q}\,.
\end{equs}
A consequence of the above observation is that we need a Kolmogorov-type argument in order to control the probabilistic norm of the operator norm, allowing us to push the supremum inside the expectation. This is done in the following lemma.
\begin{lemma}\label{lem:kolmofornormop}
   Fix a random multilinear operator $\upxi^m:(\R^N)^{m}\rightarrow \R^N$. There exists a universal constant $c_m>1$ depending on $m$ only such that 
    \begin{equs}
        \| |\upxi^m|_{\op} \|_{L^q_\omega} \lesssim e^{c_mN/q} \Big(\sum_{\pi\in\CB P([q]) } \prod_{i\in [|\pi|]} |\kappa_{|\pi_i|}(\upxi^m,\dots,\upxi^m)|_{\op}\Big)^{1/q}\,.
    \end{equs}
\end{lemma}
\begin{proof}
    Our starting point is \eqref{eq:fromsupoutsidetocum}. As often when performing Kolmogorov type arguments, we replace the supremum over the sphere by a maximum over a lattice. Take a lattice of mesh $\delta$ of the sphere $\S^{N-1}$, and fix some points $v_0,\dots,v_m$ which are at a distance $\delta$ from $u_0,\dots,u_m$. By a telescoping argument, we have
\begin{equs}
    | \langle u_0, \upxi^m(u_1,\dots,u_m)\rangle|\leqslant| \langle v_0, \upxi^m(v_1,\dots,v_m)\rangle|+(m+1)\delta |\upxi^m|_{\op}
\end{equs}
Taking $\delta$ small enough, we can subsume $(m+1)\delta |\upxi^m|_{\op}$ inside the left-hand side and get 
\begin{equs}
    |\upxi^m|^q_{\op}\leqslant 2^q \max_{\text{\scriptsize{lattice of mesh $\delta$}}}| \langle v_0, \upxi^m(v_1,\dots,v_m)\rangle|^q
\leqslant 2^q\sum_{\text{\scriptsize{lattice of mesh $\delta$}}}| \langle v_0, \upxi^m(v_1,\dots,v_m)\rangle|^q\,.
\end{equs}
We can now take the expectation on both sides, and commute with the sum over the points of the lattice on the right-hand side. Then, the right-hand side can be bounded by a sum over products of operator norms of cumulants using the moment-to-cumulants relation.

To conclude the proof, we must estimate the size of the lattice of mesh $\delta$. It turns out that this size is exponential in $N$, since the $Q$ balls of radius $\delta/2$ must all fit in the ball of radius $(1+\delta/2)$ of $\R^N$, so $Q\lesssim (1+\delta/2)^N/(\delta/2)^N\lesssim e^{N/\delta}\lesssim e^{(m+1)N}$.
\end{proof}

In practice, we are interested in some random fields $\upxi^m(x,y_{1:m})$, and we aim to take a total variation norm in $y_{1:m}$. To lighten the notation, we write
\begin{equs}
   \| \upxi^m\|_{L^\infty_x L^1_y} \equiv  \sup_{x\in\R\times\T^4}\||\upxi^m(x,y_{1:m})|_{\op} \|_{\mathrm{TV}_y}
\end{equs}
We have the following moment-to-cumulants relation for multilinear-operator-valued random fields.
\begin{lemma}\label{lem:mainkolmo}
Fix $m\leqslant3$ and write 
\begin{equs}
    w^m_{-n}(x,y_{1:m}) &\eqdef 1+L^{20n}\St(x,y_{1:m})^{20}\,,
\\
    K_{-n}^{(m+1)}&\eqdef K_{-n} \otimes (K_{-n}^*)^{\otimes m}\,.
\end{equs}
For every $q\geqslant2$ even, uniform in $n\geqslant0$, it holds
    \begin{equs}
          \| \langle x_0\rangle^{-2/q}& K_{-n}^{(m+1)}\upxi^m\|_{L^q_\omega L^\infty_x L^1_y} \\&\lesssim e^{c_mN/q}L^{6n/q}\Big(\sum_{\pi\in\CB P([q]) } \prod_{i\in [|\pi|]}  \Big\| (w^{m}_{-n})^{\otimes|\pi_i|}(x^{|\pi_i|},y^{|\pi_i|}) |\kappa_{|\pi_i|}\big( \upxi^m,\dots, \upxi^m\big)(x^{|\pi_i|},y^{|\pi_i|})|_{\op}\Big\|_{L^\infty_x L^1_y}\Big)^{1/q}
    \,.
    \end{equs}
\end{lemma} 
\begin{proof}
Using Lemma~\ref{lem:kolmofornormop}, commuting the $L^\infty L^1_y$ norm with the probabilistic $L^q$ norm and writing $\widetilde K^{(m+1)}_{-n}= (\Id\otimes (K^*_{-n})^{\otimes m})$, we obtain
\begin{equs}
    \| &\langle x_0\rangle^{-2/q} K_{-n}^{(m+1)}\upxi^m\|_{L^q_\omega L^\infty_x L^1_y} \\&\lesssim L^{6n/q}  \|  \langle x_0\rangle^{-2/q}\widetilde K_{-n}^{(m+1)}\upxi^m\|_{L^q_\omega L^q_x L^1_y} \lesssim L^{6n/q}  \|  \langle x_0\rangle^{-2/q}\widetilde K_{-n}^{(m+1)}\upxi^m\|_{ L^q_x L^1_y L^q_\omega} \\&\lesssim 
    e^{c_mN/q}L^{6n/q} \Big\|
    \langle x_0\rangle^{-2/q}
    \Big(\sum_{\pi\in\CB P([q]) } \prod_{i\in [|\pi|]} |\kappa_{|\pi_i|}\big(\widetilde K_{-n}^{(m+1)}\upxi^m(x,y_{1:m}),\dots,\widetilde K_{-n}^{(m+1)}\upxi^m(x,y_{1:m})\big)|_{\op}\Big)^{1/q}\Big\|_{L^q_x L^1_y}
    \\
    &\lesssim 
    e^{c_mN/q}L^{6n/q} L^{-6mn} \Big\|\Big(\sum_{\pi\in\CB P([q]) } \prod_{i\in [|\pi|]} \big(w^{m}_{-n}(x,y_{1:m})\big)^{|\pi_i|} |\kappa_{|\pi_i|}\big(\widetilde K_{-n}^{(m+1)}\upxi^m(x,y_{1:m}),\dots,\widetilde K_{-n}^{(m+1)}\upxi^m(x,y_{1:m})\big)|_{\op}\Big)^{1/q}\Big\|_{L^\infty_x L^\infty_y}
 \\
    &\lesssim 
    e^{c_mN/q}L^{6n/q} L^{-6mn}\Big(\sum_{\pi\in\CB P([q]) } \prod_{i\in [|\pi|]}  \Big\| (w^{m}_{-n})^{\otimes|\pi_i|}(x^{|\pi_i|},y^{|\pi_i|}) |\kappa_{|\pi_i|}\big(\widetilde K_{-n}^{(m+1)}\upxi^m,\dots,\widetilde K_{-n}^{(m+1)}\upxi^m\big)(x^{|\pi_i|},y^{|\pi_i|})|_{\op}\Big\|_{L^\infty_x L^\infty_y}\Big)^{1/q}
    \\
    &\lesssim 
    e^{c_mN/q}L^{6n/q}\Big(\sum_{\pi\in\CB P([q]) } \prod_{i\in [|\pi|]}  \Big\| (w^{m}_{-n})^{\otimes|\pi_i|}(x^{|\pi_i|},y^{|\pi_i|}) |\kappa_{|\pi_i|}\big( \upxi^m,\dots, \upxi^m\big)(x^{|\pi_i|},y^{|\pi_i|})|_{\op}\Big\|_{L^\infty_x L^1_y}\Big)^{1/q}
    \,.
\end{equs}
Above, we used the integrability of $\langle x_0\rangle^{-2}$ in time and of $(w_{0}^m)^{-1}$ in $y_{1:m}$. In the first inequality, we performed a Sobolev embedding in $x$, and in the last inequality in $y$.
    \end{proof}

The moment-to-cumulants relation for $\upzeta^\tau_{-n}$ being now established, the next step is to evaluate the cumulant contribution. Recall that in Proposition~\ref{prop:bestrepreesntation}, we gave a representation of the cumulant $\kappa_p(\upzeta_{-n}^\tau,\dots,\upzeta_{-n}^\tau)$ expressed as a sum indexed by connected $\Phi^4$-graphs.

In turn, we will thus express the upper bound on moments as a sum indexed by non-connected graphs.
\begin{definition}
    For $\tau\in\mfT$ and $1\leqslant c\leqslant q$, we denote by 
    \begin{equs}
        \overline\mcG^\rmd_F(\tau^q,c)
    \end{equs}
    the set of all possibly disconnected graphs $G^\mfd$ whose $c$ connected components $(G^{\mfd_i}_i)_{i\in[c]}$ are in $\mcG^\rmd_F(\tau^{p_i})$ for some $1\leqslant p_i\leqslant q$ with $\sum_{i\in[c]}p_i=q$. 
\end{definition}

With this notation at hand, we are ready to rewrite the counterpart of Lemma~\ref{lem:upperboundcumul} for moments.
\begin{lemma}\label{lem:frommomentstosumgrphas}
For every $q\geqslant2$ even, $\tau\in\mfT_{o\geqslant1}$ with $m_\tau\leqslant3$ and $n\geqslant N^6$, the cumulants of the force coefficients are controlled as
\begin{equs}
    \sum_{\pi\in\CB P([q]) }& \prod_{i\in [|\pi|]}  \Big\| w^{{\tau^{p_i}}}_{-n} |(K_{-n}^{{\tau^{p_i}}})^2\kappa_{p_i}\big( \upzeta_{-n}^\tau,\dots, \upzeta^\tau_{-n}\big)|_{\op}\Big\|_{L^\infty_x L^1_y}
\\&\leqslant C^{q|\tau|}L^{q(3-m_\tau)n} N^{-q|V_\tau^g|}  \\&\quad\times\sum_{k,\ell,c}  N^{c-q(1+m_\tau)/2+q|V_\tau^g|+q|V_\tau^{r,z}|+3q|V_\tau^b|-k} n^{-q|\tau|+\ell} \; \#\Big\{ G^\mfd\in\overline \mcG^{\rmd}_F(\tau^q,c):\ell_G=\ell\;\text{and}\; k({G^\mfd})=k\Big\}    \,,
    \end{equs}
    where on the left-hand side we set $p_i\eqdef |\pi_i|$ and on the right-hand side $k$ and $\ell$ run over their admissible values so, in particular $k\vee\ell\leqslant q|\tau|$ and $c\leqslant q$.

Consequently, we have the Kolmogorov type estimate
\begin{equs}
    \begin{aligned}
        \label{eq:firstconclusionkolmo}
          \|  &\big(K_{-n}^{(m_\tau+1)}\big)^3\upzeta_{-n}^\tau\|_{L^q_\omega L^\infty_x L^1_y((\R_{\leqslant1}\times \T^4)^{m_\tau+1})} \\&\leqslant  C^{|\tau|} N^{-|V_\tau^g|}e^{c_{m_\tau}N/q}L^{6n/q}L^{(3-m_\tau)n}\\&\quad\times\Big(\sum_{k,\ell,c}  N^{c-q(1+m_\tau)/2+q|V_\tau^g|+q|V_\tau^{r,z}|+3q|V_\tau^b|-k} n^{-q|\tau|+\ell} \; \#\Big\{ G^\mfd\in\overline \mcG^{\rmd}_F(\tau^q,c):\ell_G=\ell\;\text{and}\; k({G^\mfd})=k\Big\} \Big)^{1/q}
    \,.
    \end{aligned}
    \end{equs}

\end{lemma}
\begin{proof}
       The first claim follows writing the sum over the partitions as a sum over disconnected graphs, and using Lemma~\ref{lem:upperboundcumul}.
  
To prove \eqref{eq:firstconclusionkolmo}, we used the first claim and Lemmas~\ref{lem:kolmofornormop} and \ref{lem:mainkolmo}. Note that we took the freedom to eliminate the weight $\langle x_0\rangle^{-2/q}$ from Lemma~\ref{lem:mainkolmo}, which is spurious since the effective force coefficients are supported on positive times, and we only consider $x_0\leqslant1$.
\end{proof}

Now that we are done with combinatorial estimates, we are ready to give the conclusion of the Kolmogorov analysis, which is obtained by applying Corollary~\ref{coro:endcombinatorics} to \eqref{eq:firstconclusionkolmo}.

\begin{proposition}
Denote by $C_\Gamma(L)>0$ the constant which is such that for every $n\geqslant0$
\begin{equs}
   \|
     K_{-n+1}^{-6}
      \Gamma_{-n+1}\|_{\CB L(L^\infty)} \leqslant C_\Gamma(L)L^{-2(n-1)}
\end{equs}
 and introduce the radius
    \begin{equs}\label{eq:defrn}
        r_n\eqdef C_\Gamma(L)\sqrt{n} L^{n}
    \end{equs}

    We also introduce the short-hand notation
\begin{equs}
   \|\upxi^{m}_{-n} \|_{-n}\eqdef     \|  |\big(K_{-n}^{(m+1)}\big)^3\upxi_{-n}^{m}|_{\op}\|_{L^\infty_x L^1_y(([0,1]\times \T^4)\times (\R_{\leqslant1}\times \T^4)^{m})}
\end{equs}
for functions of variable $(x,y)$ with $y=(y_i)_{i\in [m]}$ which are multilinear operators $(\R^N)^{m}\rightarrow \R^N$.

    Fix $\tau\in\mfT_{o\geqslant 1}$ with $m_\tau\leqslant 3$, $1\leqslant d\equiv |\tau|\leqslant n$, and take $q$ even of order $n/|\tau|\geqslant 1$ (for instance $q=2\lceil 16+n/d\rceil$). Then, for every $n_{\max}\geqslant n\geqslant  N^6$ we have the moment bound
  \begin{equs}
           \label{eq:momentbound}
      \big  \|  \|  &\upzeta_{-n}^{\tau,(n_{\max})}\|_{ -n} \big\|_{L^q_\omega}\leqslant  (C/N)^{|\tau|}  \sqrt{n} L^{3n}  r_n^{-m_\tau}\,,
 \end{equs}
     with $C=C(L)>0$ universal depending on $L$ only.

     Moreover, given $a\geqslant0$ and $0<c\leqslant 6/(N+8)$, we have the moment bound ensuring ultraviolet stability:
      \begin{equs}
     \big   \|  \|  &\upzeta_{-n}^{\tau,(n_{\max}+a)}-\upzeta_{-n}^{\tau,(n_{\max})}\|_{ -n} \big\|_{L^q_\omega}\leqslant n_{\max}^{-c}  (C/N)^{|\tau|}  n^{1/2+c} L^{3n}  r_n^{-m_\tau}\,,
 \end{equs}

In particular, for every fixed $n$ and $\tau$ of size smaller than $n$,
the family $(\upzeta_{-n}^{\tau,(n_{\max})})_{n\leqslant n_{\max}}$
is Cauchy in $L^q_\omega$ with respect to the norm
$\|\bigcdot\|_{-n}$, and the limiting sequence $(\upzeta_{-n}^{\tau})$ satisfies 
\begin{equs} \label{eq:momentboundconvergence}
    \big\|
       \|
          \upzeta_{-n}^{\tau,(n_{\max})}
          -\upzeta_{-n}^{\tau}
      \|_{-n}
    \big\|_{L^q_\omega}
    \leqslant
    n_{\max}^{-c}(C/N)^{|\tau|}
    n^{1/2+c}L^{3n}r_n^{-m_\tau}\,.
\end{equs}
In particular, the force coefficients converge in probability as $n_{\max}\nearrow\infty$.

\end{proposition}
\begin{proof}
    With \eqref{eq:firstconclusionkolmo} and Corollary~\ref{coro:endcombinatorics}, we have all the needed ingredients. Now that $q$ is of order $n/|\tau|$ and $m_\tau$ is bounded we can absorb the contributions $e^{c_{m_\tau} N/q}\leqslant e^{cN^2/q}\leqslant e^{cn/q}\leqslant C^{|\tau|}$ as well as $L^{6n/q}\leqslant L^{c|\tau|}$. Finally, the sum over $k,\ell,c$ is estimated in \eqref{eq:combinatorialsum}.
    
    To conclude, to establish convergence, we rely on the adaptation of Lemma~\ref{lem:frommomentstosumgrphas} based on Lemma~\ref{lem:upperboundcumulconvergence}.
\end{proof}

Besides the force coefficients indexed by trees, we need to control the trajectory of Gaussians defined below.
\begin{definition}
    For every $N^6\leqslant n\leqslant n_{\max}$, we define the trajectory of Gaussians
    \begin{equs}
    \X_{-n}^{(n_{\max})} \eqdef \sqrt2(G_{-n}-G_0)\xi
    \end{equs}
starting from $ \X_{-n_{\max}}^{(n_{\max})} = \X^{(n_{\max})}$. It is chosen in such a way that in view of the definitions of the translated and effective forces $T$ and $F$ and of the explicit expression \eqref{eq:fromStoT} the translated and effective forces $T^{(n_{\max})}_{-n}$ and $F^{(n_{\max})}_{-n}$ are functions of $v+ \X^{(n_{\max})}_{-n}$. 
\end{definition}
Moment bounds on the trajectory of Gaussians are straightforward, and we omit their proof.
\begin{lemma}
    Fix $q\geqslant 1$, $a\geqslant0$, $0<c<1/4$ and $N^6\leqslant n\leqslant n_{\max}$. We have the moment bounds
    \begin{equs}\label{eq:momentboundlollipop}
         \| \X^{(n_{\max})}_{-n}\|_{L^q_\omega L^\infty([0,1]\times\T^4,\ell^2_N)}&\lesssim_L (\sqrt q+ \sqrt N+\sqrt n)L^n\,,\\
         \label{eq:momentboundlollipopstability}
           \| \X^{(n_{\max}+a)}_{-n}-\X^{(n_{\max})}_{-n}\|_{L^q_\omega L^\infty([0,1]\times\T^4,\ell^2_N)}&\lesssim_L (n/n_{\max})^c(\sqrt q+ \sqrt N+\sqrt n)L^n\,.
    \end{equs}
\end{lemma}

\subsection{Definition of the good event}\label{sec:goodeven}

In this section, we introduce the event on which the solution is constructed, and we show that it is an event of high probability.

\begin{definition}

    Fix $n_{\max}\geqslant n_{\min}\geqslant N^6$. For every $m,d\geqslant0$, we denote by $\mfT^{m,d}$ the set of those trees $\tau$ in $\mfT$ with $m_\tau=m$ and $|\tau|=d$. We introduce the events
\begin{equs}
    \Omega^{\upzeta,(n_{\max})}_{n_{\min}} &\eqdef
    \bigcap_{ n_{\max}\geqslant n\geqslant n_{\min}}\bigcap_{d\leqslant n}\bigcap_{m\leqslant 3} \bigcap_{\tau\in\mfT^{m,d}}\Big\{ \|  \upzeta_{-n}^{\tau,(n_{\max})}\|_{ -n}\leqslant  N^{-3(|\tau|\vee1)/4} \sqrt{n} L^{3n} r_n^{-m_\tau} \Big\}\,,\\
      \Omega^{\upzeta}_{n_{\min}} &\eqdef
    \bigcap_{n\geqslant n_{\min}}\bigcap_{d\leqslant n}\bigcap_{m\leqslant 3} \bigcap_{\tau\in\mfT^{m,d}}\Big\{ \|  \upzeta_{-n}^{\tau}\|_{ -n}\leqslant \tfrac12  N^{-3(|\tau|\vee1)/4} \sqrt{n} L^{3n} r_n^{-m_\tau} \Big\}\,,\\
    \Omega^{\smallX,(n_{\max})}_{n_{\min}} &\eqdef
    \bigcap_{n_{\max}\geqslant n\geqslant n_{\min}} \Big\{  \| \X^{(n_{\max})}_{-n}\|_{L^\infty([0,1]\times\T^4,\ell^2_N)}\leqslant N^{1/5} \sqrt{n} L^{n} \Big\}\,,
    \\
    \Omega^{\smallX}_{n_{\min}} &\eqdef
    \bigcap_{n\geqslant n_{\min}} \Big\{  \| \X_{-n}\|_{L^\infty([0,1]\times\T^4,\ell^2_N)}\leqslant \tfrac 12 N^{1/5} \sqrt{n} L^{n} \Big\}\,,
\end{equs}
and denote by
\begin{equs}
   \Omega^{(n_{\max})}_{n_{\min}} \eqdef\Omega^{\zeta,(n_{\max})}_{n_{\min}}\cap\Omega^{\smallX,(n_{\max})}_{n_{\min}}\quad\text{and}\quad   \Omega_{n_{\min}} \eqdef\Omega^{\zeta}_{n_{\min}}\cap\Omega^{\smallX}_{n_{\min}}
\end{equs}
the good events on which we will construct the regularised solution and the solution.
\end{definition}

\begin{proposition}
For every $n_{\min}\geqslant N^6$, the probability of the good event is bounded as 
    \begin{equs}\label{eq:probagoodevent}
        \P[  \Omega_{n_{\min}}] \wedge \inf_{n_{\max}\geqslant n_{\min}}  \P[  \Omega^{(n_{\max})}_{n_{\min}}] \geqslant 1-L^{- \sqrt{\log N} n_{\min}}\,.
    \end{equs}

    Moreover, we have
    \begin{equs}\label{eq:halfconvergenceenproba}
\lim_{n_{\max}\nearrow\infty}
\P[
\Omega_{n_{\min}}\setminus\Omega^{(n_{\max})}_{n_{\min}}
]=0\,.
    \end{equs}
\end{proposition}
\begin{proof}

We first handle the event $\Omega^\zeta_{n_{\min}}$ (the proof for $\Omega^{\zeta,(n_{\max})}_{n_{\min}}$ is similar). We start by considering the force coefficients with $o_\tau\geqslant1$. We need to lighten a bit the notation, so we denote by
\begin{equs}
    a_{n,\tau}\eqdef
    N^{-3|\tau|/4}\sqrt n\,L^{3n}r_n^{-m_\tau}
\end{equs}
the threshold.

We will use the moment bound \eqref{eq:momentbound} with 
\begin{equs}
    q=q(n,d)\eqdef 2\Big\lceil 16+\frac nd\Big\rceil\,,
\end{equs}
where here and throughout the proof we write $d\equiv |\tau|$. In particular, $q\geqslant32$ and $qd$ is comparable to $n$.

Denote by $\Omega^{\zeta,c}_{n,\tau}$ the event that the required inequality for $\upzeta^\tau_{-n}$ fails for some $n\geqslant n_{\min}$.
Markov's inequality and the moment bounds \eqref{eq:momentbound} give
\begin{equs}
    \P[\Omega^{\zeta,c}_{n,\tau}]
    &\leqslant
    \P\big[ \|\upzeta_{-n}^{\tau}\|_{-n}>\tfrac12a_{n,\tau}\big]\leqslant
    (C/N^{1/4})^{dq}
   \leqslant
    N^{-dq/8} \leqslant
    N^{-n/4}\,.
\end{equs}

Therefore, denoting by $\Omega^{\zeta,c}_{n_{\min},o\geqslant1}$ the event that one of the required inequalities fails for some force coefficient of positive order and bounding by $C^d$ the number of trees of size $d$, we have shown that
\begin{equs}
    \P[\Omega^{\zeta,c}_{n_{\min},o\geqslant1}]
    &\leqslant
    \sum_{n\geqslant n_{\min}}C^n
       N^{-n/4}\leqslant  N^{-n_{\min}/8}\leqslant \tfrac{1}{4} L^{- \sqrt{\log N} n_{\min}}
        \,.
\end{equs}

    To conclude the proof, note that the intersection defining the event runs over all values of $d\leqslant n$ including 0 and 1. For $d=1$, on top of the random force coefficients, there are the deterministic ones, namely the couplings. Note that for $x=g,m,b$ they satisfy
    \begin{equs}
        \| \upzeta^x_{-n}\|_{-n}\leqslant\frac12 N^{-3/4}\sqrt n L^{3n}r_n^{-m_x}\,.
    \end{equs} 
For instance, the boundary value mass contribution, which is the most delicate term since it is of size $N^3L^{2n}n^{-1}$ while the other couplings have another power of $N^{-1}$ or $n^{-1}$, verifies deterministically
\begin{equs}
    \|\upzeta^b_{-n}\|_{-n}\lesssim N^3L^{2n}/n \lesssim  n^{-1} \frac{N^3\sqrt n L^{3n}}{C_\Gamma(L) \sqrt{n}L^n} \leqslant\frac{1}{2} N^{-3/4} \sqrt{n}L^{3n}r_n^{-1}\,,
\end{equs}
where we used $n\geqslant N^6$. Similar estimates hold for the stability bounds.

Finally, regarding the case where $\tau=0$, we denote by $0$ the trivial tree of degree $0$ (note that it is independent from $n_{\max}$ so we do not have to worry about ultraviolet stability). We have that
    \begin{equs}
        \upzeta_{-n}^0\equiv \upzeta^0=\1_{\geqslant0}\sqrt 2(\partial_0-\Delta)G_0\xi
    \end{equs}
    is an almost surely bounded Gaussian random field on $[0,1]\times\T^4$, independent of $n$. Then,  
    \begin{equs}
        \|\upzeta^0_{-n}\|_{-n}\leqslant C_L \| \upzeta^0\|_{L^\infty([0,1]\times \T^4)} \leqslant  C_L \|(\partial_0-\Delta)G_0\xi\|_{L^\infty([0,1]\times \T^4)}\,,
    \end{equs}
    and $(\partial_0-\Delta)G_0\xi$ is a smooth Gaussian field. Then, for every
$q\geqslant2$, because the domain is bounded, a standard moment estimate on smooth Gaussian vectors gives
\begin{equs}
  \|(\partial_0-\Delta)G_0\xi\|_{L^q_\omega L^\infty([0,1]\times \T^4)}
    \leqslant C_L\big(\sqrt N+\sqrt q\big)\,.
\end{equs}
Using the above with $q=n$, Markov's inequality yields
\begin{equs}
    \P\Big[
       \|(\partial_0-\Delta)G_0\xi\|_{ L^\infty([0,1]\times \T^4)}
        \geqslant N^{-1}\sqrt n\,L^{3n}
    \Big]
    \leqslant
    \left(\frac{NC_L}{L^{3n}}\right)^n
    \leqslant L^{-2n^2}\,,
\end{equs}
which is a much faster decay than needed.

Next, we deal with the event $\Omega^{\smallX}_{n_{\min}}$. Using the moment bound~\eqref{eq:momentboundlollipop} with $q=n$, we obtain
\begin{equs}
    \|\X_{-n}\|_
    {L^n_\omega L^\infty([0,1]\times\T^4,\ell^2_N)}
    \lesssim_L \sqrt n L^n\,.
\end{equs}
Markov's inequality thus yields
\begin{equs}
    \P\Big[
    \|\X_{-n}\|_
    {L^\infty([0,1]\times\T^4,\ell^2_N)}
    >\tfrac12 N^{1/5}\sqrt n L^n
    \Big]
    &\leqslant ({C}/{N^{1/5}})^n
    \leqslant N^{-n/8}\,,
\end{equs}
which is summable:
\begin{equs}
    \P\big[(\Omega^{\smallX}_{n_{\min}})^c\big]
    &\leqslant
    \sum_{n\geqslant n_{\min}}N^{-n/8}
    \leqslant \tfrac14 L^{-\sqrt{\log N}n_{\min}}\,.
\end{equs}

To conclude the proof, the fact that the good events with cutoff eventually fit inside the good event is a consequence of the convergence in probability of the force coefficients and the Gaussian trajectory, see \eqref{eq:momentboundconvergence} and \eqref{eq:momentboundlollipopstability}.
\end{proof}

In order to control the ultraviolet stability of the effective force, and therefore of the solution, we will keep track of the convergence of the effective force coefficients using the following random variable.
\begin{lemma}\label{lem:convergenceforcecoefficients}
    For every $n_{\max}\geqslant n_{\min}\geqslant N^6$, we introduce
    the random variable
    \begin{equs}
        Y^{(n_{\max})}\eqdef
        \sup_{n_{\min}\leqslant n\leqslant n_{\max}}  \Big(\frac{n_{\max}}{n}\Big)^{4/N}\bigg(
        \sup_{\substack{\tau\in\mfT_{o\geqslant1}\\
        1\leqslant|\tau|\leqslant n\\
        m_\tau\leqslant3}}
              \frac{\|\upzeta_{-n}^{\tau,(n_{\max})}
        -\upzeta_{-n}^{\tau}\|_{-n}}
        {N^{-3|\tau|/4}\sqrt n L^{3n}r_n^{-m_\tau}}\vee  \frac{\| \X_{-n}^{(n_{\max})}- \X_{-n}\|_{L^\infty([0,1]\times\T^4,\ell^2_N)}}{N^{1/5} \sqrt{n} L^{n}} \bigg) \,.
    \end{equs}
    Then, we have the second moment bound
    \begin{equs}
        \sup_{n_{\max}\geqslant n_{\min}}
        \|Y^{(n_{\max})}\|_{L^2_\omega}
        \lesssim_{N}1\,.
    \end{equs}
\end{lemma}
\begin{proof}
    The estimate \eqref{eq:momentboundconvergence} yields an upper bound on each covariance for fixed $n$ which is summable in $n$, so we can commute the supremum and the expectation.
\end{proof}

\subsection{Pathwise construction of the effective force}\label{sec:effectiveforce}

In the previous section, we introduced an event $\Omega_{n_{\min}}$ where we have almost sure control on the force coefficients $(\upzeta^{\tau,(n_{\max})}_{-n})$ for every tree $\tau$ of degree bounded by $n$ and of number of external fields bounded by three. This section is dedicated to the almost sure construction of the full effective force on this event, and to the study of its ultraviolet stability. We proceed in two steps: first, we construct the force coefficients $(\upzeta^{\tau,(n_{\max})}_{-n})$ keeping $|\tau|\leqslant n$ but with $m\geqslant 4$, and then we construct the force coefficients with $|\tau|\geqslant n+1$, until we reach $n=n_{\min}$. When this is done, we will have successfully made sense of $F^{(n_{\max})}_{-n_{\min}}[u]$.

Recall that, regardless of the potential regularisation at scale $n_{\max}$, the effective force is expanded as
\begin{equs}
    F_{-n}[u]= \sum_{\tau\in\mfT } \upzeta_{-n}^\tau[u^{\otimes m_\tau}]\,.
\end{equs}
To lighten the notation, and since the tree structure is inessential to the fixed point, we introduce for $n\geqslant n_{\min}$, $m\geqslant0$ and $d\geqslant0$
\begin{equs}
  \upzeta_{-n}^{m,d}   \eqdef \sum_{\tau\in\mfT^{m,d} } \upzeta^\tau_{-n}\,,
\end{equs}
which allows us to write
\begin{equs}
     F_{-n}[u]= \sum_{m,d } \upzeta_{-n}^{m,d}[u^{\otimes m}]\,.
\end{equs}

\begin{definition}\label{def:projections}
     For every trajectory $A=(A_{-n})_{n\geqslant n_{\min}}$ of effective forces which admits an expansion over some force coefficients
\begin{equs}
     A_{-n}[u]= \sum_{\substack{m,d}} \upalpha_{-n}^{m,d}[u^{\otimes m}]\,,
\end{equs}
we write $\Pi_{\substack{\leqslant m_0}}(A)$ to denote the trajectory of effective forces with expansion
\begin{equs}
   \Pi_{\substack{\leqslant m_0}}(A)_{-n}[u]= \sum_{\substack{m\leqslant m_0\\d\geqslant 0}} \upalpha_{-n}^{m,d}[u^{\otimes m}]\,.
\end{equs}
 We use the analogous notation with $>$ instead of $\leqslant$ to denote the restriction to a high number of external fields.

We denote by $L$ and $H$ the projections onto the low and high degree components of the trajectory $A$, which are respectively defined as 
\begin{equs}
   L(A)_{-n}[u]= \sum_{\substack{m\geqslant 0\\d\leqslant n}} \upalpha_{-n}^{m,d}[u^{\otimes m}]\quad\text{and}\quad  H(A)_{-n}[u]= \sum_{\substack{m\geqslant 0\\d\geqslant n+1}} \upalpha_{-n}^{m,d}[u^{\otimes m}]\,.
\end{equs}
We will also need the projection
\begin{equs}
  \widetilde   L(A)_{-n}[u]= \sum_{\substack{m\geqslant 0\\d\leqslant n-1}} \upalpha_{-n}^{m,d}[u^{\otimes m}]\,.
\end{equs}

Finally, we denote by $\mathrm{RG}(A)$ the trajectory defined
\begin{equs}
  \mathrm{RG}(A)_{-n+1}\eqdef A_{-n}[\bigcdot +\Gamma_{-n+1}A_{-n+1}]
\end{equs}
and by $\mathrm{RGS}(A)$ the action of a renormalisation group step on $A$, namely the trajectory defined as the solution to the fixed point problem
\begin{equs}
  \mathrm{RGS}(A)_{-n+1}= A_{-n}[\bigcdot +\Gamma_{-n+1} \mathrm{RGS}(A)_{-n+1}]\,.
\end{equs}
\end{definition}

In fact, we will mostly be interested in the three trajectories
\begin{equs}
    \mathring F \eqdef  \Pi_{\substack{\leqslant 3}}L(F)\,,\quad\overline F^{>}\eqdef \Pi_{>3}L(F) \quad\text{and}\quad F^>\eqdef H(F)\,.
\end{equs}
They correspond to the following decomposition of the force:
\begin{equs}
    F=   \mathring F+ \overline F^{>}+F^{>}\,.
\end{equs}
Setting
\begin{equs}
    \overline F\eqdef L(F)=  \mathring  F+\overline F^{>}\,,
\end{equs}
we will also use the coarser decomposition
\begin{equs}
    F=   \overline F+F^{>}\,.
\end{equs}

With the notation of Definition~\ref{def:projections}, the renormalisation group flow \eqref{eq:RGflow} was recast as
\begin{equs}\label{eq:RGflowshort}
   F= \mathrm{RG}(F)\,.
\end{equs}
Note also that the equation 
\begin{equs}
    F=\RGS(F)
\end{equs}
implies \eqref{eq:RGflowshort}.

With this notation at hand, we are ready to start expressing the two fixed point problems we aim to solve. In order to do so we need to face a small difficulty which up to now we completely ignored: the extraction procedure of the counterterms has a delicate interplay with the grading of the force coefficients by their degrees $d$. Indeed, when writing for instance that 
\begin{equs}
    g_{-n+1}=g_{-n}+\beta_2 \log L N g_{-n}^2+\CB R^g_{-n}\,,
\end{equs}
we treat the term $\beta_2\log L N g_{
    -n
}^2$ which is of degree two as a first degree contribution. When performing the extraction, we first need to reorganise the grading at the same time. 
\begin{definition}\label{def:4-9}
Denote by 
\begin{equs}
  \mathring  F^{\mathrm{cou}}_{-n}[v]\eqdef \1_{\geqslant0}g_{-n}|v+\X_{-n}|^2 (v+\X_{-n})+\1_{\geqslant0}r_{-n}(v+\X_{-n})+\1_{\geqslant0}z_{-n}\cdot\partial^2 (v+\X_{-n})+\delta_{0}b_{-n}( v+\X_{-n})
\end{equs}
the projection of $ \mathring F_{-n}$ onto the sector of the couplings, and by $\CT(\mathring F)_{-n+1}$ the projection onto the counterterms which are extracted when going from $ \mathring F_{-n}$ to $ \mathring F_{-n+1}$, so
\begin{equs}
   {} \CT( \mathring F)_{-n+1}[v]\eqdef\sum_{d=1}^n\Big( &\1_{\geqslant0}\CT^{g,d}_{-n+1}  |v+\X_{-n}|^2(v+\X_{-n})+
     \1_{\geqslant0}\CT^{r,d}_{-n+1} (v+\X_{-n})\\&+
     \1_{\geqslant0} \CT^{z,d}_{-n+1} \cdot \partial^2(v+\X_{-n})+
        \CT^{b,d}_{-n+1} \delta_0(v+\X_{-n})
    \Big)\,,
\end{equs}
where for $d\leqslant n$
\begin{empheq}[left=\empheqlbrace]{alignat=2}
        \CT^{g,d}_{-n+1} &\eqdef \sum_{\substack{\tau\in\mfT_{o\geqslant1}\\m_\tau=3\\|\tau|=d}} \sum_{G^\mfd\in\mcG^\rmd_S(\tau)}N^{-1-k({G^\mfd})+|V_G^g|}\I_3^0\R_3^{-1}\big(\Kappa_{-n+1}^{S,G}-\Kappa_{-n}^{S,G}\big)\,,\nonumber\\
        \CT^{r,d}_{-n+1} &\eqdef\sum_{\substack{\tau\in\mfT_{o\geqslant1}\\m_\tau=1\\|\tau|=d}} \sum_{G^\mfd\in\mcG^\rmd_S(\tau)}N^{-k({G^\mfd})+|V_G^g|}\I_1^0\R_1^{-1}\big(\Kappa_{-n+1}^{S,G}-\Kappa_{-n}^{S,G}\big)\,,\nonumber\\
 \CT^{z,d}_{-n+1} &\eqdef
        \sum_{\substack{\tau\in\mfT_{o\geqslant1}\\m_\tau=1\\|\tau|=d}} \sum_{G^\mfd\in\mcG^\rmd_S(\tau)}N^{-k({G^\mfd})+|V_G^g|}\I_1^2\R_1^{-1}\big(\Kappa_{-n+1}^{S,G}-\Kappa_{-n}^{S,G}\big)
        \,,\nonumber
        \\
        \CT^{b,d}_{-n+1} &\eqdef
        \sum_{\substack{\tau\in{\mfT_{o\geqslant1}}\\m_\tau=1\\|\tau|=d}} \sum_{\substack{{G^\mfd\in\mcG^\rmd_F(\tau)}\\{E_G^\lhc=E_G^\ihc=\emptyset}}}N^{-k({G^\mfd})+|V_G^g|}\I^0_{x_0}\I_1^0\R_{x_0,1}^{-1}\big(\Kappa_{-n+1}^{R,G}-\Kappa_{-n}^{R,G}\big)
        \,.\nonumber
        \end{empheq}
In view of our choice of evolution of the counterterms, algebraically we have
\begin{equs}\label{eq:naiveextraction}
   \mathring F_{-n+1}^{\mathrm{cou}}= \mathring F_{-n}^{\mathrm{cou}}[\bigcdot+\X_{-n+1}-\X_{-n}]+\CT(\mathring F)_{-n+1}[\bigcdot+\X_{-n+1}-\X_{-n}]\,.
\end{equs}

However, the above relation does not hold as an equality between graded forces, since the left-hand side is of unit degree while the right-hand side sees all degrees $d\leqslant n$. To fix this, we introduce the force $U$ which is defined by
\begin{equs}
U_{-n}[v]\eqdef\sum_{d=1}^{n+1}\Big(\1_{\geqslant0}\upupsilon_{-n}^{g,d}|v+\X_{-n}|^2(v+\X_{-n})+
     \1_{\geqslant0}\upupsilon^{r,d}_{-n} (v+\X_{-n})+
     \1_{\geqslant0} \upupsilon^{z,d}_{-n} \cdot \partial^2(v+\X_{-n})+
        \upupsilon^{b,d}_{-n} \delta_0(v+\X_{-n})\Big)\,,
\end{equs}
where, for $x=g,r,z,b$,
\begin{equs}\label{eq:fromCTtoU}
    \upupsilon_{-n}^{x,d}\eqdef\begin{cases}
       \sum_{k=1}^{n+1}\CT_{-n}^{x,k}-\CT_{-n}^{x,1}&\text{if}\;d=1 \,, \\ -\CT_{-n}^{x,d}&\text{for}\;2\leqslant d\leqslant n+1\,.
    \end{cases}
\end{equs}
Note that as a whole $U_{-n}[v]=0$ is trivial but that it has nontrivial coefficients.
\end{definition}

The reason why we introduced the trivial force $(U_{-n})$ is because $(U_{-n})$ is precisely the ingredient we need in order to fix \eqref{eq:naiveextraction}, since now we have the equality of graded forces 
\begin{equs}
    \label{eq:extractionfixed}
  \mathring  F_{-n+1}^{\mathrm{cou}}= \mathring F_{-n}^{\mathrm{cou}}[\bigcdot+\X_{-n+1}-\X_{-n}]+\CT(\mathring F)_{-n+1}[\bigcdot+\X_{-n+1}-\X_{-n}]+U_{-n+1}\,.
\end{equs}
In the same way, $U_{-n+1}$ measures the gap between the naive output of a step of the renormalisation group flow $\RGS(F)_{-n+1}$ and $F_{-n+1}$ when the two quantities are compared as graded forces, so it holds 
\begin{equs}
  F_{-n+1}&=  \RGS(F)_{-n+1}+U_{-n+1}=F_{-n}[\bigcdot+\Gamma_{-n+1}\RGS(F)_{-n+1}]+U_{-n+1}\nonumber\\
  &=F_{-n}[\bigcdot+\Gamma_{-n+1}(F_{-n+1}-U_{-n+1})]+U_{-n+1}\,.\label{eq:tweakedflow}
\end{equs}
Note that \eqref{eq:tweakedflow} does imply \eqref{eq:RGflow}, since as a whole $U_{-n}[v]=0$, while being compatible with the graded structure. This is why, in the sequel, we will denote by $\mathrm{RG}^\gr(A)$ the trajectory defined by
\begin{equs}\label{eq:RGgr}
  \mathrm{RG}^\gr(A)_{-n+1}\eqdef A_{-n}[\bigcdot +\Gamma_{-n+1}(A_{-n+1}-U_{-n+1})]+U_{-n+1}\,.
\end{equs}
With this notation, the graded renormalisation group flow is rewritten as
\begin{equs}
    F=\RG^\gr(F)\,.
\end{equs}

With the graded renormalisation group flow \eqref{eq:tweakedflow} at hand, we are ready to introduce the two fixed point problems we need to solve. To do so, recall that $\overline F$ is given in terms of $\mathring F$ by $\overline F=\mathring F+\overline F^>$, with $\overline F^>=\Pi_{>3}(\overline F)$. Since the flow equation $F=\mathrm{RG}^\gr(F)$ is stable under projection to the low degrees, $\overline F$ solves
\begin{equs}
  \overline F=  L\big(\mathrm{RG}^\gr(\overline F)\big)\,,
\end{equs}
so the flow of $\overline F^>$ can be obtained applying $\Pi_{>3}$ to the above flow equation. Isolating the linear part and using $\Pi_{>3}(U)=0$ ($U$ only contains linear and cubic counterterms, and the shift preserves the fact that $U$ is cubic in the field), this gives the fixed point problem
\begin{equs}
    \begin{aligned}
    \label{eq:FPforce1} 
 \overline F^>_{-n+1}
   &=\widetilde L\big(\overline F^>_{-n}\big)\\&\quad+\int_0^1\widetilde L\Pi_{>3}\Big(\rmD (\mathring F_{-n}+\overline F^>_{-n})[\bigcdot +\tau\Gamma_{-n+1}(\mathring F_{-n+1}+\overline F^>_{-n+1}-U_{-n+1})]\cdot\\&\qquad\qquad\qquad\qquad\qquad\qquad\qquad\qquad\qquad\qquad\qquad\qquad\cdot\Gamma_{-n+1} (\mathring F_{-n+1}+\overline F^>_{-n+1}-U_{-n+1})\Big)\rmd\tau
 \,.\qquad\qquad
 \end{aligned}
\end{equs}
In the above equation, $\mathring F$ and $U$ are regarded as a given data driving the flow of $\overline F^>$. The first step of the construction of $F$ will thus be to obtain $\overline F^>$ solving the above fixed point problem.
 
To derive the flow equation solved by $F^>$, observe that the facts that the trajectory $F$ solves the flow equation $F=\mathrm{RG}^\gr(F)$ and that $F=\overline F+F^>$ imply that $F^>$ must be a solution to
\begin{equs}
    \begin{aligned}\label{eq:FPforce2} 
  F^>_{-n+1}
   &=   H\big(\mathrm{RG}^\gr(\overline F)\big)_{-n+1}
   \\
   &\quad+ F^>_{-n}[\bigcdot +\Gamma_{-n+1}(\overline F_{-n+1}+ F^>_{-n+1}-U_{-n+1})]   
   \\&\quad+\int_0^1\rmD \overline F_{-n}[\bigcdot +\Gamma_{-n+1}(\overline F_{-n+1}+\tau F^>_{-n+1}-U_{-n+1})]\Gamma_{-n+1} F^>_{-n+1} \rmd\tau\,.
 \end{aligned}
\end{equs}
In the above equation, it is $\overline F$ which is regarded as a given data driving the flow of $F^>$, alongside $U$. The second step of the construction of $F$ will be to obtain $ F^>$ solving the latter fixed point problem.

In practice, we will work with fixed ultraviolet regularisation $n_{\max}$, and construct the trajectories $\overline F^{>,(n_{\max})}$ and $F^{>,(n_{\max})}$ on $\llbracket n_{\min},n_{\max}\rrbracket$, and their initial values at $n_{\max}$ are zero. In other words, the bare value of the force given in \eqref{eq:ansatzforcenmax} is equal to $\mathring F^{(n_{\max})}_{-n_{\max}}$.

\subsubsection{Banach spaces of effective forces}
On the good event $\Omega_{n_{\min}}$, we have control over $\mathring F$. Our aim is thus to construct first $\overline F^>$ and then $F^>$ via two fixed point procedures. The topology for these fixed point arguments is introduced in the following definition.
\begin{definition}\label{def:normforfixedpoint}
    For every trajectory $A=(A_{-n})_{n\geqslant n_{\min}}$ of effective forces which admits an expansion over some force coefficients
\begin{equs}
     A_{-n}[u]= \sum_{\substack{m\geqslant0\\d\geqslant0}} \upalpha_{-n}^{m,d}[u^{\otimes m}]
\end{equs}
which are distributions on $\big([0,1)\times\T^4\big)\times \big(\R_{<1}\times\T^4\big)^m$ verifying the support property
\begin{equs}
    \supp\big(\alpha^{m,d}_{-n}\big)
\subset
\left\{
0\leqslant x_0<1\quad\text{and}\quad y_{j,0}\le x_0\; \forall j
\right\}\,.
\end{equs}
We set for $s,r>0$ and $b\in\R$
\begin{equs}
    \nnorm{A_{-n}}_{-n,r,s} \eqdef \sum_{m,d} s^dr^{m} \|\upalpha^{m,d}_{-n} \|_{-n}\quad\text{and}\quad \nnorm{A}_{b,s}\eqdef \sup_{n\geqslant n_{\min}} L^{-bn}n^{-1/2}  \nnorm{A_{-n}}_{-n,r_n,s}\,.
\end{equs}
We also introduce a norm probing ultraviolet stability, and defined for $c>0$ as
\begin{equs}
    \nnorm{A^{(n_{\max})}-A}_{b,s,c}
    \eqdef n_{\max}^{c}\sup_{n\geqslant n_{\min}} L^{-bn}n^{-1/2-c}  \nnorm{A_{-n}^{(n_{\max})}-A_{-n}}_{-n,r_n,s}\,.
\end{equs}

\end{definition}

\begin{lemma}
    Fix $b\in\R$ and $s>0$. We denote by $\CB F^{b,s}$ the space of all sequences $A=(\upalpha^{m,d}_{-n})^{m,d}_{n\geqslant n_{\min}}$ such that 
    \begin{equs}
        \nnorm{A}_{b,s}<\infty\,.
    \end{equs}
    $\CB F^{b,s}$ is a Banach space.
\end{lemma}
\begin{proof}
    It is a mixed $\ell^\infty\ell^1$ space of sequences, and $\|\bigcdot\|_{-n}$ defines a Banach space, thanks to the support properties of the coefficients, and to the fact that the smoothing operators are non-anticipative.
\end{proof}

As anticipated, the above topology is well-suited for our problem, since it is already the topology in which we control $\mathring F$ and $U$. Our estimates on $\mathring F$ and $U$ are given below. In order to state them, we need the following notation.
\begin{notation}
Starting from here, we would like to state some estimates which hold both for finite $n_{\max}$ and without ultraviolet regularisation. This is why we will use the convention $\Omega^{(\infty)}_{n_{\min}}\equiv \Omega_{n_{\min}}$ and, in general, for any quantity $Q^{(n_{\max})}$ converging to $Q$ as $n_{\max}$ is sent to infinity, we write $Q^{(\infty)}\equiv Q$.
\end{notation}

Using the above notation, we first give our estimates on $\mathring{F}$.
 
\begin{lemma}\label{lem:mathringF}
For every $n_{\min}\leqslant n_{\max}\leqslant \infty$, the following holds true on the event $\Omega^{(n_{\max})}_{n_{\min}}$:
    \begin{equs}
        \nnorm{\mathring{F}^{(n_{\max})}}_{3,\sqrt{N}} \leqslant N^{-1/9}\,.
    \end{equs}

Moreover, on $\Omega_{n_{\min}}\cap\Omega^{(n_{\max})}_{n_{\min}}$, we have
\begin{equs}
        \nnorm{\mathring{F}^{(n_{\max})}-\mathring{F}}_{3,\sqrt{N},1/N}  \lesssim_{N}1+Y^{(n_{\max})}\,.
\end{equs}
\end{lemma}
\begin{proof}
  This is a straightforward consequence of the definition of the event:
    \begin{equs}
    \nnorm{\mathring F_{-n}}_{-n,r_n,\sqrt{N}} &=  \sum_{\substack{m\leqslant 3\\d\leqslant n} } N^{d/2}r_n^{m} \|\upzeta^{m,d}_{-n} \|_{-n} \leqslant
     \sum_{\substack{m\leqslant 3\\d\leqslant n} } N^{d/2}r_n^{m} \sum_{\tau\in\mfT^{m,d}} \|\upzeta^{\tau}_{-n} \|_{-n} \\
     &\leqslant CN^{-3/4}\sqrt{n}L^{3n} + \sqrt{n}L^{3n} 
      \sum_{\substack{m\leqslant 3\\1\leqslant d\leqslant n} }C^d N^{-d/4}\\
      &\leqslant  CN^{-3/4}\sqrt{n}L^{3n}+4 \sqrt{n}L^{3n} 
      \sum_{\substack{d\geqslant 1} } N^{-d/8}\\
      &\leqslant CN^{-3/4}\sqrt{n}L^{3n}+ CN^{-1/8} \sqrt{n}L^{3n}\leqslant N^{-1/9} \sqrt{n}L^{3n}\,.
\end{equs}

The proof of the stability bound is similar.
\end{proof}

We also have control on $U$.
\begin{lemma}\label{lem:Uisbounded}
For every $n_{\min}\leqslant n_{\max}\leqslant \infty$, the following holds true on the event $\Omega^{(n_{\max})}_{n_{\min}}$:
    \begin{equs}
        \nnorm{U^{(n_{\max})}}_{3,\sqrt{N}} \leqslant N^{-1/9}\,.
    \end{equs}

Moreover, on $\Omega_{n_{\min}}\cap\Omega^{(n_{\max})}_{n_{\min}}$, we have
\begin{equs}
        \nnorm{U^{(n_{\max})}-U}_{3,\sqrt{N},1/N}  \lesssim_{N}1+Y^{(n_{\max})}\,.
\end{equs}
\end{lemma}
\begin{proof}
The first step of the proof is to discuss the effect of the shift by $\X_{-n}$ in the definition of $U_{-n}$. Note that since we always apply the kernel $K_{-n}^3$ to the force coefficients, $\X_{-n}$ always comes as $K_{-n}^3\X_{-n}$. Therefore the almost sure control
\begin{equs}
    \|\X_{-n}\|_{L^\infty}\lesssim_L N^{1/5} r_n
\end{equs}
implies that we can control the effect of the action of a wave-function or a boundary value mass vertex on $\X_{-n}$. For the effect of the wave-function, we use the identity
\begin{equs}
    K_{-n}^3(\1_{\geqslant0}\partial_0 \X_{-n})(x)
    =\partial_0   K_{-n}^3(\1_{\geqslant0}\X_{-n})(x)-K_{-n}^3(x_0,\bigcdot)*_{\T^4}\X_{-n}(0,\bigcdot)\,,
\end{equs}
which implies that 
\begin{equs}
    \| K_{-n}^3(\1_{\geqslant0}\partial_0 \X_{-n})\|_
    {L^\infty}\vee
     \| K_{-n}^3(\1_{\geqslant0}\Delta \X_{-n})\|_{L^\infty}\vee \| K_{-n}^3(\delta_0 \X_{-n})\|_{L^\infty}
    \lesssim_L N^{1/5}L^{2n}r_n\,.
\end{equs}
Therefore, each occurrence of $v+\X_{-n}$ costs $r_n+C_L N^{1/5}r_n\lesssim_L N^{1/5}r_n$. Since $U_{-n}$ is polynomial of degree three, the overall cost of the presence of $\X_{-n}$ is thus $C_LN^{3/5}$.

Using the fact that the kernels $K_{-n}$ have $L^1$-norm bounded by
an $L$-dependent constant and $W^{1,2}$ and
$L^\infty_{x_0}L^1_{\mathtt{x}}$-norm bounded by $L^{2n}$ times an
$L$-dependent constant, we have
\begin{equs}
    \nnorm{U_{-n}}_{-n,r_n,\sqrt{N}}
    &\lesssim_L N^{3/5}\Big(
   \sum_{x=r,z,b}\sum_{d\leqslant n+1}
    N^{d/2}r_n L^{2n(1-\1\{x=r\})}|\upupsilon_{-n}^{x,d}|
    +\sum_{d\leqslant n+1}
    N^{d/2}r_n^3|\upupsilon_{-n}^{g,d}|\Big)\\
    &\lesssim_L N^{3/5}\sqrt{n}L^{3n}\Big(
   \sum_{x=r,z,b}\sum_{2\leqslant d\leqslant n+1}
    (N^{1/2}+N^{d/2})L^{-2n\1\{x=r\}}|\CT_{-n}^{x,d}|\\
    &\qquad\qquad\qquad\qquad+
   n\sum_{2\leqslant d\leqslant n+1}
    (N^{1/2}+N^{d/2})|\CT_{-n}^{g,d}|\Big)\,.
\end{equs}
On the second line, we used the relation \eqref{eq:fromCTtoU} between
$U$ and the counterterms and the expression of $r_n$. Note that $r_n^3$
contains $(\sqrt n)^3$, so the coupling constant counterterms come
with an additional factor $n$.

We already estimated the counterterms in
Section~\ref{sec:constructioncouplings}. Let us recall how this works.
We have, using the estimate \eqref{eq:finalestimaterandzG} on the
graph counterterms and the fact that the couplings are controlled,
\begin{equs}
   |\CT^{r,d}_{-n}|
   &\leqslant
   \sum_{\substack{\tau\in\mfT_{o\geqslant1}\\m_\tau=1\\|\tau|=d}}
   \sum_{G^\mfd\in\mcG^\rmd_S(\tau)}
   N^{-k(G^\mfd)+|V_G^g|}
   |\I_1^0\R_1^{-1}(\Kappa_{-n}^{S,G}-\Kappa_{-n-1}^{S,G})|\\
   &\leqslant C_L^d L^{2n}
   \sum_{\substack{\tau\in\mfT_{o\geqslant1}\\m_\tau=1\\|\tau|=d}}
   \sum_{G^\mfd\in\mcG^\rmd_S(\tau)}
   N^{-k(G^\mfd)+|V_G^{r,z}|}n^{-d+\ell(G)}\\
   &\leqslant C_L^d L^{2n}
   \sum_{\substack{\tau\in\mfT_{o\geqslant1}\\m_\tau=1\\|\tau|=d}}
   \sum_{\substack{\ell\leqslant |V_\tau^g|/2\\k\leqslant |V_\tau^g|}}
   N^{-k+|V^{r,z}_\tau|}n^{-d+\ell}d^{(|V^g_\tau|+k)/2-\ell}\\
   &\leqslant C_L^d L^{2n}
   \sum_{\substack{\tau\in\mfT_{o\geqslant1}\\m_\tau=1\\|\tau|=d}}
   \sum_{\substack{\ell\leqslant |V_\tau^g|/2\\k\leqslant |V_\tau^g|}}
   (d/N^2)^{k/2} N^{-|V^{r,z}_\tau|}n^{-d/2}
   (d/n)^{|V^g_\tau|/2-\ell}\\
   &\leqslant C_L^d L^{2n}\big(n^{-d/2}+N^{-d}\big)
   \leqslant C_L^d L^{2n}N^{-d}\,,
\end{equs}
since $n\geqslant N^6$. Here, we estimated the number of graphs $G^\mfd$
using \eqref{eq:combinatoricsofkandell}, which gives that there are at most
\begin{equs}
   C^{|\tau|} |\tau|^{|V^g_\tau|+(-|V_\tau^g|+k)/2-\ell}
    \leqslant C^{|\tau|} |\tau|^{(|V^g_\tau|+k)/2-\ell}
\end{equs}
such graphs, and we used
\eqref{eq:gettingridofkandell} to get the upper bound
\begin{equs}
(d/N^2)^{k/2} N^{-|V^{r,z}_\tau|} n^{-d/2}
(d/n)^{|V^g_\tau|/2-\ell}
\leqslant n^{-d/2}+N^{-d}(d/n)^{d/2}\,.
\end{equs}

The wave-function and boundary value mass counterterms satisfy a
similar bound without the scaling $L^{2n}$.

For the coupling constant counterterm, we need to be a bit more careful,
since we want to absorb the factor $n$. Working as we did for the mass
counterterm but using \eqref{eq:finalestimaterG} keeping
in the factor $(d/n)^{d/2}$ in \eqref{eq:gettingridofkandell}, we get for $d\geqslant 3$
\begin{equs}
    |\CT^{g,d}_{-n}|
    &\leqslant C_L^d\big(n^{-d/2}+N^{-d}(d/n)^{d/2}\big)
    \leqslant C_L^d n^{-1}\big(n^{-d/6}+N^{-d}\big)
    \leqslant C^d_L n^{-1}N^{-d}\,,
\end{equs}
where we used $n\geqslant N^6$.
For $d=2$, the counterterm was directly computed in
Lemma~\ref{lem:flowg} and is bounded by
\begin{equs}
    C_L n^{-2}\leqslant C^d_L n^{-1}N^{-d}\,.
\end{equs}

Overall, we thus have that
\begin{equs}
    \nnorm{U_{-n}}_{-n,r_n,\sqrt{N}}
    &\lesssim_L N^{3/5}\sqrt{n}L^{3n}
  \sum_{2\leqslant d\leqslant n+1}(C_L/\sqrt N)^d
    \lesssim_L N^{3/5}\sqrt{n}L^{3n}\sum_{d\geqslant2}N^{-2d/5}
    \\ &\lesssim_L \sqrt{n}L^{3n}N^{-1/5}
\leqslant \sqrt n L^{3n}N^{-1/9}\,.
\end{equs}

Again, the proof of the stability bound is similar, and left to the reader.
\end{proof}

With the topology at hand, we are now ready to solve the fixed point problems \eqref{eq:FPforce1} and \eqref{eq:FPforce2}. To finish the present section, we give three technical lemmas which will allow us to close the fixed points.

In the following lemma, we examine the good contraction properties of the projections $H$ and $\Pi_{> m_0}$ under the above topology. We will state the estimate both in the regular norm $\nnorm{\bigcdot}_{b,s}$ and in the topology for ultraviolet convergence $\nnorm{\bigcdot}_{b,s,c}$. We will write  $\nnorm{\bigcdot}_{b,s,(c)}$ to denote the latter if $c>0$ and the former for $c=0$. Note that, of course, the argument of the norm with $c>0$ needs to be a difference $A^{(n_{\max})}-A$, but we omit it in order to lighten the notation.

\begin{lemma}
    For every $b\in\R$, $a>0$, $c\geqslant0$ and $s>0$, it holds
    \begin{equs}\label{eq:contractionH}
        \nnorm{H(A)}_{b-a,L^{-a}s,(c)} \leqslant  L^{-a} \nnorm{A}_{b,s,(c)}\,.
    \end{equs}

Moreover, we have 
 \begin{equs}\label{eq:Piisbounded}
        \nnorm{\Pi_{> m_0}(A)}_{b, s,(c)}&\leqslant  \nnorm{A}_{b,s,(c)}\,,\\
        \label{eq:widetildeLisbounded}
     \nnorm{\widetilde{L}(A)}_{b, s,(c)}&\leqslant  \nnorm{A}_{b,s,(c)}
    \end{equs}
and, for every $m_0\geqslant0$ and $n\geqslant n_{\min}+1$, 
     \begin{equs}\label{eq:contractionPi}
        \nnorm{\Pi_{> m_0}(A)_{-n}}_{-n+1,r_{n-1}, s}&\leqslant 2 (\log L)^{m_0+2}L^{b-m_0-1} \sqrt {(n-1)} L^{b(n-1)} \nnorm{A}_{b,s}
    \,,\\
    \nnorm{\Pi_{>m_0}(A)_{-n}}_{-n+1,r_{n-1},s}
    &\leqslant
    2(\log L)^{m_0+2}L^{b-m_0-1}
    \Big(\frac{n}{n_{\max}}\Big)^c
    \sqrt{n-1}\,L^{b(n-1)}
    \nnorm{A}_{b,s,c}\,.
 \end{equs}
\end{lemma}
\begin{proof}
    We start with \eqref{eq:contractionH}:
     \begin{equs}
     \nnorm{H(A)_{-n}}_{-n,r_{n},L^{-a} s}&=\sum_{\substack{m\geqslant 0\\ d\geqslant n+1}}(L^{-a} s)^{d}r_n^m \|\upalpha^{m,d}_{-n}\|_{-n}\leqslant 
    L^{-a(n+1)}
     \sum_{m,d} s^{d}r_n^m \|\upalpha^{m,d}_{-n}\|_{-n}
     \leqslant L^{-a} \sqrt n L^{(b-a)n} \nnorm{A}_{b,s}
    \,.
\end{equs}

The fact that $\Pi_{> m_0}$ and $\widetilde{L}$ are bounded is straightforward since they are some projections.

We thus turn to \eqref{eq:contractionPi}. Using 
\begin{equs}\label{eq:fromnormtonextnorm}
    \| \upalpha_{-n}^{m,d}\|_{-n+1}\leqslant  (\log{L})^{m+1}\| \upalpha_{-n}^{m,d}\|_{-n}\,,
\end{equs}
which is a consequence of \eqref{eq:operatornormquotient}, and $r_{n-1}\leqslant L^{-1}r_n$, we have
   \begin{equs}
     \nnorm{\Pi_{> m_0}(A)_{-n}}_{-n+1,r_{n-1}, s}&=\sum_{\substack{m> m_0\\ d\geqslant 0}} s^{d}r_{n-1}^m \|\upalpha^{m,d}_{-n}\|_{-n+1}\leqslant 
     \sum_{\substack{m> m_0\\ d\geqslant 0}} s^{d}r_{n-1}^m(\log L)^{m+1} \|\upalpha^{m,d}_{-n}\|_{-n}
     \\&\leqslant \log L
  \Big(\frac{\log L r_{n-1}}{r_n}\Big)^{m_0+1}
     \sum_{m,d} s^{d}r_n^m \|\upalpha^{m,d}_{-n}\|_{-n}
   \\&\leqslant 2 (\log L)^{m_0+2} L^{b-m_0-1} \sqrt {(n-1)} L^{b(n-1)} \nnorm{A}_{b,s}
    \,.
\end{equs}

Finally, the proofs for the norm giving ultraviolet convergence are similar.
\end{proof}

 Some other good properties of the norms introduced in Definition~\ref{def:normforfixedpoint} are given in the next two lemmas.
\begin{lemma}\label{lem:normcomposition}
 Fix $s>0$ and a force $B$ satisfying  
    \begin{equs}
 \nnorm{B}_{3,s}\leqslant 1\,.
    \end{equs}

Then, for every $b\in\R$, $c>0$ and $n\geqslant n_{\min}+1$,
    \begin{equs}\label{eq:firstlemnormal}
          \nnorm{A_{-n}[\bigcdot+\Gamma_{-n+1}B_{-n+1}[\bigcdot]]}_{-n+1,r_{n-1},s} &\leqslant 2 (\log L) L^{b}   \sqrt{ (n-1)} L^{b(n-1)}\nnorm{A}_{b,s} \,,
\\
  \nnorm{
        A_{-n}[\bigcdot+\Gamma_{-n+1}B_{-n+1}[\bigcdot]]
    }_{-n+1,r_{n-1},s}
    &\leqslant
    2(\log L)L^b
    \Big(\frac{n}{n_{\max}}\Big)^c
    \sqrt{n-1}\,L^{b(n-1)}
    \nnorm{A}_{b,s,c}\,.
    \end{equs}   
\end{lemma}
\begin{proof}
     We denote by $(\upalpha_{-n}^{m,d})$ and $(\upbeta_{-n}^{m,d})$ the coefficients of $A_{-n}$ and $B_{-n}$. We start from the algebraic expression
    \begin{equs}
           A_{-n}[u+\Gamma_{-n+1}B_{-n+1}[u]](x) &=\sum_{m,d} \sum_{\substack{a,b\geqslant0\\d_0\geqslant0}}
    \binom{a+b}{a}
           \sum_{\substack{
        m_1,\ldots,m_b\geqslant0\\
        d_1,\ldots,d_b\geqslant0\\
        a+\sum_{i=1}^{b}m_i=m\\
        d_0+\sum_{i=1}^{b}d_i=d
    }}
    \\
    &\quad\times
    \upalpha_{-n}^{a+b,d_0}
    \Big[
        u^{\otimes a},
        \Gamma_{-n+1}
\upbeta_{-n+1}^{m_1,d_1}[u^{\otimes m_1}],
        \ldots,
        \Gamma_{-n+1}
            \upbeta_{-n+1}^{m_b,d_b}[u^{\otimes m_b}]
    \Big](x)\,.
    \end{equs}
    We can deduce that 
 \begin{equs}
         {}&\nnorm{A_{-n}[\bigcdot+\Gamma_{-n+1}B_{-n+1}[\bigcdot]]}_{-n+1,r_{n-1},s}\\
       {}&\leqslant\sum_{m,d} s^d r_{n-1}^m \sum_{\substack{a,b\geqslant0\\d_0\geqslant0}} \binom{a+b}{a}
    \sum_{\substack{
        m_1,\ldots,m_b\geqslant0\\
        d_1,\ldots,d_b\geqslant0\\
        a+\sum_{i=1}^{b}m_i=m\\
        d_0+\sum_{i=1}^{b}d_i=d
    }}
   \| \upalpha_{-n}^{a+b,d_0}\|_{-n+1}
    \prod_{i=1}^b\|
      K_{-n+1}^{-6} \Gamma_{-n+1}\|_{\CB L(L^\infty)}
\|\upbeta_{-n+1}^{m_i,d_i}\|_{-n+1}
       \\ {}&\leqslant\sum_{m,d}  \sum_{\substack{a,b\geqslant0\\d_0\geqslant0}}
 \binom{a+b}{a}
\sum_{\substack{
        m_1,\ldots,m_b\geqslant0\\
        d_1,\ldots,d_b\geqslant0\\
        a+\sum_{i=1}^{b}m_i=m\\
        d_0+\sum_{i=1}^{b}d_i=d
    }}
 s^{d_0}r_{n-1}^{a}\| \upalpha_{-n}^{a+b,d_0}\|_{-n+1}
\prod_{i=1}^b  C_\Gamma(L) L^{-2(n-1)} s^{d_i}r_{n-1}^{m_i}
\|\upbeta_{-n+1}^{m_i,d_i}\|_{-n+1}
  \\ {}&\leqslant  \sum_{\substack{a,b\geqslant0\\d_0\geqslant0}}
    \binom{a+b}{a}
   s^{d_0}r_{n-1}^{a}\| \upalpha_{-n}^{a+b,d_0}\|_{-n+1}
\big(C_\Gamma(L) L^{-2(n-1)} 
\nnorm{B_{-n+1}}_{-n+1,r_{n-1},s}\big)^b
 \\ {}&\leqslant  \sum_{m_0,d_0}
   s^{d_0}\big(r_{n-1}+r_{n-1}
\nnorm{B}_{3,s}\big)^{m_0} (\log{L})^{m_0+1}\| \upalpha_{-n}^{m_0,d_0}\|_{-n}
       \,.
    \end{equs}
At the end, we used the definition \eqref{eq:defrn} of $r_{n-1}$, and \eqref{eq:fromnormtonextnorm}.

In view of this definition, we have $r_{n-1}\leqslant L^{-1}r_n$ so that, under the assumption on the force $B$, we have
    \begin{equs}
        \log L r_{n-1}(1+ 
\nnorm{B}_{3,s})\leqslant 2L^{-1/2}r_n\leqslant r_n\,,
    \end{equs}
    which concludes the proof of \eqref{eq:firstlemnormal}.
\end{proof}
\begin{lemma}\label{lem:normgradandcomposition}
Fix $s>0$ and a force $B$ satisfying
\begin{equs}
    \nnorm{B}_{3,s}\leqslant1\,.
\end{equs}
Then, for every $b_1,b_2\in\R$, $c>0$ and $n\geqslant n_{\min}+1$,
\begin{equs}
    {}&\begin{aligned}
    \label{eq:secondlemnormal}
    &\nnorm{
        \rmD A_{-n}
        [\bigcdot+\Gamma_{-n+1}B_{-n+1}[\bigcdot]]
        \Gamma_{-n+1}C_{-n+1}[\bigcdot]
    }_{-n+1,r_{n-1},s}
 \\&\qquad\qquad\qquad\leqslant 2L^{b_1}
  \text{$\sqrt{(n-1)}$} 
     L^{-(3-b_1-b_2)(n-1)}  \nnorm{A}_{b_1,s}
    \nnorm{C}_{b_2,s}
    \,,
      \end{aligned}
      \\
       {}&\begin{aligned}
    &\nnorm{
        \rmD A_{-n}
        [\bigcdot+\Gamma_{-n+1}B_{-n+1}[\bigcdot]]
        \Gamma_{-n+1}C_{-n+1}[\bigcdot]
    }_{-n+1,r_{n-1},s}
 \\&\qquad\qquad\qquad\leqslant 2L^{b_1} \Big(\frac{n}{n_{\max}}\Big)^c
  \text{$\sqrt{(n-1)}$} 
     L^{-(3-b_1-b_2)(n-1)}
       \nnorm{A}_{b_1,s,c}
    \nnorm{C}_{b_2,s}
    \,,
      \end{aligned}
       \\
       {}&\begin{aligned}
    &\nnorm{
        \rmD A_{-n}
        [\bigcdot+\Gamma_{-n+1}B_{-n+1}[\bigcdot]]
        \Gamma_{-n+1}C_{-n+1}[\bigcdot]
    }_{-n+1,r_{n-1},s}
 \\&\qquad\qquad\qquad\leqslant 2L^{b_1} \Big(\frac{n}{n_{\max}}\Big)^c
  \text{$\sqrt{(n-1)}$} 
     L^{-(3-b_1-b_2)(n-1)}
       \nnorm{A}_{b_1,s}
    \nnorm{C}_{b_2,s,c}
    \,.
      \end{aligned}
\end{equs}
 \end{lemma}
\begin{proof}
    We denote by $(\upalpha_{-n}^{m,d})$, $(\upbeta_{-n}^{m,d})$ and $(\upgamma_{-n}^{m,d})$ the coefficients of $A_{-n}$, $B_{-n}$ and $C_{-n}$. We start from the algebraic expression
\begin{equs}
    \rmD A_{-n}[u&+\Gamma_{-n+1}B_{-n+1}[u]]
       \Gamma_{-n+1} C_{-n+1}[u](x)
    \\
    &=
    \sum_{\substack{m\geqslant 0\\ d\geqslant 0}}
    \sum_{\substack{a,b\geqslant0\\d_0\geqslant0}}
    (a+b+1)\binom{a+b}{a}
    \sum_{\substack{
        m_1,\ldots,m_{b+1}\geqslant0\\
        d_1,\ldots,d_{b+1}\geqslant0\\
        a+\sum_{i=1}^{b+1}m_i=m\\
        d_0+\sum_{i=1}^{b+1}d_i=d
    }}
    \\
    &\quad\times
    \upalpha_{-n}^{a+b+1,d_0}
    \Big[
        u^{\otimes a},
        \Gamma_{-n+1}
        \upbeta_{-n+1}^{m_1,d_1}[u^{\otimes m_1}],
        \ldots,
        \Gamma_{-n+1}
        \upbeta_{-n+1}^{m_b,d_b}[u^{\otimes m_b}],
        \Gamma_{-n+1}\upgamma_{-n+1}^{m_{b+1},d_{b+1}}
        [u^{\otimes m_{b+1}}]
    \Big](x)\,.
\end{equs}
 We can deduce that 
 \begin{equs}
         {}&\nnorm{\rmD A_{-n}[\bigcdot+\Gamma_{-n+1}B_{-n+1}[\bigcdot]]\Gamma_{-n+1}C_{-n+1}[\bigcdot]}_{-n+1,r_{n-1},s}\\
       {}&\leqslant \sum_{\substack{m\geqslant 0\\ d\geqslant 0}} s^d r_{n-1}^m \sum_{\substack{a,b\geqslant0\\d_0\geqslant0}} (a+b+1)\binom{a+b}{a}
    \sum_{\substack{
        m_1,\ldots,m_{b+1}\geqslant0\\
        d_1,\ldots,d_{b+1}\geqslant0\\
        a+\sum_{i=1}^{b+1}m_i=m\\
        d_0+\sum_{i=1}^{b+1}d_i=d
    }}
   \| \upalpha_{-n}^{a+b+1,d_0}\|_{-n+1}
    \\&\quad\times\Big(\prod_{i=1}^b\|
       (K_{-n+1})^{-6} \Gamma_{-n+1}\|
\|\upbeta_{-n+1}^{m_i,d_i}\|_{-n+1}\Big)
\|  K_{-n+1}^{-6} \Gamma_{-n+1}\|_{\CB L(L^\infty)}
\|\upgamma_{-n+1}^{m_{b+1},d_{b+1}}\|_{-n+1}
       \\ {}&\leqslant \sum_{\substack{m\geqslant 0\\ d\geqslant 0}}  \sum_{\substack{a,b\geqslant0\\d_0\geqslant0}}
 (a+b+1)\binom{a+b}{a}
\sum_{\substack{
        m_1,\ldots,m_{b+1}\geqslant0\\
        d_1,\ldots,d_{b+1}\geqslant0\\
        a+\sum_{i=1}^{b+1}m_i=m\\
        d_0+\sum_{i=1}^{b+1}d_i=d
    }}
 s^{d_0}r_{n-1}^{a}\| \upalpha_{-n}^{a+b+1,d_0}\|_{-n+1}
\\&\quad\times\Big(\prod_{i=1}^b  C_\Gamma(L) L^{-2(n-1)} s^{d_i}r_{n-1}^{m_i}
\|\upbeta_{-n+1}^{m_i,d_i}\|_{-n+1}\Big)  C_\Gamma(L) L^{-2(n-1)} s^{d_{b+1}}r_{n-1}^{m_{b+1}}
\|\upgamma_{-n+1}^{m_{b+1},d_{b+1}}\|_{-n+1}
  \\ {}&\leqslant  \sum_{\substack{a,b\geqslant0\\d_0\geqslant0}}
    (a+b+1)\binom{a+b}{a}
   s^{d_0}r_{n-1}^{a}\| \upalpha_{-n}^{a+b+1,d_0}\|_{-n+1}
\\&\quad\times\big(C_\Gamma(L) L^{-2(n-1)} 
\nnorm{B_{-n+1}}_{-n+1,r_{n-1},s}\big)^b
C_\Gamma(L) L^{-2(n-1)} 
\nnorm{C_{-n+1}}_{-n+1,r_{n-1},s}
 \\ {}&\leqslant  \sum_{m_0,d_0}(m_0+1)
   s^{d_0}\big(r_{n-1}+ r_{n-1}
\nnorm{B}_{3,s}\big)^{m_0} (\log L)^{m_0+2}\| \upalpha_{-n}^{m_0+1,d_0}\|_{-n} r_{n-1} (n-1)^{-1/2}L^{-3(n-1)}
\nnorm{C_{-n+1}}_{-n+1,r_{n-1},s}
\\ {}&\leqslant \sum_{m_0,d_0}
   s^{d_0}m_0(2\log L r_{n-1})^{m_0-1}  ((\log L)^2r_{n-1})\| \upalpha_{-n}^{m_0,d_0}\|_{-n}L^{-(3-b_2)(n-1)}
\nnorm{C}_{b_2,s}
\\ {}&\leqslant \sum_{m_0,d_0}
   s^{d_0}m_0(r_{n}/2)^{m_0-1}r_n \| \upalpha_{-n}^{m_0,d_0}\|_{-n}L^{-(3-b_2)(n-1)}
\nnorm{C}_{b_2,s}
\\ {}&\leqslant \sup_{p\in\N}p2^{1-p} \sum_{m_0,d_0}
   s^{d_0}r_n^{m_0}\| \upalpha_{-n}^{m_0,d_0}\|_{-n} L^{-(3-b_2)(n-1)}
\nnorm{C}_{b_2,s}
       \,.
    \end{equs}
    Again, we used \eqref{eq:fromnormtonextnorm} to bound the $\|\bigcdot\|_{-n+1}$-norm by a $\|\bigcdot\|_{-n}$-norm times $(\log L)^{m_0+2}$, and we used $Lr_{n-1}\leqslant r_n$, $2\log  L r_{n-1}\leqslant 2L^{-1/2}r_n\leqslant r_n/2$. We can now conclude, since $\sup_{p\in\N}p2^{1-p}\leqslant1$.
\end{proof}

\subsubsection{Force coefficients with a large number of external fields}

In this section, we construct for $n_{\min}\leqslant n_{\max}\leqslant \infty$ the force $\overline F^{>,(n_{\max})}$. To do so, introduce the map 
\begin{equs}
    \Phi^{(n_{\max})}: \CB F^{3,\sqrt N}\longrightarrow\CB F^{3,\sqrt N}
\end{equs}
defined for $n_{\min}+1\leqslant n\leqslant n_{\max}\leqslant \infty$ by
\begin{equs}
    \begin{aligned}
 \Phi^{(n_{\max})}(A)_{-n+1}
   &=\widetilde L\Pi_{>3}(A)_{-n}\\&\quad+\int_0^1\widetilde L\Pi_{>3}\Big(\rmD (\mathring F^{(n_{\max})}_{-n}+A_{-n})[\bigcdot +\tau\Gamma_{-n+1}(\mathring F^{(n_{\max})}_{-n+1}+A_{-n+1}-U^{(n_{\max})}_{-n+1})]\cdot\\&\qquad\qquad\qquad\qquad\qquad\qquad\qquad\qquad\qquad\qquad\qquad\qquad\cdot\Gamma_{-n+1} (\mathring F^{(n_{\max})}_{-n+1}+A_{-n+1}-U^{(n_{\max})}_{-n+1})\Big)\rmd\tau
 \,,
 \end{aligned}
\end{equs}
and for $n\geqslant n_{\max}+1$ by
\begin{equs}
      \Phi^{(n_{\max})}(A)_{-n+1}\eqdef0\,.
\end{equs}

Before we close the fixed point, let us comment on the contraction mechanism. In the definition of $\Phi^{(n_{\max})}$, we isolated the linear term, $\Pi_{>3}(A)_{-n}$. Note that while $\Pi_{>3}$ does not directly produce a contraction at a fixed scale (see \eqref{eq:Piisbounded}), it is a contracting operator when going from a certain scale to a larger scale (see \eqref{eq:contractionPi}).
\begin{lemma}\label{lem:firstfpforce}
    The following holds true for every
    $n_{\min}\leqslant n_{\max}\leqslant\infty$,
    on the event $\Omega^{(n_{\max})}_{n_{\min}}$:
    the map $\Phi^{(n_{\max})}$ maps the centred ball
    of radius $N^{-1/10}$ of $\CB F^{3,\sqrt N}$ into
    the centred ball of radius $N^{-1/10}/8$.
    In particular, it is a contraction on the centred ball
    of radius $N^{-1/10}/4$, and it admits a unique fixed
    point $\overline F^{>,(n_{\max})}$ satisfying
    \begin{equs}
        \nnorm{\overline F^{>,(n_{\max})}}_{3,\sqrt N}
        \leqslant N^{-1/10}/4\,.
    \end{equs}

    Moreover, for every finite $n_{\max}$ and every
    $A,\widetilde A$ in the centred ball of radius
    $N^{-1/10}/4$ of $\CB F^{3,\sqrt N}$, we have
    \begin{equs}
        \nnorm{\Phi^{(n_{\max})}(A)
        -\Phi^{(n_{\max})}(\widetilde A)}_{3,\sqrt N,1/N}
        \leqslant
        \nnorm{A-\widetilde A}_{3,\sqrt N,1/N}/2
    \end{equs}
    and, on the event
    $\Omega_{n_{\min}}\cap\Omega^{(n_{\max})}_{n_{\min}}$,
    \begin{equs}
        \nnorm{\Phi^{(n_{\max})}(A)
        -\Phi(A)}_{3,\sqrt N,1/N}
        \lesssim_{N}1+Y^{(n_{\max})}\,,
    \end{equs}
    so that
    \begin{equs}
        \nnorm{\overline F^{>,(n_{\max})}
        -\overline F^>}_{3,\sqrt N,1/N}
        \lesssim_{N}1+Y^{(n_{\max})}\,.
    \end{equs}
\end{lemma}
\begin{proof}
We work the fixed point argument with $n_{\max}\leqslant\infty$ fixed, so we drop it from the notation.

    We show that $\Phi$ maps a ball into a smaller ball, the proof of contraction following by a telescoping argument, or by a Cauchy argument (see Lemma~\ref{lem:tricksmalerball}, the map $\Phi$ being analytic in the force coefficients).

    Assume that $\nnorm{A}_{3,\sqrt N}\leqslant N^{-1/10}$. In view of \eqref{eq:contractionPi}, the contraction of the linear part directly follows from our estimate on $\Pi_{>3}$:
 \begin{equs}
     \nnorm{\widetilde{L}\Pi_{> 3}(A)_{-n}}_{-n+1,r_{n-1}, \sqrt N}&\leqslant    \nnorm{\Pi_{> 3}(A)_{-n}}_{-n+1,r_{n-1}, \sqrt N}\\&\leqslant 2 L^{-1/2} \sqrt {(n-1)} L^{3(n-1)} \nnorm{A}_{3,\sqrt N}
        \\&\leqslant 2  L^{-1/2} N^{-1/10}\sqrt {(n-1)} L^{3(n-1)} 
    \,.
    \end{equs}
Then, we must control the nonlinear contribution using Lemma~\ref{lem:normgradandcomposition}. Combining the assumption over $A$ with Lemmas~\ref{lem:mathringF} and \ref{lem:Uisbounded}, we have
 \begin{equs}
        \nnorm{\mathring F+A-U}_{3,\sqrt N}\leqslant 2 N^{-1/10}\,.
    \end{equs}
The boundedness of $\widetilde{L}\Pi_{>3}$ (see \eqref{eq:Piisbounded} and \eqref{eq:widetildeLisbounded}) and Lemma~\ref{lem:normgradandcomposition} thus give
\begin{equs}
    \begin{aligned}
    \nnorm{
      \Phi(A)_{-n+1}-\widetilde L\Pi_{>3}(A)_{-n} }_{-n+1,r_{n-1},\sqrt N}
 &\leqslant 2L^{3}
 \big(\nnorm{\mathring F+A}_{3,\sqrt N}+\nnorm{U}_{3,\sqrt N}\big)^2
    \text{$\sqrt{(n-1)}$} 
 L^{3(n-1)}\\
 &\leqslant 18L^{3}
N^{-1/5}
    \text{$\sqrt{(n-1)}$} 
 L^{3(n-1)}
 \\
 &\leqslant 2L^{-1/2}
N^{-1/10}
    \text{$\sqrt{(n-1)}$} 
 L^{3(n-1)}
    \,.
      \end{aligned}
\end{equs}
Putting everything together, we have thus proved that
\begin{equs}
    \nnorm{\Phi(A)}_{3,\sqrt N}\leqslant 4L^{-1/2}N^{-1/10}\leqslant N^{-1/10}/8\,.
\end{equs}

Finally, the estimates giving convergence are obtained in the same way, using some telescoping argument to create at least one scale difference, and the convergence of the drivers $\mathring F^{(n_{\max})}$ and $U^{(n_{\max})}$.
\end{proof}

To conclude this section, let us examine what we already achieved. We were thus able to prove that $\overline F^>$ lies in the centred ball of radius $N^{-1/10}/4$ of $\CB F^{3,\sqrt N}$. Combining this with Lemma~\ref{lem:mathringF} gives control over $\overline F$. However, the original reason why we were interested in $\overline F$ is because it is an approximate solution to the renormalisation group flow, in the sense that it solves 
\begin{equs}\label{eq:flowhigh}
    \RG^\gr(\overline F)-\overline{F} = H\big(\RG^\gr(\overline F)\big)\,.
\end{equs}

Thanks to our construction of $\overline F^>$, we have control not only of $\overline F$, but also on $ \RG^\gr(\overline F)$. We store this information in the following corollary.
\begin{corollary}\label{coro:overlineF}
For every $n_{\min}\leqslant n_{\max}\leqslant\infty$,
the following holds true on the event
$\Omega^{(n_{\max})}_{n_{\min}}$:
\begin{equs}\label{eq:overlineF}
    \nnorm{\overline F^{(n_{\max})}}_{3,\sqrt N}
    &\leqslant N^{-1/10}\,,
    \\
    \nnorm{H\big(\mathrm{RG}^{\gr,(n_{\max})}
    (\overline F^{(n_{\max})})\big)}_{-1,N^{1/4}}
    &\leqslant N^{-1/10}\,.
\end{equs}

Moreover, on $\Omega_{n_{\min}}\cap\Omega^{(n_{\max})}_{n_{\min}}$,
we have
\begin{equs}\label{eq:overlineFstability}
    \nnorm{\overline F^{(n_{\max})}-\overline F}_{3,\sqrt N,1/N}
    &\lesssim_{N,L}1+Y^{(n_{\max})}\,,
    \\
    \nnorm{H\big(\mathrm{RG}^{\gr,(n_{\max})}
    (\overline F^{(n_{\max})})\big)
    -H\big(\mathrm{RG}^\gr(\overline F)\big)}_{-1,N^{1/4},1/N}
    &\lesssim_{N,L}1+Y^{(n_{\max})}\,.
\end{equs}
\end{corollary}
\begin{proof}
    The first estimate follows combining Lemmas~\ref{lem:mathringF} and \ref{lem:firstfpforce}.

    To prove the second estimate, we start with a naive evaluation of the size of $\RG^\gr(\overline F)$ using the triangle inequality and Lemma~\ref{lem:normcomposition}:
\begin{equs}
    \nnorm{\mathrm{RG}^\gr(\overline F)_{-n+1}}_{-n+1,r_{n-1},\sqrt N}&=\nnorm{\overline F_{-n}[\bigcdot +\Gamma_{-n+1}(\overline F_{-n+1}-U_{-n+1})]+U_{-n+1}}_{-n+1,r_{n-1},\sqrt N}\\
    &\leqslant
    \nnorm{\overline F_{-n}[\bigcdot +\Gamma_{-n+1}(\overline F_{-n+1}-U_{-n+1})]}_{-n+1,r_{n-1},\sqrt N}+\nnorm{U_{-n+1}}_{-n+1,r_{n-1},\sqrt N}\\
    &\leqslant
     2L^{7/2} \nnorm{\overline{F}}_{3,\sqrt N}  \sqrt{ (n-1)} L^{3(n-1)}
    +\nnorm{U}_{3,\sqrt N}  \sqrt{ (n-1)} L^{3(n-1)}
     \,,
\end{equs}
whence, using Lemma~\ref{lem:Uisbounded} to control $U$,
\begin{equs}
     \nnorm{\mathrm{RG}^\gr(\overline F)}_{3,\sqrt N}&\leqslant 4L^{7/2} N^{-1/10}\,.
\end{equs}
Now, using \eqref{eq:contractionH}, we end up with 
\begin{equs}
   \nnorm{H\big(\mathrm{RG}^\gr(\overline F)\big)}_{-1,N^{1/4}} &\leqslant \nnorm{H\big(\mathrm{RG}^\gr(\overline F)\big)}_{-1, L^{-4}\sqrt N}  \leqslant  L^{-4} \nnorm{\mathrm{RG}^\gr(\overline F)}_{3,\sqrt N}\\
     &\leqslant 4L^{-1/2}N^{-1/10}\leqslant N^{-1/10}\,.
\end{equs}

The estimates ensuring ultraviolet convergence are proved in the same way. For the last one, for instance, systematically writing $\Delta X^{(n_{\max})}\eqdef X^{(n_{\max})}-X$, we have
\begin{equs}
    \Delta(\mathrm{RG}^{\gr}(\overline F))^{(n_{\max})}_{-n+1}
    &=
    \Delta\overline F^{(n_{\max})}_{-n}
    [\bigcdot+\Gamma_{-n+1}(\overline F^{(n_{\max})}_{-n+1}-U^{(n_{\max})}_{-n+1})]
    +\Delta U^{(n_{\max})}_{-n+1}
    \\
    &\quad+
    \int_0^1
    \rmD\overline F_{-n}
    [\bigcdot+\Gamma_{-n+1}
       \big( \overline F_{-n+1}- U_{-n+1}+\tau(\Delta\overline F^{(n_{\max})}_{-n+1}-\Delta U^{(n_{\max})}_{-n+1})\big)]\cdot
   \\&\qquad\qquad\qquad\qquad\qquad\qquad\qquad\qquad\qquad\cdot \Gamma_{-n+1}(\Delta\overline F^{(n_{\max})}_{-n+1}-\Delta U^{(n_{\max})}_{-n+1})\rmd\tau\,,
\end{equs}
so that the convergence of $H\big(\mathrm{RG}^{\gr,(n_{\max})}(\overline F^{(n_{\max})})\big)$ stems from that of $\overline F^{(n_{\max})}$ and $U^{(n_{\max})}$.
\end{proof}

\subsubsection{Force coefficients of large size}

To conclude the fixed point argument for the effective force, we are now left with dealing with $ F^{>,(n_{\max})}$. To do so, for $n_{\min}\leqslant n_{\max}\leqslant \infty$, we introduce the map 
\begin{equs}
    \Psi^{(n_{\max})}: \CB F^{-1, N^{1/4}}\longrightarrow\CB F^{-1, N^{1/4}}
\end{equs}
defined for $n_{\min}+1\leqslant n\leqslant n_{\max}$ by
\begin{equs}
    \Psi^{(n_{\max})}(A)_{-n+1}\eqdef H\big(\mathrm{RG}^{\gr,(n_{\max})}(\overline F^{(n_{\max})})\big)_{-n+1}+ \Psi^{1,{(n_{\max})}}(A)_{-n+1}+ \Psi^{2,(n_{\max})}(A)_{-n+1}
 \,,
\end{equs}
where
\begin{equs}
    \Psi^{1,(n_{\max})}(A)_{-n+1}\eqdef A_{-n}[\bigcdot +\Gamma_{-n+1}(\overline F^{(n_{\max})}_{-n+1}+ A_{-n+1}-U^{(n_{\max})}_{-n+1})]
 \,,
\end{equs}
and 
\begin{equs}
    \Psi^{2,(n_{\max})}(A)_{-n+1}\eqdef 
    \int_0^1\rmD \overline F^{(n_{\max})}_{-n}[\bigcdot +\Gamma_{-n+1}(\overline F^{(n_{\max})}_{-n+1}+\tau A_{-n+1}-U^{(n_{\max})}_{-n+1})]\Gamma_{-n+1} A_{-n+1} \rmd\tau
 \,,
\end{equs}
and for $n\geqslant n_{\max}+1$ by
\begin{equs}
      \Psi^{(n_{\max})}(A)_{-n+1}\eqdef0\,.
\end{equs}

Again, before we perform the fixed point argument, let us comment on the origin of the contraction. We divided $\Psi^{(n_{\max})}$ into an affine term, a composition term and a fully nonlinear contribution. The interest of working in $\CB F^{b,s}$ with $b<0$ is that in this topology, going from a certain scale to a coarser scale is directly a contraction:
\begin{equs}
    \nnorm{A_{-n}}_{-n+1,r_{n-1},s}\leqslant  C  \nnorm{A_{-n}}_{-n,r_{n},s} \leqslant C \sqrt{n} L^{bn}\nnorm{A}_{b,s}\leqslant 2CL^b \sqrt{(n-1)} L^{b(n-1)} \nnorm{A}_{b,s}\,,
\end{equs}
and $2CL^b\leqslant 1/2$. However, the fixed point can be closed for $b<0$ only provided the affine term lies in such a space. Fortunately, this is already proved in Corollary~\ref{coro:overlineF}.
\begin{lemma}\label{lem:secondfpforce}
    The following holds true for every
    $n_{\min}\leqslant n_{\max}\leqslant\infty$,
    on the event $\Omega^{(n_{\max})}_{n_{\min}}$:
    the map $\Psi^{(n_{\max})}$ maps the centred ball
    of radius $N^{-1/11}$ of $\CB F^{-1,N^{1/4}}$ into
    the centred ball of radius $N^{-1/11}/8$.
    In particular, it is a contraction on the centred ball
    of radius $N^{-1/11}/4$, and it admits a unique fixed
    point $F^{>,(n_{\max})}$ satisfying
    \begin{equs}\label{eq:F>}
        \nnorm{F^{>,(n_{\max})}}_{-1,N^{1/4}} \leqslant N^{-1/11}/4\,.
    \end{equs}

    Moreover, for every finite $n_{\max}$ and every
    $A,\widetilde A$ in the centred ball of radius
    $N^{-1/11}/4$ of $\CB F^{-1,N^{1/4}}$, we have
    \begin{equs}
        \nnorm{\Psi^{(n_{\max})}(A)-\Psi^{(n_{\max})}(\widetilde A)}_{-1,N^{1/4},1/N}  \leqslant\nnorm{A-\widetilde A}_{-1,N^{1/4},1/N}/2
    \end{equs}
    and, on the event
    $\Omega_{n_{\min}}\cap\Omega^{(n_{\max})}_{n_{\min}}$,
    \begin{equs}
        \nnorm{\Psi^{(n_{\max})}(A)  -\Psi(A)}_{-1,N^{1/4},1/N}\lesssim_{N}1+Y^{(n_{\max})}\,,
    \end{equs}
    so that
    \begin{equs}
        \nnorm{F^{>,(n_{\max})} -F^>}_{-1,N^{1/4},1/N} \lesssim_{N}1+Y^{(n_{\max})}\,.
    \end{equs}
\end{lemma}
\begin{proof}
     Again, we work the fixed point argument with $n_{\max}\leqslant\infty$ fixed, so we drop it from the notation, and we only show that $\Psi$ maps a ball into a smaller ball, the proof of contraction following by a telescoping argument, or by a Cauchy argument (the map $\Psi$ being analytic in the force coefficients).

    Assume that $\nnorm{A}_{-1, N^{1/4}}\leqslant N^{-1/11}$. In view of Corollary~\ref{coro:overlineF}, we have for $\tau\in[0,1]$
\begin{equs}
\nnorm{\overline F+\tau A-U}_{3, N^{1/4}}&\leqslant  2N^{-1/11}\,,
        \\
\label{eq:psi0}            \nnorm{H\big(\mathrm{RG}^\gr(\overline F)\big)}_{-1,N^{1/4}}&\leqslant N^{-1/10}\,.
    \end{equs}

Therefore, Lemma~\ref{lem:normcomposition} gives
 \begin{equs}
          \nnorm{\Psi^1(A)_{-n+1}}_{-n+1,r_{n-1},N^{1/4}} \leqslant 2L^{-1/2} \nnorm{A}_{-1,N^{1/4}}  \sqrt{ (n-1)} L^{-(n-1)} \,,
    \end{equs}
whence 
\begin{equs}\label{eq:psi1}
    \nnorm{\Psi^1(A)}_{-1,N^{1/4}}  \leqslant 2L^{-1/2}N^{-1/11}\,.
\end{equs}

For the term $\Psi^2$, Lemma~\ref{lem:normgradandcomposition} gives
\begin{equs}
  \nnorm{
       \Psi^2(A)_{-n+1}
    }_{-n+1,r_{n-1},N^{1/4}}
\leqslant 2L^{3}
    \nnorm{\overline F}_{3,N^{1/4}}
    \nnorm{A}_{-1,N^{1/4}}\text{$\sqrt{(n-1)}$} 
     L^{-(n-1)}
    \,,
\end{equs}
whence
\begin{equs}\label{eq:psi2}
    \nnorm{\Psi^2(A)}_{-1,N^{1/4}}  \leqslant 2L^{3}N^{-1/10}N^{-1/11}\leqslant 2L^{-1/2}N^{-1/11}\,.
\end{equs}

Putting \eqref{eq:psi0}, \eqref{eq:psi1} and \eqref{eq:psi2} together finally yields 
\begin{equs}
     \nnorm{\Psi(A)}_{-1,N^{1/4}}  \leqslant N^{-1/10} +4L^{-1/2}N^{-1/11} \leqslant N^{-1/11}/8\,.
\end{equs}

Finally, convergence follows from continuity in the drivers $\overline F^{(n_{\max})}$ and $U^{(n_{\max})}$ and from their convergence.
\end{proof}
We thus completed our construction of the effective force.
\begin{corollary}
    For every $n_{\min}\leqslant n_{\max}\leqslant\infty$,
    on the event $\Omega^{(n_{\max})}_{n_{\min}}$,
    there exists a trajectory of effective forces
    $F^{(n_{\max})}=(F^{(n_{\max})}_{-n})_{n\geqslant n_{\min}}$
    solving the graded renormalisation group flow
    \begin{equs}
        \RG^{\gr,(n_{\max})}(F^{(n_{\max})})
        =F^{(n_{\max})}\,,
    \end{equs}
    and thus the renormalisation group flow
    \begin{equs}
        \RG(F^{(n_{\max})})=F^{(n_{\max})}\,,
    \end{equs}
    and satisfying
    \begin{equs}\label{eq:sizeF}
        \nnorm{F^{(n_{\max})}}_{3,N^{1/4}}
        \leqslant N^{-1/11}\,.
    \end{equs}

    Moreover, on $\Omega_{n_{\min}}\cap\Omega^{(n_{\max})}_{n_{\min}}$,
    we have
    \begin{equs}\label{eq:sizeFconverges}
        \nnorm{F^{(n_{\max})}-F}_{3,N^{1/4},1/N}
        \lesssim_N 1+Y^{(n_{\max})}\,.
    \end{equs}
    In particular, for every fixed $n\geqslant n_{\min}$,
    the regularised effective force $F^{(n_{\max})}_{-n}$
    converges in probability on $\Omega_{n_{\min}}$
    to $F_{-n}$ as $n_{\max}\nearrow\infty$.
\end{corollary}
\begin{proof}
    The estimate on $F$ follows from \eqref{eq:overlineF} and \eqref{eq:F>}. Convergence in probability is a consequence of the uniform moment bound on $Y^{(n_{\max})}$ given in Lemma~\ref{lem:convergenceforcecoefficients}.
\end{proof}

\subsection{Convergence of the solution}\label{sec:constructsolution}

This section is dedicated to establishing our final estimate on the regularised solution $u^{(n_{\max})}$, and its convergence as $n_{\max}\nearrow\infty$.

Recall that we decomposed $u^{(n_{\max})}$ as
\begin{equs}
    u^{(n_{\max})} = \X^{(n_{\max})}+v^{(n_{\max})}\,,
\end{equs}
and rewrote the dynamical $\Phi^4$ equation on $[0,L^{-2n_{\min}}]\times\T^4$ as 
\begin{equs}\label{eq:fffff}
    v^{(n_{\max})}=(G_{{-n_{\max}}}-G_{-n_{\min}})F_{{-n_{\max}}}^{(n_{\max})}[v^{(n_{\max})}]\,.
\end{equs}
Next, we also introduced for $n_{\min}\leqslant n\leqslant n_{\max}<\infty$ a truncated trajectory of effective solutions
\begin{equs}
     v^{(n_{\max})}_{-n}=(G_{-n}-G_{-n_{\min}})F_{{-n_{\max}}}^{(n_{\max})}[v^{(n_{\max})}]
\end{equs}
and a truncated trajectory of effective forces $(F^{(n_{\max})}_{-n})$ which verifies
\begin{equs}\label{eq:gggggg}
     v^{(n_{\max})}_{-n}=(G_{-n}-G_{-n_{\min}})F^{(n_{\max})}_{-n}[v^{(n_{\max})}_{-n}]\,.
\end{equs}
The interest of the effective solution lies in the fact that, by definition, on $[0,L^{-2n_{\min}}]\times\T^4$, we have
\begin{equs}
    v^{(n_{\max})}_{-n_{\min}}=0\,.
\end{equs}
This paves the way for an inductive construction of the trajectory $(v^{(n_{\max})}_{-n})_{n\geqslant n_{\min}}$ of effective solutions, using the recursion relation
\begin{equs}\label{eq:recursionvn}
    v^{(n_{\max})}_{-n}=v^{(n_{\max})}_{-n+1}+\Gamma_{-n+1}F^{(n_{\max})}_{-n+1}[v^{(n_{\max})}_{-n+1}]
\end{equs}
This relation is an immediate consequence of the definitions of the effective solution and of the effective force.

Moreover, these relations are actually robust when taking $n_{\max}\nearrow\infty$. Indeed, since $F^{(n_{\max})}_{-n}[v^{(n_{\max})}_{-n}]$ is constant in $n$ we can always substitute it with $F^{(n_{\max})}_{-n_{\min}}[0]$ in \eqref{eq:fffff} and \eqref{eq:gggggg} and pass to the limit $n_{\max}\nearrow\infty$, so the limiting effective solution $v_{-n}$ and the solution $v$ can be constructed directly as
\begin{equs}
    v_{-n}=(G_{-n}-G_{-n_{\min}})F_{-n_{\min}}[0]\quad\text{and}\quad  v=(G-G_{-n_{\min}})F_{-n_{\min}}[0]
\end{equs}
and are related by
\begin{equs}
   v=v_{-n}+(G-G_{-n})F_{-n}[v_{-n}]\,.
\end{equs}

The force coefficients are controlled in the norm $\|\bigcdot\|_{-n}$. This means that $v^{(n_{\max})}_{-n}$ shall be controlled in the dual norm 
\begin{equs}
    \|\upxi\|_{*,-n} \eqdef \| K_{-n}^{-3}\upxi\|_{L^\infty([0,L^{-2n_{\min}}]\times\T^4)}\,.
\end{equs}

\begin{lemma}
    Fix $n_{\min}\leqslant n_{\max}\leqslant\infty$. The following holds true on the event $\Omega^{(n_{\max})}_{n_{\min}}$. Assume that for some $n_{\max}\geqslant n\geqslant n_{\min}+1$,
    \begin{equs}
        \|v^{(n_{\max})}_{-n+1}\|_{*,-n+1}  \leqslant N^{-1/11}r_{n-1}\,.
    \end{equs}
    Then, we have
    \begin{equs}\label{eq:boundforceeffwithveffinside}
        \|K^3_{-n+1}F^{(n_{\max})}_{-n+1} [v^{(n_{\max})}_{-n+1}] \|_{L^\infty([0,L^{-2n_{\min}}]\times\T^4)} \leqslant N^{-1/11}\sqrt{n-1}L^{3(n-1)}
    \end{equs}
    and
    \begin{equs}\label{eq:boundveff}
        \|v^{(n_{\max})}_{-n}\|_{*,-n} \leqslant N^{-1/11}r_n\,.
    \end{equs}

    In particular, by induction, starting from $v^{(n_{\max})}_{-n_{\min}}=0$, \eqref{eq:boundforceeffwithveffinside} and \eqref{eq:boundveff} hold respectively for every $n_{\max}\geqslant n\geqslant n_{\min}+1$ and for every $n_{\max}\geqslant n\geqslant n_{\min}$.

    Finally, the effective solutions are stable under removal of the ultraviolet regularisation. More precisely, for every finite $n_{\max}$, on the event $\Omega_{n_{\min}}\cap\Omega^{(n_{\max})}_{n_{\min}}$, for every $n_{\min}\leqslant n\leqslant n_{\max}$, we have
    \begin{equs}\label{eq:UVstabilityveff}
        \|v^{(n_{\max})}_{-n}-v_{-n}\|_{*,-n}  \lesssim_N \big(1+Y^{(n_{\max})}\big)  \Big(\frac{n}{n_{\max}}\Big)^{1/N}r_n
    \end{equs}
    and, for every $n_{\min}+1\leqslant n\leqslant n_{\max}$,
    \begin{equs}
        \begin{aligned}
        \label{eq:UVstabilityforceevaluated}
        \Big\|K^3_{-n+1}\Big( F^{(n_{\max})}_{-n+1} [v^{(n_{\max})}_{-n+1}]  &-F_{-n+1}[v_{-n+1}] \Big)\Big\|_{L^\infty([0,L^{-2n_{\min}}]\times\T^4)}
        \\ &\lesssim_N \big(1+Y^{(n_{\max})}\big)
        \Big(\frac{n-1}{n_{\max}}\Big)^{1/N}\sqrt{n-1}L^{3(n-1)}\,.
         \end{aligned}
    \end{equs}
    Consequently, for every fixed $n\geqslant n_{\min}$, $v^{(n_{\max})}_{-n}$ converges in probability on $\Omega_{n_{\min}}$ to $v_{-n}$ in the norm $\|\cdot\|_{*,-n}$ as $n_{\max}\nearrow\infty$. The limiting trajectory of effective solutions $(v_{-n})_{n\geqslant n_{\min}}$ starts from $v_{-n_{\min}}=0$ and satisfies
\begin{equs}
    v_{-n}
    =v_{-n+1}
     +\Gamma_{-n+1}F_{-n+1}[v_{-n+1}]\,.
\end{equs}
\end{lemma}
\begin{proof}
  We first work with $n_{\max}$ fixed so we omit it from the notation. We have
    \begin{equs}
        K^3_{-n+1}F_{-n+1}[v_{-n+1}] =\sum_{m,d}  \big(K^{(m+1)}_{-n+1}\big)^3\upzeta^{m,d}_{-n+1}[ K_{-n+1}^{-3} v_{-n+1}^{\otimes m}]\,.
    \end{equs}
    Therefore, 
    \begin{equs}
        \|  K^3_{-n+1}F_{-n+1}[v_{-n+1}]\|_{L^\infty} &\leqslant \sum_{m,d}  \|v_{-n+1}\|_{*,-n+1}^m\|\upzeta^{m,d}_{-n+1}\|_{-n+1}
        \leqslant \sum_{m,d} r_{n-1}^m\|\upzeta^{m,d}_{-n+1}\|_{-n+1}\\&\leqslant\nnorm{F_{-n+1}}_{-n+1,r_{n-1},1}
    \leqslant \sqrt{(n-1)}L^{3(n-1)}
        \nnorm{F}_{3,1}
        \\&\leqslant \sqrt{(n-1)}L^{3(n-1)}
        \nnorm{F}_{3, N^{1/4}}
          \leqslant N^{-1/11} \sqrt{(n-1)}L^{3(n-1)}
        \,.
    \end{equs}
    The size of $F$ was estimated using \eqref{eq:sizeF}. This proves the claim on the effective force. 

    To control the effective solution, recall the recursion formula \eqref{eq:recursionvn}. It implies that 
    \begin{equs}
   K_{-n}^{-3} v_{-n}&=K_{-n}^{-3}v_{-n+1}+K_{-n}^{-3}\Gamma_{-n+1}F_{-n+1}[v_{-n+1}]
   \\
   &=K_{-n}^{-3}K^3_{-n+1}K^{-3}_{-n+1}v_{-n+1}+K_{-n}^{-3}\Gamma_{-n+1}F_{-n+1}[v_{-n+1}]\,.
    \end{equs}

    The above formula shows that, in order to go from $v_{-n+1}$ to $v{-n}$, we must control the operator norm of $K_{-n}^{-3}K^3_{-n+1}$. We have already done so in Lemma~\ref{lem:operatornormquotient}. With \eqref{eq:operatornormquotient} at hand, we obtain
    \begin{equs}
         \|v_{-n}\|_{*,-n} &\leqslant \|K_{-n}^{-3}K^3_{-n+1} \|_{\CB L(L^\infty)} \|v_{-n+1}\|_{*,-n+1} + \| K_{-n}^{-3}\Gamma_{-n+1}F_{-n+1}[v_{-n+1}]\|_{L^\infty}\\
         &\leqslant( \log L)N^{-1/11}r_{n-1}+\log L
         \|K_{-n+1}^{-6}
      \Gamma_{-n+1}\|_{\CB L(L^\infty)}
         \|K_{-n+1}^{3}F_{-n+1}[v_{-n+1}]\|_{L^\infty}
         \\
         &\leqslant ( \log L)N^{-1/11} r_{n-1}+ N^{-1/11}C_\Gamma ( \log L) \sqrt{(n-1)}L^{(n-1)} \\
         &\leqslant 2( \log L) N^{-1/11} r_{n-1}\leqslant 4 L^{-1/2}  N^{-1/11}r_n\leqslant  N^{-1/11} r_n\,.
    \end{equs}

To conclude the proof, let us discuss the convergence of the effective solution. We fix a finite $n_{\max}\geqslant n_{\min}$ and work on $\Omega_{n_{\min}}\cap\Omega^{(n_{\max})}_{n_{\min}}$. Writing $\Delta v^{(n_{\max})}_{-n}\eqdef
v_{-n}-v_{-n}^{(n_{\max})}$
and using the analogous notation for the force,
we have the algebraic relation 
\begin{equs}
    F_{-n}[v_{-n}] -F^{(n_{\max})}_{-n}[v^{(n_{\max})}_{-n}]
    &=\Delta F^{(n_{\max})}_{-n}[v_{-n}]+\int_0^1\mathrm D F^{(n_{\max})}_{-n} [v^{(n_{\max})}_{-n}+\tau\Delta v^{(n_{\max})}_{-n}]\Delta v_{-n}^{(n_{\max})}\,\mathrm d\tau\,,
\end{equs}
whence
\begin{equs}
   {} &\big\|K^3_{-n}\big(
    F_{-n}[v_{-n}] -F^{(n_{\max})}_{-n}[v^{(n_{\max})}_{-n}]
    \big)\big\|_{L^\infty}\\ &\qquad\lesssim_L \sqrt n L^{3n}\Big(  C_N(1+Y^{(n_{\max})})
  ({n}/{n_{\max}})^{1/N}  +  N^{-1/11}
    {\|\Delta v^{(n_{\max})}_{-n}\|_{*,-n}}/{r_n}
    \Big)\,.
\end{equs}
Setting $d_n\eqdef\|\Delta v^{(n_{\max})}_{-n}\|_{*,-n}/r_n$ and proceeding as above with the difference of the two recursions, we obtain
\begin{equs}
   d_n\leqslant \frac{d_{n-1}}2 +C_N(1+Y^{(n_{\max})}) \big((n-1)/{n_{\max}}\big)^{1/N}
\end{equs}
and, therefore, since $d_{n_{\min}}=0$,
\begin{equs}
    d_n&\lesssim_N  (1+Y^{(n_{\max})})  \sum_{k=n_{\min}}^{n-1}  2^{-(n-1-k)}({k}/{n_{\max}})^{1/N}\lesssim_N (1+Y^{(n_{\max})})  ({n}/{n_{\max}})^{1/N}\,.
\end{equs}

Finally, the convergence in probability of $v_{-n}^{(n_{\max})}$ is obtained as follows: we have
\begin{equs}
    \P\big[\Omega_{n_{\min}}\cap\{d_n>\varepsilon\}\big]
    \leqslant \P\big[\Omega_{n_{\min}}\setminus\Omega^{(n_{\max})}_{n_{\min}}\big]{+\P\Big[C_N(1+Y^{(n_{\max})})\Big(\frac n{n_{\max}}\Big)^{1/N}>\varepsilon\Big]\,,}
\end{equs}
and both terms of the right-hand side go to zero (see \eqref{eq:halfconvergenceenproba} and Lemma~\ref{lem:convergenceforcecoefficients}).
\end{proof}

Now that we made sense of the trajectory of effective solutions, the last step of the construction is to relate this trajectory to some norm of the solution. In fact, the algebraic formula
\begin{equs}
  v^{({n_{\max}})}=  u^{({n_{\max}})}-\X^{({n_{\max}})}= v^{({n_{\max}})}_{-n}+(G_{-{n_{\max}}}-G_{-n})F^{(n_{\max})}_{-n}[v^{(n_{\max})}_{-n}]
\end{equs}
holds for every $\infty\geqslant n_{max}\geqslant n\geqslant n_{\min}$. Combining this formula with the above result, we can obtain some control on $K_{-n}^3v$.
\begin{lemma}\label{lem:highfreqsol}
On the event $\Omega^{(n_{\max})}_{n_{\min}}$, for every $n_{\max}\geqslant n\geqslant n_{\min}$, it holds
    \begin{equs}\label{eq:boundv}
        \| K^3_{-n}v^{(n_{\max})}\|_{L^\infty([0,L^{-2n_{\min}}]\times\T^4)}
        \leqslant N^{-1/12}\sqrt n L^{n}\,.
    \end{equs}

Moreover, the regularised solution $v^{(n_{\max})}$ is stable under removal of the ultraviolet regularisation. More precisely, there exists a limiting distribution $v$ such that, for every finite $n_{\max}$ and $n_{\max}\geqslant n\geqslant n_{\min}$, on the event $\Omega_{n_{\min}}\cap\Omega^{(n_{\max})}_{n_{\min}}$, we have
    \begin{equs}
        \| K^3_{-n}\big(v^{(n_{\max})}-v\big)\|_
        {L^\infty([0,L^{-2n_{\min}}]\times\T^4)}
        \lesssim_N
        \big(1+Y^{(n_{\max})}\big)
        \Big(\frac{n}{n_{\max}}\Big)^{1/N}\sqrt n L^{n}\,.
    \end{equs}
Consequently, $v^{(n_{\max})}$ converges in probability on $\Omega_{n_{\min}}$ to a limit $v$ satisfying \eqref{eq:boundv}. The limit $v$ is related to the solution by
\begin{equs}
    u=v+\X\,.
\end{equs}
\end{lemma}
\begin{proof}
 As usual, we first argue with $n_{\max}\leqslant\infty$ fixed, and omit it from the notation. Using \eqref{eq:boundveff} and \eqref{eq:boundforceeffwithveffinside}, we have
    \begin{equs}
         \| K^3_{-n}v\|_{L^\infty([0,L^{-2n_{\min}}]\times\T^4)}&\leqslant
          \| K^3_{-n}v_{-n}\|_{L^\infty([0,L^{-2n_{\min}}]\times\T^4)}
          +
          \| K^3_{-n}(G_{-{n_{\max}}}-G_{-n})F_{-n}[v_{-n}]\|_{L^\infty([0,L^{-2n_{\min}}]\times\T^4)}\\
          &\leqslant
          C(L)\|v_{-n}\|_{*,-n}+\|G_{-{n_{\max}}}-G_{-n}\|_{\CB L(L^\infty)} \| K^3_{-n}F_{-n}[v_{-n}]\|_{L^\infty}\\
          &\leqslant C(L) N^{-1/11}r_n +C(L) L^{-2n} N^{-1/11}\sqrt{n} L^{3n}\\
          &\leqslant C(L) N^{-1/11}\sqrt{n}L^{n}\leqslant N^{-1/12}\sqrt n L^{n}\,.
    \end{equs}

    Finally, convergence follows from the convergence of the effective force, the effective solution and the trajectory of heat kernels, since we have
    \begin{equs}
v^{(n_{\max})}-v=v^{(n_{\max})}_{-n}-v_{-n}+(G_{-n_{\max}}-G_{-n})
\big(F^{(n_{\max})}_{-n}[v^{(n_{\max})}_{-n}]-F_{-n}[v_{-n}]\big)+(G_{-n_{\max}}-G)F_{-n}[v_{-n}]\,.
    \end{equs}
\end{proof}
In order to control a full H\"older-Besov norm of the solution, also we need an estimate on the low frequencies. 
\begin{lemma}\label{lem:lastlem}
For every $n_{\min}\leqslant n_{\max}\leqslant\infty$, on the event $\Omega^{(n_{\max})}_{n_{\min}}$, for every $n_{\max}\geqslant n\geqslant 0$, it holds
    \begin{equs}
        \| K^3_{-n}v^{(n_{\max})}\|_{L^\infty([0,L^{-2n_{\min}}]\times\T^4)} \leqslant N^{-1/13}\sqrt{n+1}L^n\,.
    \end{equs}

Moreover, for every finite $n_{\max}$, on $\Omega_{n_{\min}}\cap\Omega^{(n_{\max})}_{n_{\min}}$, for every $n_{\max}\geqslant n\geqslant 0$, we have
    \begin{equs}
        \| K^3_{-n}\big(v^{(n_{\max})}-v\big)\|_{L^\infty([0,L^{-2n_{\min}}]\times\T^4)}  \lesssim_N \big(1+Y^{(n_{\max})}\big) \Big(\frac{n+1}{n_{\max}}\Big)^{1/N} \sqrt{n+1}L^n\,.
    \end{equs}
\end{lemma}
\begin{proof}
  We prove the bound for the limiting object, the case of convergence being similar. The high frequencies of the solution are already controlled in Lemma~\ref{lem:highfreqsol}. To conclude, we need to prove the estimate for $n\leqslant n_{\min}$. In this case, we have 
    \begin{equs}
        K^3_{-n}v=   K^3_{-n}K^3_{-n_{\min}}v+K^3_{-n}(\Id-K^3_{-n_{\min}})v 
    \end{equs}
and 
\begin{equs}
\begin{aligned}
&K_{-n}^3(\Id-K_{-n_{\min}}^3)K_{-n_{\min}}^{-3}=
K_{-n}(\Id-K_{-n_{\min}})K_{-n_{\min}}^{-1}(K_{-n}K_{-n_{\min}}^{-1})^2
(\Id+K_{-n_{\min}}+K_{-n_{\min}}^2)\,.
\end{aligned}
\end{equs}
   Therefore, in view of the property \eqref{eq:quarticgap} of our choice of smoothing kernels, the second term is harmless, since we have 
    \begin{equs}
        \|K^3_{-n}(\Id-K^3_{-n_{\min}})v \|_{L^\infty}&\lesssim_L L^{-4(n_{\min}-n)}
          \|K^3_{-n_{\min}}v \|_{L^\infty}
          \lesssim_L N^{-1/12} L^{-4(n_{\min}-n)} \sqrt{n_{\min}}L^{n_{\min}}\\
          &\lesssim_L
          N^{-1/12} \sqrt {n+1} L^n L^{-3(n_{\min}-n)} \sqrt{(n_{\min}+1)/(n+1)}
          \lesssim_L
          N^{-1/12} \sqrt {n+1} L^n L^{-2(n_{\min}-n)} \\&\leqslant N^{-1/13} \sqrt {n+1} L^n/2\,.
    \end{equs}

    We now focus on the first term, namely $ K^3_{-n}K^3_{-n_{\min}}v$. Since the solution $v$ is supported on positive times and $K^3_{-n_{\min}}$ is non-anticipative, $K^3_{-n_{\min}}v$ is also supported on positive times. Therefore, 
    \begin{equs}
        K^3_{-n}K^3_{-n_{\min}}v(t)=\int_0^t\int_{\T^4}   K^3_{-n}(t-s,x-y)K^3_{-n_{\min}}v(s,y)\rmd y \rmd s\,.
    \end{equs}
    Consequently, since we are only interested in $t\leqslant L^{-2n_{\min}}$, we get 
    \begin{equs}
         \|K^3_{-n}K^3_{-n_{\min}}v \|_{L^\infty}&\leqslant L^{-2n_{\min}}
\| K^3_{-n}\|_{L^\infty_t L^1_x}
         \| K^3_{-n_{\min}}v\|_{L^\infty}\leqslant L^{-2(n_{\min}-n)} N^{-1/12} \sqrt{ n_{\min}} L^{n_{\min}}\\
         \\&\leqslant N^{-1/13} \sqrt {n+1} L^n/2\,,
    \end{equs}
    where again we relied on Lemma~\ref{lem:highfreqsol}.
\end{proof}

We have thus achieved the construction of the solution. We are therefore ready to prove Theorem~\ref{thm:1} stating the convergence of the solution in the logarithmic H\"older-Besov space $\CB C^{-1,-5/8}$.

\begin{proof}[Proof of Theorem~\ref{thm:1}]

    We start by controlling the contribution of the solution to the linearised equation. By a straightforward covariance computation, we have 

  \begin{equs}
     \| K_{-n}^3 \X^{(n_{\max})}\|_{L^\infty_x L^p_\omega  \ell^2_N} \lesssim_L (p^{1/2}+N^{1/2}) L^{n}\,,
  \end{equs}
  alongside the analogous bound on $ \X^{(n_{\max}+a)}- \X^{(n_{\max})}$. A classical Kolmogorov argument thus directly gives
  \begin{equs}
     \| K_{-n}^3 \X^{(n_{\max})}\|_{ L^p_\omega L^\infty_x  \ell^2_N} \lesssim_L (p^{1/2}+ (n+1)^{1/2}+N^{1/2}) L^{n}\,,
  \end{equs}
  thus proving the existence of a random constant $C^\omega_{\smallX}$ with Gaussian moments and such that 
    \begin{equs}
     \|  \X^{(n_{\max})}\|_{ \CB C^{-1,-1/2} ([0,1]\times\T^4,\ell^2_N)} &\lesssim_L C^\omega_{\smallX} \,,\\
 \| \X^{(n_{\max})}-\X\|_{ \CB C^{-1,-5/8} ([0,1]\times\T^4,\ell^2_N) } &\lesssim_L C^\omega_{\smallX} n_{\max}^{-1/8} \,.
  \end{equs}

  Finally, the claim regarding the convergence in probability of $v^{(n_{\max})}$ is deduced from Lemma~\ref{lem:lastlem}. Indeed, randomising the time of existence by setting
\begin{equs}
    n^\omega_{\min}\eqdef\inf\{k\geqslant N^6:\omega\in\Omega_k\}
    \quad\text{and}\quad T^\omega\eqdef L^{-2n^\omega_{\min}}\,,
\end{equs}
we obtain, on the event
\begin{equs}
    \widehat{\Omega}^{(n_{\max})}\eqdef
    \bigcup_{k=N^6}^{n_{\max}}
    \big(\{n^\omega_{\min}=k\}\cap\Omega_k^{(n_{\max})}\big)\,,
\end{equs}
for every $0\leqslant n\leqslant n_{\max}\leqslant\infty$,
\begin{equs}
    \begin{aligned}\label{eq:vbeforeHB}
        \| K^3_{-n}v^{(n_{\max})}\|_{L^\infty([0,T^\omega]\times\T^4)}
        &\leqslant N^{-1/13}\sqrt{n+1}L^n\,,\\
        \| K^3_{-n}\big(v^{(n_{\max})}-v\big)\|_{L^\infty([0,T^\omega]\times\T^4)}
        &\lesssim_N (1+Y^{(n_{\max})})
        \Big(\frac{n+1}{n_{\max}}\Big)^{1/N}
        \sqrt{n+1}L^n\,.
    \end{aligned}
\end{equs}

The finiteness of the negative moment of $T^\omega$ is a
consequence of the tail estimate \eqref{eq:probagoodevent}.
Moreover, since $\{n^\omega_{\min}=k\}\subset\Omega_k$, we deduce
from \eqref{eq:halfconvergenceenproba} and the dominated convergence theorem that
\begin{equs}
    \lim_{n_{\max}\nearrow\infty} \P[\widehat{\Omega}^{(n_{\max})}]=1\,.
\end{equs}
In particular, the first estimate of \eqref{eq:vbeforeHB} also holds almost surely.
  
  To conclude the proof, we can pass from the estimates \eqref{eq:vbeforeHB} to some estimates on the H\"older-Besov norm of $v$. This relies on the fact that $v$ is of H\"older-Besov regularity $-1^-$, which is larger than minus the space-time codimension of the $t=T$ hyperplane, so $v$ can be extended to be null after $t=T$. This extension is achieved in Lemma~\ref{lem:zero-extension} below.

\end{proof}

\begin{lemma}
\label{lem:zero-extension}
Fix $T>0$, $-2<\alpha<0$ and $\beta<0$. Assume that $v$ is a Schwartz distribution on $(-\infty,T)\times\T^4$ which vanishes for negative times, that, for every $n\geqslant0$, $K_{-n}^{3}v$ is a bounded function on $(-\infty,T)\times\T^4$, and that
\begin{equs}
    \sup_{n\geqslant 0}   L^{\alpha n}(1+n)^{\beta}\|K^3_{-n}v \|_{L^\infty((-\infty,T)\times\T^4)} <\infty\,.
\end{equs}

Then, $v$ can be extended to be identically null after $t=T$, and its extension $\widehat v$ to $\R\times\T^4$ satisfies
\begin{equs}
    \supp\widehat v
    \subseteq[0,T]\times\T^4
    \quad\text{and}\quad
    \|\widehat v\|_{\mathcal C^{\alpha,\beta}
        (\R\times\T^4)}
    \lesssim_L \sup_{n\geqslant 0}   L^{\alpha n}(1+n)^{\beta}\| K^3_{-n}v \|_{L^\infty((-\infty,T)\times\T^4)}\,.
\end{equs}
Consequently,
\begin{equs}
    \|v\|_{\CB C^{\alpha,\beta}
        ([0,T]\times\T^4)}
    \lesssim_L \sup_{n\geqslant 0}   L^{\alpha n}(1+n)^{\beta}\|K^3_{-n}v \|_{L^\infty((-\infty,T)\times\T^4)}\,.
\end{equs}
\end{lemma}
\begin{proof}
Fix a smooth increasing function $\eta:\R\rightarrow [0,1]$ such that
$\eta=0$ on $(-\infty,1]$ and $\eta=1$ on $[2,\infty)$, and for $i\geqslant0$ set
\begin{equs}
     \eta_i(t)\eqdef \eta\big(L^{2i}(T-t)\big)
    \quad\text{and}\quad
    \delta_i(t)\eqdef \eta_{i+1}(t)-\eta_i(t)\,,
\end{equs}
so that $\delta_i$ is supported in an interval of length of order $L^{-2i}$, and is at distance from $T$ of the same order. $\delta_i$ satisfies
\begin{equs}\label{eq:nearend}
    \|\partial_t^a\delta_i\|_{L^p_t}
    \lesssim L^{2ai-2i/p}\,.
\end{equs}

With this notation at hand, we are now ready to construct an extension from $(-\infty,T)\times\T^4$ to $\R\times\T^4$. Indeed, $\eta_i$ vanishes near $T$ and $v$ vanishes for
negative times, so $\eta_iv$ has compact support in $(-\infty,T)\times\T^4$, and its extension by zero to $\R\times\T^4$
is therefore well-defined. We denote it by $v_i\eqdef \eta_iv$.

We assume that 
\begin{equs}
 (1+3L^{-2i}\partial_t)^6(1+L^{-2i}\partial_t)^{-18} 
 (1+L^{-4i}(-\Delta)^2)^{-6}v
\end{equs}
is a bounded function. Therefore, this is also the case of 
\begin{equs}
P^{-1}_iv\eqdef (1+L^{-2i}\partial_t)^{-18} (1+L^{-4i}(-\Delta)^2)^{-6}v\,.
\end{equs}

For $\varphi$ smooth and compactly supported and $P_i\eqdef (1+L^{-2i}\partial_t)^{18}
 (1+L^{-4i}(-\Delta)^2)^{6}
$, \eqref{eq:nearend} implies that, denoting by $L^p_T$ the $L^p$-norm on $(-\infty,T)\times\T^4$, 
\begin{equs}
    \|P_i^*(\delta_i\varphi)\|_{L^1_T} \lesssim L^{-2i}\,,
\end{equs}
which in turn yields
\begin{equs}
    |\langle v_{i+1}-v_i,\varphi\rangle|
    =|\langle P^{-1}_i v,P_i^*(\delta_i\varphi)\rangle|
    &\lesssim \Big(\sup_{k\geqslant 0}   L^{\alpha k}(1+k)^{\beta}\|K^{3}_{-k}v \|_{L^\infty_T}\Big)
       L^{-(2+\alpha)i}(1+i)^{-\beta}\,.
\end{equs}
Here, we used that since $(1+3L^{-2i}\partial_t)^{-6}$ is non-anticipative, we have
\begin{equs}
    \|P_i^{-1}v\|_{L^\infty_T}=
 \|(1+3L^{-2i}\partial_t)^{-6}K_{-i}^3v\|_{L^\infty_T}
    \lesssim_L\|K_{-i}^3v\|_{L^\infty_T}\,.
\end{equs}
Under the assumption that $\alpha$ was strictly larger than $-2$, the sum over $i$ of the above is convergent, so $v_i$ converges weakly to a distribution $\widehat{v}$ supported on $[0,T]\times\T^4$, and which agrees with $v$ on $(-\infty,T)\times\T^4$.

Computing the action of the Littlewood-Paley blocks can be achieved in the same way, using the identity
\begin{equs}
      \eta_I=\eta_n+\sum_{j=n}^{I-1}\delta_j\,,
\end{equs}
which yields
\begin{equs}
    \chi_n(\CB D) v_I(z)
    &=
    \big\langle P^{-1}_n v,
       P_n^*\big(\eta_n  \chi_n(\CB D)(z-\bigcdot)\big)\big\rangle+
    \sum_{j=n}^{I-1}
    \big\langle P^{-1}_jv,
       P_j^*\big(\delta_j  \chi_n(\CB D)(z-\bigcdot)\big)\big\rangle\,,
\end{equs}
where the pairings are over $(0,T)\times\T^4$. The test functions satisfy for $j\geq n$ the estimates:
\begin{equs}
  \|P_n^* \big(\eta_n \chi_n(\CB D)(z-\bigcdot)\big)\|_{L^1_T}  &\lesssim1\,,\\
 \|P_j^* \big(\delta_j \chi_n(\CB D)(z-\bigcdot)\big)\|_{L^1_T}
   &\lesssim L^{-2(j-n)}\,.
\end{equs}
To obtain the second one, note that we applied the $L^1$-norm in time to $\delta_j$, thereby creating an $L^\infty$-norm in time of $\chi_n(\CB D)$. Combining these estimates with $\alpha>-2$ yields
\begin{equs}
 \|  \chi_n(\CB D) v_I\|_{L^\infty(\R\times\T^4)}
   &\lesssim \Big(\sup_{k\geqslant 0}   L^{\alpha k}(1+k)^{\beta}\|K^{3}_{-k}v \|_{L^\infty_T}\Big)\Big(
     L^{-\alpha n}(1+n)^{-\beta}
    +\sum_{j=n}^{I-1}
       L^{-2(j-n)}L^{-\alpha j}(1+j)^{-\beta}\Big)\\
&\lesssim
     L^{-\alpha n}(1+n)^{-\beta}
     \Big(\sup_{k\geqslant 0}   L^{\alpha k}(1+k)^{\beta}\|K^{3}_{-k}v \|_{L^\infty_T}\Big)
    \Big(1+\sum_{m\geqslant0}
       L^{-(2+\alpha)m}(1+m)^{|\beta|}
    \Big)\\
    &\lesssim  L^{-\alpha n}(1+n)^{-\beta}\Big(\sup_{k\geqslant 0}   L^{\alpha k}(1+k)^{\beta}\|K^{3}_{-k}v \|_{L^\infty_T}\Big)\,.
\end{equs}

We can now conclude, since $v_I\to\widehat v$ in distributions and all
$v_I$ have support in the same compact set.
Hence $\chi_n(\CB D) v_I(z)\to\chi_n(\CB D)\widehat v(z)$ for
every fixed $n$ and $z$. We can thus take the limit $I\nearrow \infty$ and the supremum over $n$. The bound on the restriction follows by definition.
\end{proof}

\bibliographystyle{Martin}
\bibliography{refs}

\end{document}